\documentclass[reqno,10pt]{amsart}

\usepackage[T1]{fontenc}
\usepackage[utf8]{inputenc}
\usepackage{amsmath,mathrsfs}
\usepackage{amssymb}
\usepackage{mathtools}
\usepackage{graphicx}
\usepackage{float}
\usepackage{tikz}
\usepackage{color}
\usepackage[colorlinks,
linkcolor=red,
anchorcolor=blue,
citecolor=green
]{hyperref}
\usepackage{colonequals}
\usepackage{upgreek}
\usepackage{enumerate,color,xcolor}
\usepackage[normalem]{ulem}

\newtheorem{thm}{Theorem}[section]
\newtheorem{prop}[thm]{Proposition}
\newtheorem{lem}[thm]{Lemma}
\newtheorem{cor}[thm]{Corollary}
\newtheorem{defi}[thm]{Definition}
\newtheorem{assumption}[thm]{Assumption}
\newtheorem{rmk}[thm]{Remark}
\newcommand\ds{\displaystyle}
\makeatletter
\newcommand{\opnorm}{\@ifstar\@opnorms\@opnorm}
\newcommand{\@opnorms}[1]{%
  \left|\mkern-1.5mu\left|\mkern-1.5mu\left|
   #1
  \right|\mkern-1.5mu\right|\mkern-1.5mu\right|
}
\newcommand{\@opnorm}[2][]{%
  \mathopen{#1|\mkern-1.5mu#1|\mkern-1.5mu#1|}
  #2
  \mathclose{#1|\mkern-1.5mu#1|\mkern-1.5mu#1|}
}
\makeatother
\numberwithin{equation}{section}
\newcommand{\beq}{\begin{equation*}}
\newcommand{\eeq}{\end{equation*}}
\newcommand{\ben}{\begin{equation}}
\newcommand{\een}{\end{equation}}
\newcommand{\beno}{\begin{eqnarray*}}
\newcommand{\eeno}{\end{eqnarray*}}
\let\f=\frac
\newcommand{\N}{{\mathbb N}}
\newcommand{\Z}{{\mathbb Z}}
\newcommand{\R}{{\mathbb R}}

\newcommand{\pa}{\partial}

\newcommand{\ba}{\begin{aligned}}
\newcommand{\ea}{\end{aligned}}
 \def\na{\nabla}
\let\pa=\partial
\def\cB{{\mathcal B}}
\def\cC{{\mathcal C}}
\def\cD{{\mathcal D}}

\def\cH{{\mathcal H}}
\def\cI{{\mathcal I}}
\def\cJ{{\mathcal J}}

\def\cP{{\mathcal P}}

\def\RR{\mathfrak{R}}
\def\NN{\mathfrak{N}}
\def\virgp{\raise 2pt\hbox{,}}
\def\cdotpv{\raise 2pt\hbox{;}}

\def\si{\sigma}
\def\C{\mathop{\mathbb C\kern 0pt}\nolimits}
\def\DD{\mathop{\mathbb D\kern 0pt}\nolimits}
\def\EE{\mathop{{\mathbb E \kern 0pt}}\nolimits}
\def\K{\mathop{\mathbb K\kern 0pt}\nolimits}
\def\N{\mathop{\mathbb N\kern 0pt}\nolimits}
\def\Q{\mathop{\mathbb Q\kern 0pt}\nolimits}
\def\R{\mathop{\mathbb R\kern 0pt}\nolimits}
\def\SS{\mathop{\mathbb S\kern 0pt}\nolimits}
\def\HsA{{\mathsf{H}^s_{\mathsf{A}}}}
\def\<{\langle}
\def\>{\rangle}

\def\vf{\varphi}
\def\gs{\gtrsim}
\def\ls{\lesssim}
\def\S{\mathbb{S}}

\def\sinc{\operatorname{sinc} }
\newcommand{\br}[1]{\left\langle {#1} \right\rangle}

\newcommand{\rr}[1]{\left( {#1} \right)}

\newcommand{\Lab}[3]{\left\| {#1} \right\|_{L^{#2}_{#3}}}
\newcommand{\Hab}[3]{\left\| {#1} \right\|_{H^{#2}_{#3}}}

\newcommand{\wei}{{\langle v \rangle}}%v with a cn accent
\newcommand{\weis}{{\langle v_* \rangle}}

\def\ga{{\gamma}}
\def\si{{\sigma}}
\def\th{{\theta}}

\def\tpn{{\tilde{\cP}_{N}}}
\newcommand{\ind}{\mathbf{1}}

\newcommand{\LLbracket}{[\![}
\newcommand{\RRbracket}{]\!]}
\newcommand{\tpnH}{\widetilde{\mathcal P}_N^{\frac{1}{2}}}
\newcommand{\Qp}{Q_p}

\renewcommand{\paragraph}[1]{\par\smallskip\noindent\underline{\textit{#1}}}
\begin{document}
\raggedbottom

\title[Weighted error estimates for the non-cutoff Boltzmann equation]{Weighted Error Estimates for a Fourier Spectral Method of the Spatially Homogeneous Non-Cutoff Boltzmann Equation}

 \author{Yanzhi Gui}
 \address[Yanzhi Gui]{Department of Mathematical Sciences, Tsinghua University, Beijing, 100084, P.R. China.}
 \email{guiyz22@mails.tsinghua.edu.cn}

 \author{Ling-Bing He}
 \address[Ling-Bing He]{Department of Mathematical Sciences, Tsinghua University, Beijing, 100084, P.R. China.}
 \email{hlb@tsinghua.edu.cn}


\begin{abstract}
We study the spatially homogeneous, non-cutoff Boltzmann equation with soft inverse-power-law kernels, for \(1/4 < s < 1\) and \(-1 < \gamma + 2s < 0\). For a filtered Fourier spectral scheme, we prove a weighted \(L^2(\mathbb{R}^3)\) error estimate on fixed time intervals. The estimate compares the zero extension of the spectral solution with the whole-space exact solution and gives a sufficient joint scaling of the velocity truncation radius and the Fourier mode for convergence. This fixed-time estimate extends to a global one, since the true solution converges to equilibrium. Numerical experiments on the BKW solution and a bi-Gaussian relaxation illustrate the scheme's behavior and the slow approach to equilibrium for very soft potentials.
\end{abstract}

\maketitle

\section{Introduction}
\subsection{The equation, the kernel assumptions, and the equilibrium}
The Boltzmann equation describes the evolution of a dilute gas through binary elastic collisions. In the spatially homogeneous setting considered here, the distribution function $f=f(t,v)$ satisfies

\ben\label{eq:Boltzmann}
\f{\partial f}{\partial t}(t, v) = Q(f, f)(t, v), \quad v \in \R^3,
\een
where the bilinear collision operator is
\beq
Q(g, f)(v) = \int_{\R^3} \int_{\S^2} B(v - v_*, \cos\theta)\big[ g(v'_*)f(v')  -  g(v_*)f(v) \big] \, d\sigma \, dv_*.
\eeq
Because the angular kernel is non-integrable, this formula is understood through its cancellation (equivalently, as the limit of angularly cutoff operators); the formal gain and loss terms need not be finite separately.

Here $v,v_*$ are the pre-collisional velocities of two particles and
$v',v_*'$ their post-collisional velocities. They satisfy the conservation laws
of momentum and kinetic energy, and are parametrized by the unit vector
$\sigma\in\S^2$ as
\beq
v^{\prime}=\f{v+v_*}{2}+\f{\left|v-v_*\right|}{2} \sigma,\quad v_*^{\prime}=\f{v+v_*}{2}-\f{\left|v-v_*\right|}{2} \sigma,\quad \sigma \in \S^2,
\eeq
The deflection angle $\theta$ is defined by
$\cos\theta:=\f{v-v_*}{|v-v_*|}\cdot\sigma$, where $\cdot$ denotes the Euclidean
dot product. The nonnegative collision kernel $B(v-v_*,\si)$ depends only on
$|v-v_*|$ and $\cos\theta$. Throughout the paper it satisfies the following
assumptions.

\smallskip
\noindent$\mathbf{(A1)}$ The Boltzmann kernel $B$ takes the product form
\beq
B(v-v_*,\si)=|v-v_*|^\ga \,b\!\left(\f{v-v_*}{|v-v_*|}\cdot\si\right),
\eeq
where $b$ is the hemisphere symmetrization of the angular kernel
$b_{\mathrm{IPL}}$ of an inverse power-law potential:
\beq
b(\cos\theta)=\bigl(b_{\mathrm{IPL}}(\cos\theta)
+b_{\mathrm{IPL}}(-\cos\theta)\bigr)
\mathbf1_{\{0\le\theta\le\pi/2\}}.
\eeq

\noindent$\mathbf{(A2)}$ The original angular kernel satisfies
\beq
C^{-1}\,\theta^{-2-2s}\leq b_{\mathrm{IPL}}(\cos\theta)
\leq C\,\theta^{-2-2s},
\qquad 0<\theta\le\pi,\quad 0<s<1,
\eeq
for some $C\ge1$. Consequently, the hemisphere kernel satisfies
\beq
C_b^{-1}\,\theta^{-1-2s}\leq\sin\theta\,b(\cos\theta)
\leq C_b\,\theta^{-1-2s},\qquad 0<\theta\le\pi/2,
\eeq
where $C_b\ge1$ depends only on $C$ and $s$, and
$b(\cos\theta)=0$ for $\pi/2<\theta\le\pi$.

\noindent$\mathbf{(A3)}$ The parameters $\gamma$ and $s$ satisfy
$-1<\gamma+2s<0$.

\begin{rmk}\label{rmk:parameter-window}
For an inverse power-law potential, $\gamma=(p-5)/(p-1)$ and $s=1/(p-1)$ with
$p>2$, so that $\gamma+4s=1$. Along this curve
\[
-1<\gamma+2s<0\quad\Longleftrightarrow\quad 2<p<3,
\]
since $\gamma+2s=(p-3)/(p-1)$; equivalently $s\in(1/2,1)$ and
$\gamma\in(-3,-1)$. For a fixed angular kernel, i.e.\ for fixed $s$, the
admissible range is the window
\[
-1-2s<\gamma<-2s,
\]
of length one: $s=1/2$ gives $-2<\gamma<-1$, and $s=3/4$ gives
$-2.5<\gamma<-1.5$. The condition $-3<\gamma<0$ is a consequence of
$\mathbf{(A3)}$ and $s<1$, so that the only genuine restriction on $\gamma$ is
$\gamma+2s\in(-1,0)$.
\end{rmk}

\begin{rmk}[Hemisphere convention]\label{rmk:hemisphere}
Let $Q_{\mathrm{IPL}}$ denote the collision operator with angular kernel
$b_{\mathrm{IPL}}$ and the same kinetic factor $|v-v_*|^\gamma$.
The change of variables $\sigma\mapsto-\sigma$ exchanges $v'$ and $v_*'$
and leaves $f'f_*'$ unchanged. Hence
\beq
 Q(f,f)=Q_{\mathrm{IPL}}(f,f).
\eeq
The identity follows first for the original angularly cutoff kernel and
its hemisphere symmetrization, and then by passing to the non-cutoff limit.
Thus \eqref{eq:Boltzmann} is the same nonlinear equation as that defined directly
by the inverse power-law kernel. Results concerning its solutions may
therefore be applied using either representation. The entropy production
also satisfies $D(f)=D_{\mathrm{IPL}}(f)$, since its integrand is unchanged
under $\sigma\mapsto-\sigma$.
We therefore use $D(f)$ and $D_{\mathrm{IPL}}(f)$ interchangeably throughout the paper.
All bilinear operators
below use the hemisphere kernel $b$, as in \cite{He2012,HE18,HJ}.
\end{rmk}

Throughout, $\mu(v)=(2\pi)^{-3/2}e^{-|v|^2/2}$ is the normalized Maxwellian.
For a solution $f$ we write $\mathcal H(f|\mu)$ for the relative entropy with
respect to $\mu$ and $D(f)$ for the entropy production. The H-theorem gives
$\frac{d}{dt}\mathcal H(f|\mu)=-D(f)\le0$, and $D(f)=0$ if and only if $f$ is a
Maxwellian \cite[Lemma~3.4]{Golse2005}. The precise definitions, the conservation
laws, the H-theorem, and the characterization of equilibria are collected in
Section~\ref{sec:entropy}.

\subsection{Related work and positioning}
The rigorous mathematical theory for the spatially homogeneous non-cutoff Boltzmann equation is well-established. We first recall the results on the exact solution that our analysis relies on.

Propagation of
regularity for the non-cutoff operator, with coercivity and commutator estimates,
is due to \cite{He2012,HE18,HJ}; the smoothing mechanism produced by the angular
singularity goes back to \cite{ADLV00}, and global classical solutions for
long-range interactions were obtained in \cite{GS10}. Because the angular kernel
is not integrable, none of the cutoff estimates can be applied directly: the
periodic collision form has to be estimated through its cancellation structure,
which is invisible to the separate gain and loss terms.

The large-time part of the argument uses the convergence of the exact solution to
equilibrium. The entropy method of \cite{CCL2009,Vil02,Villani2003} gives
algebraic decay for soft potentials, and \cite{Mou06} gives exponential decay for
hard potentials; for the non-cutoff case the lower bounds on the solution needed
to control the large-velocity tails were obtained in \cite{HJS2021}. The
monotonicity of the Fisher information \cite{ISV2026} supplies the a priori
growth control that makes the decay quantitative.

Numerically, deterministic Fourier spectral methods, pioneered by \cite{PP96,PR00}, provide a noise-free alternative to the widely used Direct Simulation Monte Carlo (DSMC) method by \cite{Bi,Na}. Later \cite{PTV} derived a Fourier spectral method for non-cutoff kernels and analyzed its grazing-collision limit toward the Landau equation. These methods discretize the collision operator over a truncated velocity domain.
The $O(N^{2d})$ cost of the Galerkin convolution motivated the fast algorithms of \cite{FMP,MP06}, which use a Carleman-type representation to reduce the cost to \( O(M N^d \log N) \), though this acceleration is restricted to special kernels such as the hard-sphere model. For general collision models, efficient schemes with complexity \( O(M N^{d+1} \log N) \) were developed in \cite{GHHH} using low-rank approximations. 
\cite{HQ} subsequently treated non-integrable angular kernels within the same fast Fourier framework. Thus the non-cutoff singularity has already been addressed at the level of collision evaluation and numerical simulation; the question addressed here is the stability and error analysis of the resulting evolution. See also the review \cite{DP14}.

Despite these algorithmic advances, the rigorous error analysis of Fourier spectral methods for the Boltzmann equation remains comparatively scarce. \cite{FM,HQY} establish convergence only to the periodized problem on the torus in the angular cutoff case. \cite{AGT18,GT09} give a complete convergence theory for the conservative spectral method with its Lagrange-multiplier correction, but their analysis is carried out for a cutoff collision operator. A recent work \cite{FGH} on the spatially homogeneous Landau equation demonstrates that rigorous error estimates for the whole-space problem are achievable, and the related work \cite{GHL} analyzed a filtered spectral scheme in a similar way and obtained a better result on the cutoff Boltzmann equation, providing the framework and tools for the present work in the non-cutoff case.

Fourier truncation does not preserve positivity, the collision invariants or entropy dissipation, and several recent works aim to restore such structures. \cite{AGT18,GT09} add a Lagrange-multiplier conservation correction to preserve momentum and energy, the entropic Fourier
method \cite{CFY18} preserves discrete non-negativity
and satisfies a discrete H-theorem, and \cite{PR22} impose moment constraints while
retaining spectral accuracy, whereas \cite{CLL24} construct
a moment-preserving Fourier approximation that is non-negative at the
collocation points through constrained optimization. Equilibrium preservation is a distinct objective: the stability and
convergence of an equilibrium-preserving spectral method were analyzed in
\cite{PR21}. In a different direction, \cite{WC26} approximate the collision
operator by a neural operator that enforces conservation of mass, momentum and
energy, as well as entropy dissipation, by construction. Such constructions could be combined with the filtered Fourier scheme studied here; their analysis would require additional terms to fit in our analysis framework.

There are also alternatives to Fourier velocity discretization, giving other spectral methods for Boltzmann equations. \cite{WC19} compute Hermite--Galerkin collision coefficients for
inverse-power-law interactions, retaining the grazing-angle cancellation
in the angular integrals, while \cite{KS19}
use a Maxwellian-weighted polynomial Petrov--Galerkin formulation on the
whole velocity space.
More recently, \cite{SWW25} introduced scaling and
order adaptivity into Hermite spectral approximation. These algorithmic
developments motivate an error analysis that separates velocity truncation from Fourier approximation for the original equation.
\subsection{Contributions}

We make three contributions. First, we establish finite-time stability and a
weighted solution-level error estimate for the filtered Fourier scheme. On each
fixed interval $[0,T]$, the zero-extended spectral solution converges to the
whole-space solution in $L^\infty([0,T];L^2_k(\mathbb R^3))$ as $R\to\infty$ and
\[
\frac{N^{1-\max\{s,\rho\}}}{R^{2k+3+\rho+|\gamma|}}\to\infty.
\]
Combining this estimate with weighted convergence of the exact solution to
equilibrium gives uniform-in-time convergence of the equilibrium-switched
approximation. Second, we develop
two analytical tools of independent interest: a discrete
Hardy--Littlewood--Sobolev inequality for the periodic collision form whose
summability threshold $\rho>3/2-2s$ is responsible for the restriction
$s>1/4$, and a fractional-order weighted projection--commutator
estimate that pays exactly the derivative loss caused by the angular singularity
and allows the energy method to close in $L^2_k$. Third, we give a
cancellation-based representation and a precomputation strategy for the kernel
modes $\beta(l,m)$, so that the angular singularity is never integrated directly
and the cost per time step is that of the classical spectral method.

\subsection{Main results}

The numerical solution solves
\[
\partial_t f^R_N=Q^R_N(f^R_N,f^R_N),\qquad
f^R_N|_{t=0}=\tpn(f_0\,\psi^R\,\mathbf 1_{\cD_L}),
\]
where $Q^R_N$ is the filtered periodic collision operator; see
Definition~\ref{def:scheme}. The scheme has three ingredients: the velocity
truncation $\psi^R$ with $R>0$; the smooth Fourier filter $\tpn$ with $N$ modes
per direction; and the periodic collision operator $Q_p$, evaluated on the torus
$\cD_L=[-L,L]^3$ with $L=(3+\sqrt2)R/2$. On data supported in $B(0,R)$ the
periodic operator coincides with the whole-space one, so that no aliasing error
is introduced. The kernel modes $\beta(l,m)$ are precomputed from an angular
integral in which the grazing singularity is treated by cancellation. The precise
definitions are collected in Section~\ref{sec:method}.

\begin{assumption}[Initial datum]\label{assump:f0}
Let $f_0\in L^1_{1,0,1}$ (unit mass, zero momentum, unit temperature) be the
initial datum of \eqref{eq:Boltzmann}, with bounded entropy $\cH(f_0):=\int_{\R^3}f_0\log f_0\,dv\le H_0$. Fix $k\ge14$ and
$l\ge2$. We assume that $f_0\in H^3(\R^3)$ and has algebraic decay of arbitrary
order, in the sense that $f_0\in L^\infty_q(\R^3)$ for every $q>0$; only finitely
many moment orders enter the estimates, and we assume arbitrary decay for
simplicity. Notation is as in Section~\ref{sec:method}.
\end{assumption}

\begin{rmk}\label{rmk:assump-f0} \textnormal{
The normalization and entropy bound enter the Fisher-information and coercivity
estimates. The decay assumption supplies every finite initial moment.
Together with $f_0\in H^3$, it also implies
$f_0\in H^{1+2s}_{k+l+3/2}$ by weighted interpolation, since $1+2s<3$.
Lemma~\ref{lem:initial-weighted-regularity} propagates this regularity
and gives local smoothing. Together with Fisher monotonicity,
the moment bounds give arbitrarily slow
growth of each fixed weighted Sobolev norm; the entropy method then yields
uniform positive-time bounds and convergence to equilibrium.
The bound $M_T$ in Proposition~\ref{prop:apriori}
dominates all exact-solution norms used in Section~\ref{sec:stability}, since
$k+3/2,k+2\le k+l+3/2$. A larger fixed $l$ yields the faster tail rate
$R^{-l}$ without changing the initial-data class, although the required
weighted norms and estimate constants depend on $l$.}
\end{rmk}

In the following statements, $f$ denotes the maximal local homogeneous
solution supplied by \cite{He2012}. The proof of
Proposition~\ref{prop:apriori} establishes its global continuation and
the exact-solution bounds used in the numerical analysis.

\begin{prop}\label{prop:apriori}
Let the kernel satisfy $\mathbf{(A1)}$--$\mathbf{(A3)}$. If $f_0$ satisfies Assumption~\ref{assump:f0}, then the solution $f$ of \eqref{eq:Boltzmann} with initial data $f_0$ is global and satisfies $f\in C([0,\infty);H^{1+2s}_{k+l+3/2})\cap C^\infty((0,\infty)\times\R^3)$. Moreover,
\beq
M_\infty:=\sup_{t\ge0}\|f(t)\|_{H^{1+2s}_{k+l+3/2}}<\infty,
\qquad
M_T:=\sup_{t\in[0,T]}\|f(t)\|_{H^{1+2s}_{k+l+3/2}}\le M_\infty.
\eeq
For every $\tau>0$ and every $m,a,p\ge0$, there is a constant
$C_{\tau,m,a,p}$, depending on the initial datum and fixed kernel but
not on time, such that
\ben\label{eq:weighted-equilibration}
\|f(t)-\mu\|_{H^m_a}\le C_{\tau,m,a,p}(1+t)^{-p},\qquad t\ge\tau.
\een
In particular, all fixed weighted Sobolev norms are uniformly bounded
away from the initial time, and every finite moment is uniformly bounded
on $[0,\infty)$.
\end{prop}
The proof is given in Section~\ref{sec:apriori} below.

\begin{rmk}\label{rmk:fisher-isv}
For inverse power-law kernels, the hypothesis $|\gamma|\le2\sqrt{\Lambda_b}$ of
Theorem~\ref{thm:app-ISV}(i) holds in dimension three, so that the Fisher
information is non-increasing along the flow. See the last paragraph of \cite[Section 1.3]{ISV2026}.
Strictly speaking, that paragraph is a claim rather than a rigorously proved theorem: the range $p\ge7/3$ is rigorous by \cite[Proposition~7.11]{ISV2026}, while for $2<p<7/3$ the comparison with a subordinate kernel is verified only numerically in \cite[Appendix~A]{ISV2026}, so the corresponding case rests on this numerical evidence.
\end{rmk}

\begin{thm}[Finite-time stability and weighted error estimate]\label{thm:finite-stability}
Assume that the collision kernel satisfies $\mathbf{(A1)}$--$\mathbf{(A3)}$ with $1/4<s<1$. Fix
\ben\label{eq:rho-range}
\rho\ge0,\qquad \f32-2s<\rho<1.
\een
Let $f_0$ satisfy Assumption~\ref{assump:f0}, let $f$ be the corresponding solution of \eqref{eq:Boltzmann}, and fix $T>0$. For $R>1$, set $L=(3+\sqrt2)R/2$, and let $N\in\N$ be the truncation parameter, with retained modes $k\in\cJ_N=\LLbracket -N,N-1\RRbracket^3$. Define $f^R_N$ by \eqref{eq:num} and let $f_N$ be its zero extension as in \eqref{eq:fN}. There are constants $\RR_T>1$ and $C_T,\kappa_T>0$, independent of $R,N$, which depend only on $k,l,\rho$, the fixed parameters, the collision kernel, the cutoff profiles, the exact-solution bounds on $[0,T]$, and $T$. The same data determine a threshold function $R\mapsto\NN_T(R)>L$, whose value depends on $R$. Whenever $R\ge\RR_T$ and $N\ge\NN_T(R)$, the solution $f^R_N$ exists uniquely on $[0,T]$ and
\ben\label{eq:errorEstimate}
\|f_N(t)-f(t)\|_{L^2_k(\R^3)}
\le C_T\left(\f{R^{2k+3+\rho+|\gamma|}}{N^{1-\max\{s,\rho\}}}+R^{-l}\right)e^{\kappa_Tt},
\qquad 0\le t\le T.
\een
In particular, for fixed $T$, $f_N\to f$ in $L^\infty([0,T];L^2_k)$ along every joint limit satisfying
\beq
R\to\infty,\qquad \f{N^{1-\max\{s,\rho\}}}{R^{2k+3+\rho+|\gamma|}}\to\infty.
\eeq
\end{thm}

Since $\|g\|_{L^2}\le\|g\|_{L^2_k}$ for $k\ge0$, \eqref{eq:errorEstimate} also
holds with the unweighted $L^2$ norm on the left-hand side; this is the norm in
which the numerical error is measured in Section~\ref{sec:numerical}.

\begin{rmk}\label{rmk:rho-rate}
The two strict inequalities in \eqref{eq:rho-range} have different origins.
The lower bound $\rho>3/2-2s$ is the discrete HLS summability condition
\eqref{eq:rho-HLS}, needed no matter how the derivatives are distributed
among the inputs. The upper bound $\rho<1$ reflects the spectral lifting
in Lemma~\ref{lem:spectral-lifting} below: by distributing the total
derivative loss $2s+\rho$ over the three inputs, no single input is lifted
by more than $\max\{s,\rho\}<1$ powers of $N/R$, so the error decays like
$N^{-(1-\max\{s,\rho\})}$. The admissible set $[0,1)\cap(3/2-2s,\infty)$ is
nonempty if and only if $s>1/4$. If $1/4<s\le1/2$, then
$\max\{s,\rho\}=\rho$ for every admissible $\rho$, and the choice
$\rho=3/2-2s+\varepsilon$ with $0<\varepsilon<2s-1/2$ gives the rate
\beq
N^{-(1-\rho)}=N^{-(2s-1/2-\varepsilon)}.
\eeq
If $s>1/2$, one may take $\rho<s$, so that $\max\{s,\rho\}=s$ and the
rate is $N^{-(1-s)}$.
\end{rmk}

For $T>0$, define the equilibrium tail
\ben\label{eq:etaT}
\eta_k(T):=\sup_{t\ge T}\|f(t)-\mu\|_{L^2_k(\R^3)}.
\een
The weighted equilibration result \eqref{eq:weighted-equilibration} in
Proposition~\ref{prop:apriori} gives $\eta_k(T)\to0$ for the solutions covered
there. Following the equilibrium-switching construction in \cite{GHL}, we
define the equilibrium-switched approximation by
\ben\label{eq:global-approx}
f^{\rm gl}_{N,R,T}(t,v):=
\begin{cases}
f_N(t,v),&0\le t\le T,\\
\mu(v),&t>T.
\end{cases}
\een
For a fixed switching time $T$, the error on $[0,T]$ is controlled by
Theorem~\ref{thm:finite-stability}, and the error for $t>T$ is bounded by
$\eta_k(T)$. To achieve a prescribed uniform error tolerance, we first choose
$T$ using the convergence of the exact solution to equilibrium and then choose
$R$ and $N$ using the finite-time estimate.

\begin{thm}[Uniform-in-time convergence after equilibrium switching]\label{thm:mainresult}
Let $f$ be a global exact solution of \eqref{eq:Boltzmann} whose initial datum
satisfies Assumption~\ref{assump:f0}, and assume that $\eta_k(T)\to0$ as
$T\to\infty$. Then, for every $T>0$ and every $R,N$ above
the corresponding finite-time thresholds,
\ben\label{eq:global-error}
\sup_{t\ge0}\|f^{\rm gl}_{N,R,T}(t)-f(t)\|_{L^2_k}
\le
\max\left\{
C_Te^{\kappa_TT}\left(\f{R^{2k+3+\rho+|\gamma|}}{N^{1-\max\{s,\rho\}}}+R^{-l}\right),
\eta_k(T)
\right\}.
\een
Consequently, for every $\varepsilon>0$ there exist a switching time $T_\varepsilon$ and parameters $R_\varepsilon,N_\varepsilon$ such that
\ben\label{eq:global-epsilon}
\sup_{t\ge0}\|f^{\rm gl}_{N_\varepsilon,R_\varepsilon,T_\varepsilon}(t)-f(t)\|_{L^2_k}\le\varepsilon.
\een
Equivalently, choosing $\varepsilon_j\downarrow0$ and the associated triples $(T_j,R_j,N_j)$ produces a sequence of approximations converging to $f$ in $L^\infty(\R_+;L^2_k)$.
\end{thm}

\begin{rmk}[What the estimates give]\label{rmk:qualitative}
For $R$ sufficiently large, the proof of
Theorem~\ref{thm:finite-stability} gives the sufficient resolution
threshold
\[
N\ge C R^{\frac{2k+3+\rho+|\gamma|}{1-\max\{s,\rho\}}},
\]
where $C$ depends on the fixed time interval, the exact-solution bounds,
and the fixed problem parameters. Since $k\ge14$ and $1-\max\{s,\rho\}<1/2$,
the power of $R$ in this sufficient threshold is at least $62$.
Theorem~\ref{thm:finite-stability} gives convergence on each fixed time
interval along joint limits for which the right-hand side of
\eqref{eq:errorEstimate} tends to zero.
Theorem~\ref{thm:mainresult} uses that estimate together with equilibration
to obtain convergence over all time after the switch.
\end{rmk}
\begin{rmk}\label{rmk:practical-rate}
Throughout the paper, all constants and thresholds may depend on $\gamma$, $s$,
the constants in $\mathbf{(A2)}$, and the fixed cutoffs $\psi,\Phi$; these are
fixed once and for all, and we do not repeat this dependence. The exponential
factor in \eqref{eq:errorEstimate} comes from Gronwall's inequality, and the two
terms in the parenthesis correspond to Fourier truncation and velocity
truncation; their relative size is discussed in Section~\ref{subsec:relation}.
\end{rmk}

\subsection{Strategy of the proof}

\noindent\emph{Step 1: reduction to the torus.} On functions supported in
$B(0,R)$ the periodic and whole-space collision operators agree; this is the only
place where the torus enters. Writing $f^R=f\psi^R$ for the truncated exact
solution, the error $g=f^R_N-f^R$ solves an equation whose right-hand side is
split into three terms: the consistency defect between the filtered scheme and
the periodic operator applied to filtered data, the quadratic difference between
the numerical and the truncated exact solution, and the truncation defect which
compares the periodic operator on $f^R$ with $Q(f,f)\psi^R$.

\noindent\emph{Step 2: energy identity in $L^2_k$.} Testing against $g\,m_k^2$
and writing $X=\|g\,m_k\|_{L^2}$ gives
\[
\frac12\frac{d}{dt}X^2=\mathcal I_1+\mathcal I_2+\mathcal I_3 ,
\]
where $\mathcal I_1$ is the consistency error of the filtered scheme,
$\mathcal I_2$ is the quadratic term, and $\mathcal I_3$ is the truncation
defect. The coercivity of the non-cutoff operator \cite{HE18}, applied with the
exact solution as the reference state, whose positive lower bound is available
from \cite{HJS2021}, gives in $\mathcal I_2$ the term $K_0Y^2$ with
$Y=\|\tpn(g)\psi^Rm_k\|_{H^s}$, up to lower-order terms.

\noindent\emph{Step 3: the two new estimates.} The term $\mathcal I_1$ is
controlled by the discrete Hardy--Littlewood--Sobolev inequality, with
summability exponent $\rho>3/2-2s$, and by the weighted commutator estimate;
together they yield
\[
|\mathcal I_1|\lesssim A\bigl((1+X)Y^2+(1+X^2)Y+X+X^3\bigr),\qquad
A:=\frac{R^{2k+3+\rho+|\gamma|}}{N^{1-\max\{s,\rho\}}}+R^{-l},
\]
where the factor $R^{2k+3+\rho+|\gamma|}$ is the price of the weight and of the
angular singularity, and $M$ denotes a bound for the exact-solution norm
$\|f\|_{H^{1+2s}_{k+l+3/2}}$ on $[0,T]$. The truncation defect satisfies $\mathcal I_3\lesssim AM^2X$; the
threshold $k\ge14$ is the amount of weight needed to absorb the $|\gamma|$-loss.
Hence, for $X\le\delta_0$ with $\delta_0$ a small absolute constant,
\[
\frac{d}{dt}X^2+K_0Y^2\lesssim X^2+A^2 .
\]

\noindent\emph{Step 4: bootstrap and the equilibrium switch.} The initial error
satisfies $X(0)\lesssim A$. If $A$ is small enough, a bootstrap and Gronwall's
inequality give $X(t)\lesssim A\,e^{\kappa t}$ on $[0,T]$; this is the content of
Theorem~\ref{thm:finite-stability}, and the smallness of $A$ is exactly the
threshold $N\ge N_T(R)$. For the global statement, let $\eta_k(T)$ be as in
\eqref{eq:etaT}; it tends to zero by Proposition~\ref{prop:apriori}. Choosing
first $T$ and then $R,N$ gives a uniform-in-time approximation. After the
switching time the approximation is prescribed to be $\mu$, which is why no
uniform-in-time stability of the scheme itself is claimed.

\subsection{Organization and open problems}\label{subsec:open}

Section~\ref{sec:method} introduces the notation, the periodic machinery, and the
scheme. Section~\ref{sec:prelim} collects the whole-space estimates used in the
proof, including the regularity and the equilibration of the exact solution.
Section~\ref{sec:periodic-framework} develops the projection and weighted
commutator estimates, Section~\ref{sec:Qp} the periodic collision and kernel-mode
estimates, and Section~\ref{sec:stability} the stability proof and the global
argument. Section~\ref{sec:numerical} reports the numerical experiments.
Appendix~\ref{app:technical} collects the quoted analytical results and
Appendix~\ref{app:beta} the computation of the kernel modes.

Several questions are left open. (a) Can the equilibrium switch be removed, that
is, can one prove a uniform-in-time stability estimate for the scheme itself?
(b) Does the method extend to $s\le1/4$, where the discrete HLS threshold
$\rho>3/2-2s$ is incompatible with the lifting bound $\rho<1$? (c) What happens for
$\gamma+2s\ge0$, that is, for $p\ge3$: Maxwell and hard potentials without angular
cutoff? (d) Can the $R$-dependence in \eqref{eq:errorEstimate} be improved, and
what is the optimal relation between $R$ and $N$? (e) Can the equilibration rate
be made unconditional for $2<p<7/3$? (f) Can the analysis be extended to
space-dependent data, or combined with the fast algorithm of \cite{HQ} with a
controlled additional error?

\section{Notation and the numerical method}\label{sec:method}

We use the following notation.

 \noindent$\bullet$ We use the notation $a \ls b (a \gs b)$ to indicate that there is a uniform constant $C$, which may be different on different lines, such that $a \leq C b (a \geq C b)$. We use the notation $a \sim b$ whenever $a \ls b$ and $b \ls a$.
 
 \noindent$\bullet$  The notation $C_{a_1,\ldots,a_n}$ (or $C(a_1,\ldots,a_n)$) denotes a constant depending on the displayed parameters.

  \noindent$\bullet$ $\mathbf{1}_{\Omega}$ is the characteristic function of the set $\Omega$. We write $\wei:=(1+|v|^2)^{1/2}$ for the Japanese bracket. For $R>0$, let $B_R=B(0,R)=\{v\in\R^3:|v|<R\}$. We use $\br{f, g}:=\int_{\R^3}f(v)\overline{g(v)}\,dv$ to denote the inner product of $f, g$; the conjugation is immaterial for real-valued functions.

   \noindent$\bullet$ For a multi-index $\alpha=(\alpha^1,\alpha^2,\alpha^3)\in \Z_{\ge 0}^3$, we denote the partial derivative operator with respect to $\alpha$ as $\pa^\alpha=\pa^{\alpha^1}_1\pa^{\alpha^2}_2\pa^{\alpha^3}_3$. Also, we denote the order $|\alpha|=|\alpha^1|+|\alpha^2|+|\alpha^3|$, and for two multi-indices $\alpha$ and $\beta$, we define $\alpha\le \beta$ by $\alpha^1\le \beta^1,\alpha^2\le \beta^2,\alpha^3\le \beta^3$.
 \smallskip
\subsection{Function spaces on $\R^3$}
For $f=f(v)$, we use the following function spaces. 

\begin{itemize}
\item[(1).] The normalized space $L^1_{1,0,1}$ is defined as
\ben\label{eq:defL101}
L_{1,0,1}^1:=\left\{0\le f \in L^1 \mid \rho_f=1, u_f=0, T_f=1\right\}.
\een The $L \log L$ space is defined as
\beq
L \log L :=\left\{f(v)\left|\|f\|_{L \log L}=\int_{\mathbb{R}^3}|f| \log (1+|f|) d v<\infty\right.\right\}.
\eeq
\item[(2).] For $p \in [1, \infty)$ and $l \in \mathbb{R}$, we define the weighted $L_l^p$ space as follows:
\beq
L_l^p := \left\{ f(v) \, \bigg| \, \| f \|_{L_l^p} = \left( \int_{\mathbb{R}^3} |f(v)|^p \langle v \rangle^{lp} \, dv \right)^{\f{1}{p}} < \infty \right\},
\eeq
For an integer $m\ge0$, the weighted derivative norm satisfies
\beq
\left(\sum_{|\alpha|\le m}\|\pa^\alpha f\|_{L^2_l}^2\right)^{1/2}
\sim\|\wei^lf\|_{H^m}.
\eeq
This follows from the Leibniz rule, since every derivative of $\wei^l$ divided by $\wei^l$ is bounded, and from the same argument applied to $\wei^{-l}$. We use the Bessel-potential norm in \eqref{eq:defHml} for $H_l^m$.
\item[(3).] For real numbers $k$ and $l$, the weighted Sobolev space $H_l^k$ is defined as follows:
\ben\label{eq:defHml}
H_l^k := \left\{ f(v) \mid \|f\|_{H_l^k} = \left\| \langle D \rangle^k \langle \cdot \rangle^l f \right\|_{L^2} < +\infty \right\},
\een
where $a(D)$ represents a pseudo-differential operator characterized by the symbol $a(\xi)$, given by:
\beq
(a(D) f)(x) := \f{1}{(2 \pi)^3} \int_{\mathbb{R}^3} \int_{\mathbb{R}^3} e^{i(x-y)\cdot\xi} a(\xi) f(y) \, d y \, d \xi.
\eeq
\end{itemize}
\medskip

\subsection{Velocity truncation, periodic domain, weights, and norms}
\label{sec:periodic-domain}

The periodic constructions used throughout the paper---the domain $\cD_L$, the truncation $\psi^R$, the weight
$m_k$, the Fourier filters---are
taken from \cite{GHL}. We recall the definitions in the form needed
here.

\paragraph{Periodic velocity domain.}
Throughout the paper, we define the periodic velocity domain
\begin{equation}\label{eq:Ddef}
\cD_L:=[-L,L]^3,\qquad L:=\frac{3+\sqrt{2}}{2}R, \qquad R\ge 1.
\end{equation}
The choice of $L$ guarantees that any function supported in $B(0,R)$ is identified
with a periodic function on $\cD_L$, and that collision interactions remain inside the domain. Since $\lambda=R/L=2/(3+\sqrt2)$ is a fixed
constant, we may absorb it into the implicit constants of $\ls$ in the following proof.

\paragraph{Velocity truncation function.}
Let $\psi\in C^\infty_0(B(0,1))$ be a fixed radial bump function satisfying
$$
\ind_{\{|v|\le 1/2\}}\le \psi\le \ind_{\{|v|\le 1\}},
$$
and for any scaling parameter $s>0$, define the dilated function
$$
\psi^{s}(v):=\psi(v/s).
$$
Then for $R\ge 1$, the function $\psi^R\in C^\infty_0(B(0,R))$ satisfies
\begin{equation}\label{eq:psidef}
\ind_{\{|v|\le R/2\}}\le \psi^R(v)\le \ind_{\{|v|\le R\}},
\end{equation}
Define the annulus $
\cC_R := \bigl\{ v \in \R^3 \mid R/2 \leq |v| \leq R \bigr\}$.
All positive-order derivatives of $\psi^R$ are supported in $\cC_R$. Scaling gives
\beq
|\pa^{\alpha_0} \psi^R| \ls R^{-|\alpha_0|} \ind_{\cC_R}\le R^{-|\alpha_0|},
\eeq
for every multi-index $\alpha_0$ with $|\alpha_0|\ge 1$.

For any function $f$ defined on $\R^3$, the product $f\psi^R$ is supported in $B(0,R)\subset\cD_L$
and is also regarded as a periodic function on $\cD_L$; conversely a function $g$ on $\cD_L$
supported in $B(0,R)$ can be extended to $\R^3$ by zero. In this situation we shall not
distinguish between the function on $\cD_L$ and its zero extension to $\R^3$:
the same symbol will be used for both, with the intended domain understood
from the context.

\paragraph{Periodic weight function.}
For every real $k$, define the positive periodic weight
\begin{equation}\label{eq:mkdef}
 m_k(v)=
 \begin{cases}
  \langle v\rangle^k,&|v|\le R,\\
  [\psi^{2R}(v)\langle v\rangle
   +(1-\psi^{2R}(v))(R+1)]^k,&R<|v|<2R,\\
  (R+1)^k,&|v|\ge2R.
 \end{cases}
\end{equation}
The formula is specified on $\cD_L$ and extended $2L$-periodically.
Since $2R<L$, it is constant near the boundary of $\cD_L$ and defines
a smooth periodic function.

The weight $m_k$ has the following properties:
\begin{itemize}
	\item[(1)] $m_k$ is a smooth, positive, periodic function on $\cD_L$.
	\item[(2)] For $k\ge 0$ and any $v\in\cD_L$, $\wei^k\sim m_k(v)\ls R^k$. For any $v\in \cD_L\backslash B(0,R)$, $m_k(v)\ge R^k$.
	\item[(3)] For $k \ge 0$ and any multi-index $\alpha\neq 0$,
$|\partial^\alpha m_k(v)|\ls \wei^{k-|\alpha|}\,\mathbf{1}_{|v|\le 2R}\ls m_{k-|\alpha|}(v)$.
	\item[(4)] For any $k_1,k_2$, $m_{k_1}\,m_{k_2}=m_{k_1+k_2}$, and $1\le m_j\le m_{j'}\ \ \text{for }0\le j\le j'$. 
	\item[(5)] For any function $g$ compactly supported in $B(0,R)$, $g(v)\,\wei^k=g(v)\,m_k(v)$ for $v\in\cD_L$.
\end{itemize}
All constants are independent of $R$ when $R\ge1$.

\paragraph{Domain conventions and norm abbreviations.}
When no confusion can arise, we omit the domain from the weighted
periodic norms and write $L^2$ for either $L^2(\R^3)$ or $L^2(\cD_L)$. For example, if $u$ is defined only on $\cD_L$ or supported in $B(0,R)$, we write
$\|u\|_{L^2}$ for $\|u\|_{L^2(\cD_L)}$. If $u$ is supported in $B(0,R)$, then $m_q=\langle v\rangle^q$ on its support, so the periodic norm $\|u\,m_q\|_{L^2(\cD_L)}$
and whole-space weighted norms $\|u\|_{L^2_q(\R^3)}$ coincide there.

We may also abbreviate the unweighted $L^p$ norms on the velocity domain, $\R^3$ or $\cD_L$, to $\|\cdot\|_p$.

\subsection{Fourier coefficients}
\label{sec:fourier-filters}
We fix the Fourier normalization on $\cD_L$ as follows:

\noindent$\bullet$ For any periodic function $f\in L^2(\cD_L)$,
\ben\label{eq:Ffk}
f=\f{1}{(2L)^3}\sum_{k\in\Z^3}\hat{f}(k)e^{i\f{\pi}{L}k\cdot v}\ \ , \text{where} \quad
 \hat{f}(k):=\int_{\cD_L}f(v)e^{-i\f{\pi}{L}k\cdot v}d v.
\een

\noindent$\bullet$   
For functions $f,g\in L^2(\cD_L)$, the $L^2(\cD_L)$ inner product and Parseval's identity are given by
\ben\label{eq:fgfl2}
\br{f,g}_p:=\int_{\cD_L}f(v)\overline{g(v)}\, d v=(2L)^{-3}\sum_{k\in\Z^3}\hat{f}(k)\overline{\hat{g}(k)}, \ \ \|f\|^2_{L^2}=\br{f,f}_p=(2L)^{-3}\sum_{k\in\Z^3}|\hat{f}(k)|^2.
\een

\noindent$\bullet$ The standard Sobolev norms are defined as follows: for $a\ge 0$,
\ben\label{eq:Hda}
\|f\|_{H^a_{per}}^2:=(2L)^{-3}\sum_{k\in\Z^3}|\hat{f}(k)|^2\left( 1+\f{\pi^2|k|^2}{L^2} \right)^{a},\ \ 
\|f\|_{\dot{H}^a_{per}}^2:=(2L)^{-3}\sum_{k\in\Z^3}|\hat{f}(k)|^2\left(\f{\pi|k|}{L} \right)^{2a}.
\een
For $a>0$ the zero mode contributes zero to the homogeneous seminorm. At $a=0$ we use the convention $\dot H^0_{per}=L^2(\cD_L)$ with its full $L^2$ norm.
 
\noindent$\bullet$ For a positive integer $N$, we denote by $\mathbb{P}_N$ the space of trigonometric polynomials on $\cD_L$ with modes in $\cJ_N:=\LLbracket -N, N-1\RRbracket^3
=\{k\in\Z^3:-N\le k_j\le N-1,\ j=1,2,3\}$,
\beq
\mathbb{P}_N:=\operatorname{span}\bigl\{e^{i\f{\pi}{L}n\cdot v}\ :\ n\in\cJ_N\ \bigr\},
\eeq
and by $\cP_N:L^2(\cD_L)\to\mathbb{P}_N$ the orthogonal Fourier projection as
\begin{equation}\label{eq:PNdef}
\cP_N f:=\frac{1}{(2L)^3}\sum_{k\in\cJ_N}\hat f(k)\,e^{i\frac{\pi}{L}k\cdot v}.
\end{equation}
\noindent$\bullet$ For the projection operator $\cP_N$ and $a>s$,
\ben
\ba
\|(I-\cP_N)f\|_{\dot{H}_{per}^s}\ls \left( \f{L}{N} \right)^{a-s}\|f\|_{\dot{H}_{per}^a}, \quad
\|\cP_Nf\|_{\dot{H}^{a}_{per}}\ls \left( \f{N}{L} \right)^{a-s}\|\cP_Nf\|_{\dot{H}_{per}^s}.
\ea
\een

We omit the subscript $p$ or $per$ when the periodic domain is clear.
\begin{rmk}[Periodic versus whole-space Sobolev norms]\label{rmk:per-vs-wholespace}
For any function $f$ compactly supported in the open cell $(-L,L)^3$, we identify it
with its zero extension to $\R^3$ as in the convention above. Then the
periodic norm $\|\cdot\|_{H^s_{per}(\cD_L)}$ defined in \eqref{eq:Hda} and the
whole-space norm $\|\cdot\|_{H^s(\R^3)}$ of \eqref{eq:defHml} agree exactly
when $s$ is a nonnegative integer. 
For noninteger $s$ they may not agree.

The two norms are nevertheless equivalent on functions supported in a fixed
compact subset of $(-L,L)^3$, the constants depending only on $s$, on $L$ and
on the distance of the support from $\pa\cD_L$. In the truncation geometry
\eqref{eq:Ddef}, that is $\operatorname{supp}f\subset B(0,R)$ with
$L=(3+\sqrt2)R/2$, the equivalence $\|f\|_{H^s_{per}(\cD_L)}\sim \|f\|_{H^s(\R^3)}$ is uniform in $R$. See
Lemma~\ref{lem:app-sobolev-comparison} in Appendix~\ref{app:technical}.
\end{rmk}
\subsection{Smoothing projection operator}
We choose a fixed mode-truncation function
$\Phi\in C^\infty(\R^3)$ satisfying
\begin{equation}\label{eq:Phidef}
\ind_{[-0.9,0.9]^3}\le \Phi\le \ind_{[-1,1]^3},\qquad
\Phi(-\xi)=\Phi(\xi),\qquad \sqrt{\Phi}\in C^\infty(\R^3).
\end{equation}
Define the smooth Fourier multipliers $\tpn$ and $\tpnH$ by
\begin{equation}\label{eq:tPNdef}
\tpn f:=\frac{1}{(2L)^3}\sum_{k\in\Z^3}\hat f(k)\,\Phi\Big(\frac{k}{N}\Big)
\,e^{i\frac{\pi}{L}k\cdot v},\qquad
\tpnH f:=\frac{1}{(2L)^3}\sum_{k\in\Z^3}\hat f(k)\,\sqrt{\Phi\Big(\frac{k}{N}\Big)}
\,e^{i\frac{\pi}{L}k\cdot v}.
\end{equation}
Since their multipliers are real,
$\tpn$ and $\tpnH$ are self-adjoint on $L^2(\cD_L)$. 
Although $\cJ_N$ is half open, smooth support implies
$\Phi(k/N)=0$ whenever $|k|_\infty=N$. The nonzero filtered modes therefore
belong to the symmetric set $\{-N+1,\ldots,N-1\}^3$.
The real even full and half filters preserve real-valuedness.

We write $\tpnH:=\tpn^{\f12}$; its symbol is $\sqrt{\Phi(k/N)}$, so that $\tpnH\circ \tpnH=\tpn$. By \eqref{eq:Phidef}, this symbol satisfies the same smoothness, support and plateau conditions as $\Phi(k/N)$.

The smoothing operator $\tpn$ has the following bounds shared with $\tpnH$, although $\tpn^2\ne\tpn$:
\begin{itemize}
	\item $\tpn f\in\mathbb{P}_N$, hence $\tpn \circ \cP_N=\cP_N\circ\tpn=\tpn$, and $\|\tpn f\|_{L^2}\le \|f\|_{L^2}$.
	\item For $a>s$,
\ben\label{eq:1-P}
\ba
\|(I-\tpn)f\|_{\dot{H}_{per}^s}\ls \left( \f{L}{N} \right)^{a-s}\|f\|_{\dot{H}_{per}^a},\quad 
\|\tpn f\|_{\dot{H}^{a}_{per}}\ls \left( \f{N}{L} \right)^{a-s}\|\tpn f\|_{\dot{H}_{per}^s}.
\ea
\een
\end{itemize}

\subsection{Periodic collision operator}
\label{sec:collision-operator}

On $\cD_L$, following the classical spectral method \cite{PP96,PR00,PTV}, the periodic collision operator $\Qp$ is defined as
\begin{equation}\label{eq:Qpdef}
\Qp(g,h)(v):=\int_{[-L,L]^3\times\S^2}B(z,\sigma)\,\ind_{\{|z|\le 2R\}}\,
\big(g(v-z^+)h(v-z^-)-g(v-z)h(v)\big)\,dz\,d\sigma,
\end{equation}
where $z=v-v_*$, $z^+=\frac{z+|z|\sigma}{2}$ and
$z^-=\frac{z-|z|\sigma}{2}$. All shifted arguments of $g,h$ are
evaluated using their $2L$-periodic extensions.

For $s\ge1/2$ the integral in \eqref{eq:Qpdef} is not absolutely convergent at
$\theta=0$. As is standard for non-cutoff kernels, it is understood as a
principal value with respect to the angular variable $\theta$, that is, as the
limit of the operators obtained by restricting the angular integration to
$\cos\theta\le1-\varepsilon$ and then letting $\varepsilon\downarrow0$;
equivalently, the azimuthal integration is performed first.

By \cite[Proposition~3.1]{PR00} or \cite[Proposition~4]{PTV}, if the inputs $g,h$ are supported in
$B(0,R)$ and extended by zero to $\R^3$ with the periodic domain size $L\ge \frac{3+\sqrt{2}}{2}R$, then the periodic collision
operator coincides with its whole-space counterpart:
\begin{equation}\label{eq:Qp-Q-no-alias}
 \Qp(g,h)(v)=Q(g,h)(v),\qquad v\in\cD_L.
\end{equation}
In this case, both $\Qp(g,h)$ and $Q(g,h)$ are supported in
$B(0,\sqrt{2} R)$.

\subsection{The numerical scheme}
\begin{defi}[Numerical approximation to \eqref{eq:Boltzmann}]\label{def:scheme}
\begin{itemize}
\item The numerical solution $f^R_N$ is the solution of the following finite-dimensional system on the torus:
\ben\label{eq:num}
  \partial_t f^R_N=Q^R_N(f^R_N,f^R_N),  \quad f^R_N|_{t=0}=\tpn(f_0\, \psi^R\,\mathbf{1}_{\cD_L}).
 \een
Here $Q^R_N$ is the \textit{truncated periodic collision operator in Fourier space} defined by
\ben\label{defQNR} Q^R_N(g,h):=\tpn^{\f12}\left(\tpn^{\f12}\left(Q_p(G_N,H_N )\right)\, \psi^R\right), \een   
where $G_N:=\tpn(g\psi^R)$, $H_N:=\tpn(h\psi^R)$, with $\tpn,\tpnH$ defined in \eqref{eq:tPNdef}, $Q_p$ defined in \eqref{eq:Qpdef}.
\item By zero-extending $f^R_N$ outside $\cD_L$:
\ben\label{eq:fN}
f_N(t,v)\,:=\,
\left\{\begin{array}{ll}
      \ds   f^{R}_N(t,v), & {\rm if }\, v\in \cD_L,\\[0.5em]
         \ds 0, &  {\rm if }\, v\in \R^3\setminus \cD_L,
\end{array}\right.
\een
we obtain the numerical approximation $f_N$ on $\mathbb{R}^3$.
\end{itemize}
Since $\tpn$ projects onto $\mathbb{P}_N$ and $Q_p$ is quadratic in the Fourier
coefficients, the right-hand side of \eqref{eq:num} defines a quadratic vector
field on a finite-dimensional space; hence \eqref{eq:num} has a unique maximal
solution for every initial datum.
\end{defi}
\subsection{Entropy, equilibrium, and the H-theorem}\label{sec:entropy}
We recall the conservation laws and the entropy structure used in the proof.
Due to the microscopic conservation of mass, momentum, and energy during binary elastic collisions, solutions to the Boltzmann equation formally conserve these macroscopic quantities. For any solution \( f(t, v) \) with initial data \( f_0(v) \), the following moments remain constant in time:
\ben\label{cons}
\int_{\R^3} f(t, v) \, \varphi(v) \, dv = \int_{\R^3} f_0(v) \, \varphi(v) \, dv \quad\text{for the collision invariants}\quad \varphi(v) = 1, v_1, v_2, v_3, \f{|v|^2}{2},
\een
where \( \varphi(v)=1, v_i, \f{|v|^2}{2} \) correspond to mass, the three components of momentum, and kinetic energy, respectively. This conservation law can be derived directly from the weak formulation of the collision operator. For any suitable test function \(\varphi(v)\), we have:
\ben
\int_{\R^3} Q(f,f)(v)\, \varphi(v) \, dv= \f{1}{2} \iint_{\R^3 \times \R^3} \int_{\S^2}  B\left(v-v_*, \sigma\right) f f_* \big(\varphi(v')+\varphi(v'_*)-\varphi(v)-\varphi(v_*)\big) \, d\sigma \, dv_{*} \, dv.
\een
A measurable, finite almost everywhere function $\varphi$ is a collision invariant when
\beq
\varphi(v')+\varphi(v'_*)-\varphi(v)-\varphi(v_*)=0
\quad\hbox{for almost every }(v,v_*,\sigma)\in\R^3\times\R^3\times\S^2.
\eeq
By \cite[Definition~3.5 and Proposition~3.6]{Golse2005}, this condition is equivalent to
$\varphi(v)=a+b\cdot v+c|v|^2$ almost everywhere, with $a,c\in\R$ and $b\in\R^3$.
For these functions the collision bracket vanishes, which gives \eqref{cons}.
The characterization concerns the collision bracket; the integral against a particular density may vanish for other test functions.

The density, mean velocity, and temperature are defined by
\begin{equation} \label{cco}
\rho_f(t):= \int_{\R^3} f(t,v) \, dv, \quad
u_f(t) := \f{1}{\rho_f(t)} \int_{\R^3} v \, f(t,v) \, dv, \quad
T_f(t) := \f{1}{3 \rho_f(t)} \int_{\R^3} |v-u_f(t)|^2\, f(t,v) \, dv.
\end{equation}
These quantities are conserved according to \eqref{cons}. Given these fields, we can define the local Maxwellian (or Gibbs equilibrium state):
\ben\label{MaxGen}
\mu_{\rho_f,u_f,T_f}(v) = \f{\rho_f}{(2\pi T_f)^{3/2}} \, \exp\left({-\f{|v-u_f|^2}{2T_f}}\right),
\een
which shares the same mass, momentum, and energy as $f$.

The system's irreversibility is captured by the \emph{relative entropy} with respect to this Maxwellian:
\ben\label{DefHt}
H(f|\mu_{\rho_f,u_f,T_f})(t) := \int_{\R^3} \left[ f(t,v) \log \left( \f{f(t,v)}{\mu_{\rho_f,u_f,T_f}(v)} \right) - f(t,v) + \mu_{\rho_f,u_f,T_f}(v) \right] \, dv.
\een
This functional is non-negative and serves as a measure of how far the distribution \( f \) is from its local equilibrium \( \mu_{\rho_f,u_f,T_f} \).

For regular solutions for which the following entropy identity is justified, Boltzmann's H-theorem gives
\ben\label{entropyeq}
\f{d}{dt} H(f|\mu_{\rho_f,u_f,T_f})(t) = - D(f(t,\cdot)) \le 0,
\een
where, for regular positive densities, the {\it entropy dissipation rate} is
\ben\label{D(f)}
D(f) := - \int_{\R^3} Q(f,f)(v)\, \log f(v) \, dv \ge 0.
\een
The collision symmetries give
\beq
D(f) = \f{1}{4} \iint_{\R^3 \times \R^3} \int_{\S^2} B\left(v-v_*, \sigma\right) \left( f' f'_* - f f_* \right) \log\f{f' f'_*}{f f_*} \, d\sigma \, dv_{*} \, dv.
\eeq
For $a,b>0$, the function $(a-b)\log(a/b)$ is nonnegative and vanishes exactly when $a=b$.
For nonnegative $f$, the preceding nonnegative integral defines $D(f)\in[0,\infty]$ with the conventions
\beq
(a-b)\log(a/b)=
\begin{cases}
0,&a=b=0,\\
+\infty,&a>0,\ b=0\ \hbox{or }a=0,\ b>0.
\end{cases}
\eeq
Let $f\ge0$ belong to $L^1_2(\R^3)$, with $\int_{\R^3}f\,dv>0$.
Then $D(f)=0$ if and only if
$f'f'_*=ff_*$ for almost every $(v,v_*,\si)\in\R^3\times\R^3\times\S^2$.
For $e=(v-v_*)/|v-v_*|$, the reflection parametrization
$\sigma=e-2(e\cdot\omega)\omega$ is nonsingular on each open hemisphere $e\cdot\omega\ne0$.
Thus the identity also holds almost everywhere in $(v,v_*,\omega)$.
By \cite[Lemma~3.4]{Golse2005}, $f$ is a Maxwellian; that lemma permits $f$ to vanish and only requires nonnegativity and finite mass and energy.
Conversely, the conservation laws give $f'f'_*=ff_*$ for a Maxwellian, hence $D(f)=0$.
Under the normalization used below, the corresponding equilibrium is
\ben\label{eq:mu}
\mu(v):=(2\pi)^{-3/2}e^{-|v|^2/2}.
\een
\smallskip

The conservation laws and entropy inequality provide the basic a priori structure for the analysis below.
\section{Preliminary results (whole space)}\label{sec:prelim}
\setcounter{equation}{0}

\subsection{Estimates for the non-cutoff collision operator on \texorpdfstring{$\R^3$}{R3}}

We first introduce some estimates from \cite{HE18,HJ} for the non-cutoff
Boltzmann collision operator. They are quoted in the generality in which they
are used; some of them hold under weaker assumptions than those of
Theorem~\ref{thm:finite-stability}.
\begin{lem}[\cite{HE18}, Theorem~1.2(2)]\label{lem:HE18-coercivity}
Suppose $g$ is a non-negative and smooth function verifying that
\beq
\|g\|_{L^1} > \delta \quad \text{and} \quad \|g\|_{L^1_2} + \|g\|_{L\log L} < \lambda,
\eeq
and let $\mathbf{A}=0,1$. Then, for sufficiently small $\eta>0$, there
exist positive constants $C_1,\ldots,C_5$ with dependence
\beq
\ba
C_1&=C_1(\delta,\lambda,\eta^{-1}),&
C_2&=C_2(\lambda,\delta),&
C_3&=C_3(\delta,\lambda,\eta^{-1}),\\
C_4&=C_4(\lambda,\delta),&
C_5&=C_5(\lambda,\delta).
\ea
\eeq
such that, if $-1-2s<\gamma<-2s$,
\beq
\ba
\langle -Q(g,f), f \rangle_v & \gs \mathbf{A} \Bigg[ C_1(\delta,\lambda,\eta^{-1}) \left( \|(-\Delta_{\mathbb{S}^2})^{s/2} f\|_{L^2_{\gamma/2}}^2 + \|f\|_{H^s_{\gamma/2}}^2 \right) - \eta C_2(\delta,\lambda) \|f\|_{L^2_{\gamma/2+s}}^2 \\
& \quad - C_3(\delta,\lambda,\eta^{-1}) \left( 1 + \|g\|_{L^{p}_{|\gamma|}}^{\f{(\gamma+2s+3)p}{(\gamma+2s+3)p-3}} \right) \|f\|_{L^2_{\gamma/2}}^2 \Bigg] \\
& \quad + C_4(\lambda,\delta) \|f\|_{H^s_{\gamma/2}}^2 - C_5(\lambda,\delta) \left( 1 + \|g\|_{L^{p}_{|\gamma|}}^{\f{(\gamma+2s+3)p}{(\gamma+2s+3)p-3}} \right) \|f\|_{L^2_{\gamma/2}}^2,
\ea
\eeq
with $p > \f{3}{\gamma+2s+3}$.
\end{lem}
\begin{lem}[\cite{HE18}, Theorem~1.1(3)]\label{thm:noncutoffQfull}

Let $w_1,w_2 \in \mathbb{R}, a,b \in[0,2s]$ with $w_1+w_2=\gamma+2s$ and $a+b=2s$. Then for smooth functions $g,h$ and $f$, it holds that, if $-1<\gamma+2s<0$,
\beq
\ba
|\langle Q(g,h),f \rangle_v| & \ls \left( \|g\|_{L^1_{w_4}} + \|g\|_{L^2_{-(\gamma+2s)}} \right) \|h\|_{H^a_{w_1}} \|f\|_{H^b_{w_2}},
\ea
\eeq
where $w_4 = \max \left\{ -(\gamma+2s),\, \gamma+2s+(-w_1)^++(-w_2)^+ \right\}$.
\end{lem}
\begin{lem}[\cite{HE18}, Theorem~1.4(3)]\label{thm:noncutoffQ}

Let $a,b \in [0,2s], a_1,b_1,w_1,w_2 \in \mathbb{R}$ with $a+b=2s$, $a_1+b_1=s$ and $w_1+w_2=\gamma+s$. Then for smooth functions $g,h$ and $f$, it holds that, if $\gamma<0$,
\beq
\ba
|\langle Q(g,h),f \rangle_v| & \ls \left( \|g\|_{L^1_{-\gamma+2s}} + \|g\|_{L^1_{\gamma+s+(-w_1)^++(-w_2)^+}} + \|g\|_{L^2_{-\gamma}} \right) \\
& \quad \times \left( \left( \|(-\Delta_{\mathbb{S}^2})^{a/2}h\|_{L^2_{\gamma/2}} + \|h\|_{H^a_{\gamma/2}} \right) \left( \|(-\Delta_{\mathbb{S}^2})^{b/2}f\|_{L^2_{\gamma/2}} + \|f\|_{H^b_{\gamma/2}} \right) + \|h\|_{H^{a_1}_{w_1}} \|f\|_{H^{b_1}_{w_2}} \right).
\ea
\eeq
\end{lem}

\begin{lem}[\cite{HJ}, Lemma~B.2]\label{thm:commgfhvk}
Suppose $\gamma < 0$, $\gamma + 2s > -1$ and $k \geq 14$. Then, for any $s \leq \mathbf{a} \leq 1$ and some $0<\varrho<s$, the following estimate holds:
\beq
\ba
& \left| \left( \langle v \rangle^k Q(g,f) - Q(g, \langle v \rangle^k f), h \langle v \rangle^k \right) \right| \\
& \leq C_k \Big( \|g\|_{L^2_{14}} \|f\|_{L^2_{k+\gamma/2}} \|h\|_{L^2_{k+\gamma/2}} + \|f\|_{L^2_{14}} \|g\|_{L^2_{k+\gamma/2}} \|h\|_{L^2_{k+\gamma/2}}  + \|f\|_{L^2_{14}} \|g\|_{H^\varrho_{k-1+\gamma/2}} \|h\|_{H^\varrho_{k+\gamma/2}} \\
& \quad + \|g\|_{L^2_{14}} \|f\|_{H^s_{k+s-\mathbf{a}+\gamma/2}} \|h\|_{H^\varrho_{k+\mathbf{a}-1+\gamma/2}}  + \|g\|_{L^2_{14}} \|f\|_{H^s_{k-1+\gamma/2}} \|h\|_{H^\varrho_{k+\gamma/2}} \Big).
\ea
\eeq
\end{lem}
We introduce an anisotropic Sobolev space associated with the collision operator:  
\ben
\label{eq:defhsA}
\mathsf{H}^s_{\mathsf{A}}\,:=\,\left\{ f:\R^3\mapsto \R, \quad \|f\|_{\mathsf{H}^s_{\mathsf{A}}}^2\;=\;\Lab{(-\Delta_{\S^2})^{\f{s}{2}}f}{2}{\gamma/2}^2+\Hab{f}{s}{\gamma/2}^2<\infty  \right\}.
\een
The next two lemmas are weighted consequences of the preceding collision
estimates. We record the upper bound and coercivity in the forms used
in Section~\ref{sec:stability}.

\begin{lem}\label{thm:weightedQest}
Suppose $\gamma<0$, $-1<\gamma+2s<0$ and $k\ge14$. Then, for all smooth functions $g,h,f$ and every $\varepsilon>0$,
\ben
\ba
|\br{Q(g,h),f\wei^{2k}}|
&\le C_{k,\varepsilon}\|g\|_{L^2_{14}}
 \Bigl(\|h\wei^k\|_{\HsA}\|f\wei^k\|_{\HsA}
 +\|h\|_{L^2_k}\|f\|_{H^s_{k+\gamma/2}}\Bigr)\\
&\quad+\varepsilon\|g\|_{H^s_{k+\gamma/2}}
 \|h\|_{L^2_{14}}\|f\|_{H^s_{k+\gamma/2}}\\
&\quad+C_{k,\varepsilon}\|g\|_{L^2_{k+\gamma/2}}
 \|h\|_{L^2_{14}}\|f\|_{L^2_{k+\gamma/2}}.
\ea
\een
Here $C_{k,\varepsilon}$ also depends on the fixed parameters $\gamma,s$ and on the constants of the collision kernel.
\end{lem}

\begin{proof}
We use weighted monotonicity
\ben\label{eq:whole-weight-monotonicity}
 \|u\|_{H^{r_1}_{\ell_1}}\ls\|u\|_{H^{r_2}_{\ell_2}},
 \qquad 0\le r_1\le r_2,\quad \ell_1\le\ell_2,
\een
which follows from Lemma~\ref{thm:Dml}. Write the commutator 
$\mathcal C_k(g,h)=\wei^kQ(g,h)-Q(g,\wei^kh)$.
For the principal term, apply Lemma~\ref{thm:noncutoffQ} with
$a=b=s$, $a_1=0$, $b_1=s$ and
$(w_1,w_2)=(\gamma/2+s,\gamma/2)$. Since $\gamma+2s<0$ and
$k\ge14$, Cauchy--Schwarz and \eqref{eq:defhsA} give
\ben\label{eq:princ}
 |\br{Q(g,h\wei^k),f\wei^k}|
 \ls\|g\|_{L^2_{14}}
 \bigl(\|h\wei^k\|_{\HsA}\|f\wei^k\|_{\HsA}
       +\|h\|_{L^2_k}\|f\|_{H^s_{k+\gamma/2}}\bigr).
\een
Here the first-input norms
$L^1_{-\gamma+2s}$, $L^1$ and $L^2_{-\gamma}$ are controlled by
$L^2_{14}$, since $-\gamma+2s<5$ and $-\gamma<3$.

For $\br{\mathcal C_k(g,h),f\wei^k}$, apply
Lemma~\ref{thm:commgfhvk} with $s\le\mathbf a\le1$.
Its first, fourth and fifth terms are bounded by the right-hand side
of \eqref{eq:princ}: the extra factors
$\wei^{s-\mathbf a}$, $\wei^{\mathbf a-1}$ and $\wei^{-1}$
are bounded Sobolev multipliers. The second term is already the last
term in the assertion. For the third, put $\vartheta=\varrho/s<1$.
Weighted interpolation in Lemma \ref{thm:interpolationSobolev} and Young's inequality give
\beq\ba
 \|g\|_{H^\varrho_{k-1+\gamma/2}}
 \|f\|_{H^\varrho_{k+\gamma/2}}
 &\ls
 \bigl(\|g\|_{L^2_{k+\gamma/2}}\|f\|_{L^2_{k+\gamma/2}}\bigr)^{1-\vartheta}
 \bigl(\|g\|_{H^s_{k+\gamma/2}}\|f\|_{H^s_{k+\gamma/2}}\bigr)^\vartheta\\
 &\le C_\varepsilon
 \|g\|_{L^2_{k+\gamma/2}}\|f\|_{L^2_{k+\gamma/2}}
 +\varepsilon
 \|g\|_{H^s_{k+\gamma/2}}\|f\|_{H^s_{k+\gamma/2}}.
\ea\eeq
Multiplying by $\|h\|_{L^2_{14}}$ and combining the bounds proves the claim.
\end{proof}

\begin{lem}\label{thm:coercivitync}
Suppose $\gamma<0$, $-1<\gamma+2s<0$ and $k\ge14$. Fix an admissible exponent $0<\varrho<s$ in Lemma~\ref{thm:commgfhvk} and set
\beq
P:=\max\left\{2,\f{2s}{s-\varrho}\right\}.
\eeq
Let $g$ be non-negative and smooth with
\ben
\|g\|_{L^1}>\delta,\qquad \|g\|_{L^1_2}+\|g\|_{L\log L}<\lambda,
\een
and $\|g\|_{H^1_k}<\infty$. Then for any smooth $f$,
\ben\label{eq:coercivity_nc_lem}
-\br{Q(g,f),f\wei^{2k}}\ge K_0\|f\wei^k\|_{\HsA}^2
-C_k\rr{1+\|g\|_{H^1_k}^{P}}\,\|f\wei^k\|_{L^2}^2,
\een
where $K_0=C_0(\delta,\lambda)>0$ depends only on $\delta$ and $\lambda$, and the constant $C_k$ depends only on $k,\delta,\lambda$ and the fixed parameters $\gamma,s,\varrho$ and the collision kernel.
\end{lem}

\begin{rmk}\label{rmk:coercivitync}
The $H^1_k$ hypothesis is convenient rather than sharp: all background
norms in the proof are controlled by $H^\sigma_k$, where
\beq
\sigma:=\max\left\{s,\f{-\gamma-2s}{2}\right\}\in(0,1).
\eeq
This follows from weighted monotonicity and the Sobolev embedding with
$p=6/(\gamma+2s+3)$ used below.
\end{rmk}

\begin{proof}
Let $\vartheta=\varrho/s\in(0,1)$. We decompose
\beq
 \wei^kQ(g,f)=Q(g,f\wei^k)+\mathcal C_k(g,f).
\eeq
Fix the auxiliary $\eta$ in Lemma~\ref{lem:HE18-coercivity} and take
$p=6/(\gamma+2s+3)$; the exponent on $\|g\|_{L^p_{|\gamma|}}$
is then $2$. Since
$H^{(-\gamma-2s)/2}\hookrightarrow L^p$, $(-\gamma-2s)/2<1$,
and $\gamma/2+s<0$, that lemma gives
\beq
 -\br{Q(g,f\wei^k),f\wei^k}
 \ge c_0\|f\wei^k\|_{\HsA}^2
 -C\bigl(1+\|g\|_{H^1_k}^2\bigr)\|f\wei^k\|_{L^2}^2.
\eeq
Here $c_0>0$ depends only on the bounds and fixed kernel.

In Lemma~\ref{thm:commgfhvk}, all norms of $g$ are bounded by
$\|g\|_{H^1_k}$, while $k\ge14$ controls the low-order norms of $f$
by $\|f\wei^k\|_{L^2}$.
Weighted interpolation and the nonpositive extra weights, as in
the proof above, therefore yield
\beq\ba
 |\br{\mathcal C_k(g,f),f\wei^k}|
 \ls\|g\|_{H^1_k}\Bigl(
       \|f\wei^k\|_{L^2}^2
       +\|f\wei^k\|_{L^2}^{2-\vartheta}\|f\wei^k\|_{\HsA}^{\vartheta}
       +\|f\wei^k\|_{L^2}^{1-\vartheta}\|f\wei^k\|_{\HsA}^{1+\vartheta}
       \Bigr).
\ea\eeq
Here we also use \eqref{eq:defhsA} to get $\|f\|_{H^s_{k+\gamma/2}}\le \|f\wei^k\|_{\HsA}$. Young's inequality bounds the right-hand side by
\beq
 \varepsilon\|f\wei^k\|_{\HsA}^2
 +C_{\varepsilon,k}\bigl(1+\|g\|_{H^1_k}^{P}\bigr)
  \|f\wei^k\|_{L^2}^2,
\eeq
since
\beq
 1,\quad \f{2}{2-\vartheta},\quad \f{2}{1-\vartheta}
 \le P=\max\{2,2/(1-\vartheta)\}.
\eeq
Taking $\varepsilon=c_0/2$ proves \eqref{eq:coercivity_nc_lem}.
\end{proof}

\subsection{A priori regularity of the exact solution}\label{sec:apriori}

We first prove propagation of regularity and local smoothing for the
local solution of \cite{He2012}. We then derive quantitative Sobolev bounds from Fisher
information, and use the entropy method to obtain uniform bounds and
convergence to equilibrium.

\begin{lem}[Propagation of regularity and local smoothing]\label{lem:initial-weighted-regularity}
Suppose $0<s<1$, $-3<\gamma<0$, $-1<\gamma+2s<0$, and $a>16$.
Let the angular kernel $b$ satisfy the two-sided bound in $\mathbf{(A2)}$.
If $f_0\ge0$ is not identically zero and
$f_0\in H^3\cap\bigcap_{q>0}L^\infty_q$, then the local solution of
\cite{He2012} satisfies, for some $T_0>0$,
\ben\label{eq:initial-H-strong}
 f\in C([0,T_0];H^3)\cap C([0,T_0];H^{1+2s}_a),\qquad f(0)=f_0.
\een
Every finite moment is locally bounded on its maximal $H^3$ existence
interval $[0,T_*)$. Moreover, $f$ is smooth on $(0,T_*)\times\R^3$, and for every
$m,b\ge0$ and $0<\tau<T<T_*$,
\beq
 \sup_{\tau\le t\le T}\|f(t)\|_{H^m_b}<\infty.
\eeq
\end{lem}

\begin{proof}
Choose one finite moment order
$Q\ge\max\{\psi(3),3a/(1-s),12\}$, where $\psi$ is the moment
threshold in Theorem~\ref{thm:app-He2012}.
The initial assumptions give $f_0\in H^3\cap L^1_Q$, so this theorem
provides $f\in C([0,T_0];H^3)\cap L^\infty([0,T_0];L^1_Q)$.
In particular, $\|f\|_\infty$ is bounded there.

The truncated-moment calculation propagates every other fixed
moment on this same existence interval. Indeed, for $q>2$, the
symmetrized weak collision form and second-order angular cancellation give
\beq
 \f{d}{dt}M_q(t)
 \le C_q\iint ff_*|v-v_*|^{\gamma+2}
       (\wei^{q-2}+\weis^{q-2})\,dv\,dv_*
 \le C_q(1+\|f(t)\|_\infty)
 M_{\max\{2,q-\delta_\gamma\}}(t),
\eeq
where $M_q(t):=\|f(t)\|_{L^1_q}$ and
$\delta_\gamma=\min\{2,|\gamma|\}>0$; constants also depend on mass and
energy. For $|v-v_*|<1$, the kernel $|v-v_*|^{\gamma+2}$ is integrable
and $\|f\|_\infty$ suffices. On the complement, mass and energy control
the extra power, since $\gamma+2<2$. Use the bounded test functions
$\varphi_R(v)=\wei^q\chi(v/R)$, where $\chi$ is a nonnegative radial,
nonincreasing smooth cutoff equal to one near zero. Then
$\varphi_R\uparrow\wei^q$ and
$|D^2\varphi_R|\le C_q\wei^{q-2}$ uniformly in $R$.
Induction in increments of $\delta_\gamma$, starting from $M_2$,
therefore justifies the calculation before passage to the limit.
Thus all moments propagate on the same local interval, without an
intersection of moment-dependent lifespans.

For completeness, the weighted interpolation inequality used here and
below is
\ben\label{eq:exact-weighted-interpolation}
 \|u\|_{H^r_b}\le C\|u\|_{H^R_\eta}^{\theta}
                    \|u\|_{H^{r_0}_L}^{1-\theta},\qquad
 \theta=\f{r-r_0}{R-r_0},\quad b=\theta\eta+(1-\theta)L,
\een
for $0\le r_0<r<R$ and real weights. To see this, localize into a smooth
unit-cube partition, use ordinary Sobolev interpolation on each piece,
and sum by H\"older; polynomial weights are comparable to constants
on each cube. A larger interpolated weight also controls the target norm.
Set $r=1+2s<3$ and $B=3a/(3-r)$. Then
\beq
 \|u\|_{H^r_a}\le C\|u\|_{H^3}^{r/3}
                            \|u\|_{L^2_B}^{1-r/3},\qquad
 \|f(t)\|_{L^2_B}^2\le\|f(t)\|_\infty M_{2B}(t).
\eeq
In particular, $f_0\in H^r_a$: indeed,
$\|f_0\|_{L^2_B}\ls\|f_0\|_{L^\infty_q}$ whenever $q>B+3/2$.
Our choice of $Q$ ensures $2B\le Q$. Apply the first inequality to
$u=f(t)-f(t_0)$: its $H^3$ norm tends to zero and its $L^2_B$ norm
stays bounded. This proves propagation of the initial regularity and
continuity in $H^{1+2s}_a$, including at $t=0$.

We next establish a priori smoothing estimates for smooth solutions
on a local interval $[0,T]$.
For each fixed $L\ge0$, interpolation gives
\beq
 \|f\|_{H^2_L}
 \ls\|f\|_{H^3}^{2/3}
       \|f\|_{L^2_{3L}}^{1/3},
 \qquad
 \|f\|_{L^2_{3L}}^2
 \le\|f\|_\infty M_{6L}.
\eeq
Thus each weighted $H^2$ norm is controlled by the local $H^3$ bound
and a fixed moment.
For an integer $m\ge3$ and $b\ge0$, set
\beq
 E_{m,b}=\sum_{|\alpha|\le m}
       \|\wei^b\pa^\alpha f\|_2^2,
 \qquad X=\|f\|_{H^{m+s}_{b+\gamma/2}}.
\eeq
Suppose the required $H^{m-1}_L$ norms are bounded on $[t_0,T]$.
Differentiating the equation and applying the coercivity, upper bound
and weight-commutator estimates of \cite{He2012} gives
\beq
 E_{m,b}'+cX^2\le C,
 \qquad X^2\ge cE_{m,b}^{1+s}.
\eeq
Indeed, the highest nonlinear products have derivative orders
$(m,s)$ and $(1,m-1+s)$ besides the test factor $X$.
Interpolation with a sufficiently large fixed $H^{m-1}_L$ weight
gives powers $X^{1+1/(1+s)}$ and $X^{1+s/(1+s)}$, both strictly
below $X^2$. The remaining nonlinear products and the principal
commutator remainders are lower order and are absorbed in the same way.
For $L\ge b-\gamma/(2s)$, the second inequality follows from
$\|f\|_{H^m_b}\ls
 X^{1/(1+s)}\|f\|_{H^{m-1}_L}^{s/(1+s)}$.
The constants depend on the indicated lower-order bounds on $[t_0,T]$,
but not on $E_{m,b}(t_0)$. Comparison with a singular supersolution yields
\beq
 E_{m,b}(t)\le C\bigl(1+(t-t_0)^{-1/s}\bigr),
 \qquad t_0<t\le T.
\eeq
Starting from the weighted $H^2$ bound and choosing successive interior
starting times proves every fixed order and weight away from zero.
Only finitely many moment orders are needed for each such estimate;
fractional derivative orders follow by interpolation.

These a priori estimates are justified by regularizing the kinetic
factor as $(\epsilon^2+|v-v_*|^2)^{\gamma/2}$, $0<\epsilon\le1$, and
approximating the initial datum in $H^3$ by nonnegative smooth rapidly
decreasing functions with uniform bounds on each fixed moment.
We use the local construction of \cite{He2012}, retaining the
non-cutoff angular kernel.
On the common local interval, the $H^3$, moment and collision estimates
are uniform in $\epsilon$, and Fourier regularization or difference
quotients justify the differentiated energy estimates.
The bounds above are independent of the approximate initial
high-order norms, so compactness, lower semicontinuity and local
uniqueness give the same positive-time bounds for $f$.
Every compact subinterval of $[0,T_*)$ is covered by finitely many
local restarts, whose common lifespan depends only on the bounded
$H^3$ norm and finitely many fixed moments there.
The equation then supplies time regularity, completing the proof.
\end{proof}

\begin{lem}[Quantitative bounds from Fisher information]\label{lem:fisher-slow-growth}
Let $0<s<1$, $-3<\gamma<0$, and $\gamma+2s>-1$, and assume the angular bounds in $\mathbf{(A1)}$--$\mathbf{(A2)}$.
Let $f\ge0$ be a smooth homogeneous solution on $[\tau,T_*)$, with
all fixed weighted Sobolev norms finite on compact subintervals.
Assume fixed mass, energy and entropy bounds, and, with
$M_q(t):=\|f(t)\|_{L^1_q(\R^3)}$,
\ben\label{eq:slow-growth-inputs}
 I(f(t))\le K_\tau,\qquad
 M_q(t)\le C_q(1+t)\quad\hbox{for every finite }q>2.
\een
Then, for every $m,a\ge0$ and $\varepsilon>0$,
\ben\label{eq:exact-slow-growth}
 \|f(t)\|_{H^m_a}\le C_{m,a,\varepsilon,\tau}(1+t)^\varepsilon,
 \qquad \tau\le t<T_*.
\een
The constants depend on finitely many moment bounds and initial norms
at $\tau$, but not on the upper endpoint $T_*$.
\end{lem}

\begin{proof}
We call a nonnegative quantity slowly growing if it is bounded by
$C_\varepsilon(1+t)^\varepsilon$ for every $\varepsilon>0$, with
constants independent of $T_*$. Finite sums, products and fixed positive
powers preserve this property. We write $\mathfrak S(t)$ for a generic
nonnegative slowly growing function of $t$; the symbols
$\mathfrak S_1(t)$ and $\mathfrak S_m(t)$ below are instances of the
same convention.

\smallskip
\noindent\underline{\it{Low-order bounds.}}
For fixed $q>2$, interpolate between conserved energy and a larger moment:
\ben\label{eq:exact-slow-moments}
 M_q(t)\le M_2^{(Q-q)/(Q-2)}M_Q(t)^{(q-2)/(Q-2)}
 \le C_Q(1+t)^{(q-2)/(Q-2)},\qquad Q>q.
\een
Thus every fixed moment is slowly growing. Fisher information gives
\beq
 \|f\|_3\ls I(f),\qquad
 \|f\|_2\le M_0^{1/4}\|f\|_3^{3/4},\qquad
 \|\na f\|_{3/2}\le2\|\sqrt f\|_6\|\na\sqrt f\|_2\ls I(f).
\eeq
The Hardy--Littlewood--Sobolev inequality and the boundedness of Riesz
transforms yield
\beq
 \||D|^{1/2}f\|_2\ls\|\na f\|_{3/2}.
\eeq
Consequently $\|f\|_{H^{1/2}}$ is uniformly bounded. Moreover,
\ben\label{eq:exact-low-weighted}
 \|f\|_{L^2_A}^2\le\|f\|_3^{3/2}M_{4A}^{1/2},\qquad
 \|f\|_{H^d_A}\ls\|f\|_{H^{1/2}}^{2d}
                 \|f\|_{L^2_{A/(1-2d)}}^{1-2d},\quad 0<d<\f12.
\een
Hence every fixed weighted $L^2$ norm and every $H^d_A$ norm with
$d<1/2$ is slowly growing.

\smallskip
\noindent\underline{\it{Coercivity and differentiated energy.}}
We use the isotropic collision estimates of \cite{He2012}, with their
coefficient dependence made explicit. Choose
\beq
 \max\{0,(-\gamma-1)/2\}<\rho_0<s.
\eeq
In the cancellation term put $G=f\wei^{-\gamma}$ and
$H=h\wei^{\gamma/2}$. Since
$\chi_\gamma(z)=|z|^\gamma\mathbf1_{|z|<1}$ belongs to
$L^{3/(1+2\rho_0)}$, Young and Sobolev give
\beq
 \int(\chi_\gamma*G)H^2\,dv
 \ls\|G\|_{3/2}\|H\|_{H^{\rho_0}}^2,
 \qquad \|f\wei^b\|_{3/2}\le\|f\|_3^{1/2}M_{2b}^{1/2}\quad(b\ge0).
\eeq
The far-relative-velocity term costs $C\|G\|_1\|H\|_2^2$.
Combining this with the principal coercivity estimate in \cite{He2012}
and absorbing $H^{\rho_0}$ into $H^s$ gives
\ben\label{eq:exact-isotropic-coercivity}
 -\br{Q(f,h),h}\ge c\|h\|_{H^s_{\gamma/2}}^2
                    -K(t)\|h\|_{L^2_{\gamma/2}}^2.
\een
Here $c>0$ depends only on the hydrodynamic and entropy bounds, and
$K$ is slowly growing. Indeed the remaining principal coefficient
involves $M_{|\gamma+2|}$, which is bounded, while absorbing
$B\|H\|_{H^{\rho_0}}^2$ costs only
$CB^{s/(s-\rho_0)}\|H\|_2^2$. This also treats $\gamma+2s=0$
without an exponential-in-moment coefficient.

For an integer $m\ge1$, write
\beq
 E_{m,a}:=\sum_{|\alpha|\le m}\|\wei^a\pa^\alpha f\|_2^2
 \sim\|f\|_{H^m_a}^2,\qquad
 X:=\|f\|_{H^{m+s}_{a+\gamma/2}}.
\eeq
Translation invariance gives
$\pa^\alpha Q(f,f)=\sum_{\beta\le\alpha}\binom{\alpha}{\beta}
Q(\pa^\beta f,\pa^{\alpha-\beta}f)$.
For the term $\beta=0$, use \eqref{eq:exact-isotropic-coercivity}
and the weight commutator in \cite{He2012}.
For $s<1/2$ the commutator has a derivative order $\rho_c<s$
in both test factors; for $s\ge1/2$ it has order $s$ in one factor
and order zero in the other. Taking $0\le\rho_c<s$, all principal
remainders are therefore bounded by
\beq
 K(t)\bigl(\|f\|_{H^m_B}^2+
       \|f\|_{H^{m+\rho_c}_B}^2+X\|f\|_{H^m_B}\bigr)
\eeq
for a sufficiently large fixed weight $B$; unused terms may be omitted.
The coefficients are weighted $L^1$ and $L^{3/2}$ norms of $f$,
and hence are slowly growing.

For $\beta\ne0$, apply the trilinear upper bound of \cite{He2012}
directly with test function $\wei^{2a}\pa^\alpha f$ and weights
$N_2=a+\gamma/2+2s$, $N_3=\gamma/2-a$.
Their sum is $\gamma+2s$, and the test norm is controlled by $X$.
Weighted $L^1$ and $L^{3/2}$ norms of the first input are controlled
by $L^2$ with a larger fixed weight. This gives
\ben\label{eq:exact-differentiated-energy}
 \f{d}{dt}E_{m,a}+cX^2
 \le K(t)\bigl(\|f\|_{H^m_B}^2+
       \|f\|_{H^{m+\rho_c}_B}^2+X\|f\|_{H^m_B}\bigr)
 +CX\sum_{j=1}^m\sum_{r=1}^j
       \|f\|_{H^r_A}\|f\|_{H^{j-r+s}_B}.
\een
All weights are finite and fixed. The cited upper bounds extend to
signed inputs by positive/negative-part decomposition, bounded on
the weighted fractional spaces of orders below one that occur here.
The pairings follow first with smooth localization and then by the
compact-time weighted bounds; no uniform-in-time regularity is assumed
in deriving this inequality.

\smallskip
\noindent\underline{\it{First derivative and induction.}}
Choose $0<d<\min\{s,1/2\}$. For $m=1$, let
$Z=1+\|f\|_{H^d_L}$ with a sufficiently large fixed $L$.
Interpolation \eqref{eq:exact-weighted-interpolation} gives
\beq
 \theta_1=\f{1-d}{1+s-d},\qquad
 \theta_s=\f{s-d}{1+s-d},\qquad
 e:=1-\theta_1-\theta_s=\f d{1+s-d}>0.
\eeq
The nonlinear product in \eqref{eq:exact-differentiated-energy} satisfies
\ben\label{eq:exact-first-absorption}
 X\|f\|_{H^1_A}\|f\|_{H^s_B}
 \ls X^{2-e}Z^{1+e}
 \le\epsilon X^2+C_\epsilon Z^{2(1+s)/d}.
\een
Every principal remainder has strictly smaller derivative order than
$1+s$ and is absorbed by the same interpolation and Young inequalities.
Hence, for a slowly growing function $\mathfrak S_1(t)$,
\beq
 E_{1,a}'+cX^2\le \mathfrak S_1(t),\qquad
 X^2\gs Z^{-2s/(1-d)}E_{1,a}^{1+s/(1-d)}.
\eeq
The strict gap $e>0$ is supplied by Fisher's positive Sobolev derivative.

Suppose next that every fixed $H^{m-1}_L$ norm is slowly growing,
where $m\ge2$, and take $Z=1+\|f\|_{H^{m-1}_L}$ with $L$ large enough.
The top products in \eqref{eq:exact-differentiated-energy} obey
\beq\ba
 X\|f\|_{H^m_A}\|f\|_{H^s_B}
 &\le\epsilon X^2+C_\epsilon Z^{4+2/s},\\
 X\|f\|_{H^1_A}\|f\|_{H^{m-1+s}_B}
 &\le\epsilon X^2+C_\epsilon Z^{4+2s},\\
 X\|f\|_{H^r_A}\|f\|_{H^{m-r+s}_B}
 &\le\epsilon X^2+C_\epsilon Z^4\qquad(2\le r\le m-1).
\ea\eeq
The first two interpolation exponents are $1/(1+s)$ and $s/(1+s)$;
in the third line both derivative orders are at most $m-1$.
The lower-$j$ terms and the principal remainders are treated in the
same way. We obtain
\ben\label{eq:exact-high-damping}
 E_{m,a}'+cX^2\le \mathfrak S_m(t),\qquad
 X^2\gs Z^{-2s}E_{m,a}^{1+s},
\een
with $\mathfrak S_m(t)$ slowly growing.

Finally, if $Y'+cA(t)^{-1}Y^{1+\eta}\le \mathfrak S(t)$, $\eta>0$, and
$A,\mathfrak S\ge1$ are slowly growing, then so is $Y$. For any prescribed
$P>0$, choose $u,v>0$ with $u+v<P(1+\eta)$, bound
$A\le C(1+t)^u$, $\mathfrak S\le C(1+t)^v$, and compare with the increasing
supersolution $C_0(1+t)^P$. A sufficiently large $C_0$ controls both
the differential inequality and the value at $\tau$.
This proves the first-derivative bound and then the induction in
\eqref{eq:exact-high-damping}, without losing a power of time by
discarding dissipation. Fractional orders follow by interpolation.
\end{proof}

\begin{proof}[Proof of Proposition~\ref{prop:apriori}]
\noindent\underline{\it{Global continuation.}}
Let $f$ be the maximal local solution of \cite{He2012}, with existence
interval $[0,T_*)$. Lemma~\ref{lem:initial-weighted-regularity} supplies
propagation of its weighted regularity and local smoothing.
The conserved quantities and the entropy inequality are
\ben\label{eq:exact-initial-entropy}
 \int f\,dv=1,\quad\int vf\,dv=0,\quad\int |v|^2f\,dv=3,
 \qquad \cH(f(t))+\int_0^tD(f(r))\,dr\le\cH(f_0)\le H_0.
\een
These are the identities of the local entropy solution. They also
follow from angular truncation and the symmetrized weak form;
$s<1$ supplies second-order angular integrability, and continuity at
$t=0$ together with the moment bounds justifies passage to the initial time.
They also bound $\int f|\log f|$ uniformly, since
$f\log^-f\le f\wei^2+C e^{-\wei^2/2}$.

Fix $0<\tau<T_0$. The Fisher information criterion and monotonicity in
Theorem~\ref{thm:app-ISV} (See Remark~\ref{rmk:fisher-isv} for the condition), applied on each compact subinterval of
$[\tau,T_*)$, give
\ben\label{eq:positive-time-inputs}
 I(f(t))\le I(f(\tau))<\infty,\qquad \tau\le t<T_*.
\een
Here $f(\tau)\in H^2_2$, and all subsequent applications concern the
smooth, positive, decaying solution already constructed locally.
To verify positivity, fix an interior time. A zero of $f$ has
$\pa_t f=0$ and $\na_vf=0$ by nonnegativity, so the loss vanishes
and the gain is nonnegative and finite by second-order cancellation.
Any positive ball $B(c,r)$ forces positivity on $B(c,\sqrt2r)$:
otherwise take $v_*=c$ and scattering angles near $\pi/2$, so that
both postcollisional velocities lie in $B(c,r)$ and the gain is
strictly positive. Positive mass supplies the first ball, and iteration
excludes all zeros. Thus the smooth-solution hypotheses of the Fisher
theorem hold. No global existence result is used in this step.

By Remark~\ref{rmk:hemisphere}, we use the original inverse power-law
kernel for the moment estimate. Since $b_{\mathrm{IPL}}(\cos\theta)>0$
for $0<\theta<\pi$ and
\ben\label{eq:exact-CCL-kernel}
 0<\int_{\S^2}b_{\mathrm{IPL}}(\cos\phi)\sin^2\phi\,d\sigma<\infty,
 \qquad |u|^\gamma\ge\langle u\rangle^\gamma,
\een
the hypotheses of Theorem~\ref{thm:app-CCL} hold with
$A_*=A^*=\int_{\S^2}b_{\mathrm{IPL}}(\cos\phi)\sin^2\phi\,d\sigma$.
Thus the finite-interval moment estimate in Theorem~\ref{thm:app-CCL}
gives $M_q(t)\le C_q(1+t)$ for every fixed $q>2$ and $t<T_*$,
with constants independent of the upper time endpoint.
Lemma~\ref{lem:fisher-slow-growth} now applies on $[\tau,T_*)$.
If $T_*<\infty$, it bounds $\|f(t)\|_{H^3}$ and any fixed restart
moment uniformly as $t\uparrow T_*$. The local existence result in
Theorem~\ref{thm:app-He2012}, with one fixed moment order above $\psi(3)$, then gives
a common positive lifespan for data $f(t)$ near $T_*$. Local uniqueness
extends $f$ beyond $T_*$, a contradiction. Hence $T_*=\infty$.
In particular,
\ben\label{eq:exact-finite-time-moments}
 \sup_{0\le t\le T}\|f(t)\|_{L^1_q}<\infty
 \qquad(T<\infty,\ q\ge0),
\een
and \eqref{eq:exact-slow-growth} holds for all positive times away from zero.

\smallskip
\noindent\underline{\it{Entropy decay.}}
Fix $p>3/(3+\gamma)$ and an integer $n>7/2$.
Lemma~\ref{lem:fisher-slow-growth} and Sobolev embedding give
\beq
 \|f(t)\|_{W^{2,\infty}}+\|f(t)\|_{L^p}
 \le C_\varepsilon(1+t)^\varepsilon\qquad(t\ge\tau)
\eeq
for every $\varepsilon>0$. By Remark~\ref{rmk:hemisphere}, we may apply
Theorem~\ref{thm:app-HJS} using $b_{\mathrm{IPL}}$ and its angular bounds
in $\mathbf{(A2)}$. For a fixed sufficiently
large $K$, and after any further positive time shift, it yields
\ben\label{eq:exact-pointwise-lower}
 f(t,v)\ge c_\varepsilon
       \exp\{-C_\varepsilon(1+t)^{A\varepsilon}\wei^K\},
 \qquad A=A(s,\gamma,K)<\infty.
\een
We use $\varepsilon\le1$ as required by that theorem; it can be chosen
arbitrarily small. In particular, one need not assume $p=3$, which
would be inadmissible when $\gamma\le-2$.

Write $\mathcal H(t)=H(f(t)\mid\mu)$ and, for positive $x,y$, set
$\Psi(x,y)=(x-y)\log(x/y)$. The lower bound, the slowly growing
$L^\infty$ norm and \eqref{eq:exact-slow-moments} imply, for every
fixed $q>K+2$ and every $\zeta>0$,
\beq
 |\log f(t,v)|\le C_\zeta(1+t)^{\zeta/2}\wei^K,
 \qquad M_q(t)\le C_{q,\zeta}(1+t)^{\zeta/2}.
\eeq
Let $D_2(f)$ be the reference entropy production with collision kernel
$1+|v-v_*|^2$ and constant angular factor. Theorem~\ref{thm:app-Villani}
and the entropy bound imply $D_2(f)\ge c_H\mathcal H$.
By Remark~\ref{rmk:hemisphere}, $D(f)=D_{\mathrm{IPL}}(f)$, and
$\mathbf{(A2)}$ gives $b_{\mathrm{IPL}}(\cos\theta)\ge C^{-1}\pi^{-2-2s}>0$
for $0<\theta\le\pi$. For $R\ge1$, comparison of kernels therefore gives
\beq
 D(f)\ge cR^{-(2-\gamma)}\bigl(D_2(f)-\mathcal T_R(f)\bigr),
\eeq
where
\beq
 \mathcal T_R(f):=\f14\iiint_{|v-v_*|>R}
 (1+|v-v_*|^2)\Psi(f'f_*',ff_*)\,d\sigma\,dv_*\,dv.
\eeq
This tail uses the finite reference angular measure, not the original
nonintegrable factor $b$. By energy conservation and the pre/postcollisional
change of variables, it is bounded by
\beq\ba
 \mathcal T_R(f)
 &\le C(1+t)^{\zeta/2}\iint_{|v-v_*|>R}
 ff_*(1+|v-v_*|^2)(\wei^K+\weis^K)\,dv_*\,dv\\
 &\le C_{q,\zeta}(1+t)^\zeta R^{-(q-K-2)}.
\ea\eeq
For the last step, split according to the larger velocity, whose modulus
is at least $R/2$, and use $M_0M_q$.
We have proved
\beq
 D(f)\ge cR^{-(2-\gamma)}
 \bigl(\mathcal H-C_{q,\zeta}(1+t)^\zeta R^{-(q-K-2)}\bigr).
\eeq
If $\mathcal H=0$ the solution is Maxwellian. Otherwise choose $R\ge1$
so that the error is $\mathcal H/2$, enlarging the constant using
the fixed entropy upper bound. With $b_q=(2-\gamma)/(q-K-2)$,
the positive-time entropy identity $\mathcal H'=-D$ gives
\beq
 \mathcal H'+c(1+t)^{-\zeta b_q}\mathcal H^{1+b_q}\le0,
 \qquad
 \mathcal H(t)\le C_{q,\zeta}(1+t)^{-1/b_q+\zeta}
 \quad(\zeta b_q<1).
\eeq
The identity holds on every positive-time subinterval: the polynomial
bound on $|\log f|$, smoothness and the moment bounds justify it by
truncation.
Since $q$ is arbitrarily large, the relative entropy decays at every
algebraic rate.

\smallskip
\noindent\underline{\it{Uniform weighted regularity and convergence.}}
Set $h=f-\mu$. Pinsker's inequality and the slowly growing
$L^\infty$ norm imply
\beq
 \|h\|_2\le\|h\|_\infty^{1/2}\|h\|_1^{1/2}
 \le C_\varepsilon(1+t)^\varepsilon\mathcal H^{1/4}.
\eeq
For any fixed $m,a\ge0$, choose an integer $n>2m$ and use
\eqref{eq:exact-weighted-interpolation} to obtain
\beq
 \|h\|_{H^m_a}\ls\|h\|_{H^{n/2}_a}
 \ls\|h\|_{H^n_{2a}}^{1/2}\|h\|_2^{1/2}
 \le C_\varepsilon(1+t)^\varepsilon\mathcal H^{1/8}.
\eeq
This proves the asserted arbitrary algebraic convergence and, in
particular, \eqref{eq:weighted-equilibration}. It also gives uniform
positive-time $H^m_a$ bounds. For $A>q+3/2$,
\beq
 M_q(t)\le\|\wei^{q-A}\|_2\|f(t)\|_{L^2_A},
\eeq
so every fixed moment is uniformly bounded as well. Finally combine
the positive-time bound for $H^{1+2s}_{k+l+3/2}$ with
Lemma~\ref{lem:initial-weighted-regularity} at $a=k+l+3/2$ to obtain $M_\infty$.
\end{proof}

\section{Periodic framework: projection, weights, and commutators}\label{sec:periodic-framework}
\setcounter{equation}{0}
Let the periodic velocity domain $\cD_L=[-L,L]^3$, with $L=\f{3+\sqrt{2}}{2}R$ and $R>1$ defined in \eqref{eq:Ddef}. We give the Fourier and weighted projection estimates used in the stability proof. Throughout this section, constants may depend on the fixed cutoff $\psi$ and filter $\Phi$, but are independent of $R$, $L$ and $N$ unless stated otherwise.

The Fourier definition \eqref{eq:Hda} gives the isometric interpolation identity
\[
 [H^a_{per}(\cD_L),H^b_{per}(\cD_L)]_\theta
 =H^{(1-\theta)a+\theta b}_{per}(\cD_L),\qquad 0\le a<b,\quad 0<\theta<1.
\]
Thus interpolation of uniform operator bounds on this scale introduces
no additional dependence on $L$.

\subsection{Projection--weight commutators}
We first recall the projection--weight estimates from \cite{GHL}.
\begin{lem}[\cite{GHL}, Lemma 2.1]\label{thm:comm}
Let $f\in L^2(\cD_L)$ and let $m\in C^1(\cD_L)$ be a periodic function. When $N>L$, the following estimates for $\tpn (fm)-(\tpn f)m$ hold:
\begin{itemize}
	\item[(1)] There exists a constant depending only on the bump function $\Phi$ such that
\ben
\|\tpn (fm)-(\tpn f)\,m\|_{L^2}\ls \f{L}{N}\|f\|_{L^2}\|\nabla m\|_{L^\infty}.
\een
\item[(2)] When $m=m_k$ is the weight function defined by \eqref{eq:mkdef} with any real number $k\ge 1$,
\ben
\|\tpn (fm_k)-(\tpn f)\,m_k\|_{L^2}\ls \f{L}{N}\|fm_{k-1}\|_{L^2},
\een
where the constant depends only on $k$.

\end{itemize}
\end{lem}

\begin{cor}[\cite{GHL}, Corollary 2.1]\label{thm:gnmk}Let $g\in L^2(\cD_L)$ and $m_k$ be the weight function defined by \eqref{eq:mkdef}. Then the following estimates hold:
\begin{itemize}
	\item [(1)]When $N>L$ with $k\ge 1$,
	\ben\label{eq:gnmk}
	\|\tpn(g)\,m_k\|_{L^2}\ls \|g\,m_k\|_{L^2},
	\een
	where the constant depends only on $k$.
	\item [(2)]When $k\ge 1$ and $N>L$,
	\ben\label{eq:gymk}
	\|\tpn(g\,\psi^R\,m_k)-\tpn(g)\,\psi^R\,m_k\|_{L^2}\ls \f{L}{N}\|g\,m_{k-1}\|_{L^2},
	\een
	where the constant depends only on $k$.
\end{itemize}

\end{cor}

We extend Lemma~\ref{thm:comm} to $H^s(\cD_L)$, for $s\ge0$. Since $\tpn$ commutes with derivatives, the Leibniz formula reduces integer-order estimates to $L^2$ commutators. We first prove the weighted norm equivalence and multiplication estimates needed for this argument and for interpolation to real orders.

\begin{lem}\label{lem:weighted-estimates}
Let $m_k$ be the weight function defined by \eqref{eq:mkdef}. For $s\ge 0$, let $\Lambda^s$ denote the Fourier multiplier on $\cD_L$ defined by
\beq
\widehat{\Lambda^s f}(n)=\Bigl(1+\f{\pi^2|n|^2}{L^2}\Bigr)^{s/2}\,\hat{f}(n),\qquad n\in\Z^3,
\eeq
so that $\|f\|_{H^s_{per}}=\|\Lambda^s f\|_{L^2(\cD_L)}$ by \eqref{eq:Hda}.
\begin{itemize}
\item[(1)] For any $s\ge 0$ and any $k\ge \lceil s\rceil$,
\ben\label{eq:weighted-equiv}
\|\Lambda^s(m_k f)\|_{L^2(\cD_L)}\sim\|m_k\,\Lambda^s f\|_{L^2(\cD_L)},
\een
or equivalently $\|m_k f\|_{H^s_{per}}\sim\|m_k\,\Lambda^s f\|_{L^2}$.
\item[(2)] For any $0\le s_1\le s_2$ and $0\le k_1\le k_2$,
\ben\label{eq:weighted-derivatives}
\|g\,m_{k_1}\|_{H^{s_1}(\cD_L)}\ls\|g\,m_{k_2}\|_{H^{s_2}(\cD_L)}.
\een
\end{itemize}
All constants are independent of $R$ and $L$.
\end{lem}

\begin{proof}
It suffices to consider smooth periodic functions. Write $w=m_k$.
The definition of the weight gives
$|\pa^\alpha w^{\pm1}|\ls w^{\pm1}$ for every fixed multi-index
$\alpha$, uniformly in $R,L$.
For $\ell\in\Z_{\ge0}$, Leibniz's rule applied to $wf$ and to $f=w^{-1}(wf)$ gives
\ben\label{eq:Hell-equiv}
 \|m_kf\|_{H^\ell}
 \sim\Big(\sum_{|\alpha|\le\ell}\|m_k\pa^\alpha f\|_2^2\Big)^{1/2}.
\een
In particular, for every $|\beta|\le\ell$,
\ben\label{eq:weighted-derivatives-bound}
 \|m_k\pa^\beta f\|_2
 \ls\sum_{|\alpha|\le|\beta|}\|\pa^\alpha(m_kf)\|_2
 \ls\|m_kf\|_{H^{|\beta|}}.
\een

To compare weighted derivatives with $w\Lambda^\ell f$, set
$T_\alpha=\pa^\alpha\Lambda^{-\ell}$ for $|\alpha|\le\ell$.
The symbols of both $T_\alpha$ and $T_\alpha^*$ satisfy the derivative
bounds in Lemma~\ref{lem:app-weighted-multiplier}.
Expanding $(1+|\xi|^2)^\ell=\sum_{|\alpha|\le\ell}c_\alpha\xi^{2\alpha}$,
with $c_\alpha>0$, gives
\[
 \pa^\alpha=T_\alpha\Lambda^\ell,
 \qquad
 \Lambda^\ell=\sum_{|\alpha|\le\ell}c_\alpha T_\alpha^*\pa^\alpha.
\]
Applying that lemma to these identities gives
\begin{equation}\label{eq:weighted-integer-bessel}
 \Big(\sum_{|\alpha|\le\ell}\|w\pa^\alpha f\|_2^2\Big)^{1/2}
 \sim\|w\Lambda^\ell f\|_2.
\end{equation}

For $0<\sigma<1$, the same lemma gives
\[
 \|\Lambda^\sigma(wf)-w\Lambda^\sigma f\|_2\ls\|wf\|_2,
 \qquad
 \|wf\|_2=\|w\Lambda^{-\sigma}\Lambda^\sigma f\|_2
 \ls\|w\Lambda^\sigma f\|_2.
\]
Together with $\|wf\|_2\le\|wf\|_{H^\sigma}$, these imply
\begin{equation}\label{eq:weighted-fractional-base}
 \|wf\|_{H^\sigma}\sim\|w\Lambda^\sigma f\|_2,
 \qquad 0\le\sigma<1,
\end{equation}
where $\sigma=0$ is immediate.

Now write $s=\ell+\sigma$, with $\ell\in\Z_{\ge0}$ and $0\le\sigma<1$.
The coefficients $w^{-1}\pa^\beta w$ and $w\pa^\beta w^{-1}$
are uniformly bounded in $W^{1,\infty}$, so multiplication by them is
bounded on $H^\sigma$ by interpolation between $L^2$ and $H^1$.
Applying Leibniz's rule to $wf$ and $w^{-1}(wf)$, as above, and then
using \eqref{eq:weighted-fractional-base} and
\eqref{eq:weighted-integer-bessel}, we obtain
\[
 \begin{aligned}
 \|wf\|_{H^{\ell+\sigma}}
 \sim\Big(\sum_{|\alpha|\le\ell}
       \|w\pa^\alpha f\|_{H^\sigma}^2\Big)^{1/2}
 \sim\Big(\sum_{|\alpha|\le\ell}
       \|w\pa^\alpha\Lambda^\sigma f\|_2^2\Big)^{1/2}
 \sim\|w\Lambda^{\ell+\sigma}f\|_2.
 \end{aligned}
\]
This proves (1).

For (2), put $u=gm_{k_2}$. Since $k_1-k_2\le0$, the definition of the
weight gives uniformly bounded derivatives of every fixed order for
$m_{k_1-k_2}$. Leibniz's rule and interpolation thus give
\beq
 \|gm_{k_1}\|_{H^{s_1}}
 =\|m_{k_1-k_2}u\|_{H^{s_1}}
 \ls\|u\|_{H^{s_1}}
 \le\|u\|_{H^{s_2}}.
\eeq
All the estimates extend by density, completing the proof.
\end{proof}

\begin{lem}\label{lem:aux}
Let $\psi^R\in C^\infty_0(\cB(0,R))$ be the smooth cutoff defined by \eqref{eq:psidef}. Let $m_k$ be the weight function defined by \eqref{eq:mkdef}. For any $s\ge 0$ and $g\in H^s(\cD_L)$, the following estimates hold:
\begin{itemize}
\item[(1)] It holds that
\ben\label{eq:cutoffHsall}
\|g\,\psi^R\|_{H^s(\cD_L)}\ls\|g\|_{H^s(\cD_L)}.
\een
\item[(2)] For any $k\ge0$,
\ben\label{eq:Rkweight}
\|g\,m_k\|_{H^s(\cD_L)}\ls R^k\|g\|_{H^s(\cD_L)}.
\een
\end{itemize}
All constants are independent of $R$ and $L$, depending only on $s$ and $k$.
\end{lem}

\begin{proof}
For (1) we prove the integer-order bounds first, then interpolate to real orders.

\smallskip\underline{\it{Point (1).}}
For integer order $s=\ell\in\Z_{\ge0}$:
For $\ell=0$, $|\psi^R|\le1$ gives $\|g\psi^R\|_{L^2}\le\|g\|_{L^2}$. Assume the bound for $H^{\ell-1}$ ($\ell\ge1$). Then
\beq
\|g\psi^R\|_{H^\ell}\ls \|g\psi^R\|_{H^{\ell-1}}+\sum_{|\alpha|=\ell}\|\partial^\alpha(g\psi^R)\|_{L^2}.
\eeq
The $H^{\ell-1}$ term is $\ls\|g\|_{H^{\ell-1}}\le\|g\|_{H^\ell}$ by the induction hypothesis. For $|\alpha|=\ell$, Leibniz yields
\beq
\partial^\alpha(g\psi^R)=(\partial^\alpha g)\psi^R+\sum_{\beta<\alpha}\binom{\alpha}{\beta}(\partial^\beta g)(\partial^{\alpha-\beta}\psi^R).
\eeq
The first term satisfies $\|(\partial^\alpha g)\psi^R\|_{L^2}\le\|\partial^\alpha g\|_{L^2}$. For $\beta<\alpha$ we have $|\alpha-\beta|\ge1$, and the cutoff satisfies $|\partial^{\alpha-\beta}\psi^R|\ls R^{-|\alpha-\beta|}\le1$ (as $R\ge1$), while $\|\partial^\beta g\|_{L^2}\le\|g\|_{H^{\ell-1}}\le\|g\|_{H^\ell}$. Summing the finitely many terms depending only on $\ell$, we obtain $\|\partial^\alpha(g\psi^R)\|_{L^2}\ls\|g\|_{H^\ell}$.

For noninteger $s>0$, complex interpolation between $H^{\ell-1}$ and $H^\ell$ with $\ell=\lceil s\rceil$ extends the bound to all $s\ge0$.

\smallskip
\smallskip\underline{\it{Point (2).}}
For every fixed $k\ge0$, the definition of $m_k$ and its derivative bounds give
$\|\partial^\alpha m_k\|_{L^\infty}\ls_{k,\alpha}R^k$
for every multi-index $\alpha$, since $R\ge1$.
Thus Leibniz's rule yields
\[
 \|g m_k\|_{H^\ell}\ls_{k,\ell}R^k\|g\|_{H^\ell},
 \qquad \ell\in\Z_{\ge0}.
\]
Interpolation between adjacent integer orders proves \eqref{eq:Rkweight}
for every $s\ge0$, with constants independent of $R$ and $L$.
\end{proof}

We lift the $L^2$ commutators to real Sobolev orders by the Leibniz rule, Lemma~\ref{lem:weighted-estimates} and interpolation.

\begin{prop}[$H^s$ commutator with a periodic function]\label{thm:commHsgen}
Let $s\ge 0$, $f\in H^s(\cD_L)$, $N>L$, and let $m\in C^{\lceil s\rceil+1}(\cD_L)$ be periodic. Then
\ben
\|\tpn(fm)-(\tpn f)\,m\|_{H^s}\ls\f{L}{N}\,\|f\|_{H^s}\,\|\nabla m\|_{W^{\lceil s\rceil,\infty}},
\een
where $\|\nabla m\|_{W^{k,\infty}}:=\sum_{j=0}^{k}\|\nabla^{j+1} m\|_{L^\infty}=\sum_{j=0}^{k}\|\nabla^{j}(\nabla m)\|_{L^\infty}$ is the standard $W^{k,\infty}$ norm of $\nabla m$. The constant depends only on $s$, independent of $R,N,L$.
\end{prop}

\begin{proof}\underline{\it{Step 1. Integer case $\ell\in\Z_{\ge0}$.}}
For $\ell=0$ this is Lemma~\ref{thm:comm}(1). For $\ell\ge1$, set $C(f,m)=\tpn(fm)-(\tpn f)m$. The $H^\ell$ norm splits as
\beq
\|C(f,m)\|_{H^\ell}\ls\sum_{|\alpha|\le\ell}\|\partial^\alpha C(f,m)\|_{L^2}.
\eeq
For each term $|\alpha|\le\ell$, since $\tpn$ commutes with all derivatives, the Leibniz rule gives
\ben\label{eq:leibniz_comm}
\partial^\alpha C(f,m)=\sum_{\beta\le\alpha}\binom{\alpha}{\beta}
\Bigl[\tpn\bigl((\partial^\beta f)(\partial^{\alpha-\beta}m)\bigr)-\bigl(\tpn(\partial^\beta f)\bigr)(\partial^{\alpha-\beta}m)\Bigr].
\een
For each $\beta\le\alpha$, the bracketed term is a commutator of $\tpn$ with the multiplier $\partial^{\alpha-\beta}m$. Since $m\in W^{\ell+1,\infty}$ and $|\alpha-\beta|\le\ell$, we have $\partial^{\alpha-\beta}m\in W^{1,\infty}$. Applying Lemma~\ref{thm:comm}(1) to each such commutator yields
\beq
\bigl\|\tpn\bigl((\partial^\beta f)(\partial^{\alpha-\beta}m)\bigr)-\bigl(\tpn(\partial^\beta f)\bigr)(\partial^{\alpha-\beta}m)\bigr\|_{L^2}
\ls\f{L}{N}\|\partial^\beta f\|_{L^2}\,\|\nabla(\partial^{\alpha-\beta}m)\|_{L^\infty}.
\eeq
Now $\|\partial^\beta f\|_{L^2}\le\|f\|_{H^\ell}$ (since $|\beta|\le\ell$), and
\beq
\|\nabla(\partial^{\alpha-\beta}m)\|_{L^\infty}\le\|\nabla^{|\alpha-\beta|+1}m\|_{L^\infty}\le\sum_{j=0}^{\ell}\|\nabla^{j+1} m\|_{L^\infty}=\|\nabla m\|_{W^{\ell,\infty}}.
\eeq
Summing over the finitely many $\beta\le\alpha$ (the number of terms depends only on $\ell$ and the dimension $3$) and then over all $|\alpha|\le\ell$, we obtain
\beq
\sum_{|\alpha|\le\ell}\|\partial^\alpha C(f,m)\|_{L^2}\ls\f{L}{N}\|f\|_{H^\ell}\,\|\nabla m\|_{W^{\ell,\infty}}.
\eeq
This completes the integer case.

\smallskip
\noindent\underline{\it{Step 2. Interpolation to real $s\ge0$.}}
For $s=0$ the result is Lemma~\ref{thm:comm}(1). For non-integer $s>0$, let $\ell=\lceil s\rceil$; then $\ell-1<s<\ell$. The linear operator $T_m:f\mapsto\tpn(fm)-(\tpn f)m$ satisfies, by Step~1,
\beq
\|T_m\|_{H^{\ell-1}\to H^{\ell-1}}\ls\f{L}{N}\|\nabla m\|_{W^{\ell-1,\infty}},\qquad
\|T_m\|_{H^\ell\to H^\ell}\ls\f{L}{N}\|\nabla m\|_{W^{\ell,\infty}}.
\eeq
Since $\|\nabla m\|_{W^{\ell-1,\infty}}\le\|\nabla m\|_{W^{\ell,\infty}}$, both endpoint norms are bounded by $C\f{L}{N}\|\nabla m\|_{W^{\ell,\infty}}$. Complex interpolation gives $\|T_m\|_{H^s\to H^s}\ls\f{L}{N}\|\nabla m\|_{W^{\ell,\infty}}=\f{L}{N}\|\nabla m\|_{W^{\lceil s\rceil,\infty}}$.
\end{proof}

\begin{prop}[$H^s$ commutator with $m_k$]\label{thm:commHsgenmk}
Let $s\ge 0$, real $k\ge\lceil s\rceil+1$, $f\in H^s(\cD_L)$, $N>L$. Then
\ben
\|\tpn(f m_k)-(\tpn f)\,m_k\|_{H^s}\ls\f{L}{N}\,\|f\,m_{k-1}\|_{H^s},
\een
where the constant depends only on $s$, $k$, independently of $R,N,L$.
\end{prop}

\begin{proof}\underline{\it{Step 1. Integer case $\ell\in\Z_{\ge0}$ with $k\ge \ell+1$.}}
The hypothesis $k\ge\lceil s\rceil+1$ ensures $k\ge\ell+1$.
For $\ell=0$ this is Lemma~\ref{thm:comm}(2). For $\ell\ge 1$, set $C_k(f)=\tpn(f m_k)-(\tpn f)m_k$. Decompose the $H^\ell$ norm as
\beq
\|C_k(f)\|_{H^\ell}\ls\sum_{|\alpha|\le\ell}\|\partial^\alpha C_k(f)\|_{L^2}.
\eeq
For each term $|\alpha|\le\ell$, applying the Leibniz rule as in~\eqref{eq:leibniz_comm} with $m=m_k$ gives
\ben\label{eq:leibniz_Ck}
\partial^\alpha C_k(f)=\sum_{\beta\le\alpha}\binom{\alpha}{\beta}
\bigl[\tpn\bigl((\pa^\beta f)(\pa^{\alpha-\beta}m_k)\bigr)-\bigl(\tpn(\pa^\beta f)\bigr)(\pa^{\alpha-\beta}m_k)\bigr].
\een
We distinguish two cases for $\beta\le \alpha$.

\smallskip
\noindent\underline{\it{Case 1: $\beta=\alpha$.}} Here the multiplier is $m_k$ itself. Applying Lemma~\ref{thm:comm}(2) with $f$ replaced by $\pa^\alpha f$ yields
\beq
\|\tpn((\pa^\alpha f)m_k)-(\tpn(\pa^\alpha f))m_k\|_{L^2}
\ls\f{L}{N}\|(\pa^\alpha f)\,m_{k-1}\|_{L^2}
\ls\f{L}{N}\|f m_{k-1}\|_{H^\ell},
\eeq
where the last inequality is \eqref{eq:weighted-derivatives-bound} with weight index $k-1\ge\ell$. 

\smallskip
\noindent\underline{\it{Case 2: $|\alpha-\beta|>0$.}} Here the multiplier is $\pa^{\alpha-\beta}m_k$. Denote $p=|\alpha-\beta|\ge 1$ and define
\beq
w(v):=\f{\pa^{\alpha-\beta}m_k(v)}{m_{k-1}(v)},
\eeq
which is well-defined since $m_{k-1}>0$. The bound $|\pa^{\alpha-\beta}m_k|\ls m_{k-p}$ (property (3) of $m_k$) together with $m_{k-p}\ls m_{k-1}$ (as $p\ge1$) yields $\|w\|_{L^\infty}\ls1$. Differentiating $w\,m_{k-1}=\pa^{\alpha-\beta}m_k$,
\beq
(\partial_i w)\,m_{k-1}+w\,\partial_i m_{k-1}=\partial_i\pa^{\alpha-\beta}m_k,
\eeq
whence $|\partial_i w|\ls\f{|\partial_i\pa^{\alpha-\beta}m_k|+|w||\partial_i m_{k-1}|}{m_{k-1}}\ls\f{m_{k-p-1}+m_{k-2}}{m_{k-1}}\le C_{k,p}$. Thus $\|\nabla w\|_{L^\infty}\ls1$, both bounds independent of $R$.

Now write $\pa^{\alpha-\beta}m_k=m_{k-1}w$. The commutator in~\eqref{eq:leibniz_Ck} becomes
\beq
\ba
&\tpn\bigl((\pa^\beta f)(m_{k-1}w)\bigr)-(\tpn(\pa^\beta f))m_{k-1}w\nonumber
\\
=&\bigl[\tpn((\pa^\beta f\,m_{k-1}) w)-(\tpn (\pa^\beta f\,m_{k-1}))w\bigr]
+\bigl[\tpn(\pa^\beta f\,m_{k-1})-(\tpn(\pa^\beta f))m_{k-1}\bigr]w.
\ea
\eeq
The first term is a commutator with $w$. Since $w\in C^1$ with $\|\nabla w\|_{L^\infty}\ls1$, applying Lemma~\ref{thm:comm}(1) gives
\beq
\|\bigl[\tpn((\pa^\beta f\,m_{k-1}) w)-(\tpn (\pa^\beta f\,m_{k-1}))w\bigr]\|_{L^2}\ls\f{L}{N}\|(\pa^\beta f)\,m_{k-1}\|_{L^2}\,\|\nabla w\|_{L^\infty}\ls\f{L}{N}\|(\pa^\beta f)\,m_{k-1}\|_{L^2}.
\eeq
The second term is the commutator of $\tpn$ with $m_{k-1}$ applied to $\pa^\beta f$ multiplied by $w$, hence we may apply Lemma~\ref{thm:comm}(2):
\beq
\ba
\|\bigl[\tpn(\pa^\beta f\,m_{k-1})-(\tpn(\pa^\beta f))m_{k-1}\bigr]w\|_{L^2}&\le \|\tpn(\pa^\beta f\,m_{k-1})-(\tpn(\pa^\beta f))m_{k-1}\|_{L^2}\|w\|_{L^\infty} \\ \ls\f{L}{N}\|(\pa^\beta f)\,m_{k-2}\|_{L^2}
&\le\f{L}{N}\|(\pa^\beta f)\,m_{k-1}\|_{L^2},
\ea
\eeq
where the second inequality is from $\|w\|_{L^\infty}\ls1$.

Finally, with \eqref{eq:weighted-derivatives-bound} we have $\|(\pa^\beta f)\,m_{k-1}\|_{L^2}\ls \|f\,m_{k-1}\|_{H^|\beta|}\le \|f\,m_{k-1}\|_{H^\ell}$. Thus we obtain the bound for each $\beta$:
\beq
\|\bigl[\tpn\bigl((\pa^\beta f)(\pa^{\alpha-\beta}m_k)\bigr)-\bigl(\tpn(\pa^\beta f)\bigr)(\pa^{\alpha-\beta}m_k)\bigr]\|_{L^2}\ls \f{L}{N}\|f\,m_{k-1}\|_{H^\ell}.
\eeq
Summing over $\beta\le\alpha$ and then over $|\alpha|\le\ell$ (finitely many terms, depending only on $\ell$) completes the integer case.

\smallskip
\noindent\underline{\it{Step 2. Interpolation to real $s\ge0$.}}
For $s=0$ the result is Lemma~\ref{thm:comm}(2). For non-integer $s>0$ with $k\ge\lceil s\rceil+1$, set $\ell=\lceil s\rceil$ and define the linear operator
\beq
A_k:=T_k\,M_{m_{k-1}}^{-1},\qquad\text{where }T_k:f\mapsto\tpn(f m_k)-(\tpn f)m_k
\eeq
and $M_{m_{k-1}}$ denotes multiplication by $m_{k-1}$. By Step~1,
\beq
\|T_k f\|_{H^{j}}\ls\f{L}{N}\|f m_{k-1}\|_{H^{j}},\qquad j\in\{\ell-1,\ell\}.
\eeq
Indeed, setting $u=M_{m_{k-1}}f=fm_{k-1}$, the two endpoint estimates state exactly that
\beq
\|A_k u\|_{H^j}=\|T_k(M_{m_{k-1}}^{-1}u)\|_{H^j}\ls\f{L}{N}\|u\|_{H^j},
\qquad j\in\{\ell-1,\ell\}.
\eeq
Complex interpolation of the linear operator $A_k$ between $H^{\ell-1}$ and $H^\ell$ therefore gives $\|A_k u\|_{H^s}\ls\f{L}{N}\|u\|_{H^s}$. Substituting $u=fm_{k-1}$ yields
\beq
\|T_k f\|_{H^s}\ls\f{L}{N}\|f m_{k-1}\|_{H^s},
\eeq
which is the desired estimate.
\end{proof}

\begin{cor}[$H^r$ weighted estimates]\label{cor:gnmkHsgen}
Let $r\ge 0$, real $k\ge\lceil r\rceil+1$, $g\in H^r(\cD_L)$. Then:
\begin{itemize}
\item[(1)] When $N>L$, $\|\tpn(g)\,m_k\|_{H^r}\ls\|g\,m_k\|_{H^r}$.
\item[(2)] When $N>L$, $\|\tpn(g\,\psi^R\,m_k)-\tpn(g)\,\psi^R\,m_k\|_{H^r}\ls\f{L}{N}\|g\,m_{k-1}\|_{H^r}$.
\end{itemize}
In both cases the constants depend only on $r,k$, independently of $R,N,L$.
\end{cor}

\begin{proof}\underline{\it{Point (1).}}
Since $\tpn$ commutes with all derivatives and $\|\tpn h\|_{L^2}\le\|h\|_{L^2}$, it is a contraction on $H^r$ and in particular $\|\tpn(g m_k)\|_{H^r}\le\|g m_k\|_{H^r}$. The triangle inequality and Proposition~\ref{thm:commHsgenmk} with $f=g$ give
\beq
\|\tpn(g)m_k\|_{H^r}\le\|\tpn(g)m_k-\tpn(g m_k)\|_{H^r}+\|\tpn(g m_k)\|_{H^r}
\ls\f{L}{N}\|g m_{k-1}\|_{H^r}+\|g m_k\|_{H^r}.
\eeq
Lemma~\ref{lem:weighted-estimates}(2) with $r_1=r_2=r$, $k_1=k-1$, $k_2=k$ gives $\|g m_{k-1}\|_{H^r}\ls\|g m_k\|_{H^r}$. As $N>L$, the commutator term is absorbed, yielding $\|\tpn(g)m_k\|_{H^r}\ls\|g m_k\|_{H^r}$.

\smallskip
\noindent\underline{\it{Point (2).}}
Splitting the commutator as in Corollary~\ref{thm:gnmk},
\beq
\ba
\|\tpn(g\psi^R m_k)-\tpn(g)\psi^R m_k\|_{H^r}
&\le\|\tpn(g\psi^R m_k)-\tpn(g m_k)\psi^R\|_{H^r}\\
&\quad+\|\tpn(g m_k)\psi^R-\tpn(g)\psi^R m_k\|_{H^r}.
\ea
\eeq
For the first term, apply Proposition~\ref{thm:commHsgen} with $f=g m_k$ and $m=\psi^R$ ($\psi^R\in C^\infty$):
\beq
\|\tpn((g m_k)\psi^R)-\tpn(g m_k)\psi^R\|_{H^r}
\ls\f{L}{N}\|g m_k\|_{H^r}\|\nabla\psi^R\|_{W^{\lceil r\rceil,\infty}}.
\eeq
Scaling gives $\|\nabla\psi^R\|_{W^{\lceil r\rceil,\infty}}\ls R^{-1}$, and \eqref{eq:weighted-equiv} with $m_k=m_1m_{k-1}\ls R\,m_{k-1}$ gives $\|g m_k\|_{H^r}\ls R\|g m_{k-1}\|_{H^r}$. Hence
\beq
\f{L}{N}\|g m_k\|_{H^r}\|\nabla\psi^R\|_{W^{\lceil r\rceil,\infty}}
\ls\f{L}{N}\cdot R\|g m_{k-1}\|_{H^r}\cdot\f{1}{R}
\ls\f{L}{N}\|g m_{k-1}\|_{H^r}.
\eeq

For the second term, Lemma~\ref{lem:aux}(1) states that multiplication by $\psi^R$ is bounded on $H^r$ uniformly in $R$. Applying Proposition~\ref{thm:commHsgenmk} with $f=g$,
\beq
\|\tpn(g m_k)\psi^R-\tpn(g)\psi^R m_k\|_{H^r}
\ls\|\tpn(g m_k)-\tpn(g)m_k\|_{H^r}
\ls\f{L}{N}\|g m_{k-1}\|_{H^r}.
\eeq
Combining both bounds completes the proof.
\end{proof}
\medskip
We shall use these weighted bounds and the commutator factor $L/N$ in the stability proof.

\section{Periodic Boltzmann operator}\label{sec:Qp}
\setcounter{equation}{0}
\subsection{Periodic operator and Fourier representation}
We recall the definition of $Q_p$ from \eqref{eq:Qpdef}:
\ben\label{defQp}
Q_p(g,h):=\int_{[-L,L]^3\times\S^2}B(z,\sigma)\mathbf{1}_{|z|\le 2R} (g(v-z^+)h(v-z^-)-g(v-z)h(v))\,dz\,d\sigma,
\een
where
\beq
z=v-v_*,\ \ \ z^+=\f{z+|z|\sigma}{2},\ \ \ z^-=\f{z-|z|\sigma}{2}.
\eeq

By this definition, one has
\ben\label{eq:beta-definition}
\ba
Q_p(e^{i\f{\pi}{L}l\cdot v},e^{i\f{\pi}{L}m\cdot v})&=\int_{\cD_L\times\S^2}B(z,\sigma)\mathbf{1}_{|z|\le 2R} \rr{e^{i\f{\pi}{L}l\cdot (v-z^+)}e^{i\f{\pi}{L}m\cdot (v-z^-)}-e^{i\f{\pi}{L}l\cdot (v-z)}e^{i\f{\pi}{L}m\cdot v}}\,dz\,d\sigma
\\ &=e^{i\f{\pi}{L}(l+m)\cdot v}\int_{\cD_L\times\S^2}B(z,\sigma)\mathbf{1}_{|z|\le 2R}\rr{e^{-i\f{\pi}{L}(l\cdot z^++m\cdot z^-)}-e^{-i\f{\pi}{L}l\cdot z}}\,dz\,d\sigma
\\&:= \beta(l,m)\,e^{i\f{\pi}{L}(l+m)\cdot v}.
\ea
\een
Thus, for trigonometric polynomials $g,h$, the Fourier series of $Q_p(g,h)$ is given by
\ben\label{eq:betalm_g}
Q_p(g,h)=(2L)^{-6}\sum_{l\in\Z^3}\sum_{m\in\Z^3}\hat{g}(l)\hat{h}(m)\beta(l,m)e^{i\f{\pi}{L}(l+m)\cdot v}.
\een

\begin{rmk}\label{rmk:betalm-PTV}
The order of the arguments fixes the order of the kernel indices. With the convention used in \cite{PTV}, and after restoring our velocity scale, the modes are
\beq
\widehat\beta_{\rm PTV}(l,m)=\int_{|z|\le2R}\int_{\S^2}B(z,\sigma)
\left(e^{i\f{\pi}{L}(l\cdot z^-+m\cdot z^+)}-e^{i\f{\pi}{L}m\cdot z}\right)\,d\sigma\,dz.
\eeq
The change $(z,\sigma)\mapsto(-z,-\sigma)$ gives
\beq
\beta(l,m)=\widehat\beta_{\rm PTV}(m,l).
\eeq
Thus our loss phase carries the first index, and the factor $|m|^{2s}$ below places derivatives on the second argument. This choice leaves the quadratic operator $Q_p(f,f)$ unchanged.

The whole-space pre- and post-collisional change of variables does not preserve a periodic cell together with the truncated integration domain. We instead use the convolution formula \eqref{eq:betalm_g} to estimate the periodic operator. For compactly supported inputs, the coincidence \eqref{eq:Qp-Q-no-alias} allows us to retain the whole-space weighted estimates.
\end{rmk}

\subsection{Pointwise bounds for the kernel modes}
We consider the general case $\gamma>-3$. We state the following estimate for $\beta(l,m)$:
\begin{thm}\label{thm:betalm-general}
For any $l,m\in\Z^3$ and $\gamma>-3$, the kernel modes $\beta(l,m)$ defined in \eqref{eq:beta-definition} satisfy the following bounds:

When $l=0$, it holds that
\ben\label{eq:beta_l0}
|\beta(l,m)|\ls L^{3+\gamma}|m|^{2s}.
\een

When $l\neq 0$, it holds that
\ben\label{eq:beta_lneq0}
|\beta(l,m)|\ls L^{3+\gamma}\rr{1+\f{|m|^{2s}}{|l|^{2s}}}.
\een

When $l\neq 0$, we also have
\ben\label{eq:betak}
|\beta(l,m)|\ls L^{3+\gamma}\f{|l+m|^s(|l|^s+|m|^s)}{|l|^{2s}}.
\een
The implicit constants depend on $s,\gamma$, and the constants in Assumption~$\mathbf{(A2)}$.
\end{thm}
\begin{proof}
Although the angular kernel is not integrable at the grazing angle, from \cite{HQ} we obtain the integrability of the kernel mode $\beta(l,m)$ near the singular point $\theta=0$. Thus we could directly compute $\beta(l,m)$.
Using $z=\rho\tau$, $\tau\in\S^2$, and then rescaling the radial variable gives
\ben\label{eq:beta-delta-scaled}
\ba
\beta(l,m)
=\rr{\f{2L}{\pi}}^{\gamma+3}
\int_0^{\lambda\pi}\int_{\S^2}\int_{\S^2}
\rho^{2+\gamma}\,b(\tau\cdot\sigma)
\rr{e^{-i\rho((l+m)\cdot\tau+(l-m)\cdot\sigma)}
-e^{-i\rho\,2l\cdot\tau}}\,d\sigma\,d\tau\,d\rho,
\ea
\een
where $\lambda=R/L=2/(3+\sqrt2)$.  If $l=m$, the two phases in \eqref{eq:beta-delta-scaled} coincide, so $\beta(l,l)=0$.  We may therefore assume $l\ne m$ and set
\ben\label{eq:def-e1}
e_1:=\f{l-m}{|l-m|},\qquad
e_3:=\f{l\times m}{|l\times m|},\qquad
e_2:=e_3\times e_1 .
\een
The formula for $e_3$ is understood when $l\times m\ne0$.  If $l\times m=0$, which implies $l\parallel m$, we choose any unit vector $e_3\perp e_1$ and set $e_2:=e_3\times e_1$. In either case $\{e_1,e_2,e_3\}$ is a right-handed orthonormal basis with $l,m\in\mathrm{span}\{e_1,e_2\}$.

For each $\tau\in\S^2$, choose a symmetric orthogonal matrix $H_\tau$ satisfying $H_\tau\tau=e_1$ and $H_\tau e_1=\tau$.  We may take $H_\tau=I$ if $\tau=e_1$ and otherwise the Householder reflection
\beq
H_\tau=I-2\f{(\tau-e_1)\otimes(\tau-e_1)}{|\tau-e_1|^2}.
\eeq
In the inner integral of \eqref{eq:beta-delta-scaled}, set $\sigma_{\rm old}=H_\tau\sigma$.  Orthogonality and symmetry give
$\tau\cdot\sigma_{\rm old}=e_1\cdot\sigma$ and
$(l-m)\cdot\sigma_{\rm old}=|l-m|\tau\cdot\sigma$. Thus by change of variables we obtain
\beq
\ba
\beta(l,m)
=\rr{\f{2L}{\pi}}^{\gamma+3}
\int_0^{\lambda\pi}\int_{\S^2}\rho^{2+\gamma}\,b(e_1\cdot\sigma)
\int_{\S^2}\rr{e^{-i\rho((l+m)+|l-m|\sigma)\cdot\tau}
-e^{-i\rho\,2l\cdot\tau}}\,d\tau\,d\sigma\,d\rho.
\ea
\eeq
Using $\int_{\S^2}e^{-ia\cdot\tau}\,d\tau=4\pi\sinc(|a|)$, set
\beq
A=A(\sigma):=\bigl|(l+m)+|l-m|\,\sigma\bigr|,\qquad B:=2|l|.
\eeq
Then
\ben\label{eq:beta-delta-sinc}
\beta(l,m)=4\pi\rr{\f{2L}{\pi}}^{\gamma+3}
\int_0^{\lambda\pi}\int_{\S^2}\rho^{2+\gamma}\,b(e_1\cdot\sigma)
\rr{\sinc(\rho A)-\sinc(\rho B)}\,d\sigma\,d\rho.
\een
Define
\ben\label{eq:def-g-kernel}
g(x):=\int_0^{\lambda\pi}\rho^{2+\gamma}\sinc(\rho x)\,d\rho,\qquad x\ge0.
\een
Since $\gamma>-3$, this integral is finite. Put $h(y):=g(\sqrt y)$. Expanding the sinc function on the fixed radial interval gives
\beq
h(y)=\sum_{n=0}^\infty
\f{(-1)^n(\lambda\pi)^{\gamma+3+2n}}
{(2n+1)!(\gamma+3+2n)}y^n,
\eeq
so $h$ is entire and $h',h''$ are bounded on compact intervals. Integrating first in $\rho$ in \eqref{eq:beta-delta-sinc} gives
\ben\label{eq:betalm_gnew}
\beta(l,m)=C_0\int_{\S^2}b(e_1\cdot\sigma)\rr{g(A)-g(B)}\,d\sigma,
\qquad
C_0:=4\pi\rr{\f{2L}{\pi}}^{\gamma+3}\ls L^{3+\gamma}.
\een

Expanding the definition of $\sinc$ and setting $r=\rho x$ gives
\beq
g(x)=\int_{0}^{\lambda\pi} \rho^{2+\gamma}\f{\sin(\rho x)}{\rho x}\,d\rho=\f{1}{x}\int_{0}^{\lambda\pi} \rho^{1+\gamma}\sin(\rho x)\,d\rho=\f{1}{x^{3+\gamma}}\int_0^{\lambda\pi x}r^{1+\gamma}\sin r\,dr.
\eeq
Set $I(x):=\int_0^{\lambda\pi x}\rho^{1+\gamma}\sin\rho\,d\rho$. Then $g(x)=x^{-(3+\gamma)}I(x)$.
Differentiating via the product rule,
\beq
g'(x)=-(3+\gamma)x^{-(4+\gamma)}I(x)+x^{-(3+\gamma)}I'(x).
\eeq
By the fundamental theorem of calculus,
\beq
I'(x)=(\lambda\pi x)^{1+\gamma}\sin(\lambda\pi x)\cdot\lambda\pi=(\lambda\pi)^{2+\gamma}\,x^{1+\gamma}\sin(\lambda\pi x).
\eeq
Hence
\ben\label{eq:dg}
g'(x)=\f{(\lambda\pi)^{2+\gamma}\sin(\lambda\pi x)}{x^2}-\f{3+\gamma}{x}\cdot\f{I(x)}{x^{3+\gamma}}
=\f{(\lambda\pi)^{2+\gamma}\sin(\lambda\pi x)}{x^2}-\f{3+\gamma}{x}\,g(x).
\een

Differentiating \eqref{eq:dg} directly,
\beq
\ba
g''(x)&=(\lambda\pi)^{2+\gamma}\f{d}{dx}\!\left(\f{\sin(\lambda\pi x)}{x^2}\right)
      -(3+\gamma)\f{d}{dx}\!\left(\f{g(x)}{x}\right)\\[2mm]
     &=(\lambda\pi)^{2+\gamma}\!\left(\f{\lambda\pi\cos(\lambda\pi x)}{x^2}-\f{2\sin(\lambda\pi x)}{x^3}\right)
       -(3+\gamma)\!\left(\f{g'(x)}{x}-\f{g(x)}{x^2}\right)\\[2mm]
     &=\f{(\lambda\pi)^{3+\gamma}\cos(\lambda\pi x)}{x^2}
       -\f{2(\lambda\pi)^{2+\gamma}\sin(\lambda\pi x)}{x^3}
       -\f{3+\gamma}{x}\,g'(x)+\f{3+\gamma}{x^2}\,g(x).
\ea
\eeq
Substituting $g'(x)$ from \eqref{eq:dg} gives
\ben\label{eq:gpp}
g''(x)=\f{(\lambda\pi)^{3+\gamma}\cos(\lambda\pi x)}{x^2}
      -\f{(5+\gamma)(\lambda\pi)^{2+\gamma}\sin(\lambda\pi x)}{x^3}
      +\f{(3+\gamma)(4+\gamma)}{x^2}\,g(x).
\een

Now we estimate $g$ directly from its definition. For $x\le 1/(\lambda\pi)$, use $|\sin\rho|\le\rho$:
\beq
|g(x)|\le\f{1}{x^{3+\gamma}}\int_0^{\lambda\pi x}\rho^{2+\gamma}\,d\rho=\f{(\lambda\pi)^{3+\gamma}}{3+\gamma}.
\eeq
For $x>1/(\lambda\pi)$ and $\gamma\ne-2$, split the integral $\int_0^{\lambda\pi x}=\int_0^1+\int_1^{\lambda\pi x}$ and use $|\sin\rho|\le 1$:
\beq
\ba
|g(x)|&\le\f{1}{x^{3+\gamma}}\left(\int_0^1\rho^{2+\gamma}\,d\rho+\int_1^{\lambda\pi x}\rho^{1+\gamma}\,d\rho\right)\\[2mm]
      &=\f{1}{x^{3+\gamma}}\left(\f{1}{3+\gamma}+\f{(\lambda\pi x)^{2+\gamma}-1}{2+\gamma}\right)
       =\f{(\lambda\pi)^{2+\gamma}}{2+\gamma}\,x^{-1}-\f{1}{x^{3+\gamma}(2+\gamma)(3+\gamma)},
\ea
\eeq
For $\gamma=-2$, the corresponding integral is logarithmic, and $x^{-1}\log x=O(x^{-1/2})$ as $x\to\infty$. Combining the two regimes gives the uniform bound $|g(x)|\le C_g$ for $x>0$. Moreover, near $x=0$, Taylor expansion $\sin\rho=\rho-\rho^3/6+O(\rho^5)$ yields
\ben\label{eq:gTaylor}
g(x)=\f{(\lambda\pi)^{3+\gamma}}{3+\gamma}-\f{(\lambda\pi)^{5+\gamma}}{6(5+\gamma)}\,x^2+O(x^4),
\een
In particular, $g(0)=(\lambda\pi)^{3+\gamma}/(3+\gamma)$, $g'(0)=0$, and $g''(0)=-(\lambda\pi)^{5+\gamma}/(3(5+\gamma))$, confirming that $g,g',g''$ are all bounded near the origin.

Substituting this into \eqref{eq:dg} and \eqref{eq:gpp} yields $|g'(x)|\le C'_g\min\{1,\,x^{-1}\}$, $|g''(x)|\le C''_g\min\{1,\,x^{-2}\}$. We summarize as
\ben\label{eq:gbounds}
|g(x)|\le C_g,\qquad
|g'(x)|\le C'_g\,\min\{1,\,x^{-1}\},\qquad
|g''(x)|\le C''_g\,\min\{1,\,x^{-2}\},
\een
where the constants depend only on $\gamma$ and the fixed ratio $\lambda=R/L$.

Now we estimate $\beta(l,m)$ directly from \eqref{eq:betalm_gnew}. Recall the orthonormal basis $\{e_1,e_2,e_3\}$ of \eqref{eq:def-e1}, write
\beq
l-m=a_1e_1,\qquad l+m=b_1e_1+b_2e_2,\qquad a_1=|l-m|,
\eeq
and use the polar coordinates $\sigma=\cos\theta\,e_1+\sin\theta\cos\phi\,e_2+\sin\theta\sin\phi\,e_3$ with $0\le\theta\le\pi$, $0\le\phi<2\pi$.  Then
\beq
A^2=a_1^2+b_1^2+b_2^2+2a_1b_1\cos\theta+2a_1b_2\sin\theta\cos\phi,\qquad
B^2=(a_1+b_1)^2+b_2^2=4|l|^2,
\eeq
and
\ben\label{eq:A2-B2-gamma0}
B^2-A^2=2a_1b_1(1-\cos\theta)-2a_1b_2\sin\theta\cos\phi.
\een
Thus
\beq
\beta(l,m)=C_0\int_0^\pi\int_0^{2\pi} b(\cos\theta)\sin\theta\,\big(g(A)-g(B)\big)\,d\phi\,d\theta.
\eeq

By $\mathbf{(A2)}$, we have $b(\cos\theta)\sin\theta\ls\theta^{-1-2s}$ for $0<\theta\le\pi$, since $b=0$ on the backward hemisphere. Split the integral: $\cJ_1+\cJ_2:=\int_0^\epsilon d\theta+\int_\epsilon^\pi d\theta$, where $0<\epsilon<\pi$ will be chosen properly later. From \eqref{eq:gbounds} we have $|g(x)|\le C_g$, so
\beq
|\cJ_2|\le C_0\int_\epsilon^\pi\int_0^{2\pi} b(\cos\theta)\sin\theta\cdot 2C_g\,d\phi\,d\theta\ls L^{3+\gamma}\epsilon^{-2s}.
\eeq

For $\cJ_1$, Taylor expansion of the function $h$ above at $B^2$ gives
\beq
g(A)-g(B)=h'(B^2)(A^2-B^2)+\f12 h''(\xi)(A^2-B^2)^2,
\eeq
with $\xi$ between $A^2$ and $B^2$. By the chain rule,
\beq
h'(x)=\f{g'(\sqrt{x})}{2\sqrt{x}},\qquad
h''(x)=\f{g''(\sqrt{x})}{4x}-\f{g'(\sqrt{x})}{4x^{3/2}}.
\eeq
The Taylor expansion \eqref{eq:gTaylor} gives $g'(\sqrt{x})=O(\sqrt{x})$ and $g''(\sqrt{x})-x^{-1/2}g'(\sqrt{x})=O(x)$ near zero, so the apparent singularities in $h'$ and $h''$ cancel. Together with the bounds at infinity in \eqref{eq:gbounds}, this yields
\ben\label{eq:h-bounds-new}
|h'(x)|\le \min\{C_1,\f{C_2}{x}\},\qquad
|h''(x)|\le \min\{C_3,\f{C_4}{x^{2}}\},
\een
where the constants depend on $\gamma$ and the fixed ratio $\lambda$.

Thus we split $\cJ_1$ into two parts:
\beq
\cJ_{11}=C_0\int_0^\epsilon\int_0^{2\pi}b(\cos\theta)\sin\theta\,h'(B^2)(A^2-B^2)\,d\phi\,d\theta,
\eeq
\beq
\cJ_{12}=\f{C_0}{2}\int_0^\epsilon\int_0^{2\pi}b(\cos\theta)\sin\theta\,h''(\xi)(A^2-B^2)^2\,d\phi\,d\theta.
\eeq

For $\cJ_{11}$, integration in $\phi$ eliminates the term proportional to $\cos\phi$ in \eqref{eq:A2-B2-gamma0}, yielding
\beq
\cJ_{11}=C_0\,h'(B^2)\int_0^\epsilon b(\cos\theta)\sin\theta \int_0^{2\pi}(A^2-B^2)\,d\phi\,d\theta
=-4\pi C_0\,a_1b_1\,h'(B^2)\int_0^\epsilon b(\cos\theta)\sin\theta\,(1-\cos\theta)\,d\theta.
\eeq
Since $b(\cos\theta)$ is nonnegative, we obtain
\beq
|\cJ_{11}|\le 4\pi C_0\,|a_1b_1|\,|h'(B^2)|\int_0^\epsilon b(\cos\theta)\sin\theta\,(1-\cos\theta)\,d\theta.
\eeq
By the assumption on $b$, as before,
\beq
\int_0^\epsilon b(\cos\theta)\sin\theta\,(1-\cos\theta)\,d\theta\ls \int_0^\epsilon \theta^{-1-2s}(2\sin^2\f{\theta}{2})\,d\theta\ls \int_0^\epsilon\theta^{1-2s}\,d\theta\ls \epsilon^{2-2s}.
\eeq

We now distinguish two cases. When $|l|\neq 0$, we have $B^2=4|l|^2\ge 4$, so by \eqref{eq:h-bounds-new}, $|h'(B^2)|\le C_2/B^2\ls |l|^{-2}$. Then with $a_1b_1=(l+m)\cdot(l-m)=|l|^2-|m|^2$,
\beq
|\cJ_{11}|\ls L^{3+\gamma}\,|a_1b_1|\,|l|^{-2}\,\epsilon^{2-2s}=L^{3+\gamma}\,\f{\big||l|^2-|m|^2\big|}{|l|^2}\,\epsilon^{2-2s}.
\eeq

When $|l|=0$, we have $B=0$ and, by \eqref{eq:gTaylor}, $|h'(0)|=(\lambda\pi)^{5+\gamma}/(6(5+\gamma))\le C_1$. Since $\gamma$ is fixed and $\lambda=2/(3+\sqrt2)$ is an absolute constant, this value is absorbed into $C_1$. Moreover, $a_1+b_1=0$, $b_2=0$, so $a_1b_1=-|m|^2$. Hence
\beq
|\cJ_{11}|\ls L^{3+\gamma}\,|m|^2\,\epsilon^{2-2s}.
\eeq

For $\cJ_{12}$, we treat $l=0$ and $l\neq 0$ separately.

\smallskip
\noindent\underline{\it{Case 1: $|l|=0$.}} Then $B=0$, $a_1+b_1=0$, $b_2=0$, so that
\beq
A^2-B^2=A^2=2|m|^2(1-\cos\theta)=4|m|^2\sin^2\f{\theta}{2}.
\eeq
Moreover, $\xi$ lies between $0$ and $A^2$, hence $|h''(\xi)|\le C_3$. Consequently,
\beq
|\cJ_{12}|\ls L^{3+\gamma}|m|^4\int_0^\epsilon b(\cos\theta)\sin\theta\,\sin^4\f{\theta}{2}\,d\theta
\ls L^{3+\gamma}|m|^4\int_0^\epsilon \theta^{3-2s}\,d\theta\ls L^{3+\gamma}|m|^4\epsilon^{4-2s}.
\eeq
Collecting the estimates for $|l|=0$, we have
\ben\label{eq:beta0-gamma0}
|\beta(0,m)|\ls L^{3+\gamma}\big(\epsilon^{-2s}+\epsilon^{2-2s}|m|^2+\epsilon^{4-2s}|m|^4\big).
\een
When $m=0$, $\beta(0,0)=0$ follows directly from the definition. When $m\neq 0$, we have $|m|\ge 1$, and we may choose $\epsilon=|m|^{-1}$ to obtain
\beq
|\beta(0,m)|\ls L^{3+\gamma}|m|^{2s}.
\eeq
This completes the proof for the case $l=0$.

\smallskip
\noindent\underline{\it{Case 2: $|l|\neq 0$.}} In this case $|l|\ge 1$ and $B=2|l|\ge 2$. Suppose $\epsilon$ is chosen small enough so that $|A^2-B^2|\le \f14 B^2$ for all $0\le\theta\le\epsilon$. Then $\xi$, being between $A^2$ and $B^2$, satisfies $\xi\ge \f34 B^2$, and by \eqref{eq:h-bounds-new},
\beq
|h''(\xi)|\le \f{C_4}{\xi^2}\le \f{C}{B^4}\ls |l|^{-4}.
\eeq
Thus, using \eqref{eq:A2-B2-gamma0},
\beq
\ba
|\cJ_{12}|&\ls L^{3+\gamma}|l|^{-4}\int_0^\epsilon\int_0^{2\pi}b(\cos\theta)\sin\theta\,\big|A^2-B^2\big|^2\,d\phi\,d\theta\\
&\ls L^{3+\gamma}|l|^{-4}\int_0^\epsilon b(\cos\theta)\sin\theta\,\big(|a_1b_1|^2\theta^4+|a_1b_2|^2\theta^2\big)\,d\theta\\
&\ls L^{3+\gamma}|l|^{-4}\big(|a_1b_1|^2\epsilon^{4-2s}+|a_1b_2|^2\epsilon^{2-2s}\big).
\ea
\eeq

Combining the three estimates for $|l|\neq 0$ and using $|a_1b_1|=|(l+m)\cdot(l-m)|=||l|^2-|m|^2|$, $|a_1b_2|=|(l-m)\times(l+m)|=2|l\times m|$, we obtain
\ben\label{eq:beta-gamma0-combined}
|\beta(l,m)|\ls L^{3+\gamma}\Big(\epsilon^{-2s}+\epsilon^{2-2s}\Lambda_0+\epsilon^{4-2s}\f{(|l|^2-|m|^2)^2}{|l|^4}\Big),
\een
where
\beq
\Lambda_0:=\f{\big||l|^2-|m|^2\big|}{|l|^2}+\f{4|l\times m|^2}{|l|^4}\le C\Big(1+\f{|m|^2}{|l|^2}\Big).
\eeq

We now choose $\epsilon$ and verify that the condition $|A^2-B^2|\le \f14 B^2$ is satisfied. Set
\ben\label{eq:ep-gamma0}
\epsilon^{-2}=M\Big(1+\f{|m|^2}{|l|^2}\Big),
\een
where $M$ is a sufficiently large absolute constant such that $\epsilon<1$. Then $\Lambda_0\le C_M\epsilon^{-2}$. Now from \eqref{eq:A2-B2-gamma0},
\beq
|A^2-B^2|\le 2|a_1b_1|(1-\cos\theta)+2|a_1b_2|\sin\theta\le |a_1b_1|\theta^2+2|a_1b_2|\theta\le |a_1b_1|\epsilon^2+2|a_1b_2|\epsilon.
\eeq
Using $|a_1b_1|\le |l|^2+|m|^2$ and $|a_1b_2|\le 2|l||m|$,
\beq
\ba
|a_1b_1|\epsilon^2\le \f{|l|^2+|m|^2}{M\big(1+\f{|m|^2}{|l|^2}\big)}=\f{|l|^2}{M},\quad 
2|a_1b_2|\epsilon\le \f{4|l||m|}{\sqrt{M}\sqrt{1+\f{|m|^2}{|l|^2}}}\le \f{4|l|^2}{\sqrt{M}}.
\ea
\eeq
Choosing $M$ large enough (for instance $M\ge 1024$) yields
\beq
|A^2-B^2|\le \f{|l|^2}{M}+\f{4|l|^2}{\sqrt{M}}< |l|^2= \f14 B^2,
\eeq
so the condition on $\epsilon$ is indeed fulfilled.

Finally, we estimate the three terms in \eqref{eq:beta-gamma0-combined}. Since $\epsilon^{-2}$ is comparable to $1+|m|^2/|l|^2$,
\beq
\epsilon^{-2s}\ls 1+\f{|m|^{2s}}{|l|^{2s}}.
\eeq
For the second term,
\beq
\epsilon^{2-2s}\Lambda_0\le C\,\epsilon^{2-2s}\epsilon^{-2}\le C\,\epsilon^{-2s}\ls 1+\f{|m|^{2s}}{|l|^{2s}}.
\eeq
For the third term, note that $(|l|^2-|m|^2)^2/|l|^4\le (1+|m|^2/|l|^2)^2\le C\epsilon^{-4}$, hence
\beq
\epsilon^{4-2s}\f{(|l|^2-|m|^2)^2}{|l|^4}\le C\,\epsilon^{4-2s}\epsilon^{-4}=C\,\epsilon^{-2s}\ls 1+\f{|m|^{2s}}{|l|^{2s}}.
\eeq
Combining all the estimates, we obtain
\beq
|\beta(l,m)|\ls L^{3+\gamma}\Big(1+\f{|m|^{2s}}{|l|^{2s}}\Big).
\eeq
Thus \eqref{eq:beta_lneq0} is proven.

\smallskip
\noindent\underline{\it{Refined estimate \eqref{eq:betak}.}}
If $|l+m|=0$, then $m=-l$ and, by \eqref{eq:betalm_gnew}, $A=B=2|l|$, so $\beta(l,m)=0$ and \eqref{eq:betak} is trivial. Assume now $|l+m|\neq 0$ and set $X:=\f{|l+m|(|l|+|m|)}{|l|^2}$. We split into two cases according to the size of $X$.

\smallskip
\noindent\underline{\it{Boundary case $X\le c$.}}
Let $c\in(0,\f14)$ be a small absolute constant. Recall the orthogonal basis and the polar coordinates introduced above in \eqref{eq:def-e1}, with $l-m=a_1e_1$, $l+m=b_1e_1+b_2e_2$ and $\sigma=\cos\theta\,e_1+\sin\theta\cos\phi\,e_2+\sin\theta\sin\phi\,e_3$; in particular $|l+m|^2=b_1^2+b_2^2$. Since $|l|+|m|\ge|l|$,
\beq
X=\f{|l+m|\,(|l|+|m|)}{|l|^2}\ge\f{|l+m|}{|l|},
\eeq
so $X\le c$ implies $|l+m|\le c|l|$ and hence $|b_1|,|b_2|\le c|l|$ (and also $|l|\ge1/c\ge4$, since $|l+m|\ge1$). Moreover $l-m=2l-(l+m)$, whence
\beq
a_1=|l-m|\in\bigl[(2-c)|l|,\,(2+c)|l|\bigr],
\eeq
so that $a_1\sim|l|$.

We argue exactly as in the treatment of $\cJ_1$, reusing the function $h(x)=g(\sqrt x)$ and its bounds \eqref{eq:h-bounds-new}. By the displayed formulas for $A^2$ and $B^2$, together with \eqref{eq:A2-B2-gamma0},
\ben\label{eq:A2B2-bdry2}
A^2-B^2=2a_1\bigl[b_1(\cos\theta-1)+b_2\sin\theta\cos\phi\bigr],
\qquad B^2=(a_1+b_1)^2+b_2^2=4|l|^2 .
\een
Taylor expansion of $h$ at $B^2$ gives
\beq
g(A)-g(B)=h(A^2)-h(B^2)=h'(B^2)\,(A^2-B^2)+\f12\,h''(\xi)\,(A^2-B^2)^2,
\eeq
with $\xi$ between $A^2$ and $B^2$. The crucial point is that, in the present regime, $\xi$ is bounded from below uniformly in the angles: since $|l+m|\le c|l|<(2-c)|l|\le a_1$, the reverse triangle inequality gives, for all $(\theta,\phi)\in[0,\pi]\times[0,2\pi]$,
\beq
A=\bigl|(l+m)+a_1\sigma\bigr|\ge a_1-|l+m|\ge(2-2c)|l|,
\qquad\text{so}\qquad
\xi\ge\min\{A^2,B^2\}\ge(2-2c)^2|l|^2\ge1 .
\eeq
Consequently \eqref{eq:h-bounds-new} yields, uniformly in the angles,
\ben\label{eq:h-unif-bdry}
|h'(B^2)|\le\f{C_2}{B^2}=\f{C_2}{4|l|^2}\ls|l|^{-2},
\qquad
|h''(\xi)|\le\f{C_4}{\xi^2}\ls|l|^{-4}.
\een
We split $\beta(l,m)$ accordingly into a linear and a quadratic part, similar to $\cJ_{11}$ and $\cJ_{12}$.

\smallskip
\noindent\underline{\it{Linear term.}} As in the computation of $\cJ_{11}$, the $\cos\phi$-part integrates to zero,
\beq
\int_0^{2\pi}(A^2-B^2)\,d\phi=2\pi\cdot 2a_1b_1(\cos\theta-1)=-4\pi\,a_1b_1\,(1-\cos\theta),
\eeq
so, using $|a_1b_1|\le a_1|l+m|\ls|l|\,|l+m|$, the kernel bound $b(\cos\theta)\sin\theta\ls\theta^{-1-2s}$ on $(0,\pi]$, the estimate $1-\cos\theta\le\theta^2/2$ and the convergence of $\int_0^\pi\theta^{1-2s}\,d\theta$ (as $s<1$), with $|a_1|\ls |l|$ and $|b_1|\le |l+m|$,
\beq\ba
\Bigl|C_0\,h'(B^2)\int_0^\pi\!\!\int_0^{2\pi} b(\cos\theta)\sin\theta\,(A^2-B^2)\,d\phi\,d\theta\Bigr|
&\ls L^{3+\gamma}\,\f{1}{|l|^2}\,|a_1b_1|\int_0^\pi\theta^{1-2s}\,d\theta\\
&\ls L^{3+\gamma}\,\f{|l+m|}{|l|}
\le L^{3+\gamma}\,X .
\ea\eeq

\smallskip
\noindent\underline{\it{Quadratic term.}} From \eqref{eq:A2B2-bdry2}, using $1-\cos\theta\le\theta^2/2$, $\sin\theta\le\theta$ and $2|b_1||b_2|\theta^3\le|b_1|^2\theta^4+|b_2|^2\theta^2$,
\beq
(A^2-B^2)^2\ls a_1^2|b_1|^2\,\theta^4+a_1^2|b_2|^2\,\theta^2 .
\eeq
Together with \eqref{eq:h-unif-bdry}, $a_1\ls|l|$, $|b_1|^2+|b_2|^2=|l+m|^2$, $\theta^4\le\pi^2\theta^2$ on $[0,\pi]$ and again $\int_0^\pi\theta^{1-2s}d\theta\ls1$,
\beq\ba
\f{C_0}{2}\int_0^\pi\!\!\int_0^{2\pi} b(\cos\theta)\sin\theta\,|h''(\xi)|\,(A^2-B^2)^2\,d\phi\,d\theta
&\ls L^{3+\gamma}\,|l|^{-4}\,a_1^2\bigl(|b_1|^2+|b_2|^2\bigr)\int_0^\pi\theta^{1-2s}\,d\theta\\
&\ls L^{3+\gamma}\,\f{|l+m|^2}{|l|^2}
\le c\,L^{3+\gamma}\,\f{|l+m|}{|l|}
\le c\,L^{3+\gamma}\,X ,
\ea\eeq
where the second inequality uses $a_1^2\ls|l|^2$ and the third uses $|l+m|\le c|l|$.

\smallskip
Combining the two terms, $|\beta(l,m)|\ls L^{3+\gamma}\,\f{|l+m|}{|l|}\le L^{3+\gamma}\,X$. As $X\le c<1$ and $0<s<1$, we have $X=X^{1-s}X^s\le c^{1-s}X^s$, hence $|\beta(l,m)|\ls L^{3+\gamma}X^s$, which is exactly \eqref{eq:betak} in this regime.

\smallskip
\noindent\underline{\it{Main case $X\ge c$.}}
It remains to treat $X\ge c$, for which we return to the small-angle estimate \eqref{eq:beta-gamma0-combined}, with the hypothesis $|A^2-B^2|\le\f14B^2$ for the properly chosen $\epsilon$. Two elementary bounds entering it are
\beq
|a_1b_1|=|(l+m)\cdot(l-m)|\le|l+m|(|l|+|m|)=X|l|^2,
\qquad
|a_1b_2|=2|l\times m|.
\eeq
We choose
\ben\label{eq:ep-betak}
\epsilon^{-2}=M X,
\een
with $M$ a sufficiently large absolute constant, so that $\epsilon\le(Mc)^{-1/2}$ because $X\ge c$. As in the verification above, $|A^2-B^2|\le |a_1b_1|\epsilon^2+2|a_1b_2|\epsilon$, and the hypothesis $|A^2-B^2|\le\f14B^2$ is again fulfilled: indeed $|a_1b_1|\epsilon^2\le|l|^2/M$, and we have the elementary bound
\ben\label{eq:lmX}
|l\times m|= |l\times (l+m)|\le |l|\,|l+m|\le |l|\sqrt{|l+m|(|l|+|m|)}=|l|^2 X^{1/2},
\een
where we use the triangle inequality $|l+m|\le |l|+|m|$. Consequently
\beq
2|a_1b_2|\epsilon=4|l\times m|\,\epsilon
\le\f{4|l|^2\sqrt{X}}{\sqrt{MX}}
= \f{4|l|^2}{\sqrt M},
\eeq
so that $|A^2-B^2|\le|l|^2/M+4|l|^2/\sqrt M<|l|^2=\f14B^2$ for $M$ large (e.g.\ $M\ge1024$). Thus \eqref{eq:beta-gamma0-combined} applies with this $\epsilon$ and yields
\beq
|\beta(l,m)|\ls L^{3+\gamma}\Big(\epsilon^{-2s}+\epsilon^{2-2s}X
+\epsilon^{2-2s}\f{4|l\times m|^2}{|l|^4}
+\epsilon^{4-2s}X^2\Big).
\eeq
Substituting \eqref{eq:ep-betak} and using $|l\times m|^2\le|l|^4X$ from \eqref{eq:lmX}, all error terms are absorbed by $CX^s$. Hence
\beq
|\beta(l,m)|\ls L^{3+\gamma}\,X^s \ls L^{3+\gamma}\f{|l+m|^s(|l|^s+|m|^s)}{|l|^{2s}},
\eeq
where the last inequality follows from $(|l|+|m|)^s\ls|l|^s+|m|^s$. This proves \eqref{eq:betak} for all $l\neq 0$.
\end{proof}
\subsection{Unweighted periodic collision estimates}
The loss of derivatives needed below is encoded by the following elementary
discrete Hardy--Littlewood--Sobolev estimate.  Its strict inequality also
identifies the endpoint that cannot be reached by the present argument.

\begin{lem}[Discrete HLS estimate]\label{lem:discrete-HLS}
Let $\sigma\ge0$, $\delta\ge0$, and $\sigma+\delta>3/2$.  For nonnegative
sequences $A,B,C\in\ell^2(\Z^3)$,
\ben\label{eq:discrete-HLS}
\sum_{\substack{l\neq0,\ m\neq0}}\f{A_lB_mC_{l+m}}
{|l|^{\sigma}|m|^\delta}
\ls_{\sigma,\delta}\|A\|_{\ell^2}\|B\|_{\ell^2}\|C\|_{\ell^2}.
\een
\end{lem}
\begin{proof}
Cauchy's inequality on $\Z^3\times\Z^3$ gives
\beq
\left(\sum_{l\neq0,m\neq0}\f{A_lB_mC_{l+m}}
{|l|^{\sigma}|m|^\delta}\right)^2
\le \|A\|_{\ell^2}^2\|B\|_{\ell^2}^2
\sum_k C_k^2\sum_{\substack{l\neq0\\k-l\neq0}}
|l|^{-2\sigma}|k-l|^{-2\delta}.
\eeq
The standard lattice convolution bound
\ben\label{eq:lattice-convolution}
\sup_{k\in\Z^3}\sum_{\substack{l\neq0\\k-l\neq0}}
|l|^{-a}|k-l|^{-b}<\infty,
\qquad a,b\ge0,\quad a+b>3,
\een
follows by splitting into $|l|\le|k|/2$, $|k-l|\le|k|/2$, and their
complement (with the finitely many $|k|\le2$ handled separately).  Taking
$a=2\sigma$ and $b=2\delta$ proves \eqref{eq:discrete-HLS}.
\end{proof}

\begin{lem}\label{thm:Qpghf-gamma0}
Let $\gamma>-3$, $0<s<1$, and let $a,b,c\ge0$ satisfy
\ben\label{eq:abc}
b+c\ge2s,\qquad a+b+\min(c,s)>\f32.
\een
Then, for $g\in H^a_{per}(\cD_L)$, $h_1\in H^b_{per}(\cD_L)$, and
$h_2\in H^c_{per}(\cD_L)$,
\ben\label{eq:Qtri}
|\br{Q_p(g,h_1),h_2}|\ls
L^{\gamma+\f32}\|g\|_{L^2}\|h_1\|_{L^2}\|h_2\|_{L^2}
+L^{\gamma+\f32+a+b+c}\|g\|_{H^a_{per}}
\|h_1\|_{\dot H_{per}^{b}}\|h_2\|_{\dot H_{per}^{c}}.
\een
The constants depend only on $s,\gamma,a,b,c$, the angular-kernel bounds in $\mathbf{(A2)}$, and the fixed ratio $R/L$.
\end{lem}

\begin{rmk}
Two choices of $(a,b,c)$ are used in the sequel; both are governed by the
same threshold on a parameter $\rho\ge0$, namely
\ben\label{eq:rho-HLS}
\rho>\f32-2s.
\een

\smallskip
\noindent(i) With $(a,b,c)=(0,2s+\rho,0)$, condition \eqref{eq:abc}
reduces to \eqref{eq:rho-HLS}, and \eqref{eq:Qtri}, dualized in the last
argument ($\|Q_p(g,h)\|_{L^2}=\sup_{\|h_2\|_{L^2}=1}
|\br{Q_p(g,h),h_2}|$), yields
\ben\label{eq:Qpgh-gamma0}
\|Q_p(g,h)\|_{L^2}\ls
L^{\gamma+\f32}\|g\|_{L^2}\|h\|_{L^2}
+L^{\gamma+\f32+2s+\rho}\|g\|_{L^2}
\|h\|_{\dot H_{per}^{2s+\rho}},
\een
for $g\in L^2(\cD_L)$ and $h\in H^{2s+\rho}_{per}(\cD_L)$.

\smallskip
\noindent(ii) With $(a,b,c)=(0,s+\rho,s)$, condition \eqref{eq:abc} again
reduces to \eqref{eq:rho-HLS}, and \eqref{eq:Qtri} gives, for $g\in
L^2(\cD_L)$, $h_1\in H^{s+\rho}_{per}(\cD_L)$, and $h_2\in
H^s_{per}(\cD_L)$,
\ben\label{eq:QHs}
|\br{Q_p(g,h_1),h_2}|\ls
L^{\gamma+3/2}\|g\|_{L^2}\|h_1\|_{L^2}\|h_2\|_{L^2}
+L^{\gamma+\f32+2s+\rho}\|g\|_{L^2}
\|h_1\|_{\dot H_{per}^{s+\rho}}\|h_2\|_{\dot H_{per}^{s}}.
\een
\end{rmk}

\begin{rmk}\label{rmk:abc}
Condition \eqref{eq:abc} shows how the singularity of the kernel modes is
shared by the three arguments: the $2s$ derivatives carried by the factor
$|l|^{-2s}$ in \eqref{eq:betak} must be borne by $h_1$ and $h_2$ together
($b+c\ge2s$, forced already by the mode
$|\beta(0,m)|\ls L^{3+\gamma}|m|^{2s}$ of \eqref{eq:beta_l0}), while the lattice excess $3/2$ may be
covered by any of the three exponents, cf.\ $a+b+\min(c,s)>3/2$; in
particular $c=0$ is admissible. For instance, the excess $\rho$ in
\eqref{eq:rho-HLS} may be shifted to the first argument: for
$\rho_1,\rho_2\ge0$ with $\rho_1+\rho_2>\f32-2s$,
\beq
|\br{Q_p(g,h_1),h_2}|\ls
L^{\gamma+\f32}\|g\|_{L^2}\|h_1\|_{L^2}\|h_2\|_{L^2}
+L^{\gamma+\f32+2s+\rho_1+\rho_2}\|g\|_{H^{\rho_1}_{per}}
\|h_1\|_{\dot H_{per}^{s+\rho_2}}\|h_2\|_{\dot H_{per}^{s}}.
\eeq
\end{rmk}
\begin{proof}
By \eqref{eq:betalm_g} and the Parseval identity \eqref{eq:fgfl2},
\beq
\br{Q_p(g,h_1),h_2}
=(2L)^{-6}\sum_{l,m\in\Z^3}\beta(l,m)\,\hat g(l)\hat h_1(m)\,
\overline{\hat h_2(l+m)}.
\eeq

\smallskip
\noindent\underline{\it{Zero modes.}}
The modes with $m=0$, $l\ne0$, are controlled by \eqref{eq:beta_lneq0},
which gives $|\beta(l,0)|\ls L^{3+\gamma}$, and by Cauchy--Schwarz:
\beq
(2L)^{-6}L^{3+\gamma}|\hat h_1(0)|
\sum_{l\ne0}|\hat g(l)||\hat h_2(l)|
\le(2L)^{-6}L^{3+\gamma}|\hat h_1(0)|
\|\hat g\|_{\ell^2}\|\hat h_2\|_{\ell^2}\ls L^{3/2+\gamma}\|h_1\|_{L^2}\|g\|_{L^2}\|h_2\|_{L^2},
\eeq
which is the first term in \eqref{eq:Qtri}, as $|\hat h_1(0)|\le \|h_1\|_{L^1}\le(2L)^{3/2}\|h_1\|_{L^2}$ and the Parseval identity \eqref{eq:fgfl2}. 

The mode $l=0$ is bounded by \eqref{eq:beta_l0},
$|\beta(0,m)|\ls L^{3+\gamma}|m|^{2s}$.
Since $b+c\ge2s$, we may split $|m|^{2s}\le |m|^{b}|m|^{c}$ so that,
using $|\hat g(0)|\le(2L)^{3/2}\|g\|_{L^2}$ and \eqref{eq:Hda},
\beq
\ba
(2L)^{-6}L^{3+\gamma}|\hat g(0)|
\sum_{m\ne0}|m|^{2s}|\hat h_1(m)||\hat h_2(m)|
&\le(2L)^{-6}L^{3+\gamma}(2L)^{3/2}\|g\|_{L^2}
\||m|^{b}\hat h_1\|_{\ell^2}\||m|^{c}\hat h_2\|_{\ell^2}\\
&\ls L^{3/2+\gamma+b+c}\|g\|_{L^2}\|h_1\|_{\dot{H}^{b}}\|h_2\|_{\dot{H}^{c}},
\ea
\eeq
which is bounded by the second term in \eqref{eq:Qtri}, since
$\|g\|_{L^2}\le\|g\|_{H^a_{per}}$, $b+c\le a+b+c$ and $L\ge1$. Finally $\beta(l,-l)=0$ (see the proof of
\eqref{eq:betak}), so only the modes with $l\ne0$, $m\ne0$, $l+m\ne0$
remain.

\smallskip
\noindent\underline{\it{Main sum.}}
Set $k=l+m$ and
\beq
A_l=|l|^a|\hat g(l)|,\qquad
B_m=|m|^b|\hat h_1(m)|,\qquad
C_k=|k|^c|\hat h_2(k)|.
\eeq
By \eqref{eq:betak}, the remaining part of the sum is bounded by
$L^{3+\gamma}(2L)^{-6}$ times
\beq
\sum_{\substack{l\neq0,\ m\neq0\\l+m\neq0}}A_lB_mC_{l+m}\,
\f{|l+m|^{s-c}\bigl(|l|^s+|m|^s\bigr)}{|l|^{2s+a}|m|^b}.
\eeq
Since $0<s<1$ and $|m|\le|l|+|l+m|$, we have $|m|^s\le|l|^s+|l+m|^s$, so
the multiplier is bounded by
\ben\label{eq:two-mult}
2\,\f{|l+m|^{s-c}}{|l|^{s+a}|m|^b}
+\f{|l+m|^{2s-c}}{|l|^{2s+a}|m|^b}.
\een
We now distribute the two numerators in \eqref{eq:two-mult} onto $|l|$ and
$|m|$, using that, for all $\eta\ge0$,
$|l+m|^\eta\ls_\eta |l|^\eta+|m|^\eta$ on $l+m\ne0$, while
$|l+m|^\eta\le1$ on $l+m\ne0$ whenever $\eta\le0$.

For the first fraction in \eqref{eq:two-mult}: if $c\ge s$, drop the
factor $|l+m|^{s-c}$ and apply Lemma~\ref{lem:discrete-HLS} with
$(\sigma,\delta)=\bigl(s+a,b\bigr)$; the condition
$\sigma+\delta=s+a+b>3/2$ is exactly the second condition in
\eqref{eq:abc}, since $\min(c,s)=s$. If $c<s$, using the split $|l+m|^{s-c}\ls |l|^{s-c}+|m|^{s-c}$, it becomes two terms with
denominators $|l|^{a+c}|m|^b$ and $|l|^{s+a}|m|^{b+c-s}$, treated with
$(\sigma,\delta)=\bigl(a+c,b\bigr)$ and
$(\sigma,\delta)=\bigl(s+a,b+c-s\bigr)$; note that $b+c-s\ge s>0$
by \eqref{eq:abc}. Both pairs satisfy $\sigma+\delta=a+b+c>3/2$, which is
the second condition in \eqref{eq:abc} since $\min(c,s)=c$.

For the second fraction in \eqref{eq:two-mult}: if $c\ge2s$, drop the
factor $|l+m|^{2s-c}$ and apply Lemma~\ref{lem:discrete-HLS} with
$(\sigma,\delta)=\bigl(2s+a,b\bigr)$, the condition
$\sigma+\delta=2s+a+b>3/2$ follows from $s<2s\le c$ with \eqref{eq:abc}.
If $c<2s$, the split $|l+m|^{2s-c}\ls |l|^{2s-c}+|m|^{2s-c}$  gives the two denominators $|l|^{a+c}|m|^b$ and
$|l|^{2s+a}|m|^{b+c-2s}$, treated with
$(\sigma,\delta)=\bigl(a+c,b\bigr)$ and
$(\sigma,\delta)=\bigl(2s+a,b+c-2s\bigr)$; the exponent $b+c-2s$
is nonnegative by \eqref{eq:abc}, and both conditions read
$\sigma+\delta=a+b+c>3/2$, which follows from the second condition in \eqref{eq:abc}
because $\min(c,s)\le c$.

Each application of Lemma~\ref{lem:discrete-HLS} yields
\beq
\sum_{\substack{l\neq0,\ m\neq0\\l+m\neq0}}A_lB_mC_{l+m}\,
\f{|l+m|^{s-c}\bigl(|l|^s+|m|^s\bigr)}{|l|^{2s+a}|m|^b}\ls \|A_l\|_{\ell^2}\|B_m\|_{\ell^2}\|C_k\|_{\ell^2},
\eeq
and by \eqref{eq:Hda},
\beq
\|A_l\|_{\ell^2}\ls L^{3/2+a}\|g\|_{\dot H^{a}_{per}},\quad
\|B_m\|_{\ell^2}\ls L^{3/2+b}\|h_1\|_{\dot H^{b}_{per}},\quad
\|C_k\|_{\ell^2}\ls L^{3/2+c}\|h_2\|_{\dot H^{c}_{per}}.
\eeq
Together with the prefactor $(2L)^{-6}L^{3+\gamma}$ this is precisely the
second term in \eqref{eq:Qtri}, which proves \eqref{eq:Qtri}.
\end{proof}
\subsection{Weighted periodic collision estimates}
We follow the inner--outer decomposition of \cite[Lemma~2.5]{GHL}.
Since the estimates below involve Sobolev norms, we use smooth cutoffs
and first establish the following bound for the outer part.

\begin{lem}[Weighted estimate for the outer part]\label{lem:periodic-tail}
Let $R\ge1$, $L=(3+\sqrt2)R/2$, $s,k\ge0$, and $0<c\le r<R$.
For every $u\in H^s_{per}(\cD_L)$,
\ben\label{eq:periodic-tail-multiplier}
r^k\|u(1-\psi^r)\|_{H^s_{per}(\cD_L)}
\le C_{s,k,c}\|u(1-\psi^r)m_k\|_{H^s_{per}(\cD_L)},
\een
where, with the cutoff profile fixed, $C_{s,k,c}$ depends only on
$s,k,c$ and is independent of $r,R,L$.
\end{lem}

\begin{proof}
To prove \eqref{eq:periodic-tail-multiplier}, define the smooth periodic
multiplier
\beq
a_{r,k}:=r^k(1-\psi^{r/2})m_k^{-1}.
\eeq
The factor $1-\psi^{r/2}$ vanishes on $B(0,r/4)$, and $m_k\gs r^k$
on its support.
Combining the derivative bounds $|\pa^\beta m_k|\ls m_{k-|\beta|}$ with
$|\pa^\beta\psi^{r/2}|\ls_\beta r^{-|\beta|}$ gives, for every multi-index $\alpha$,
\beq
\|\pa^\alpha a_{r,k}\|_{L^\infty(\cD_L)}
\ls_{\alpha,k}r^{-|\alpha|}\le C_{\alpha,k}c^{-|\alpha|}.
\eeq
Thus, for every integer $n\ge0$, multiplication by $a_{r,k}$ satisfies
\beq
\|a_{r,k}f\|_{H^n_{per}}\le C_{n,k,c}\|f\|_{H^n_{per}},
\eeq
uniformly in $r,R,L$ for fixed $c>0$. Here the equivalence between the integer Bessel
norm and the sum of derivative norms is uniform in $L$, by Parseval's
identity and the expansion of $(1+|\xi|^2)^n$.
For $s=n+\theta$, $0<\theta<1$, interpolate this same operator between
the full spaces $H^n_{per}(\cD_L)$ and $H^{n+1}_{per}(\cD_L)$.
The Fourier normalization \eqref{eq:Hda} gives
\beq
[H^n_{per}(\cD_L),H^{n+1}_{per}(\cD_L)]_\theta
=H^s_{per}(\cD_L)
\eeq
isometrically, and hence
$\|a_{r,k}f\|_{H^s_{per}}\le C_{s,k,c}\|f\|_{H^s_{per}}$
with the same uniformity.

Finally, put $w=u(1-\psi^r)$. Since $\psi^r=1$ on $B(0,r/2)$ and
$\operatorname{supp}\psi^{r/2}\subset B(0,r/2)$, one has
$\psi^{r/2}w=0$, and therefore
\beq
a_{r,k}(w\,m_k)=r^kw.
\eeq
Applying the multiplier bound to $w\,m_k$ proves the claim.
\end{proof}

\begin{lem}\label{lem:Qpnoncutoff}
Let $-3<\gamma<0$, $-1<\gamma+2s<0$, $0<s<1$, and $k\ge2$.

\smallskip
\noindent(1) Let $\rho_1,\rho_2\ge0$ satisfy
$\rho_1+\rho_2>\f32-2s$. For $g,h$ with
$g\,m_{k+3/2}\in H^{\rho_1}(\cD_L)$ and
$h\,m_{k+3/2}\in H^{2s+\rho_2}(\cD_L)$ one has
\ben\label{eq:QL2}
\|Q_p(g,h)\, m_k\|_{L^2}\ls R^{\rho_1+\rho_2}
\|g\,m_{k+3/2}\|_{H^{\rho_1}}\|h\,m_{k+3/2}\|_{H^{2s+\rho_2}}.
\een

\smallskip
\noindent(2) Let $a,b,c\ge0$ satisfy \eqref{eq:abc}. For $g,h_1,h_2$ with
$g\,m_{k+3/2}\in H^a(\cD_L)$, $h_1\,m_{k+3/2}\in H^b(\cD_L)$, and
$h_2\,m_{k}\in H^c(\cD_L)$,
\ben\label{eq:QL2Hs}
|\br{Q_p(g,h_1),h_2\,m_{2k}}|\ls R^{a+b+c-2s}
\|g\, m_{k+3/2}\|_{H^{a}}\|h_1\, m_{k+3/2}\|_{H^{b}}
\|h_2\, m_{k}\|_{H^{c}}.
\een

\smallskip
\noindent(3) If $g$ and $h$ are supported in $B(0,R)$, the estimate in (1)
also holds in the lossless form
\ben\label{eq:Qp-compact-lossless}
\|Q_p(g,h)m_k\|_{L^2}\ls
\|g m_{k+3/2}\|_{L^2}\|h m_{k+3/2}\|_{H^{2s}}.
\een
\end{lem}
\begin{rmk}
For \eqref{eq:QL2Hs}, we may choose $(a,b,c)=(0,s+\rho,s)$ with $\rho$ as in \eqref{eq:rho-HLS},
used in the sequel; so is $(a,b,c)=(\rho_1,2s+\rho_2,0)$,
in which case \eqref{eq:QL2Hs} is consistent with \eqref{eq:QL2}. Note
that in \eqref{eq:QL2} the base $2s$ stays on the second argument, since
the whole-space estimate in Lemma~\ref{thm:noncutoffQfull} places
derivatives only on its last two arguments.
\end{rmk}
\begin{proof}
We use Lemma~\ref{lem:periodic-tail} for the outer inputs and
Lemma~\ref{lem:app-sobolev-comparison} for the comparison of periodic
and whole-space norms. We also use the localization estimate for $J_R$
in \eqref{eq:app-sobcmp-real-bounds}, proved in the latter lemma.
For each fixed $j\ge0$, the ratio $\wei^j/m_j$ on $B(0,2R)$ admits a
smooth extension $b_{R,j}$ to $\R^3$ whose derivatives of every fixed
order are bounded uniformly in $R$: use \eqref{eq:mkdef} and an
additional cutoff on the scale $R$. Since
$b_{R,j}J_R(um_j)=\psi^{2R}u\wei^j$, that localization estimate and
the boundedness of multiplication by $b_{R,j}$ yield
\ben\label{eq:periodic-local-extension}
\|\psi^{2R}u\wei^j\|_{H^t(\R^3)}\ls\|um_j\|_{H^t_{per}(\cD_L)},
\een
for every $t\ge0$, with the left-hand side extended by zero outside
the cell. Conversely, for a whole-space function $f$ and $q=1,2$,
$m_jf(\psi^R)^q=\wei^jf(\psi^R)^q$ is supported in $B(0,R)$.
Lemma~\ref{lem:app-sobolev-comparison} and the uniform cutoff
multiplier bounds give
\beq
\|m_jf(\psi^R)^q\|_{H^t_{per}(\cD_L)}\ls\|f\|_{H^t_j(\R^3)}.
\eeq

\smallskip
\noindent\textit{Proof of (2).}
Set $p=k+3/2$. For any $u$ supported in $B(0,R)$, Cauchy--Schwarz and $\wei^{\gamma+2s-3/2}\in L^2(\R^3)$ give
\beq\ba
\|u\|_{L^1_{k+\gamma+2s}}+\|u\|_{L^2_{-(\gamma+2s)}}\ls\|um_p\|_{L^2}, \quad
\|u\|_{H^t_{k+\gamma+2s}(\R^3)}\ls\|um_p\|_{H^t_{per}(\cD_L)}.
\ea\eeq
The second bound follows from Lemma~\ref{lem:app-sobolev-comparison}, and 
$m_p=\wei^p$ on the support.
Decompose the first two inputs as
\ben\label{eq:decomp_smooth}
g_i=g\psi^{R/\sqrt2},\quad g_o=g-g_i,\qquad
h_{1,i}=h_1\psi^{R/\sqrt2},\quad h_{1,o}=h_1-h_{1,i}.
\een
Then $Q_p(g,h_1)=Q_p(g_i,h_{1,i})+Q_p(g_i,h_{1,o})+Q_p(g_o,h_1)$,
and $g_o,h_{1,o}$ vanish on $B(0,R/(2\sqrt2))$. The coincidence property \eqref{eq:Qp-Q-no-alias} gives
\beq
Q_p(g_i,h_{1,i})=Q(g_i,h_{1,i}),\qquad
\operatorname{supp}Q(g_i,h_{1,i})\subset B(0,R).
\eeq
Choose $b_1,c_1\in[0,2s]$ with $b_1+c_1=2s$, $b_1\le b$, and $c_1\le c$, possible since $b+c\ge2s$. Apply Lemma~\ref{thm:noncutoffQfull} with derivative orders $(b_1,c_1)$, weights $(k+\gamma+2s,-k)$, and test function $\psi^{2R}h_2\wei^{2k}$. Here $w_4=k+\gamma+2s$, since $k\ge2$ and $-1<\gamma+2s<0$. The preceding bounds and \eqref{eq:periodic-local-extension} yield
\beq\ba
|\langle Q_p(g_i,h_{1,i}),h_2m_{2k}\rangle_p|
&=|\langle Q(g_i,h_{1,i}),\psi^{2R}h_2\wei^{2k}\rangle_{\R^3}|\\
&\ls\|g_im_p\|_{L^2}\|h_{1,i}m_p\|_{H^{b_1}}\|h_2m_k\|_{H^{c_1}}\\
&\ls\|gm_p\|_{H^a}\|h_1m_p\|_{H^b}\|h_2m_k\|_{H^c}.
\ea\eeq
The last step uses the uniform cutoff multiplier bounds.

For the outer terms, apply Lemma~\ref{lem:periodic-tail} with
$r=R/(2\sqrt2)$, lower-bound parameter $c=1/(2\sqrt2)$, and weight
exponent $p=k+3/2$. Indeed, $R\ge1$ ensures $r\ge1/(2\sqrt2)$,
and the vanishing of the outer inputs on $B(0,r)$ implies
$g_o(1-\psi^r)=g_o$ and $h_{1,o}(1-\psi^r)=h_{1,o}$.
Since $r$ is a fixed multiple of $R$, for every $t\ge0$ the lemma gives,
with constants independent of $R,L$,
\beq
\|g_o\|_{H^t_{per}}\ls R^{-p}\|g_om_p\|_{H^t_{per}},
\qquad
\|h_{1,o}\|_{H^t_{per}}\ls R^{-p}\|h_{1,o}m_p\|_{H^t_{per}}.
\eeq
Thus, for either $(G,H)=(g_i,h_{1,o})$ or $(g_o,h_1)$,
\eqref{eq:Qtri} and $L\sim R$ give
\beq\ba
|\langle Q_p(G,H),h_2m_{2k}\rangle|
&\ls R^{\gamma+3/2}\|G\|_{L^2}\|H\|_{L^2}\|h_2m_{2k}\|_{L^2}\\
&\quad+R^{\gamma+3/2+a+b+c}\|G\|_{H^a}\|H\|_{H^b}\|h_2m_{2k}\|_{H^c}\\
&\ls\bigl(R^\gamma+R^{\gamma+a+b+c}\bigr)
\|Gm_p\|_{H^a}\|Hm_p\|_{H^b}\|h_2m_k\|_{H^c}.
\ea\eeq
Indeed, \eqref{eq:Rkweight} contributes $R^k$ from
$\|h_2m_{2k}\|_{H^c}\ls R^k\|h_2m_k\|_{H^c}$, while Lemma~\ref{lem:periodic-tail}
contributes $R^{-p}$ from the outer input.
Since $p=k+3/2$, these factors leave precisely $R^\gamma$ and
$R^{\gamma+a+b+c}$. Both are bounded by $R^{a+b+c-2s}$, because
$a+b+c\ge2s$, $R\ge1$, and $\gamma+2s<0$. Finally, the cutoff
multiplier bounds control the weighted norms of all inner and outer
inputs by those of $g$ and $h_1$. Summing the three terms proves
\eqref{eq:QL2Hs}.

\smallskip
\noindent\textit{Proof of (1).}
In (2), take $(a,b,c)=(\rho_1,2s+\rho_2,0)$, which satisfies \eqref{eq:abc}, and $h_2=\varphi m_k^{-1}$ with $\|\varphi\|_{L^2}=1$. Then
\beq
\langle Q_p(g,h),h_2m_{2k}\rangle=\langle Q_p(g,h)m_k,\varphi\rangle,\qquad
\|h_2m_k\|_{L^2}=1.
\eeq
Taking the supremum over $\varphi$ proves \eqref{eq:QL2}.

\smallskip
\noindent\textit{Proof of (3).}
If $g$ and $h$ are supported in $B(0,R)$, we identify them with their zero extensions to $\R^3$. Then $L^2$ duality gives
\ben\label{eq:dual_inner}
\|Q(g,h)\wei^k\|_{L^2}
=\sup_{\|\varphi\|_{L^2}=1}|\langle Q(g,h),\varphi\wei^k\rangle|.
\een
Lemma~\ref{thm:noncutoffQfull} with derivative orders $(2s,0)$ and weights $(k+\gamma+2s,-k)$ therefore yields
\ben\label{eq:trilinear_bound}
\|Q(g,h)\wei^k\|_{L^2}
\ls\bigl(\|g\|_{L^1_{k+\gamma+2s}}+\|g\|_{L^2_{-(\gamma+2s)}}\bigr)
\|h\|_{H^{2s}_{k+\gamma+2s}}.
\een
For $g,h$ supported in $B(0,R)$, the bounds in (2) give
\beq
\|Q(g,h)\wei^k\|_{L^2(\R^3)}\ls\|gm_p\|_{L^2}\|hm_p\|_{H^{2s}}.
\eeq
Since $Q_p=Q$ on the cell and $m_k\ls\wei^k$ there, this proves \eqref{eq:Qp-compact-lossless}. The estimates extend from smooth inputs by continuity.
\end{proof}

\begin{cor}[$H^1$-version of Lemma~\ref{lem:Qpnoncutoff}]\label{cor:QpnoncutoffH1}
Under the standing hypotheses $-3<\gamma<0$, $-1<\gamma+2s<0$, $0<s<1$, and $k\ge2$ of Lemma~\ref{lem:Qpnoncutoff}, assume moreover that $g,h$ are supported in $B(0,R)$, and that $g\,m_{k+3/2}\in H^1(\cD_L)$, $h\,m_{k+3/2}\in H^{1+2s}(\cD_L)$. Then
\ben\label{eq:QpnoncutoffH1}
\|Q_p(g,h)\,m_k\|_{H^1(\cD_L)}\ls\|g\,m_{k+3/2}\|_{H^1}\|h\,m_{k+3/2}\|_{H^{2s}}+\|g\,m_{k+3/2}\|_{L^2}\|h\,m_{k+3/2}\|_{H^{1+2s}}.
\een
\end{cor}

\begin{proof}
Since $g,h$ are supported in $B(0,R)$, the coincidence property after \eqref{defQp} gives $Q_p(g,h)=Q(g,h)$ on $\cD_L$. Differentiating via the product and Leibniz rules,
\beq
\na\bigl(Q(g,h)m_k\bigr)=Q(\na g,h)m_k+Q(g,\na h)m_k+Q(g,h)\na m_k,
\eeq
which follows from $\na Q(g,h)=Q(\na g,h)+Q(g,\na h)$ (the collision operator is bilinear and translation invariant in $v$) and $\na(gm_k)=(\na g)m_k+g\na m_k$. Hence
\beq
\|Q(g,h)m_k\|_{H^1}\le\|Q(g,h)m_k\|_{L^2}+\sum_{i=1}^3\Bigl(\|Q(\pa_ig,h)m_k\|_{L^2}+\|Q(g,\pa_ih)m_k\|_{L^2}+\|Q(g,h)\pa_im_k\|_{L^2}\Bigr).
\eeq
Applying the compact-support estimate \eqref{eq:Qp-compact-lossless} to each
term (with inputs $\pa_ig\in L^2$, $\pa_ih\in H^{2s}$ whenever $g,h$ are
as in the statement):
\beq\ba
\|Q(g,h)m_k\|_{L^2}&\ls\|g\,m_{k+3/2}\|_{L^2}\|h\,m_{k+3/2}\|_{H^{2s}},\\
\sum_i\|Q(\pa_ig,h)m_k\|_{L^2}&\ls\|(\na g)\,m_{k+3/2}\|_{L^2}\|h\,m_{k+3/2}\|_{H^{2s}}\ls\|g\,m_{k+3/2}\|_{H^1}\|h\,m_{k+3/2}\|_{H^{2s}},\\
\sum_i\|Q(g,\pa_ih)m_k\|_{L^2}&\ls\|g\,m_{k+3/2}\|_{L^2}\|(\na h)\,m_{k+3/2}\|_{H^{2s}}\ls\|g\,m_{k+3/2}\|_{L^2}\|h\,m_{k+3/2}\|_{H^{1+2s}},
\ea\eeq
where the last steps follow by writing
$(\pa_i h)m_j=\pa_i(hm_j)-(hm_j)(\pa_i m_j/m_j)$. The ratio $\pa_i m_j/m_j$ has uniformly bounded derivatives of every fixed order, so it is a bounded multiplier on $H^{2s}$. In particular,
$\|(\na h)m_j\|_{H^{2s}}\ls\|hm_j\|_{H^{1+2s}}$; the corresponding $L^2$ bound applies to $g$. Finally, $|\pa_i m_k|\ls_k m_{k-1}\le m_k$, so
\beq
\sum_i\|Q(g,h)\pa_im_k\|_{L^2}\le C_k\|Q(g,h)m_k\|_{L^2}\ls\|g\,m_{k+3/2}\|_{L^2}\|h\,m_{k+3/2}\|_{H^{2s}}.
\eeq
Collecting the four bounds yields \eqref{eq:QpnoncutoffH1}.
\end{proof}

\section{Proof of the stability estimate}\label{sec:stability}
\setcounter{equation}{0}

We first prove Theorem~\ref{thm:finite-stability} by a weighted energy and bootstrap argument. The short final subsection then combines that estimate with equilibration to prove Theorem~\ref{thm:mainresult}.

\subsection{Error equation and coercive structure}
Throughout this section we take $N>L$. This condition is included in the
final choice of thresholds in \eqref{eq:Rstar}.

We consider the numerical solution $f^R_N$ constructed via the truncated periodic collision operator on the torus $\cD_L$:
\ben\label{eq:num_nc}
\begin{cases}
\partial_t f^R_N = Q^R_N(f^R_N,f^R_N),\\[0.5em]
f^R_N|_{t=0} = \tpn(f_0\psi^R\mathbf{1}_{\cD_L}),
\end{cases}
\een
where $Q^R_N$ is defined in \eqref{defQNR}.
The exact solution $f$ to the Boltzmann equation satisfies, for the truncated function $f^R=f\psi^R$,
\beq
\partial_t f^R = Q(f,f)\psi^R,\qquad f^R|_{t=0}=f_0\psi^R.
\eeq
Since $f^R$ is supported in $B(0,R)\subset\cD_L$, it can be regarded as a function on the torus $\cD_L$.

\medskip
Define the error function $g = f^R_N - f^R$ on $\cD_L$. Then $f^R_N=f^R+g$ and $g$ is the solution to the equation
\ben\label{eq:eqg_nc}
\partial_t g = Q^R_N(f^R_N,f^R_N) - Q(f,f)\psi^R,\qquad 
g|_{t=0} = (\tpn-I)(f_0\psi^R\mathbf{1}_{\cD_L}).
\een

For $k\ge14$, we apply the energy method in the weighted space $L^2(\cD_L)$:
\beq
\f12\f{d}{dt}\|g m_k\|_{L^2(\cD_L)}^2 = \cI_1 + \cI_2 + \cI_3,
\eeq
with the decomposition
\ben\label{eq:I123_nc}
\begin{cases}
\cI_1 := \br{Q^R_N(f^R_N,f^R_N), g m_k^2} - \br{Q_p(\tpn(f^R_N)\psi^R,\tpn(f^R_N)\psi^R), \tpn(g) m_k^2\psi^R},\\[0.5em]
\cI_2 := \br{Q_p(\tpn(f^R_N)\psi^R,\tpn(f^R_N)\psi^R) - Q_p(\tpn(f^R)\psi^R,\tpn(f^R)\psi^R), \tpn(g) m_k^2\psi^R},\\[0.5em]
\cI_3 := \br{Q_p(\tpn(f^R)\psi^R,\tpn(f^R)\psi^R), \tpn(g) m_k^2\psi^R} - \br{Q(f,f)\psi^R, g m_k^2}.
\end{cases}
\een

Denote
\ben\label{eq:defX}
\begin{aligned}
 X(t)&:=\|g(t)\,m_k\|_{L^2},\qquad
 M:=\max\left\{1,\sup_{t\in[0,T]}\|f(t)\|_{H^{1+2s}_{k+l+3/2}}\right\}<\infty,\\
 A&:=\frac{R^{2k+3+\rho+|\gamma|}}{N^{1-\max\{s,\rho\}}}+R^{-l}.
\end{aligned}
\een
Here $M=\max\{1,M_T\}$, with $M_T$ given in Proposition~\ref{prop:apriori}; we enlarge the exact-solution bound if necessary so that $M\ge1$. Our main goal is to estimate $\cI_1$, $\cI_2$, and $\cI_3$ individually to obtain that
\ben\label{eq:expected}
\frac{d}{dt} \, X^2\ls_M X^2+A^2,
\een
when $X(t)$ is sufficiently small. With $X(0)\ls A$ sufficiently small,
Gronwall's inequality then yields \eqref{eq:errorEstimate}.

\medskip
\subsection{Estimate for \texorpdfstring{$\cI_1$}{I1}}
For simplicity, let $F_N:=\tpn(f^R_N\,\psi^R)$. We then split $\cI_1$ as $\cI_1=\cI_{11} +\cI_{12} +\cI_{13} + \cI_{14}$, where
\beq
\begin{cases}
\cI_{11}\,:=\br{Q^R_N\left(f^R_N,\,f^R_N\right)\,,\, g\,m_k^2}-\br{\tpn\rr{Q_p(F_N,F_N)\,\psi^R\,m_k},\,g\,m_k}\\[0.5em]
\cI_{12}\,:=\br{Q_p(F_N,F_N)\,\psi^R\,m_k,\,\tpn(g\,m_k)}-\br{Q_p(F_N,F_N)\,\psi^R\,,\,\tpn(g)\,m_k^2},\\[0.5em]
\cI_{13}\,:=\br{Q_p(F_N,F_N)\,\psi^R-Q_p(\tpn(f^R_N)\,\psi^R,F_N)\,\psi^R\,\,,\,\tpn(g)\,m_k^2},\\[0.5em]
\cI_{14}\,:=\br{Q_p(\tpn(f^R_N)\,\psi^R,F_N)\,\psi^R-Q_p(\tpn(f^R_N)\,\psi^R,\tpn(f^R_N)\,\psi^R)\,\psi^R\,,\,\tpn(g)\,m_k^2}.
\end{cases}
\eeq

\smallskip
\noindent\underline{\it{Term $\cI_{11}$.}}
Set $Q := Q_p(F_N,F_N)$. By definition of $Q^R_N$ and self-adjointness of $\tpn^{\f12}$,
\beq\ba
\cI_{11} &= \br{\tpn^{\f12}(\tpn^{\f12}(Q)\psi^R)\, m_k- \tpn^{\f12}(\tpn^{\f12}(Q)\psi^R\, m_k), g m_k} + \br{\tpn^{\f12}(\tpn^{\f12}(Q)\psi^R\, m_k)-\tpn(Q\psi^R m_k), g m_k}\\
&:= T_1+T_2.
\ea\eeq

\noindent\underline{\it{Estimate of $T_1$.}}
Apply Proposition~\ref{thm:commHsgenmk} at order zero to the bracket $-[\tpn^{\f12},m_k](\tpn^{\f12}(Q)\psi^R)$, with the weighted bound \eqref{eq:gnmk} and $\psi^R\le1$,
\ben\label{eq:T1_bound}
|T_1| \le \|[\tpn^{\f12}, m_k](\tpn^{\f12}(Q)\psi^R)\|_{L^2} \|g m_k\|_{L^2}
\ls \f{L}{N}\|\tpn^{\f12}(Q)\psi^R m_{k-1}\|_{L^2} \|g m_k\|_{L^2}
\ls \f{L}{N}\|Q m_{k-1}\|_{L^2} \|g m_k\|_{L^2}.
\een

\noindent\underline{\it{Estimate of $T_2$.}} By the self-adjointness of $\tpnH$ we have 
\beq
T_2=\br{\tpnH(Q)\psi^R\,m_k-\tpnH(Q\psi^R m_k), \tpnH(g m_k)}=\br{-[\tpn^{\f12},\psi^Rm_k](Q),\tpnH(g m_k)}.
\eeq
Similarly, applying Corollary~\ref{cor:gnmkHsgen}(2) at order zero and using the $L^2$ contraction of $\tpn^{\f12}$ gives
\ben\label{eq:T2_bound}
|T_2|\le \|[\tpn^{\f12},\psi^R\,m_k](Q)\|_{L^2}\|\tpnH(g\, m_k)\|_{L^2} \ls \f{L}{N}\|Q\,m_{k-1}\|_{L^2}\,\|g\, m_k\|_{L^2}.
\een

Combining the bounds for $T_1$ and $T_2$ we have $\cI_{11}\ls \f{L}{N}\|Q\,m_{k-1}\|_{L^2}\,\|g\, m_k\|_{L^2}$.

For the term $\|Q\,m_{k-1}\|_{L^2}=\|Q_p(F_N,F_N)\,m_{k-1}\|_{L^2}$, applying
\eqref{eq:QL2} with $(\rho_1,\rho_2)=(\rho,0)$ (admissible since
$\rho>\f32-2s$) it holds
\ben\label{eq:Qmk1}
\|Q\,m_{k-1}\|_{L^2}\ls R^\rho \|F_N\,m_{k+1/2}\|_{H^\rho}\|F_N\,m_{k+1/2}\|_{H^{2s}}\ls R^{1+\rho}\|F_N\,m_k\|_{H^\rho}\|F_N\,m_k\|_{H^{2s}}.
\een
Here \eqref{eq:weighted-equiv}, applied at weights $k+1/2$ and $k$,
together with $m_{1/2}\ls R^{1/2}$, gives, for $r=\rho,2s$,
\beq
\|F_Nm_{k+1/2}\|_{H^r}\ls R^{1/2}\|F_Nm_k\|_{H^r}.
\eeq
Thus with $L\ls R$, we obtain
\ben\label{eq:I111}
\ba
|\cI_{11}| \ls \f{L}{N}\|Q\,m_{k-1}\|_{L^2}\,\|g\, m_k\|_{L^2}\ls \f{R^{2+\rho}}{N}\|F_N\,m_k\|_{H^\rho}\|F_N\,m_k\|_{H^{2s}}\|g\, m_k\|_{L^2}.
\ea
\een

\smallskip
\noindent\underline{\it{Term $\cI_{12}$.}}
For $\cI_{12}$, since $m_k=m_{k-1}m_1$ and multiplication by the real-valued weight $m_1$ is self-adjoint,
\beq
\ba
|\cI_{12}|=&\left|\br{Q_p(F_N,F_N)\,\psi^R\,m_{k-1},\tpn(g\,m_k)m_1-\tpn(g)\,m_{k+1}}\right| \\ \ls &\|Q_p(F_N,F_N)\,\psi^R\,m_{k-1}\|_{L^2}\|\tpn(g\,m_k)m_1-\tpn(g)\,m_{k+1}\|_{L^2}.
\ea
\eeq
Using \eqref{eq:Qmk1} again with $\psi^R\le1$, the first factor is
$\ls R^{\rho+1}
\|F_Nm_k\|_{H^{\rho}}\|F_Nm_k\|_{H^{2s}}$; the second factor equals
$[\tpn,m_k](g)m_1$ and is bounded by
$\f{R^2}{N}\|gm_{k-1}\|_{L^2}$. Hence
\ben\label{eq:I121}
\ba
|\cI_{12}|\ls \f{R^{3+\rho}}{N}\|F_N\, m_k\|_{H^{\rho}}\|F_N\,m_k\|_{H^{2s}}\|g\, m_k\|_{L^2}.
\ea
\een

\smallskip
\medskip
\noindent\underline{\it{Refined spectral estimates.}} Before continuing to terms $\cI_{13}, \cI_{14}$,
we first isolate the spectral estimates for $F_N=\tpn(f^R_N\psi^R)$ that
exploit the band-limited structure $f^R_N=f^R+g\in\mathbb{P}_N$ of the
numerical solution.

\begin{lem}\label{lem:spectral-split}
Let $N>L$, $r\in[0,2]$, and $j\ge\lceil r\rceil+1$ be a
real weight index. Then
\ben\label{eq:fnrmk-r}
\Bigl\|\bigl(F_N-\tpn(f^R_N)\,\psi^R\bigr)\,m_j\Bigr\|_{H^r}
\ls\f LN\,\|f^R_N\,m_{j-1}\|_{H^r},
\een
\end{lem}

\begin{proof}
By linearity of $\tpn$,
\beq\ba
\bigl(F_N-\tpn(f^R_N)\,\psi^R\bigr)\,m_j
=\bigl(\tpn(f^R_N\,\psi^R\,m_j)-\tpn(f^R_N)\,\psi^R\,m_j\bigr)
+\bigl(\tpn(f^R_N\,\psi^R)\,m_j-\tpn(f^R_N\,\psi^R\,m_j)\bigr).
\ea\eeq
The first bracket is bounded by Corollary~\ref{cor:gnmkHsgen}(2) at order
$r$ with multiplier $\psi^R\,m_j$; the second is the negative commutator
$-[\tpn,m_j](f^R_N\,\psi^R)$, bounded by
Proposition~\ref{thm:commHsgenmk} at order $r$. Multiplication by $\psi^R$ is bounded on $H^r$ by Lemma~\ref{lem:aux}(1), so
$\|f^R_N\psi^Rm_{j-1}\|_{H^r}\ls\|f^R_Nm_{j-1}\|_{H^r}$.
Combining the two commutator bounds proves \eqref{eq:fnrmk-r}.
\end{proof}

\medskip
\noindent\underline{\it{Term $\cI_{13}$.}}
Since $m_{2k}=m_k^2$ and $m_k$ is real and self-adjoint,
\beq
\cI_{13}=\br{Q_p\rr{F_N-\tpn(f^R_N)\,\psi^R,F_N}m_k,\tpn(g)\,\psi^R\,m_{k}}.
\eeq
By \eqref{eq:QL2Hs} with $(a,b,c)=(0,s+\rho,s)$ (admissible by
\eqref{eq:abc} with $2s+\rho>3/2$) it holds 
\beq
|\cI_{13}|\ls R^\rho\Bigl\|\bigl(F_N-\tpn(f^R_N)\psi^R\bigr)m_{k+3/2}\Bigr\|_{L^2}
\|F_Nm_{k+3/2}\|_{H^{s+\rho}}\,\|\tpn(g)\psi^Rm_k\|_{H^s}
\eeq
By \eqref{eq:fnrmk-r} in Lemma~\ref{lem:spectral-split} with
$(r,j)=(0,k+3/2)$ we have
\beq
\|\bigl(F_N-\tpn(f^R_N)\psi^R\bigr)m_{k+3/2}\Bigr\|_{L^2}\ls \f LN\|f^R_N\,m_{k+1/2}\|_{L^2}\ls \f{R^{3/2}}{N}\|f^R_N\,m_k\|_{L^2}.
\eeq
Similarly, \eqref{eq:weighted-equiv} at weights $k+3/2$ and $k$,
together with $m_{3/2}\ls R^{3/2}$, gives
\beq
\|F_Nm_{k+3/2}\|_{H^{s+\rho}}\ls R^{3/2}\|F_Nm_k\|_{H^{s+\rho}}.
\eeq
Thus
\ben\label{eq:I131}\ba
|\cI_{13}|&\ls R^\rho\rr{\f{R^{3/2}}{N}\|f^R_N\,m_k\|_{L^2}}\rr{R^{3/2}\|F_Nm_{k}\|_{H^{s+\rho}}}
\|\tpn(g)\psi^Rm_k\|_{H^s}\\
&\ls\f{R^{3+\rho}}{N}\|f^R_N\,m_k\|_{L^2}\,\|F_Nm_k\|_{H^{s+\rho}}\,\|\tpn(g)\psi^Rm_k\|_{H^s}.
\ea\een

\noindent\underline{\it{Term $\cI_{14}$.}} For $\cI_{14}$, similar to $\cI_{13}$, we again apply \eqref{eq:QL2Hs} with $(a,b,c)=(\rho,s,s)$ (also admissible by \eqref{eq:abc}) to obtain that
\beq
|\cI_{14}|\ls R^\rho\Bigl\|\tpn(f^R_N)\psi^Rm_{k+3/2}\Bigr\|_{H^{\rho}}
\Bigl\|\bigl(F_N-\tpn(f^R_N)\psi^R\bigr)m_{k+3/2}\Bigr\|_{H^{s}}\,
\|\tpn(g)\psi^Rm_k\|_{H^s}.
\eeq
Applying \eqref{eq:fnrmk-r} in Lemma~\ref{lem:spectral-split} with $(r,j)=(s,k+3/2)$ to the middle factor gives
\beq
\Bigl\|\bigl(F_N-\tpn(f^R_N)\psi^R\bigr)m_{k+3/2}\Bigr\|_{H^{s}}\ls \f{L}{N}\|f_N^R\,m_{k+1/2}\|_{H^s}\ls \f{R^{3/2}}{N}\|f_N^R\,m_k\|_{H^s}.
\eeq
Here we again use \eqref{eq:weighted-equiv} at weights $k+1/2$ and $k$, as in \eqref{eq:Qmk1}.

For the first factor the triangle identity
$\tpn(f^R_N)\psi^R=F_N-\bigl(F_N-\tpn(f^R_N)\psi^R\bigr)$ together with
\eqref{eq:fnrmk-r} at $(r,j)=(\rho,k+3/2)$ implies
\beq
\ba
\Bigl\|\tpn(f^R_N)\psi^Rm_{k+3/2}\Bigr\|_{H^{\rho}}&\le \|F_Nm_{k+3/2}\|_{H^{\rho}}+\Bigl\|\bigl(F_N-\tpn(f^R_N)\psi^R\bigr)m_{k+3/2}\Bigr\|_{H^\rho}
\\ &\ls R^{3/2}\|F_Nm_{k}\|_{H^{\rho}}+\f{R^{3/2}}{N}\|f_N^R\,m_k\|_{H^\rho}.
\ea
\eeq
Thus it holds that
\ben\label{eq:I141}
|\cI_{14}|\ls \f{R^{3+\rho}}{N}\|f_N^R\,m_k\|_{H^s}\rr{\|F_Nm_{k}\|_{H^{\rho}}+\f{1}{N}\|f_N^R\,m_k\|_{H^\rho}}\|\tpn(g)\psi^Rm_k\|_{H^s}.
\een

\smallskip
\noindent\underline{\it{Combining the four terms.}} The bounds \eqref{eq:I111}, \eqref{eq:I121}, \eqref{eq:I131}, and \eqref{eq:I141} involve the following norms, with $r\in\{0,s,\rho,2s,s+\rho\}$:
\beq
\|F_N\,m_k\|_{H^r},\quad \|f_N^R\,m_k\|_{H^r},\quad \|\tpn(g)\psi^Rm_k\|_{H^s},\quad \|g\,m_k\|_{L^2}.
\eeq
To derive \eqref{eq:expected}, we bound these norms in terms of
\ben\label{eq:defZ}
X=\|g\,m_k\|_{L^2},\qquad M=\max\{1,M_T\},\qquad Z=\|\tpn(g)\psi^Rm_k\|_{H^s}.
\een
Here $X$ and $M$ are as in \eqref{eq:defX}. By \eqref{eq:Rkweight}, we have $\|f_N^R\,m_k\|_{H^r}\ls R^k\|f_N^R\|_{H^r}$, and since $f_N^R\in\mathbb P_N$, we have $\|f_N^R\|_{H^r}\ls \rr{\f{N}{R}}^r\|f_N^R\|_{L^2}$. Then, from $f_N^R=f^R+g$ we have
\ben\label{eq:fnrmk1}
\|f_N^R\,m_k\|_{H^r}\ls R^k\|f_N^R\|_{H^r}\ls R^k\rr{\f{N}{R}}^r\|f_N^R\|_{L^2}\ls R^k\rr{\f{N}{R}}^r\rr{\|f^R\|_{L^2}+\|g\|_{L^2}}\le R^k\rr{\f{N}{R}}^r(M+X).
\een
For the term $\|F_N\,m_k\|_{H^r}$, we introduce the following lemma:

\begin{lem}\label{lem:spectral-lifting}
Let $N>L$, $k\ge 14$. With $X=\|g\,m_k\|_{L^2}$, $M\ge\|f\|_{H^{1+2s}_{k+l+3/2}}$ and  $Z=\|\tpn(g)\psi^Rm_k\|_{H^s}$ as in
\eqref{eq:defZ}, for $0\le r\le\min\{2,1+2s\}$, $F_N=\tpn(f^R_N\,\psi^R)$ we have
\ben\label{eq:Fnmk-r}
\ba
\|F_N\,m_k\|_{H^{r}}
\ls M
+R^k\rr{\f NR}^{(r-s)_+}Z+\f{R^k}{N}\rr{\f NR}^{\max\{r,s\}}\,(M+X).
\ea
\een
\end{lem}
\begin{proof}

\smallskip
Since $f^R_N=f^R+g$,
\beq
F_N\,m_k=\tpn(f^R\psi^R)\,m_k+\tpn(g\psi^R)\,m_k.
\eeq
For the exact part, Corollary~\ref{cor:gnmkHsgen}(1) at order $r$ and the
Leibniz rule for the smooth cutoff $\psi^R$ give
\ben\label{eq:exact-part}
\|\tpn(f^R\psi^R)m_k\|_{H^r}
\ls\|f^R\psi^Rm_k\|_{H^r}
\ls\|f\|_{H^r_k(\R^3)}\ls M.
\een
The last bound uses the compact support of $f(\psi^R)^2$,
the identity $m_k=\wei^k$ on that support, and
Lemma~\ref{lem:app-sobolev-comparison}.
For the error part, note that $\tpn(g\psi^R)\in\mathbb P_N$.
Applying \eqref{eq:Rkweight} in Lemma~\ref{lem:aux}(2) at order $r$,
the embedding $H^s\hookrightarrow H^r$ for $r\le s$, and the spectral bound for $r>s$ gives
\ben\label{eq:W-lift}
\|\tpn(g\psi^R)\,m_k\|_{H^r}
\ls R^k\|\tpn(g\psi^R)\|_{H^r}
\ls R^k\rr{\f NL}^{(r-s)_+}\|\tpn(g\psi^R)\|_{H^s}
\ls R^k\rr{\f NR}^{(r-s)_+}\|\tpn(g\psi^R)\|_{H^s}.
\een
It remains to bound $\|\tpn(g\psi^R)\|_{H^s}$. Write
$\tpn(g\psi^R)=\tpn(g)\psi^R+[\tpn,\psi^R](g)$. First, by $m_k\ge1$ and
Lemma~\ref{lem:weighted-estimates}(1) at order $s$ (with $k\ge\lceil s\rceil$),
\beq
\|\tpn(g)\psi^R\|_{H^s}
=\|\Lambda^s(\tpn(g)\psi^R)\|_{L^2}
\le\|m_k\Lambda^s(\tpn(g)\psi^R)\|_{L^2}
\ls\|\tpn(g)\psi^Rm_k\|_{H^s}.
\eeq
Second, $[\tpn,\psi^R](g)$ is a commutator with the smooth multiplier
$\psi^R$. Proposition~\ref{thm:commHsgen}, with
$\|\nabla\psi^R\|_{W^{\lceil s\rceil,\infty}}\ls R^{-1}$ from the scaling, gives,
\beq
\|[\tpn,\psi^R](g)\|_{H^{s}}
\ls\f LN\,\f1R\,\|g\|_{H^{s}}\ls \f{1}{N}\|g\|_{H^s}.
\eeq
By the splitting $g=f^R_N-f^R$, with
$f^R_N\in\mathbb P_N$, and $\|f^R_N\|_{L^2}\le\|f^Rm_k\|_{L^2}+\|g\,m_k\|_{L^2}
\le M+X$, it holds
\beq
\|g\|_{H^s}\le \|f^R_N\|_{H^s}+\|f^R\|_{H^s}\ls \rr{\f NR}^{s}\|f^R_N\|_{L^2}+\|f\|_{H^s(\R^3)}\ls \rr{\f NR}^{s}(M+X).
\eeq
Here we also use that, when $N> L$ it holds $N/R\gs 1$.
Combining the last three displays with \eqref{eq:W-lift} gives
\beq
\|\tpn(g\psi^R)\,m_k\|_{H^r}
\ls R^k\rr{\f NR}^{(r-s)_+}\|\tpn(g)\psi^R m_k\|_{H^s}
+\f{R^k}{N}\rr{\f NR}^{(r-s)_++s}(M+X).
\eeq
Since $(r-s)_++s=\max\{r,s\}$, the last display
and \eqref{eq:exact-part} prove \eqref{eq:Fnmk-r}.
\end{proof}
Since $0<s<1$ and $0\le\rho<1$, all the required orders
$r\in\{0,s,\rho,2s,s+\rho\}$ lie in $[0,\min\{2,1+2s\}]$.
We now substitute \eqref{eq:fnrmk1} and \eqref{eq:Fnmk-r} into the four
estimates. Throughout the calculation we use
\ben
 R\ge1,\qquad \f NR>1,\qquad
 \f1N\rr{\f NR}^{s}\le1,\qquad
 (\rho-s)_++s=\max\{s,\rho\}.
\een

First, \eqref{eq:I111} and \eqref{eq:I121} give
\beq\ba
 |\cI_{11}|+|\cI_{12}|
 &\ls\f{R^{3+\rho}}N X
 \Bigl[M+R^k\rr{\f NR}^{(\rho-s)_+}Z
       +\f{R^k}N\rr{\f NR}^{\max\{s,\rho\}}(M+X)\Bigr]\\
 &\qquad\times
 \Bigl[M+R^k\rr{\f NR}^{s}Z
       +\f{R^k}N\rr{\f NR}^{2s}(M+X)\Bigr]\\
 &\ls\f{R^{2k+3+\rho}}N\rr{\f NR}^{\max\{s,\rho\}}
 X\bigl[(M+X)^2+Z^2\bigr].
\ea\eeq
Indeed, the two brackets are bounded by
$R^k(N/R)^{(\rho-s)_+}[2(M+X)+Z]$ and
$R^k(N/R)^s[2(M+X)+Z]$, respectively. The last line then follows from
$[2(M+X)+Z]^2\ls(M+X)^2+Z^2$.

Next, substituting at orders $0$ and $s+\rho$ into \eqref{eq:I131} yields
\beq\ba
 |\cI_{13}|
 &\ls\f{R^{k+3+\rho}}N(M+X)
 \Bigl[M+R^k\rr{\f NR}^{\rho}Z
       +\f{R^k}N\rr{\f NR}^{s+\rho}(M+X)\Bigr]Z\\
 &\ls\f{R^{2k+3+\rho}}N\rr{\f NR}^{\max\{s,\rho\}}
 \bigl[(M+X)^2Z+(M+X)Z^2\bigr],
\ea\eeq
where we used $\rho\le\max\{s,\rho\}$ and
$N^{-1}(N/R)^s\le1$.

Finally, \eqref{eq:I141} gives
\beq\ba
 |\cI_{14}|
 &\ls\f{R^{k+3+\rho}}N\rr{\f NR}^{s}(M+X)
 \Bigl[M+R^k\rr{\f NR}^{(\rho-s)_+}Z+\f{R^k}N\Bigl(\rr{\f NR}^{\max\{s,\rho\}}
                       +\rr{\f NR}^{\rho}\Bigr)(M+X)\Bigr]Z\\
 &\ls\f{R^{2k+3+\rho}}N\rr{\f NR}^{\max\{s,\rho\}}
 \bigl[(M+X)^2Z+(M+X)Z^2\bigr].
\ea\eeq
For the $Z^2$ term, we use
$s+(\rho-s)_+=\max\{s,\rho\}$. The two remainder terms carry factors bounded by
$
 \f1N\rr{\f NR}^{s+\rho-\max\{s,\rho\}}
 \le\f1N\rr{\f NR}^{s}\le1.
$

Adding the four estimates and using $XZ^2\le(M+X)Z^2$, we obtain
\ben\label{eq:I1_nc}
 |\cI_1|\ls
 \f{R^{2k+3+\rho}}N\rr{\f NR}^{\max\{s,\rho\}}
 \Bigl[(M+X)^2(X+Z)+(M+X)Z^2\Bigr].
\een
Here the constant depends only on $k,l,s,\rho$ and is independent of $X,Z,M,R,N$.
\smallskip
\subsection{Estimate for \texorpdfstring{$\cI_2$}{I2}}
Since $\psi^R$ is supported in $B(0,R)$, the coincidence property 
\eqref{eq:Qp-Q-no-alias} gives
\beq
Q_p(\tpn(f^R_N)\psi^R,\tpn(f^R_N)\psi^R)
=Q(\tpn(f^R_N)\psi^R,\tpn(f^R_N)\psi^R)
\quad\text{on }\cD_L,
\eeq
where the inputs on the right-hand side are extended by zero to $\R^3$.
Moreover, $m_k^2=\wei^{2k}$ on $B(0,R)$. Using
$\tpn(f^R_N)=\tpn(f^R)+g_N$, where $g_N:=\tpn(g)$, we decompose
$\cI_2=\cI_{21}+\cI_{22}+\cI_{23}$ as follows:
\beq
\begin{cases}
\cI_{21} := \br{Q(f^R\psi^R, g_N\psi^R), g_N\psi^R\wei^{2k}},\\[0.5em]
\cI_{22} := \br{Q((\tpn-I)(f^R)\psi^R, g_N\psi^R), g_N\psi^R\wei^{2k}},\\[0.5em]
\cI_{23} := \br{Q(g_N\psi^R, \tpn(f^R_N)\psi^R), g_N\psi^R\wei^{2k}}.
\end{cases}
\eeq

\smallskip
\noindent\underline{\it{Term $\cI_{21}$ --- coercivity.}} Apply Lemma~\ref{thm:coercivitync} with background $f^R\psi^R$ and test input $g_N\psi^R$. We first check the non-negativity, mass and entropy conditions required by Lemma~\ref{thm:coercivitync}:

\smallskip
\noindent\underline{\it{Normalization and entropy of the exact solution.}}
The solution in Proposition~\ref{prop:apriori} satisfies $f(t,\cdot)\in L^1_{1,0,1}$ and, by \eqref{eq:exact-initial-entropy},
\ben\label{eq:entropy_nc}
\cH(f(t))\le H_0,\qquad t\ge0.
\een
Here Assumption~\ref{assump:f0} supplies the initial normalization and entropy bound. Thus $\|f\|_{L^1_2}=4$, and the truncated function $f^R\psi^R=f(\psi^R)^2$ satisfies the hypotheses of Lemma~\ref{thm:coercivitync} uniformly in $R$ large: since $\psi^R\ge\mathbf1_{\{|v|\le R/2\}}$ and $\|f\mathbf1_{|v|>R/2}\|_{L^1}\le\f{4}{R^2}\|f\|_{L^1_2}=\f{16}{R^2}<\f12$ for $R>6$,
\beq
\|f^R\psi^R\|_{L^1}=\|f(\psi^R)^2\|_{L^1}\ge\|f\mathbf1_{\{|v|\le R/2\}}\|_{L^1}>\f12,
\eeq
while $\|f^R\psi^R\|_{L^1_2}\le\|f\|_{L^1_2}=4$ and, using the elementary estimate $\int f\log(1+f)\,dv\ls\cH(f)+\|f\|_{L^1_2}+1$,
\beq
\|f^R\psi^R\|_{L\log L}\ls\int f(\psi^R)^2\log(1+f(\psi^R)^2)\,dv\le\int f\log(1+f)\,dv\ls H_0+5.
\eeq
Thus Lemma~\ref{thm:coercivitync} applies with $\delta=\f12$ and $\lambda=C(H_0+5)$, uniformly in $R>6$. The remaining hypothesis follows from the cutoff multiplier bound and Proposition~\ref{prop:apriori}:
\beq
\|f^R\psi^R\|_{H^1_k}\ls\|f\|_{H^1_k}<M,
\eeq
with $M=\max\{1,M_T\}$ defined in \eqref{eq:defX}. Therefore we could apply Lemma~\ref{thm:coercivitync} on the term $\cI_{21}$ to obtain
\ben\label{eq:coercivity_nc}
-\cI_{21}\ge K_0\|g_N\psi^R\wei^{k}\|_{\HsA}^2 - C_k\rr{1+\|f\|_{H^1_k}^{P}}\|g_N\psi^R\|_{L^2_{k}}^2,
\een
where $\|\cdot\|_{\HsA}$ is the weighted anisotropic norm defined in \eqref{eq:defhsA} (with weight $\gamma/2$), $P$ is the fixed exponent in Lemma~\ref{thm:coercivitync}, the constant $K_0$ depends only on $\delta,\lambda$ above, thus depends only on $H_0$; and $C_k$ depends only on $k,\delta,\lambda$, thus depends only on $k,H_0$.

\smallskip
\noindent\underline{\it{Term $\cI_{22}$.}}
Since $k\ge14$ and $\gamma<0$, we have
\beq
 \|g_N\psi^R\|_{H^s_{k+\gamma/2}}
 \le\|g_N\psi^R\wei^k\|_{\HsA},\qquad
 \|g_N\psi^R\|_{L^2_{14}}+
 \|g_N\psi^R\|_{L^2_{k+\gamma/2}}
 \le2\|g_N\psi^R\|_{L^2_k}.
\eeq
Apply Lemma~\ref{thm:weightedQest} for some $0<\epsilon\le1$, it follows that
\ben\label{eq:I22-first}
\ba
 &|\cI_{22}|
 \le C_{k,\epsilon}\|(\tpn-I)(f^R)\psi^R\|_{L^2_{14}}
 \Bigl[\|g_N\psi^R\wei^k\|_{\HsA}^2
       +\|g_N\psi^R\|_{L^2_k}\|g_N\psi^R\wei^k\|_{\HsA}\Bigr]\\
 &\quad+\epsilon\|(\tpn-I)(f^R)\psi^R\|_{H^s_{k+\gamma/2}}
 \|g_N\psi^R\|_{L^2_k}\|g_N\psi^R\wei^k\|_{\HsA}+C_{k,\epsilon}\|(\tpn-I)(f^R)\psi^R\|_{L^2_{k+\gamma/2}}
 \|g_N\psi^R\|_{L^2_k}^2.
\ea
\een

We first estimate the three projection-error norms on $(\tpn-I)(f^R)\psi^R$. Since this term is supported in $B(0,R)$, where $m_k=\wei^k$, we can estimate it on $\cD_L$ by expanding
\ben\label{eq:proj-decomp}
\ba
 (I-\tpn)(f^R)\psi^Rm_{k+\gamma/2}
 =(I-\tpn)(f^R\psi^Rm_{k+\gamma/2})+[\tpn,\psi^R](f^Rm_{k+\gamma/2})
       +\psi^R[\tpn,m_{k+\gamma/2}](f^R).
\ea
\een
The same identity holds with $m_{14}$ in place of $m_{k+\gamma/2}$.
By \eqref{eq:1-P}, for the first term, since $\psi^R$ is supported in $B(0,R)$,
\beq
 \|(I-\tpn)(f^R\psi^Rm_{k+\gamma/2})\|_{L^2}\ls \f LN\|(f^R\psi^Rm_{k+\gamma/2})\|_{H^1}\ls\f LN\|f\|_{H^1_{k+\gamma/2}(\R^3)}.
\eeq
For the second term, we use Lemma \ref{thm:comm} to obtain the estimates. Since $\|\nabla \psi^R\|_{L^\infty}\ls \f{1}{R}$ we have
\beq\ba
 \|[\tpn,\psi^R](f^Rm_{k+\gamma/2})\|_{L^2}
 &\ls\f LN\f1R\|f^Rm_{k+\gamma/2}\|_{L^2}\ls \f{1}{N}\|f\|_{L^2_{k+\gamma/2}(\R^3)},\\
 \|\psi^R[\tpn,m_{k+\gamma/2}](f^R)\|_{L^2}
 &\ls\f LN\|f^Rm_{k+\gamma/2-1}\|_{L^2}\ls \f{R}{N}\|f\|_{L^2_{k+\gamma/2-1}(\R^3)}.
\ea\eeq
The function $f^R$ multiplied by any weight could be regarded on $\R^3$ after zero extension, as $f^R$ is supported in $B(0,R)$, where $m_k=\wei^k$.
Lemma~\ref{lem:app-sobolev-comparison} identifies the required periodic
and whole-space Sobolev norms up to uniform constants. Therefore, combining these three terms gives that
\ben\label{eq:projL2k}
\|(\tpn-I)(f^R)\psi^R\|_{L^2_{k+\gamma/2}}\ls \f{R}{N}\|f\|_{H^1_k(\R^3)}.
\een
Here we use that $N\gs R\ge 1$ and $\gamma<0$.

Similarly, repeating these bounds with weight $14$, gives
\ben\label{eq:projL2}
\ba
 \|(\tpn-I)(f^R)\psi^R\|_{L^2_{14}}
 \ls\f RN\|f\|_{H^1_{14}}.
\ea
\een

At order $s$, apply \eqref{eq:1-P} with $a=1+s$ and
Propositions~\ref{thm:commHsgen}, \ref{thm:commHsgenmk} to the same
decomposition. By the same estimate as above we obtain
\ben\label{eq:projHs}
 \|(\tpn-I)(f^R)\psi^R\|_{H^s_{k+\gamma/2}}
 \ls\f RN\|f\|_{H^{1+s}_k}.
\een
Substituting \eqref{eq:projL2k}, \eqref{eq:projL2} and \eqref{eq:projHs} into
\eqref{eq:I22-first}, then applying Young's inequality to the mixed
products, yields
\ben\label{eq:I22_nc}
\ba
 |\cI_{22}|
 \le\Bigl(C_{k,\epsilon}\f RN\|f\|_{H^1_{14}}+\epsilon\Bigr)
       \|g_N\psi^R\wei^k\|_{\HsA}^2+C_{k,\epsilon}\bigl(1+\|f\|_{H^{1+s}_k}^2\bigr)
       \|g_N\psi^R\|_{L^2_k}^2.
\ea
\een
Here $R/N<1$ bounds the squared projection-error factor in the second
term.

\smallskip
\noindent\underline{\it{Term $\cI_{23}$.}}
Apply Lemma~\ref{thm:weightedQest} with first and third inputs
$g_N\psi^R$ and second input $\tpn(f_N^R)\psi^R$. As above,
\beq\ba
 |\cI_{23}|
 &\le C_{k,\epsilon}\|g_N\psi^R\|_{L^2_k}
 \Bigl(\|\tpn(f_N^R)\psi^R\wei^k\|_{\HsA}
       +\|\tpn(f_N^R)\psi^R\|_{L^2_k}\Bigr)
 \|g_N\psi^R\wei^k\|_{\HsA}\\
 &\quad+\epsilon\|\tpn(f_N^R)\psi^R\|_{L^2_{14}}
       \|g_N\psi^R\wei^k\|_{\HsA}^2+C_{k,\epsilon}\|\tpn(f_N^R)\psi^R\|_{L^2_{14}}
       \|g_N\psi^R\|_{L^2_k}^2.
\ea\eeq
To bound the three factors involving $f_N^R$, use
$\tpn(f_N^R)\psi^R=\tpn(f^R)\psi^R+g_N\psi^R$ with $g_N=\tpn(g)$ defined as above.
For the exact part, \eqref{eq:h1s2} and $\gamma/2+s<0$ give
\beq
 \|\tpn(f^R)\psi^R\wei^k\|_{\HsA}
 \ls\|\tpn(f^R)\psi^R\|_{H^s_{k+\gamma/2+s}(\R^3)}\ls\|\tpn(f^R)\psi^R\|_{H^s_{k}(\R^3)}.
\eeq
Since $\psi^R$ is supported in $B(0,R)$, where $m_k=\wei^k$, the norm comparison in
Lemma~\ref{lem:app-sobolev-comparison} gives
\beq
\|\tpn(f^R)\psi^R\|_{H^s_{k}(\R^3)}\ls \|\tpn(f^R)\psi^R\,m_k\|_{H^s(\cD_L)}\ls \|\tpn(f^R)\,m_k\|_{H^s(\cD_L)}.
\eeq
Here we also use \eqref{eq:cutoffHsall}. Since $f^R$ is also supported in $B(0,R)$, Corollary~\ref{cor:gnmkHsgen} and the reverse norm comparison in Lemma~\ref{lem:app-sobolev-comparison} yield
\beq
\|\tpn(f^R)\,m_k\|_{H^s(\cD_L)}\ls \|f^R\,m_k\|_{H^s(\cD_L)}\ls \|f^R\|_{H^s_k(\R^3)}\ls \|f\|_{H^s_k(\R^3)}.
\eeq
Therefore we get the estimate
\ben
\|\tpn(f^R)\psi^R\wei^k\|_{\HsA}\ls \|f\|_{H^s_k(\R^3)}.
\een
Thus we could return to the estimate of $\|\tpn(f_N^R)\psi^R\wei^k\|_{\HsA}$. The triangle inequality, with $k\ge 14$, implies
\beq\ba
 \|\tpn(f_N^R)\psi^R\wei^k\|_{\HsA}
 &\ls\|f\|_{H^s_k}+\|g_N\psi^R\wei^k\|_{\HsA},\\
 \|\tpn(f_N^R)\psi^R\|_{L^2_k}
 &\ls\|f\|_{L^2_k}+\|g_N\psi^R\|_{L^2_k},\\
 \|\tpn(f_N^R)\psi^R\|_{L^2_{14}}
 &\ls\|f\|_{L^2_{14}}+\|g_N\psi^R\|_{L^2_k}.
\ea\eeq
Substituting these bounds and applying Young's inequality with parameter
$\epsilon$ to the mixed products, it follows
\ben\label{eq:I23_nc}
\ba
 |\cI_{23}|
 \le\Bigl[C_{k,\epsilon}\|g_N\psi^R\|_{L^2_k}
       +C\epsilon\bigl(1+\|f\|_{L^2_{14}}\bigr)\Bigr]
       \|g_N\psi^R\wei^k\|_{\HsA}^2+C_{k,\epsilon}
       \Bigl(1+\|f\|_{H^s_k}^2+\|g_N\psi^R\|_{L^2_k}^2\Bigr)
       \|g_N\psi^R\|_{L^2_k}^2.
\ea
\een
The constant $C$ is independent of $\epsilon,R,N$; the constants
$C_{k,\epsilon}$ may change from line to line.

\smallskip
\noindent\underline{\it{Combining the three terms.}}
Summing \eqref{eq:coercivity_nc}, \eqref{eq:I22_nc}, and
\eqref{eq:I23_nc}, we obtain
\ben
\ba
 &\cI_2+\Bigl[K_0-C_{k,\epsilon}
       \Bigl(\|g_N\psi^R\|_{L^2_k}+\f RN\|f\|_{H^1_{14}}\Bigr)
       -C\epsilon\bigl(1+\|f\|_{L^2_{14}}\bigr)\Bigr]
       \|g_N\psi^R\wei^k\|_{\HsA}^2\\
 &\qquad\le C_{k,\epsilon}
       \Bigl(1+\|f\|_{H^{1+s}_k}^4+\|f\|_{H^1_k}^{P}
             +\|g_N\psi^R\|_{L^2_k}^4\Bigr)
       \|g_N\psi^R\|_{L^2_k}^2.
\ea
\een
For the term $\|g_N\psi^R\|_{L^2_k}$ where $g_N=\tpn(g)$, by Corollary \ref{thm:gnmk} (1) it follows
\ben
\|g_N\psi^R\|_{L^2_k}= \|g_N\psi^R\,m_k\|_{L^2(\cD_L)}\le \|g_N\,m_k\|_{L^2(\cD_L)}\ls \|g \,m_k\|_{L^2(\cD_L)}.
\een
With $X$ and $M$ as in \eqref{eq:defX}, we have $\|f\|_{H^{1+s}_k},\|f\|_{H^1_k}\le M$. Increasing $P$ if necessary so that $P\ge4$, we obtain
\ben\label{eq:I2_nc}
\ba
\cI_2+\Bigl[K_0-C_{k,\epsilon}
       \Bigl(X+\f RN\|f\|_{H^1_{14}}\Bigr)
       -C\epsilon\bigl(1+\|f\|_{L^2_{14}}\bigr)\Bigr]
       \|g_N\psi^R\wei^k\|_{\HsA}^2\ls C_{k,\epsilon}
       \Bigl(1+M^{P}+X^4\Bigr)X^2.
\ea\een
\smallskip
\subsection{Estimate for \texorpdfstring{$\cI_3$}{I3}}
Denote $F'_N := \tpn(f^R)\psi^R$. Split $\cI_3 = \cI_{31}+\cI_{32}+\cI_{33}$ where
\beq
\begin{cases}
\cI_{31} := \br{Q_p(F'_N,F'_N) m_k, g_N m_k\psi^R - \tpn(g m_k\psi^R)},\\[0.5em]
\cI_{32} := \br{\tpn(Q_p(F'_N,F'_N) m_k) - Q_p(F'_N,F'_N) m_k, g m_k\psi^R},\\[0.5em]
\cI_{33} := \br{Q_p(F'_N,F'_N), g m_k^2\psi^R} - \br{Q(f,f)\psi^R, g m_k^2}.
\end{cases}
\eeq

\smallskip
\noindent\underline{\it{Term $\cI_{31}$.}}
By Corollary~\ref{thm:gnmk}(2), as $g_N=\tpn(g)$,
\beq
\|g_N m_k\psi^R - \tpn(g m_k\psi^R)\|_{L^2}\ls\f{L}{N}\|g m_{k-1}\|_{L^2}.
\eeq
Applying the compact-support estimate \eqref{eq:Qp-compact-lossless} to
$F'_N$ (which inherits $H^{2s}$ regularity from the smoothness of $f$),
\beq
\|Q_p(F'_N,F'_N) m_k\|_{L^2}\ls\|F'_N m_{k+3/2}\|_{L^2}\|F'_N m_{k+3/2}\|_{H^{2s}}.
\eeq
Since $F'_N=\tpn(f^R)\psi^R$ with $f^R=f\psi^R$, Corollary~\ref{cor:gnmkHsgen}(1), the norm equivalence in Lemma \ref{lem:app-sobolev-comparison} and the smoothness of $f$ give $\|F'_N m_{k+3/2}\|_{H^{2s}}\ls\|f\|_{H^{2s}_{k+3/2}(\R^3)}$. Hence
\ben\label{eq:I31_nc}
|\cI_{31}|\ls\f{L}{N}\|f\|_{L^2_{k+3/2}(\R^3)}\|f\|_{H^{2s}_{k+3/2}(\R^3)}\|g \,m_{k-1}\|_{L^2}\ls \f RN\|f\|^2_{H^{2s}_{k+3/2}(\R^3)}\|g \,m_{k}\|_{L^2}.
\een

\smallskip
\noindent\underline{\it{Term $\cI_{32}$.}}
Using \eqref{eq:1-P} for the operator $I-\tpn$ together with the $H^1$-version of Lemma~\ref{lem:Qpnoncutoff}, Corollary~\ref{cor:QpnoncutoffH1}, it holds that
\beq
\|(I-\tpn)(Q_p(F'_N,F'_N) m_k)\|_{L^2}\ls\f{L}{N}\|Q(F'_N,F'_N)\,m_k\|_{\dot{H}^1}\ls\f{R}{N}\|f\|_{H^{1+2s}_{k+3/2}(\R^3)}^2,
\eeq
where the last step uses $\|F'_N m_{k+3/2}\|_{H^1},\|F'_N m_{k+3/2}\|_{H^{1+2s}}\ls\|f\|_{H^{1+2s}_{k+3/2}(\R^3)}$ (the same argument as above: by Corollary~\ref{cor:gnmkHsgen}(1), the norm equivalence in Lemma \ref{lem:app-sobolev-comparison} and the smoothness of $f$). Hence
\ben\label{eq:I32_nc}
|\cI_{32}|\ls\f{R}{N}\|f\|_{H^{1+2s}_{k+3/2}(\R^3)}^2\|g m_k\|_{L^2}.
\een

\smallskip
\noindent\underline{\it{Term $\cI_{33}$.}}
By duality, Lemma~\ref{thm:noncutoffQfull} with derivative orders $(2s,0)$
and weights $(k+\gamma+2s,-k)$ gives
\ben\label{eq:QncL2k}
\|Q(g_0,h_0)\|_{L^2_k}
\ls\bigl(\|g_0\|_{L^1_{k+\gamma+2s}}+\|g_0\|_{L^2_{-(\gamma+2s)}}\bigr)
\|h_0\|_{H^{2s}_{k+\gamma+2s}}\ls \|g_0\|_{L^2_{k+3/2}}\|h_0\|_{H^{2s}_{k+2}},
\een
where we use that, since $\gamma+2s<0$, the weight
$\wei^{\gamma+2s-3/2}$ belongs to $L^2(\R^3)$, thus $\|g_0\|_{L^1_{k+\gamma+2s}}\ls \|g_0\|_{L^2_{k+3/2}}$.

Recall the bound of Sobolev norms of $f$ in \eqref{eq:defX}:
\beq
M=\max\{1,M_T\}.
\eeq

First we estimate the difference $F'_N-f$, write
\beq
F'_N-f=(\tpn-I)(f^R)\psi^R+f\,\bigl((\psi^R)^2-1\bigr).
\eeq
For the projection term, repeating the proof of \eqref{eq:projHs} at order
$2s$ and weight $k+3/2$ gives
\beq
\|(\tpn-I)(f^R)\psi^R\|_{H^{2s}_{k+3/2}}\ls\f RN\|f\|_{H^{1+2s}_{k+3/2}}.
\eeq
For the truncation term, as $\bigl((\psi^R)^2-1\bigr)$ vanishes on the smaller ball $B(0,R/2)$, 
Leibniz's rule and interpolation therefore give
\beq
\|f\,\bigl((\psi^R)^2-1\bigr)\|_{H^{2s}_{k+3/2}}\ls R^{-l}\|f\|_{H^{2s}_{k+l+3/2}}.
\eeq
Thus it follows that
\ben\label{eq:fn-f}\ba
 \|F'_N-f\|_{H^{2s}_{k+3/2}}\ls\f RN\|f\|_{H^{1+2s}_{k+3/2}}+R^{-l}\|f\|_{H^{2s}_{k+l+3/2}}\ls\Bigl(\f RN+R^{-l}\Bigr)M.
\ea\een
Both $F'_N= \tpn(f^R)\psi^R$ and $g\,\psi^R$ are supported in $B(0,R)$, so
\eqref{eq:Qp-Q-no-alias} and bilinearity reduce $\cI_{33}$ to whole-space
collision terms:
\beq
\cI_{33}=\br{\rr{Q(F'_N-f,F'_N)+Q(f,F'_N-f)}\wei^k, g \wei^k\psi^R}.
\eeq
Using \eqref{eq:QncL2k}, \eqref{eq:fn-f} and $k+\gamma+2s<k+3/2$, with $\|F_N'\|_{H^{2s}_{k+3/2}}\ls \|f\|_{H^{2s}_{k+3/2}}$ we obtain
\ben\label{eq:I33_nc}
\ba
 |\cI_{33}|
 &\le\Bigl(\|Q(F'_N-f,F'_N)\|_{L^2_k}
          +\|Q(f,F'_N-f)\|_{L^2_k}\Bigr)\|gm_k\,\psi^R\|_{L^2}\\
 &\ls \|f\|_{H^{2s}_{k+3/2}}\|F'_N-f\|_{H^{2s}_{k+3/2}}\|gm_k\|_{L^2}
 \ls\Bigl(\f RN+R^{-l}\Bigr)M^2\|gm_k\|_{L^2}.
\ea
\een

Combining \eqref{eq:I31_nc}, \eqref{eq:I32_nc} and \eqref{eq:I33_nc}, recalling the notation $X=\|gm_k\|_{L^2}$, we obtain
\ben\label{eq:I3_nc}
|\cI_3|\ls\Bigl(\f RN+R^{-l}\Bigr)M^2X.
\een

\medskip
\subsection{Energy inequality and bootstrap} Recall the quantities introduced in \eqref{eq:defX} and \eqref{eq:defZ}:
\ben\label{eq:defA}
X=\|g\,m_k\|_{L^2},\quad M=\max\{1,M_T\},\quad Z=\|\tpn(g)\psi^Rm_k\|_{H^s},\quad A=\frac{R^{2k+3+\rho+|\gamma|}}{N^{1-\max\{s,\rho\}}}+R^{-l}<1.
\een
Set $Y(t):=\|\tpn(g(t))\,\psi^R\wei^{k}\|_{\HsA}$, where $\HsA$ is the weighted anisotropic space defined in \eqref{eq:defhsA}. We next compare $Z$ and $Y$.
Since $\gamma<0$, with \eqref{eq:Rkweight} it holds
\beq
Z\ls R^{|\gamma|/2}\|\tpn(g)\psi^Rm_{k+\gamma/2}\|_{H^s(\cD_L)}.
\eeq
Since $\psi^R$ is supported in $B(0,R)$, where $m_k=\wei^k$, Lemma~\ref{lem:app-sobolev-comparison} and \eqref{eq:defhsA} give
\beq
\|\tpn(g)\psi^Rm_{k+\gamma/2}\|_{H^s(\cD_L)} \ls\|\tpn(g)\psi^R\wei^{k+\gamma/2}\|_{H^s(\R^3)}= \|\tpn(g)\psi^R\wei^{k}\|_{H^s_{\gamma/2}(\R^3)}\ls Y.
\eeq
Thus we obtain the estimate 
\ben\label{eq:ZY}
Z\ls R^{|\gamma|/2}Y.
\een
Now we will rewrite all three terms $\cI_1,\cI_2,\cI_3$ in terms of $X,Y,M,A$, under some smallness assumptions.

\noindent\underline{\it{Term $\cI_{1}$.}}
For $\cI_1$, substituting \eqref{eq:ZY} into \eqref{eq:I1_nc}, with $R\ge 1$ gives
\beq
\ba
 |\cI_1|&\ls
 \f{R^{2k+3+\rho}}N\rr{\f NR}^{\max\{s,\rho\}}
 \Bigl[(M+X)^2(X+R^{|\gamma|/2}Y)+(M+X)R^{|\gamma|}Y^2\Bigr]\\
 &\ls \f{R^{2k+3+\rho+|\gamma|}}{N^{1-\max\{s,\rho\}}}\Bigl[(M+X)^2(X+Y)+(M+X)Y^2\Bigr].
\ea
\eeq
Using the definition of $A$ in \eqref{eq:defA} and the fixed bound $M\ge1$ from \eqref{eq:defX}, we obtain
\ben
|\cI_1|\ls C_M \,A\,((1+X)Y^2+(1+X^2)Y+X+X^3).
\een
For some $0<\delta_0\le 1$ on the interval where $0\le X\le\delta_0\le1$ this becomes
\beq
|\cI_1|\ls C_M \,A\,(Y^2+Y+X).
\eeq
For any $\varepsilon>0$, Young's inequality gives 
\beq
C_M AY\le\varepsilon Y^2+C_{M,\varepsilon}A^2,\quad C_M AX\le X^2+C_M' A^2.
\eeq
Thus we have the final estimate for $\cI_1$:
\ben\label{eq:I1_expanded}
 |\cI_1|\le(\varepsilon+C_M A)Y^2
       +C_{M,\varepsilon}X^2+C_{M,\varepsilon}A^2.
\een
\noindent\underline{\it{Term $\cI_{2}$.}}
For $\cI_2$, \eqref{eq:I2_nc} with the definition of $M$ gives
\ben\label{eq:I2_expanded}
\cI_2+\Bigl[K_0-C_{k,\epsilon}\Bigl(X+\f RN M\Bigr)
-C\epsilon(1+M)\Bigr]Y^2
\ls C_{k,\epsilon}(1+M^{P}+X^4)X^2.
\een
\noindent\underline{\it{Term $\cI_{3}$.}}
For $\cI_3$, noting that $\f RN+R^{-l}\le A$, from \eqref{eq:I3_nc} and the Young inequality we have
\ben\label{eq:I3_expanded}
\cI_3\ls A M^2 X\ls X^2+ C A^2 M^4.
\een
We now fix the small parameters. Choose $0<\epsilon\le1$ and
$\varepsilon>0$ so that
\beq
C\epsilon(1+M)\le\f{K_0}{8},\qquad \varepsilon\le\f{K_0}{8},
\eeq
and set
\ben\label{eq:bootstrap-radius}
\delta_0:=\min\Bigl\{1,\f{K_0}{8C_{k,\epsilon}}\Bigr\}.
\een
Then when $X\le \delta_0$, the coefficient of $Y^2$ in the left hand side of the sum $\cI_1+\cI_2+\cI_3$ is
\beq
\ba
&\Bigl[K_0-C_{k,\epsilon}\Bigl(X+\f RN M\Bigr)-C\epsilon(1+M)\Bigr]-(\varepsilon+C_M A)\\ &\ge K_0-C_{k,\epsilon}\delta_0-C\epsilon(1+M)-\varepsilon-(C_M A+C_{k,\epsilon}\f RN M)\ge \f{5}{8}K_0-(C_M A+C_{k,\epsilon}\f RN M).
\ea
\eeq
Since $R/N\le A$, it suffices to take $R>6$ and $N>L$ large enough that
\ben\label{eq:smallA}
\bigl(C_M+C_{k,\epsilon}M\bigr)A\le\f{K_0}{8}.
\een
Combining \eqref{eq:I1_expanded}--\eqref{eq:I3_expanded} with the energy
identity $\f12\f{d}{dt}X^2=\cI_1+\cI_2+\cI_3$ then gives
\ben\label{eq:ode_nc}
\f12\f{d}{dt}X^2+\f{K_0}{2}Y^2
\le\kappa X^2+C_M A^2
\een
on every interval where $X\le\delta_0$. Here $\kappa\ge1$ and $C_M$ depend
only on the fixed parameters and $M$, and are independent of $R,N$.

\medskip
\noindent\underline{\it{Bootstrap and Gronwall.}}
For fixed $R,N$, \eqref{eq:num_nc} is a polynomial system for finitely
many Fourier coefficients, so it has a unique solution on a maximal
interval $[0,T_{\max})$.
To integrate \eqref{eq:ode_nc} from $t=0$, note that
Proposition~\ref{prop:apriori} gives $f\in C([0,T];L^2_k)$, while
\eqref{eq:QncL2k} yields
\beq
\|Q(f,f)\|_{L^2_k}
\ls\|f\|_{L^2_{k+3/2}}\|f\|_{H^{2s}_{k+2}}\ls M^2.
\eeq
Integrating the classical equation from $\tau>0$ and letting
$\tau\downarrow0$ therefore shows that $f$ and $f^R$ are absolutely
continuous in $L^2_k$ on $[0,T]$. Hence $X^2$ is absolutely continuous
on compact subintervals of $[0,T_{\max})\cap[0,T]$, and the energy
identity holds almost everywhere.

For the initial error, $f_0\psi^R$ is supported in
$B(0,R)\subset\cD_L$. The identity
\beq
(\tpn-I)(f_0\psi^R)m_k
=(\tpn-I)(f_0\psi^Rm_k)-[\tpn,m_k](f_0\psi^R),
\eeq
together with \eqref{eq:1-P} and Lemma~\ref{thm:comm}(2), gives
\beq\ba
X(0)=\|(\tpn-I)(f_0\psi^R)m_k\|_{L^2}\ls\f LN\Bigl(\|f_0\psi^Rm_k\|_{H^1}
+\|f_0\psi^Rm_{k-1}\|_{L^2}\Bigr)\ls\f RN\|f_0\|_{H^1_k}\ls MA.
\ea\eeq
Here we used $m_k=\wei^k$ on the support of $\psi^R$, the uniform cutoff
bound, and $L\ls R$. Gronwall's inequality applied to
\eqref{eq:ode_nc} now yields
\ben\label{eq:final_nc}
X(t)\le C_*A e^{\kappa t},
\een
as long as $X\le\delta_0$, where $C_*\ge1$ is independent of $R,N$.

Choose thresholds satisfying
\ben\label{eq:Rstar}
\ba
R\ge\RR_T&\ge\Bigl(\f{4C_*e^{\kappa T}}{\delta_0}\Bigr)^{1/l},\\
N\ge\NN_T(R)&\ge
\Bigl(\f{4C_*e^{\kappa T}}{\delta_0}\Bigr)^{\f{1}{1-\max\{s,\rho\}}}
R^{\f{2k+3+\rho+|\gamma|}{1-\max\{s,\rho\}}}.
\ea
\een
Enlarge these thresholds, if necessary, so that $R>6$, $N>L$, and
the smallness condition \eqref{eq:smallA} on $A$ above holds. The constants in these
thresholds depend only on the fixed data and $T$. These choices give
\beq
C_*A e^{\kappa T}\le\delta_0/2,
\qquad X(0)\le\delta_0/2<\delta_0.
\eeq
By continuity, $X<\delta_0$ initially. On any interval where
$X\le\delta_0$, \eqref{eq:final_nc} improves this to $X\le\delta_0/2$.
Thus $X$ cannot reach $\delta_0$ before $\min\{T,T_{\max}\}$.
If $T_{\max}\le T$, then
\beq
\|f^R_N(t)\|_{L^2}
\le\|f(t)\psi^R\|_{L^2}+\|g(t)\|_{L^2}
\le M+\delta_0,\qquad 0\le t<T_{\max}.
\eeq
All Fourier coefficients remain bounded, so the finite-dimensional
system extends past $T_{\max}$, a contradiction. Therefore $T_{\max}>T$
and \eqref{eq:final_nc} holds throughout $[0,T]$.

\smallskip
\noindent\underline{\it{Extension to $\R^3$.}}
By \eqref{eq:fN}, $f_N-f^R$ is the zero extension of $g$ outside
$\cD_L$. Property~(2) following \eqref{eq:mkdef} gives
$\wei^k\ls m_k$ on $\cD_L$, and $1-\psi^R$ vanishes on $B(0,R/2)$.
Consequently,
\beq\ba
\|f_N(t)-f(t)\|_{L^2_k(\R^3)}
&\le\|f_N(t)-f^R(t)\|_{L^2_k(\R^3)}
    +\|f(t)(1-\psi^R)\|_{L^2_k(\R^3)}\\
&\ls X(t)+R^{-l}\|f(t)\|_{L^2_{k+l}(\R^3)}
\le C_M A e^{\kappa t},\qquad 0\le t\le T.
\ea\eeq
By the definition of $A$, this is \eqref{eq:errorEstimate} with
$C_T=C_M$ and $\kappa_T=\kappa$, proving
Theorem~\ref{thm:finite-stability}.

\subsection{Proof of the global approximation theorem}
For $0\le t\le T$, the approximation \eqref{eq:global-approx} equals
$f_N$, so Theorem~\ref{thm:finite-stability} bounds its error by
$C_Te^{\kappa_TT}A$. For $t>T$, it equals $\mu$, and the error is bounded
by $\eta_k(T)$ defined in \eqref{eq:etaT}. Taking the supremum over both time intervals proves
\eqref{eq:global-error}.

Given $\varepsilon>0$, the assumption $\eta_k(T)\to0$ allows us to choose
$T_\varepsilon\ge1$ such that
$\eta_k(T_\varepsilon)\le\varepsilon$. With this time fixed, choose
$R_\varepsilon,N_\varepsilon$ above the finite-time thresholds so that
\beq
C_{T_\varepsilon}e^{\kappa_{T_\varepsilon}T_\varepsilon}
\left(\f{R_\varepsilon^{2k+3+\rho+|\gamma|}}
{N_\varepsilon^{1-\max\{s,\rho\}}}+R_\varepsilon^{-l}\right)
\le\varepsilon.
\eeq
This is possible by first taking $R_\varepsilon$ large and then
$N_\varepsilon$ large. The bound \eqref{eq:global-error} now gives
\eqref{eq:global-epsilon}, completing the proof.

\section{Numerical simulations}\label{sec:numerical}
\setcounter{equation}{0}
\setcounter{figure}{0}

In this section we perform numerical simulations to examine the accuracy and relaxation behavior of the
numerical method. We follow the tests in the cutoff study \cite{GHL}: first
we compare with the explicit BKW solution, and then we consider relaxation
from a bi-Gaussian initial datum. The experiments use the truncations and
filters of \eqref{eq:num}--\eqref{defQNR}, with classical fourth-order Runge--Kutta time integration. The velocity domain is $\cD_L=[-L,L]^3$,
where $L=\f{3+\sqrt2}{2}R$, or equivalently $R=\lambda L$ with
$\lambda=2/(3+\sqrt2)$. This is the geometric condition used in
\eqref{eq:Qp-Q-no-alias} for compactly supported inputs; the projected
numerical solution itself need not have compact support in $B(0,R)$.

Two conventions of this section differ from the analysis. First, the experiments
are behavioral: they exhibit the accuracy and the relaxation behavior of the
scheme, but they are not designed to test the thresholds of
Theorem~\ref{thm:finite-stability} or the admissibility of the parameters.
Second, we do not impose the normalization $\rho=1$, $u=0$, $T=1$ of
Assumption~\ref{assump:f0}: the bi-Gaussian datum below has energy $7$, and the
BKW datum has a time-dependent temperature. Both conventions are harmless for the
purpose of these tests.

The kernel modes $\beta(l,m)$ are precomputed by the procedure in
Appendix~\ref{app:beta}.

The velocity truncation $\psi^R$ and the mode filter $\Phi$ are built
from the smooth step
$$
\theta(x):=\frac{\eta(x)}{\eta(x)+\eta(1-x)},\qquad
\eta(x):=\begin{cases}e^{-1/x},&x>0,\\0,&x\le0,\end{cases}
$$
which is $C^\infty$ on $\R$, identically equal to $0$ on $(-\infty,0]$ and to
$1$ on $[1,+\infty)$, with all derivatives vanishing at the gluing points.

The
velocity truncation is the radial flat bump
$$
\psi^R(v)=\theta\Big(10\big(1-\f{|v|}{R}\big)\Big),
$$
which equals $1$ on $B(0,0.9R)$ and vanishes for $|v|\ge R$; it is the dilation
of the fixed bump $\psi=\theta(10(1-|\cdot|))$ of Section~\ref{sec:method},
so that $\psi^R\in C^\infty_0(B(0,R))$ and
$\ind_{\{|v|\le R/2\}}\le\psi^R\le\ind_{\{|v|\le R\}}$ as required in
\eqref{eq:psidef}. 

The mode filter is the tensor-product squared flat step:
with $\sigma(t):=\theta(10(1-|t|))$,
$$
\Phi(\xi)=\sigma(\xi_1)^2\,\sigma(\xi_2)^2\,\sigma(\xi_3)^2,\qquad
\sqrt{\Phi(\xi)}=\sigma(\xi_1)\,\sigma(\xi_2)\,\sigma(\xi_3),
$$
so that $\Phi$ is even, equals $1$ on $[-0.9,0.9]^3$, is supported in
$[-1,1]^3$, and $\sqrt{\Phi}\in C^\infty(\R^3)$ holds by construction; this satisfies
the choice \eqref{eq:Phidef}. The corresponding half-projection
$\tpn^{\f12}$ has symbol $\prod_{j=1}^{3}\sigma(k_j/N)$.

The velocity grid has $2N$ points per direction, i.e.\ Fourier modes
$k\in\cJ_N=\LLbracket -N, N-1\RRbracket^3$, so that the parameter $N$ of the scheme equals half of the
resolution label used in the figures and tables.

The main computational cost is the discrete convolution with the
precomputed weights $\beta(l,m)$. Its direct evaluation requires
$O(N^{2d})$ operations and $O(N^{2d})$ storage, as in the classical
spectral method \cite{PP96,PR00,PTV}. Thus each
Runge--Kutta step, consisting of four collision evaluations, has cost
$O(N^{2d})$. The angular singularity affects the precomputation of the
weights, but does not change this cost per time step.

\begin{rmk}\label{rmk:cost}\textnormal{Throughout this paper, the Fourier
convolution is the ordinary Galerkin sum over integer indices satisfying
$l+m=k$. This direct evaluation
does not use the low-rank approximation of the kernel weights in \cite{HQ},
where the computational cost is $O(MN^{d+1}\log N)$.
The fast convolution method of \cite{HQ} can also be combined with the present
filters and velocity truncation to accelerate the computation, at the cost
of an additional approximation error.}
\end{rmk}

\subsection{Angular kernels}
We take the non-cutoff profiles $b_7$ and $b_8$ from
Hu and Qi~\cite[Section~5.3]{HQ}, denoting them here by $b_1$ and $b_2$:
\beq
b_1(\cos\th)=\f{1}{6\pi^2\,\sin\th\,\sin^2(\th/2)},\qquad s=\f12,\quad \nu=1\ (=2s),
\eeq
\beq
b_2(\cos\th)=\f{5\cos(\th/2)}{192\pi\,\sin\th\,\sin^{5/2}(\th/2)},\qquad s=\f34,\quad \nu=\f32\ (=2s).
\eeq
The non-cutoff kernel is then defined by $B(v-v_*,\cos \theta)=|v-v_*|^\ga b(\cos \theta)$.
These model kernels are used to test the numerical method; their hemisphere
symmetrizations satisfy the hemisphere support condition and the two-sided
bounds on $\sin\th\,b(\cos\th)$ in $\mathbf{(A2)}$.
The two kernels have different grazing singularities, with orders $s=1/2$
and $s=3/4$, respectively. They are normalized to give the same
BKW relaxation parameter, as explained below. These choices allow us to
compare the numerical behavior of two non-cutoff kernels.

\subsection{The BKW benchmark}
For Maxwell molecules, $\gamma=0$, the Bobylev--Krook--Wu solution reads
\ben\label{eq:numer-bkw}
f_{\rm BKW}(t,v)=\f{1}{2(2\pi K(t))^{3/2}}\exp\rr{-\f{|v|^2}{2K(t)}}
\rr{\f{5K(t)-3}{K(t)}+\f{1-K(t)}{K(t)^2}\,|v|^2},
\qquad K(t)=1-0.4\,e^{-t/6},
\een
with $K(0)=0.6$, so that the initial datum is nonnegative and smooth. For any
even angular kernel $b$ the profile \eqref{eq:numer-bkw} is an exact solution if
$K'=\lambda(1-K)$ with
\ben\label{eq:numer-lambda}
\lambda=\f14\int_{\S^2}\rr{1-(\si\cdot e_1)^2}\,b(\si\cdot e_1)\,d\si
=\f{\pi}{2}\int_0^\pi\sin^3\th\,b(\cos\th)\,d\th .
\een
As in \cite[Sections~5.1 and~5.3]{HQ}, the two angular profiles $b_1$ and $b_2$ are
normalized so that \eqref{eq:numer-lambda} gives $\lambda=1/6$, the value
for the constant kernel $b\equiv1/(4\pi)$. Thus, for Maxwell molecules
($\gamma=0$), both kernels admit the same BKW solution. The choice
$K(0)=0.6$ fixes the integration constant and gives precisely
\eqref{eq:numer-bkw}. This explicit solution is used only in the Maxwell molecule benchmark.

We integrate \eqref{eq:num} with $\gamma=0$ over the interval $[0,1]$ with time step $\Delta t=0.01$ and $L^2$ error monitor
\ben\label{eq:numer-bkwerr}
e(t):=\|f_N(t)-f_{\rm BKW}(t)\|_{L^2(\cD_L)}
\approx\rr{\Delta v^3\sum_{\mathbf{j}}\rr{f_N(t,v_{\mathbf{j}})-f_{\rm BKW}(t,v_{\mathbf{j}})}^2}^{1/2},
\qquad \Delta v=\f{L}{N},
\een
where the norm is evaluated by the velocity-grid quadrature displayed in
\eqref{eq:numer-bkwerr}. The sum runs over the grid points
$v_{\mathbf j}$, and $f_N$ denotes the zero extension \eqref{eq:fN} of
the numerical solution. The nonzero value at $t=0$ reflects the finite
resolution of the initial datum.

\begin{figure}[htbp]
\centering
\includegraphics[width=0.98\textwidth]{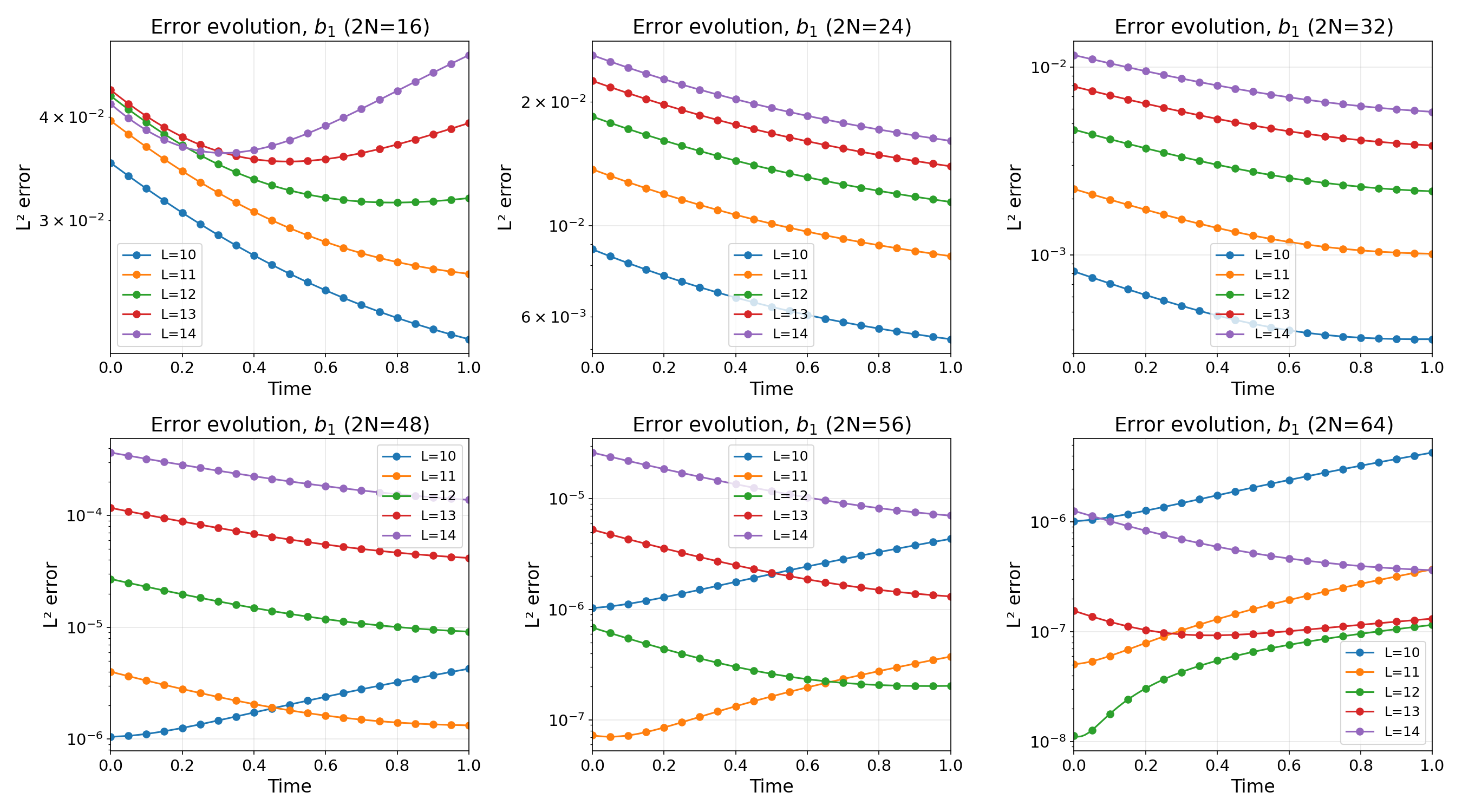}
\caption{Kernel $b_1$ ($s=1/2$): time evolution of the error
\eqref{eq:numer-bkwerr} for fixed $2N=16,24,32,48,56,64$ (one panel each),
with the curves $L=10,11,12,13,14$.}
\label{fig:numer-b1-fixedN}
\end{figure}

\begin{figure}[htbp]
\centering
\includegraphics[width=0.98\textwidth]{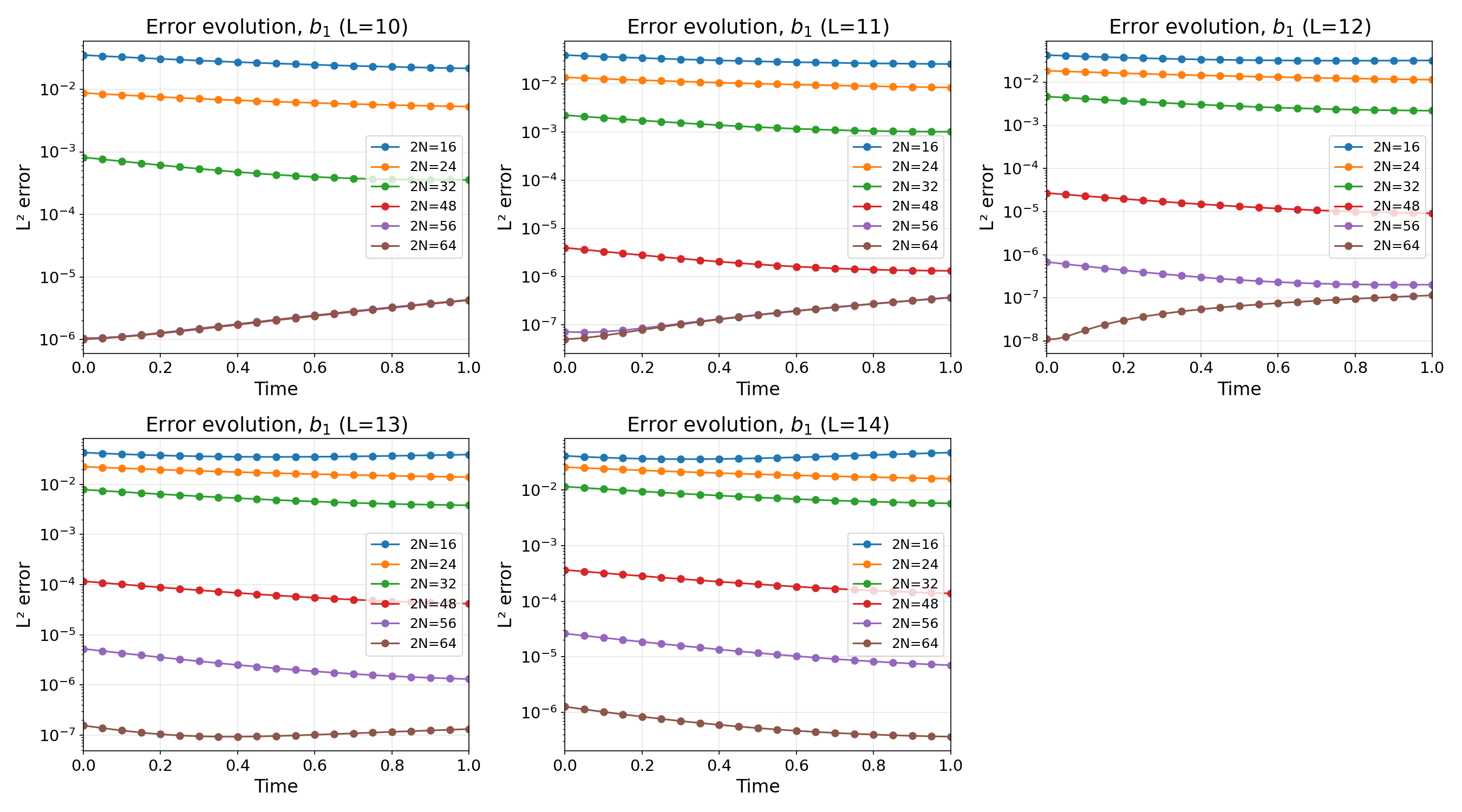}
\caption{Kernel $b_1$ ($s=1/2$): time evolution of the error
\eqref{eq:numer-bkwerr} for fixed $L=10,11,12,13,14$ (one panel each), with
the curves $2N=16,24,32,48,56,64$.}
\label{fig:numer-b1-fixedL}
\end{figure}

\begin{figure}[htbp]
\centering
\includegraphics[width=0.98\textwidth]{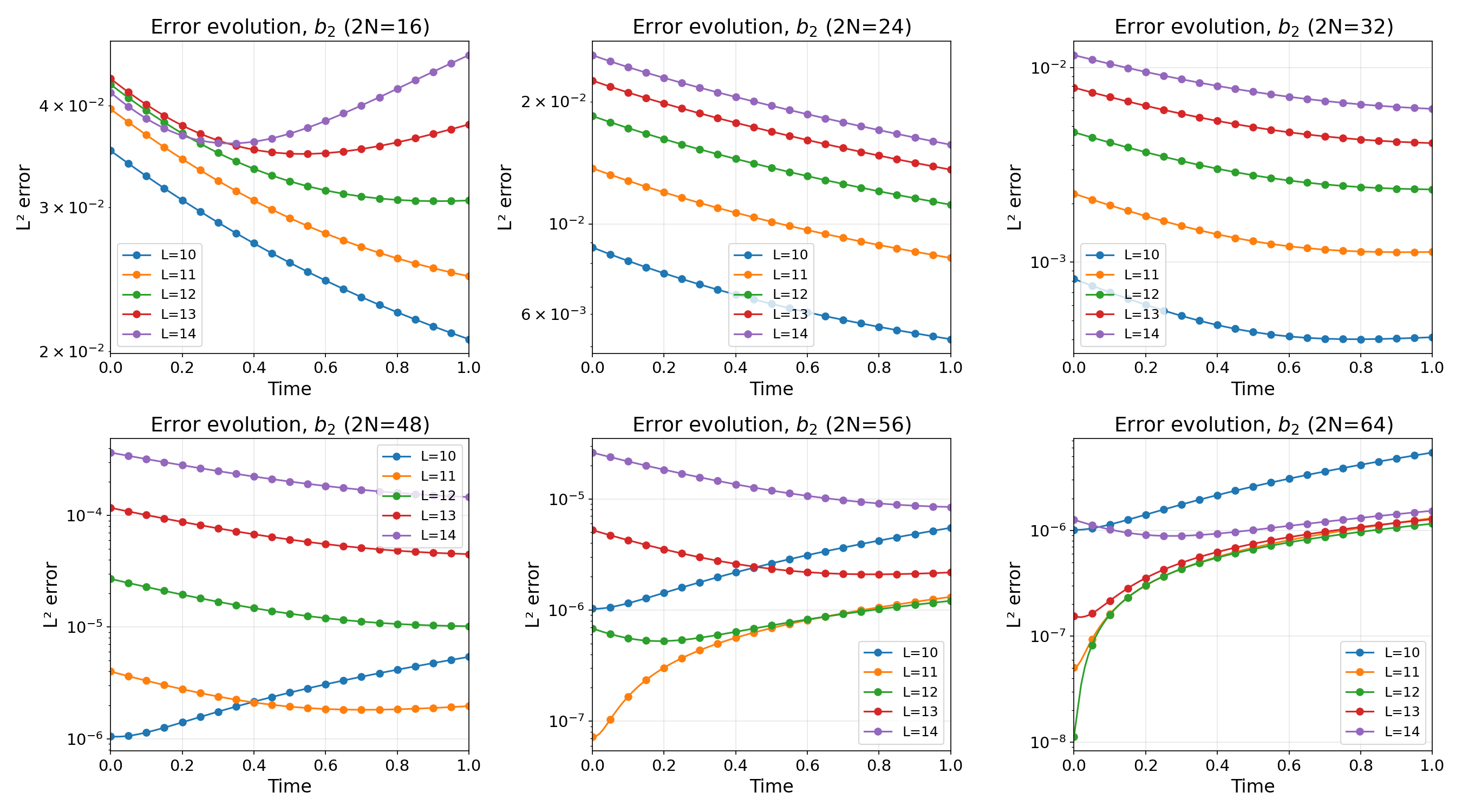}
\caption{Kernel $b_2$ ($s=3/4$): same as Figure~\ref{fig:numer-b1-fixedN},
for $2N=16,24,32,48,56,64$ and the curves $L=10,11,12,13,14$.}
\label{fig:numer-b2-fixedN}
\end{figure}

\begin{figure}[htbp]
\centering
\includegraphics[width=0.98\textwidth]{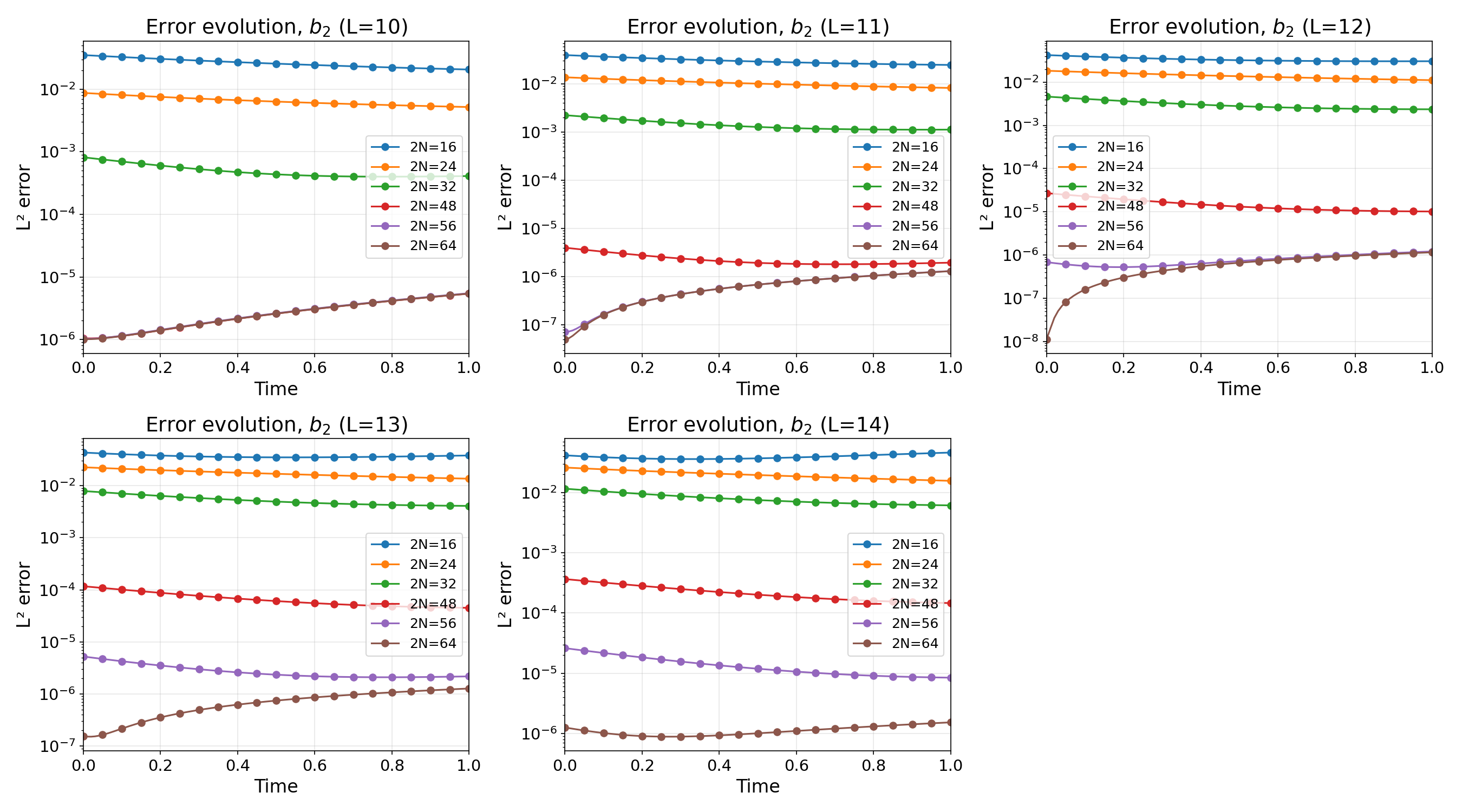}
\caption{Kernel $b_2$ ($s=3/4$): same as Figure~\ref{fig:numer-b1-fixedL},
for $L=10,11,12,13,14$ and the curves $2N=16,24,32,48,56,64$.}
\label{fig:numer-b2-fixedL}
\end{figure}

Figures~\ref{fig:numer-b1-fixedN} and~\ref{fig:numer-b2-fixedN} show the
dependence on $L$ at fixed resolution $N$. For the coarser grids, $2N=16,24,32$,
the plotted error increases monotonically with $L$. At the larger resolutions,
an interior minimum is visible: the smallest errors occur at $L=11$ for
$2N=48$, at $L=11$--$12$ for $2N=56$, and at $L=12$--$13$ for $2N=64$,
for both kernels. Thus the minimizing domain size increases with resolution
in these experiments. A qualitative explanation is the competition between
tail truncation and velocity resolution: increasing $L$ includes more of the
velocity tail, but at fixed $N$ it also increases the grid spacing $L/N$ and
lowers the largest resolved physical frequency. The minima are observed in
the figures; the error bound \eqref{eq:errorEstimate} does not determine their
location or the dominant error contribution. A similar trade-off was
observed for the cutoff equation in \cite{GHL}.

The comparison at fixed $L$ is shown in
Figures~\ref{fig:numer-b1-fixedL} and~\ref{fig:numer-b2-fixedL}. In every
panel the error decreases as $N$ increases, and for $L\ge12$ the decrease
continues up to $2N=64$. The rapid decay reported here is an observation from
the figures; Theorem~\ref{thm:finite-stability} gives an algebraic upper bound
in the soft-potential range. For the smaller domains the plotted decay
saturates: at $L=10$ the curves for $2N=48,56,64$ nearly coincide, at about
$4.3\times10^{-6}$ for $b_1$ and $5.4\times10^{-6}$ for $b_2$.
Further Fourier refinement produces little visible improvement in these runs.

The domain sizes giving the smallest errors above are determined
empirically from these experiments. As noted in Remark~\ref{rmk:practical-rate},
the theoretical upper bound has implicit constants and does not quantify
the relative sizes of the error contributions. The qualitative explanation
in terms of tail truncation and velocity resolution therefore does not
identify a sharp balance or a theoretically optimal choice of $R$ and $N$.

\begin{figure}[htbp]
\centering
\includegraphics[width=0.98\textwidth]{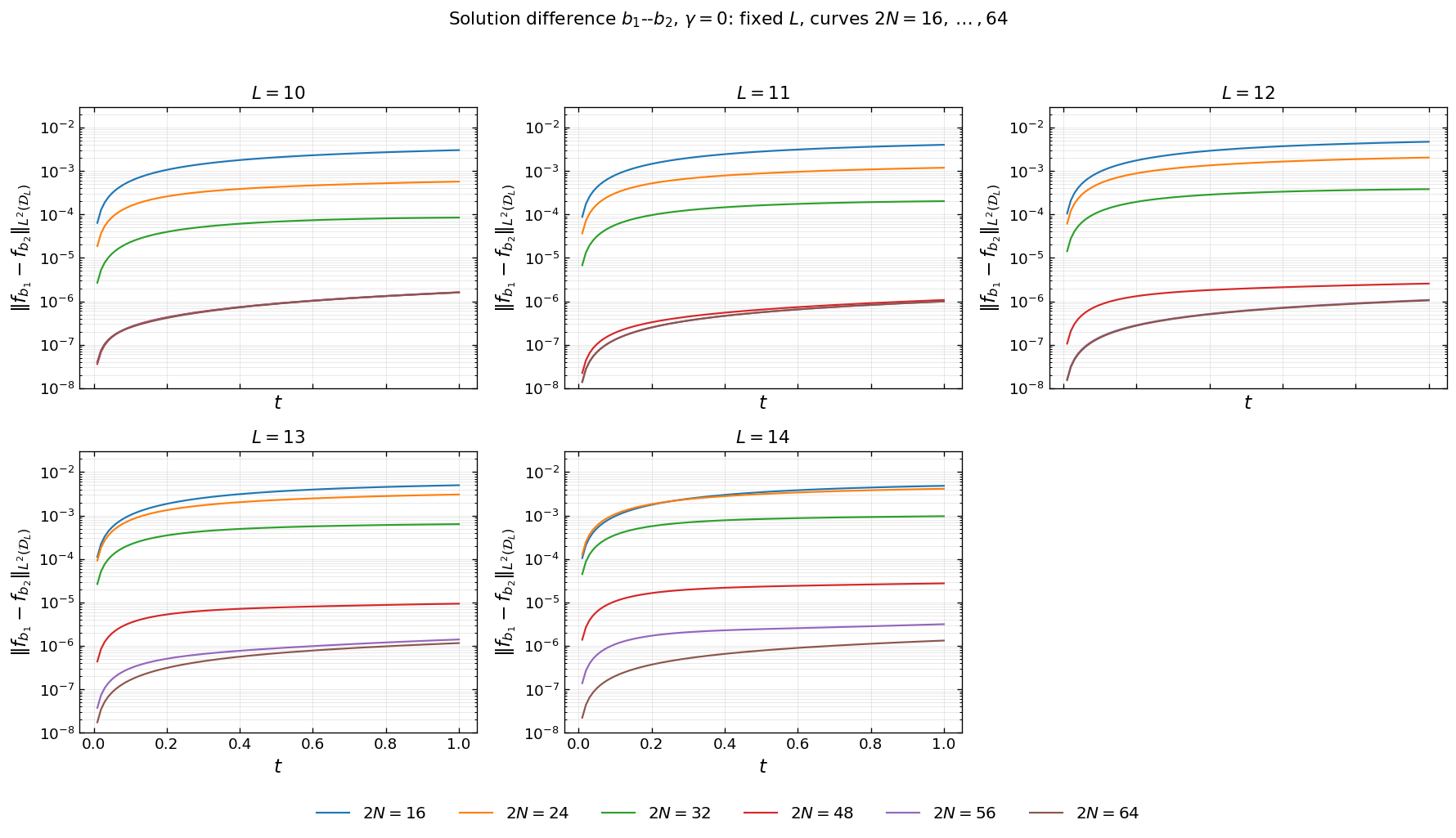}
\caption{$L^2$ difference between the numerical solutions computed with $b_1$
and $b_2$, for fixed $L=10,11,12,13,14$ (one panel each), with the curves
$2N=16,24,32,48,56,64$.}
\label{fig:numer-diff-L}
\end{figure}

The two errors are of the same order of magnitude throughout the tested range
(their ratio is at most about ten), so we compare the two numerical solutions
directly.
Figure~\ref{fig:numer-diff-L} shows
their $L^2$ difference at fixed $L$. Since both computations start from the
same truncated BKW datum, the difference vanishes at $t=0$. The two kernels
have the same exact BKW solution, so their solutions differ only through
the two numerical errors; the difference therefore shows the same
qualitative behavior as the errors above and decreases as $N$ increases.
At $L=14$ it falls from $4.8\times10^{-3}$ at $2N=16$ to
$1.3\times10^{-6}$ at $2N=64$, and at the smallest domain the curves
saturate, as in the small-domain error curves discussed above.

Maxwell molecules lie outside the soft-potential range of
Theorem~\ref{thm:mainresult}. They are nevertheless the only case among
those considered here in which an explicit solution is available: for
$\gamma=0$ the BKW profile solves the equation for any angular kernel $b$
satisfying the normalization \eqref{eq:numer-lambda}, and it therefore
provides a direct measure of the error. 

The relaxation tests below use pairs
$(\gamma,s)$ lying on or outside the
restriction $-1<\gamma+2s<0$, using the same kernel $b_1$ and $b_2$. They are performed with $\gamma=-1$ and
$\gamma=-2.9$, in order to examine the performance of the scheme when the
velocity singularity of the kernel is stronger. As in the Maxwell case, these
runs are meant to test the scheme itself and are not confined to the range of
parameters for which the estimates are proved.

\subsection{Relaxation to equilibrium: the case $\gamma=-1$}\label{sec:numer-relax-gm1}

We consider the bi-Gaussian datum already used in the cutoff study \cite{GHL},
\ben\label{eq:numer-bgauss}
f_0(v)=\f{1}{2(2\pi)^{3/2}}\rr{e^{-|v-u_1|^2/2}+e^{-|v-u_2|^2/2}},
\qquad u_1=(0,0,2),\quad u_2=(0,0,-2),
\een
with mass one, momentum zero and energy $E=\int|v|^2f_0\,dv=7$; the
corresponding Maxwellian $M$ has $\rho=1$, $u=0$ and $T=7/3$. This datum is
axisymmetric about the $v_3$-axis and carries a large anisotropy
$P_{33}(0)-T=5-7/3=8/3$, so that the approach to equilibrium is visible in the physical quantities.

For both kernels $b_1,b_2$, the relaxation tests use $2N=64$, $L=16,17,18$ and final
time $T=60$. We take $\Delta t=0.05$ on $[0,10]$ and $\Delta t=0.25$ on
$[10,60]$, giving $400$ time steps.

We monitor the entropy and relative entropy on $\cD_L$, computed by
\beq
\begin{aligned}
 H(f)=\int_{\cD_L} f\log f\,dv, \quad H(f|M)=\int_{\cD_L}[f\log(f/M)-f+M]\,dv,
\end{aligned}
\eeq
together with the $L^2$ distance $\|f-M\|_{L^2(\cD_L)}$, the Fisher information
$I(f)=\int_{\cD_L}|\na_vf|^2/f\,dv$, and the mass and energy $\rho$ and
$E$. The reference Maxwellian $M$ is fixed by the initial invariants.
The numerical integrals use the uniform velocity grid. Fisher information
is evaluated in the equivalent form $\int_{\cD_L} f|\na_v\log f|^2\,dv$, with
centred differences for the logarithmic derivative. The logarithmic
diagnostics use a positivity threshold of $10^{-30}$.

\subsubsection{Convergence in the number of modes}
\begin{figure}[htbp]
\centering
\includegraphics[width=0.32\textwidth]{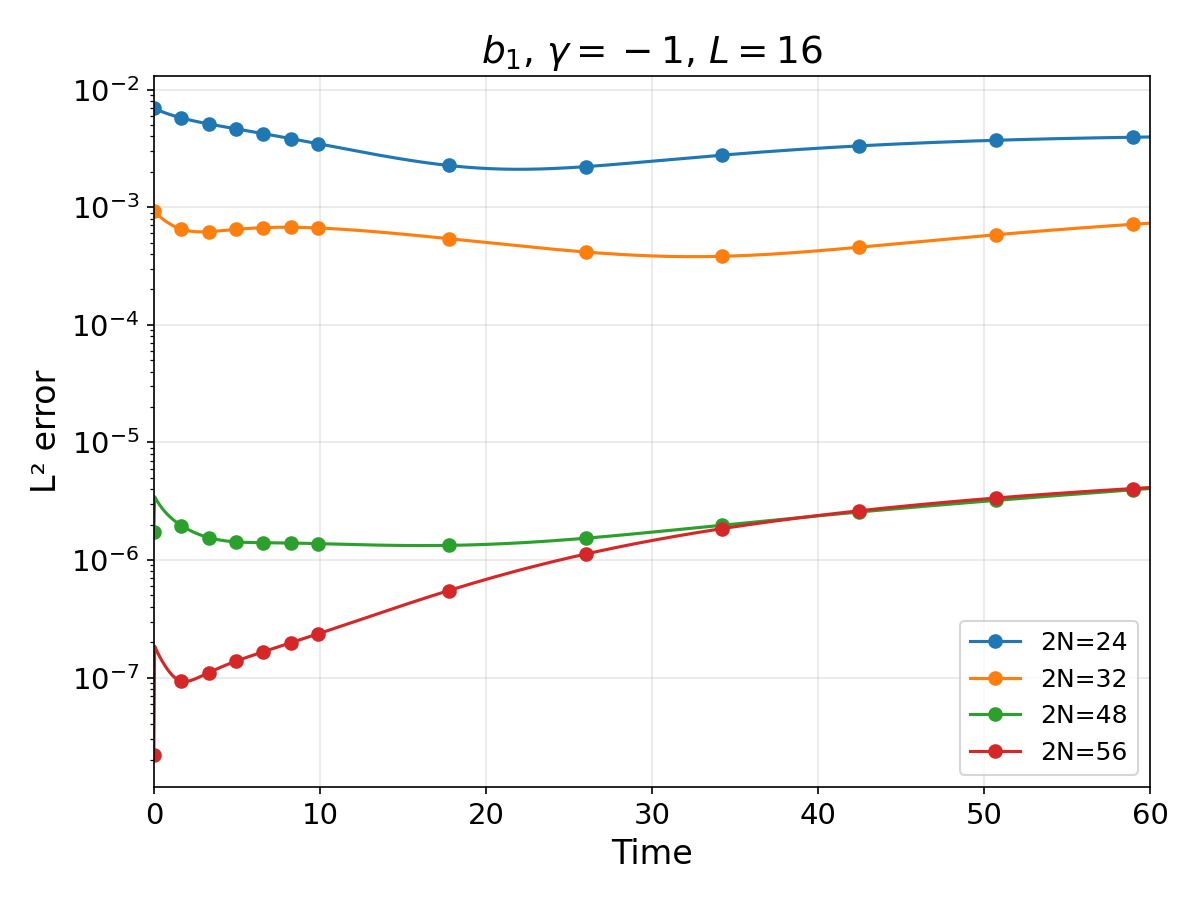}
\includegraphics[width=0.32\textwidth]{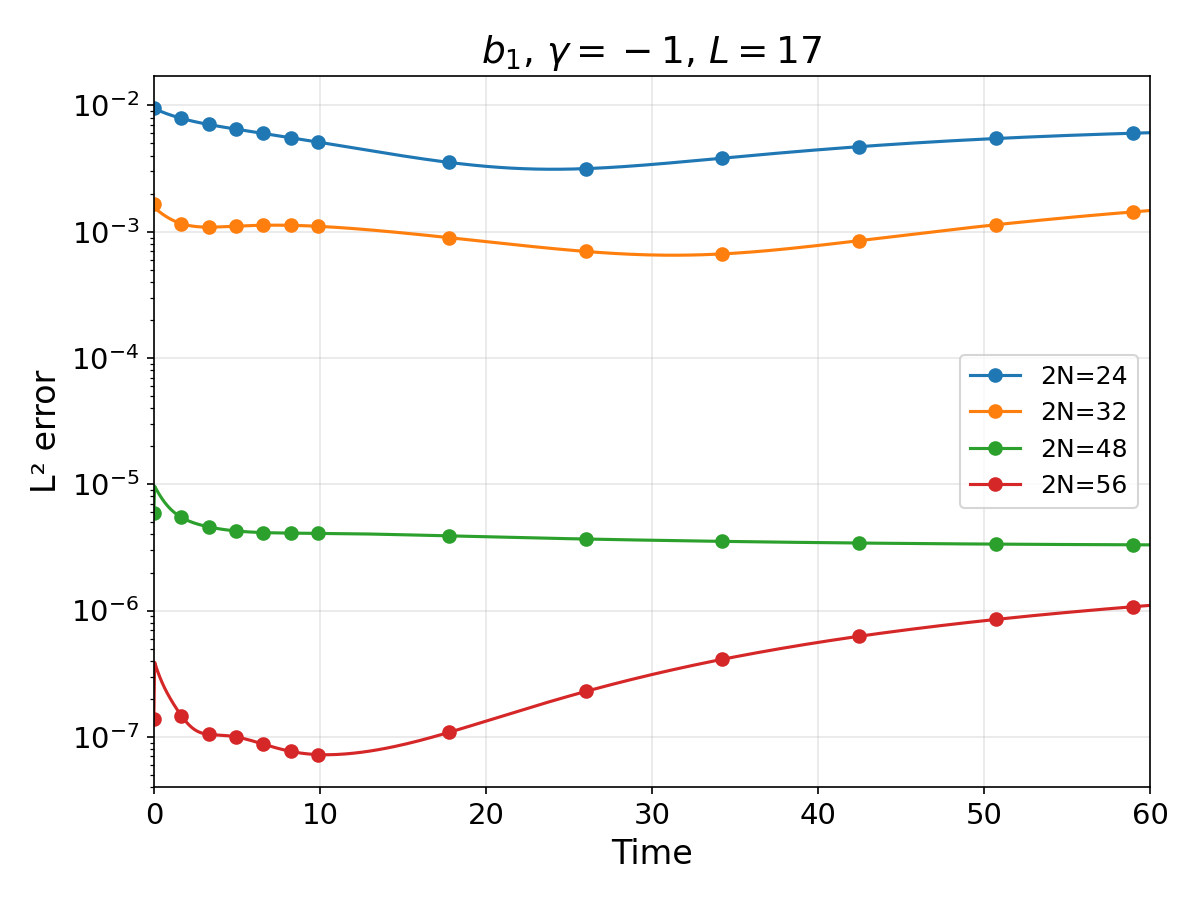}
\includegraphics[width=0.32\textwidth]{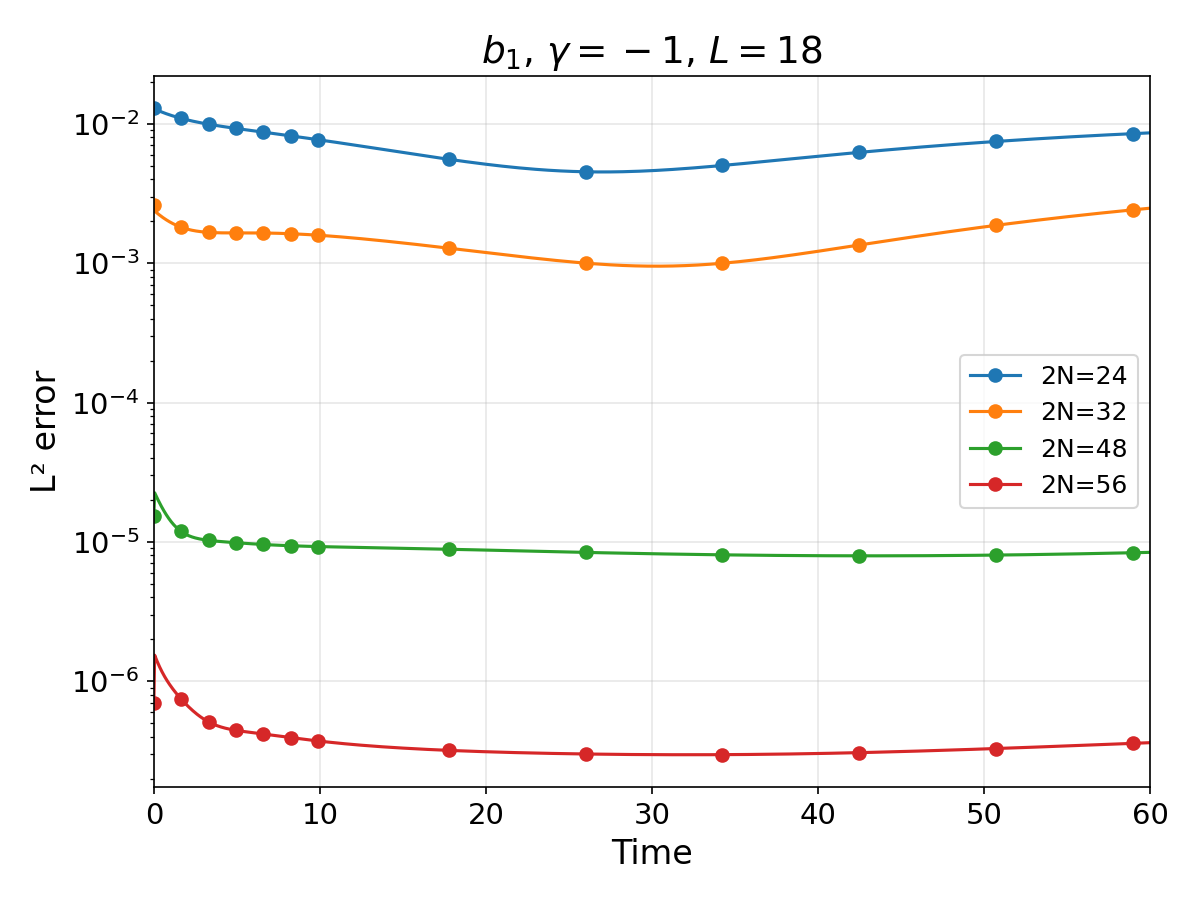}
\caption{Kernel $b_1$, $\gamma=-1$: error
$\|f_{2N}(t)-f_{64}(t)\|_{L^2(\cD_L)}$ against the $2N=64$ solution at the same
$L$, for $2N=24,32,48,56$; one panel per domain $L=16,17,18$.}
\label{fig:numer-conv-b1-gm1}
\end{figure}

\begin{figure}[htbp]
\centering
\includegraphics[width=0.32\textwidth]{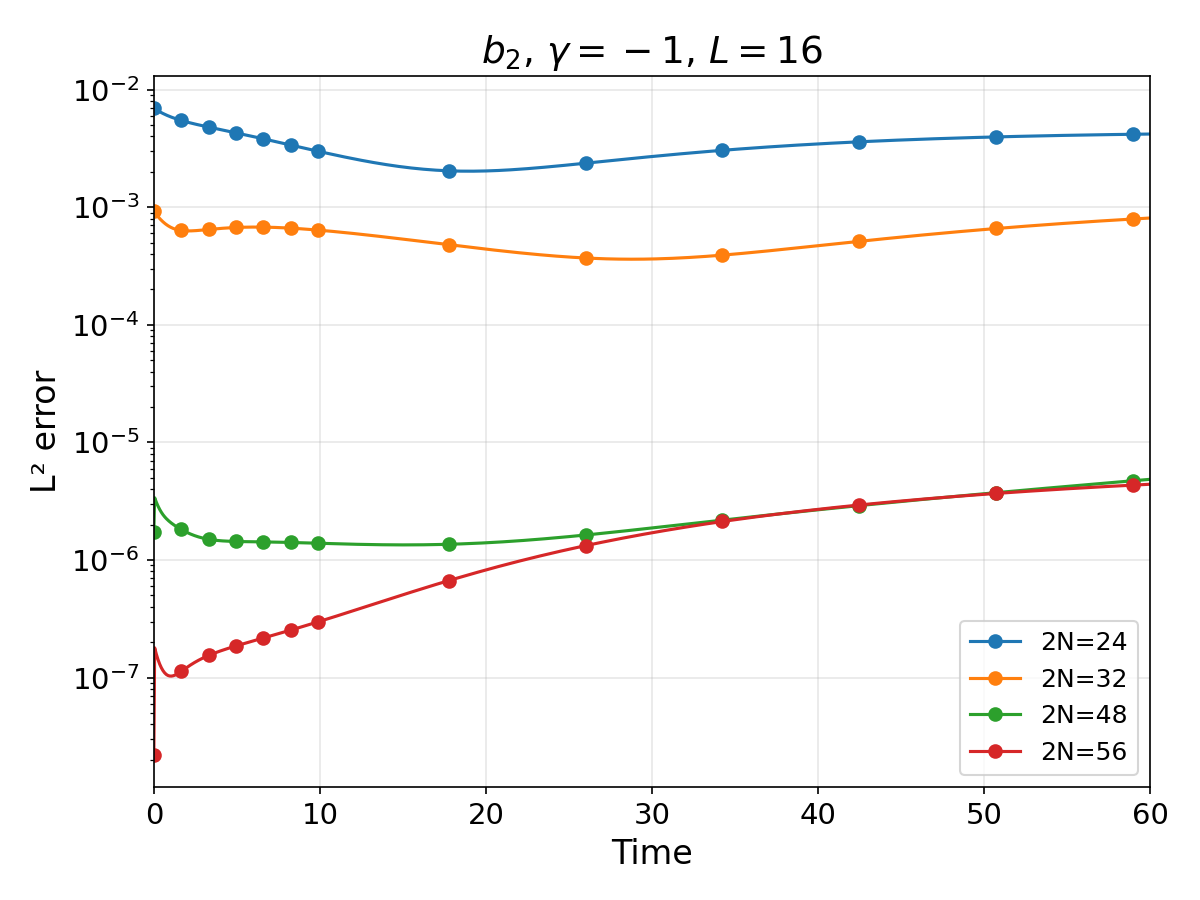}
\includegraphics[width=0.32\textwidth]{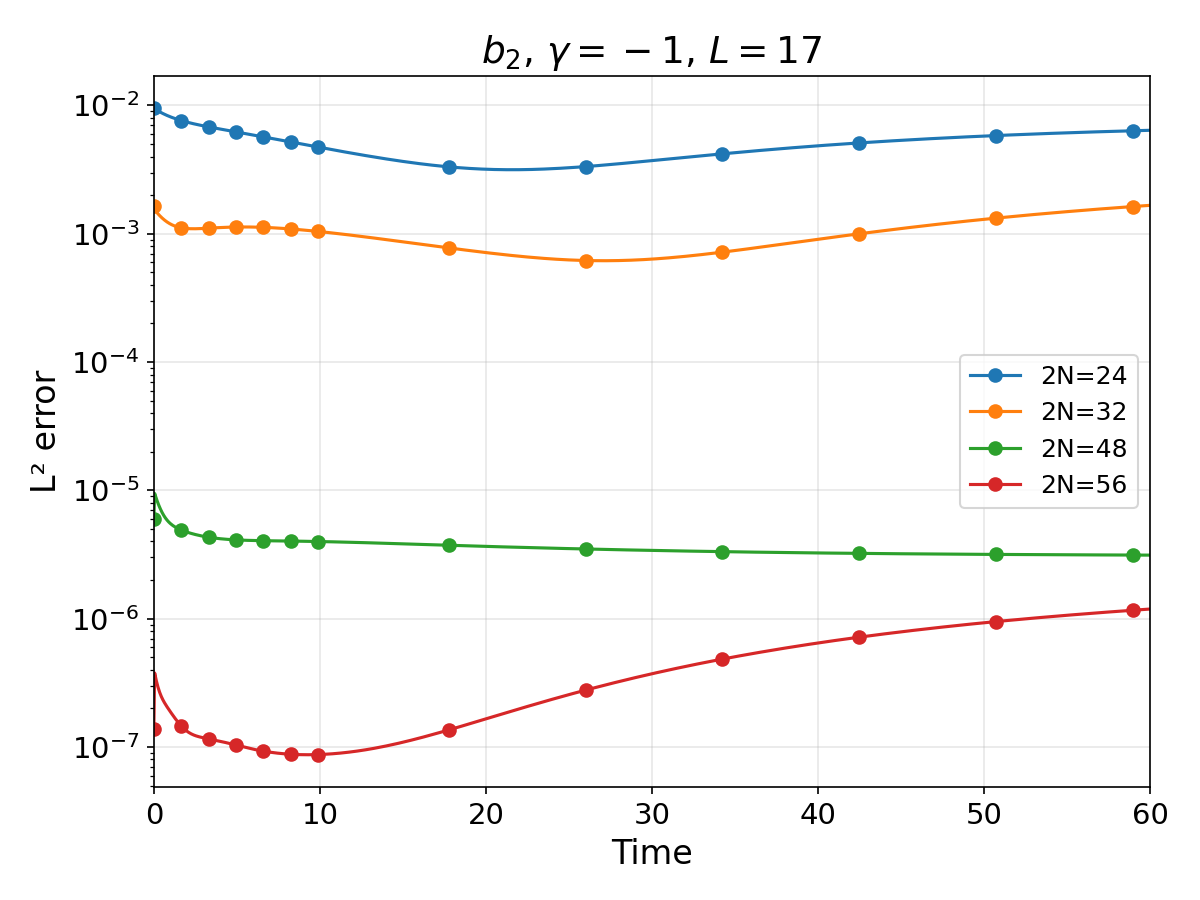}
\includegraphics[width=0.32\textwidth]{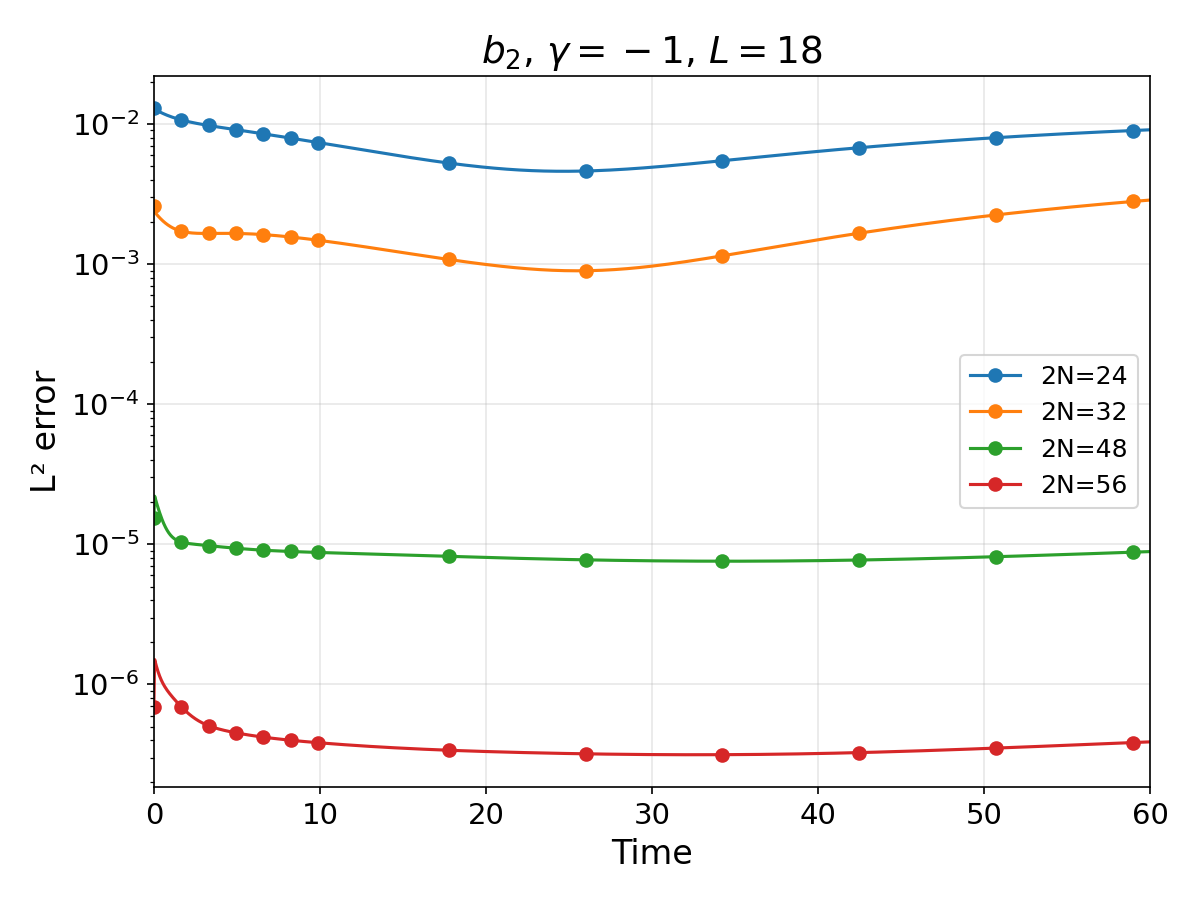}
\caption{Kernel $b_2$, $\gamma=-1$: error
$\|f_{2N}(t)-f_{64}(t)\|_{L^2(\cD_L)}$ against the $2N=64$ solution at the same
$L$, for $2N=24,32,48,56$; one panel per domain $L=16,17,18$.}
\label{fig:numer-conv-b2-gm1}
\end{figure}

Figures~\ref{fig:numer-conv-b1-gm1} and~\ref{fig:numer-conv-b2-gm1} compare,
for $b_1$ and $b_2$ respectively, the solutions with $2N=24,32,48,56$ against
the reference computation at $2N=64$ on the same domain. The subscripts in
$\|f_{2N}(t)-f_{64}(t)\|_{L^2(\cD_L)}$ denote the number of grid points per
direction, and the norm is computed from the Fourier coefficients by
Parseval's identity, without interpolation between velocity grids, as in
\cite{GHL}. It measures the difference between two numerical solutions; the
error of the reference solution is not known independently.

At $t=0$ the difference comes from the different grid representations of the
same initial datum, which is independent of the kernel. In
every panel, and for both kernels, the difference decreases as $N$ increases.
The evolution is not monotone: most curves decrease initially and increase
again at large times. For the smaller domain the improvement with $N$
saturates: at $L=16$ the curves for $2N=48$ and $2N=56$ nearly coincide at
large times, so that the remaining difference is dominated by the
velocity-truncation error common to both computations. This is the same
regime as in the BKW test above, where a small domain and a large $N$ leave
the velocity truncation as the leading error.

\subsubsection{Decay of the functionals}
\begin{figure}[htbp]
\centering
\includegraphics[width=0.48\textwidth]{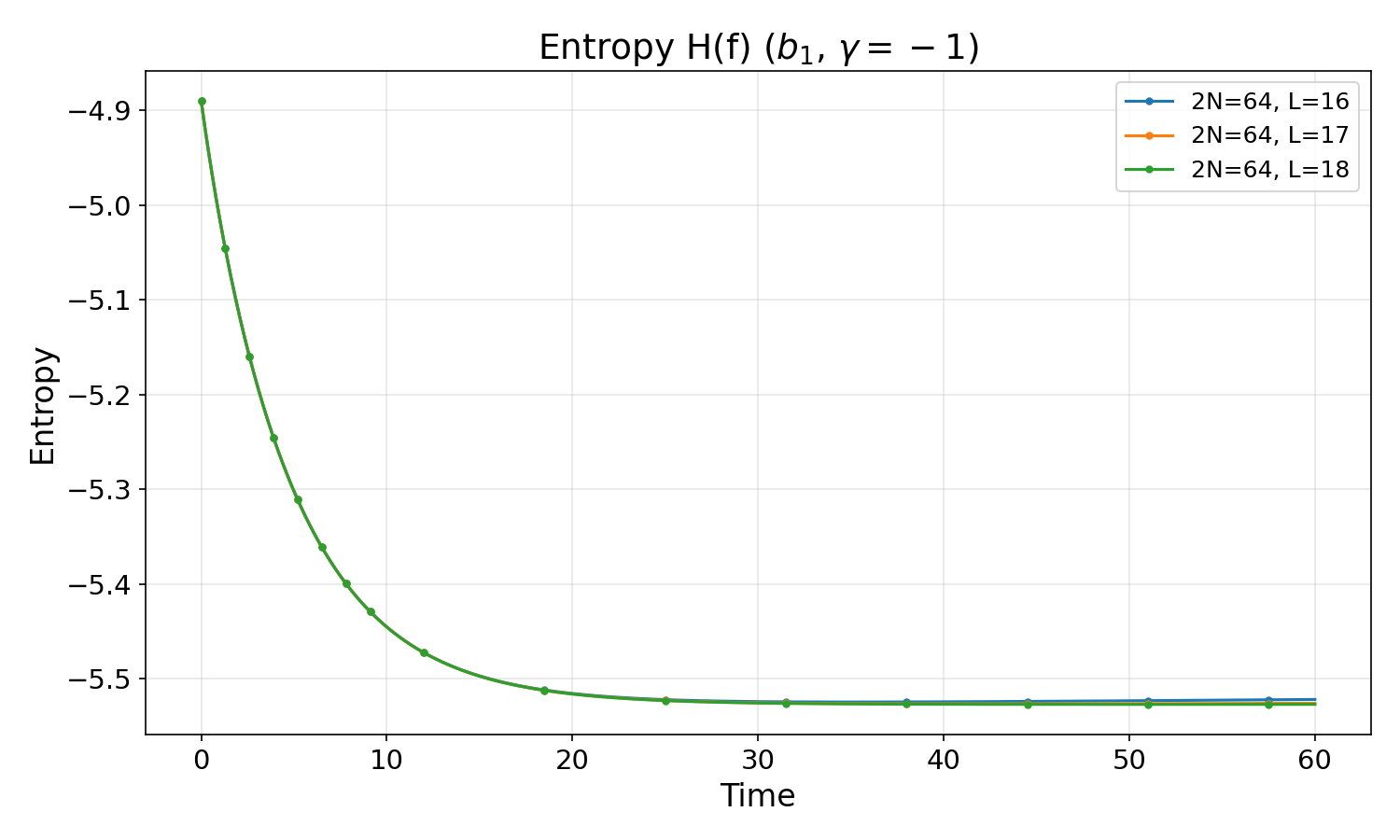}
\includegraphics[width=0.48\textwidth]{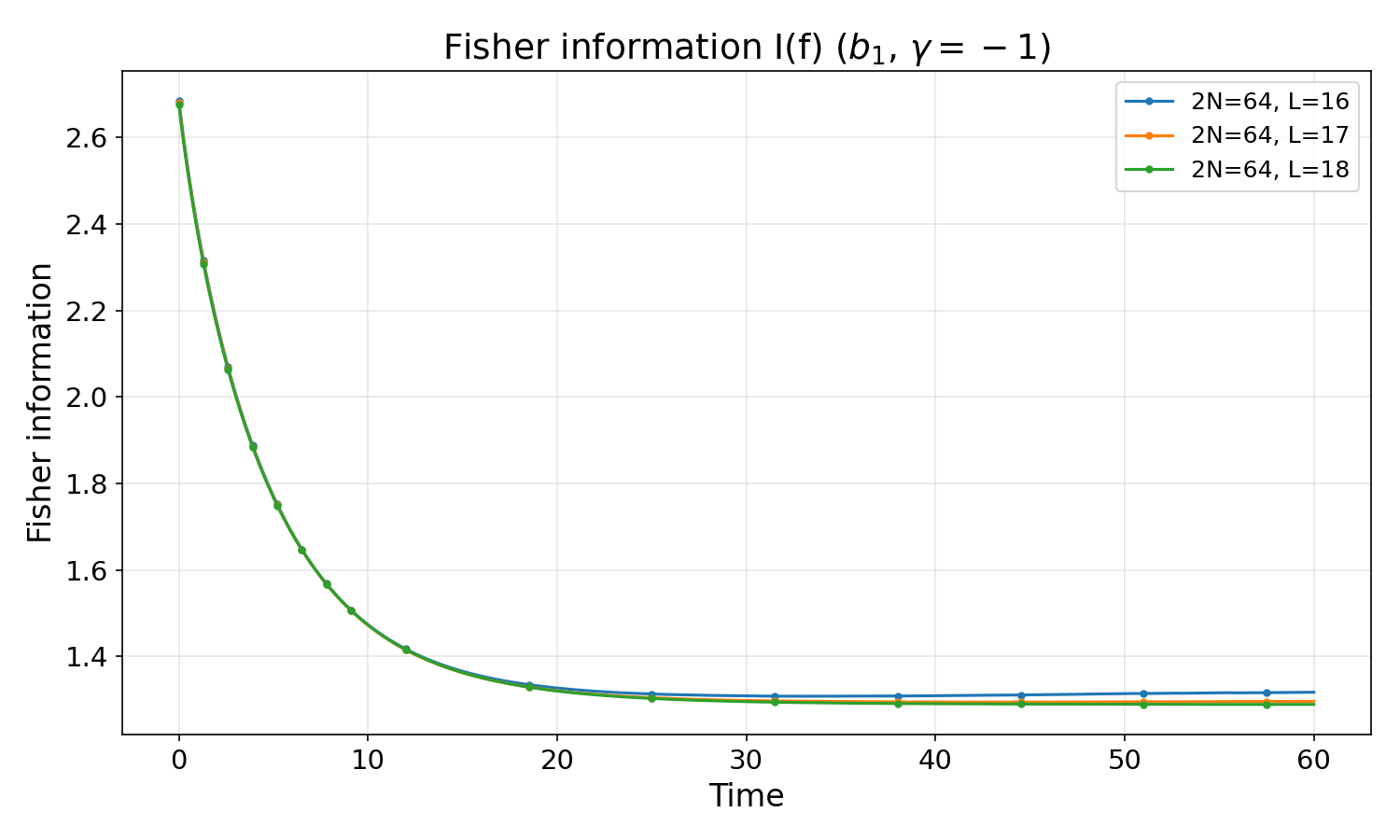}
\includegraphics[width=0.48\textwidth]{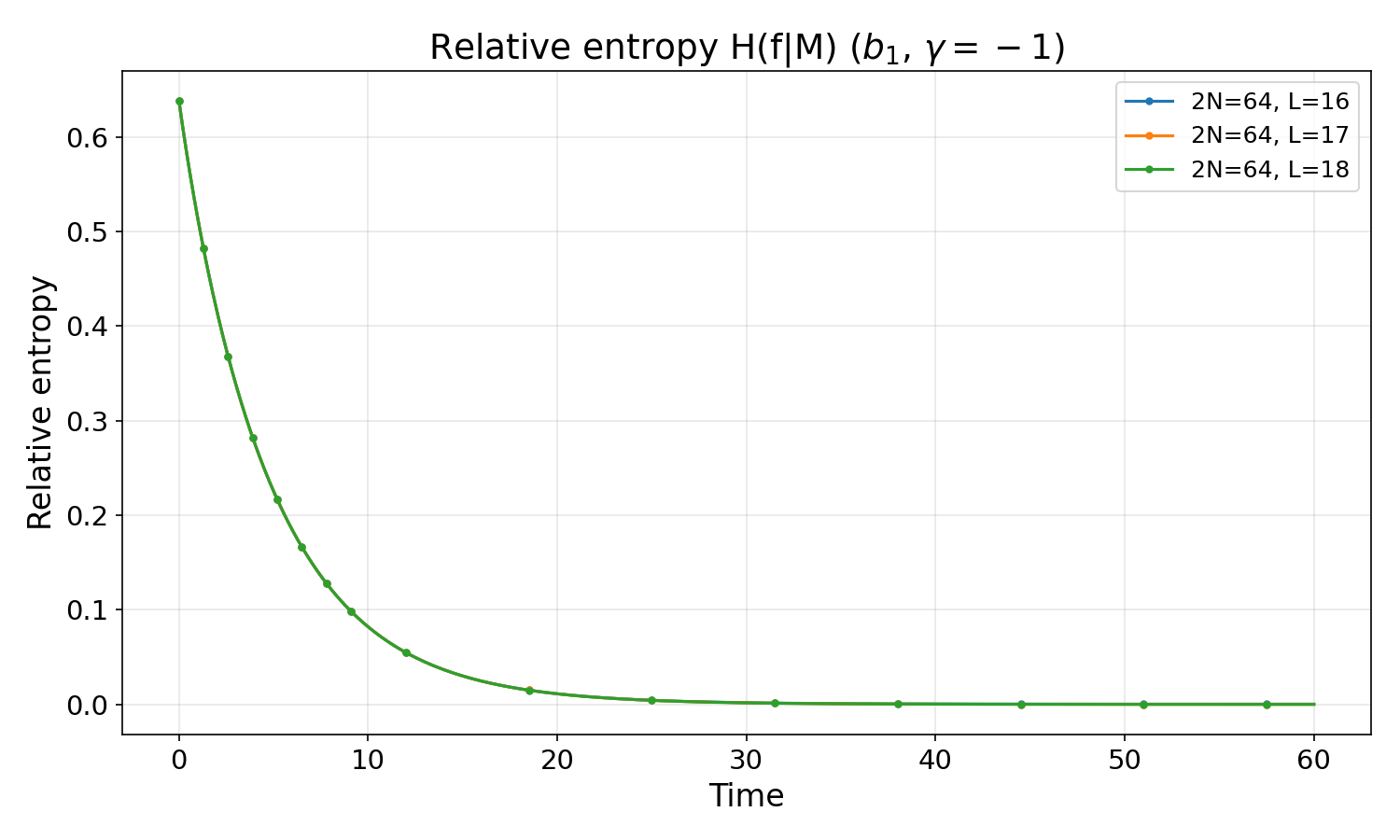}
\includegraphics[width=0.48\textwidth]{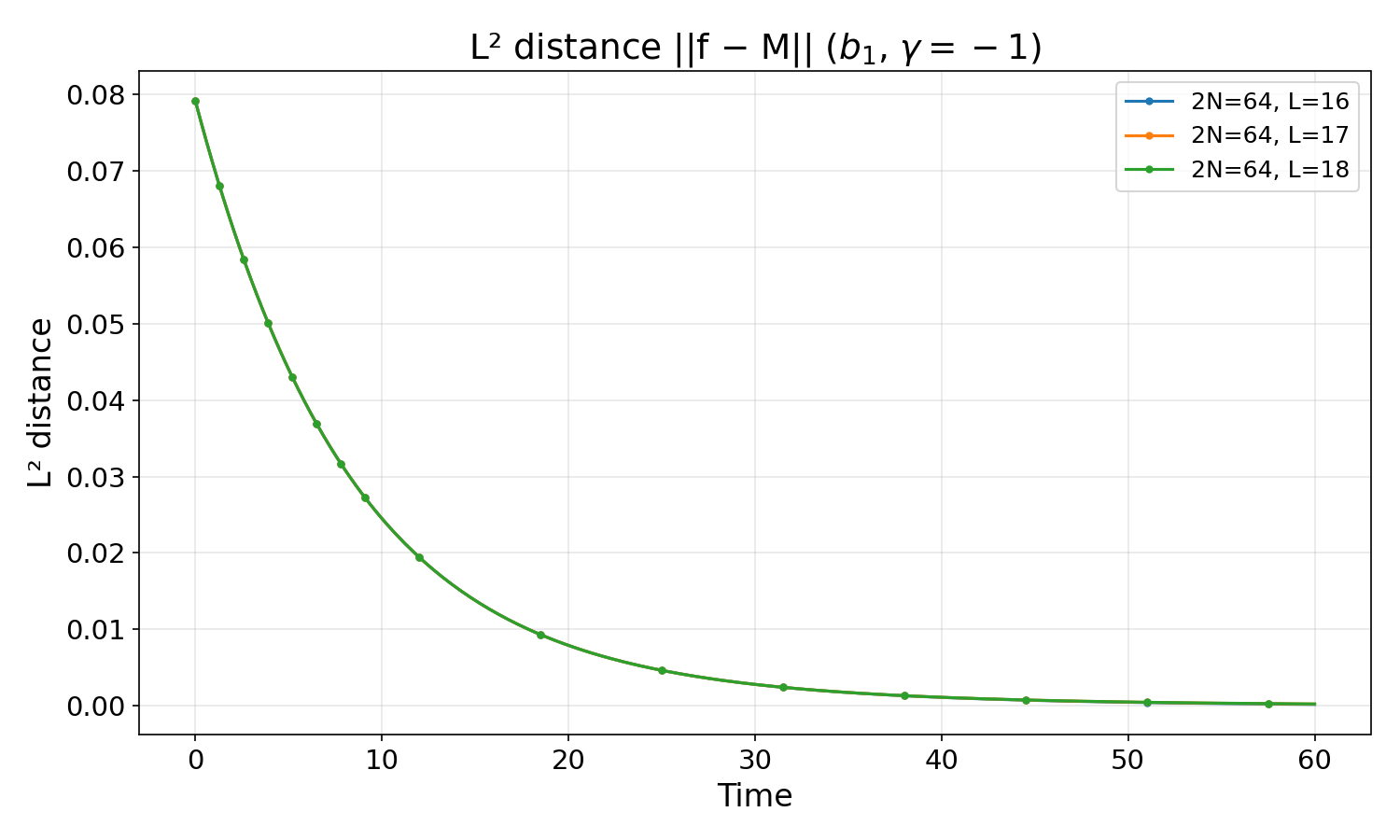}
\caption{Kernel $b_1$, $\gamma=-1$: entropy $H(f)$ (top left), Fisher
information $I(f)$ (top right), relative entropy
(bottom left) and
$L^2$ distance $\|f-M\|_{L^2(\cD_L)}$ (bottom right), for $2N=64$ and the
curves $L=16,17,18$.}
\label{fig:numer-rel-b1-gm1}
\end{figure}

\begin{figure}[htbp]
\centering
\includegraphics[width=0.48\textwidth]{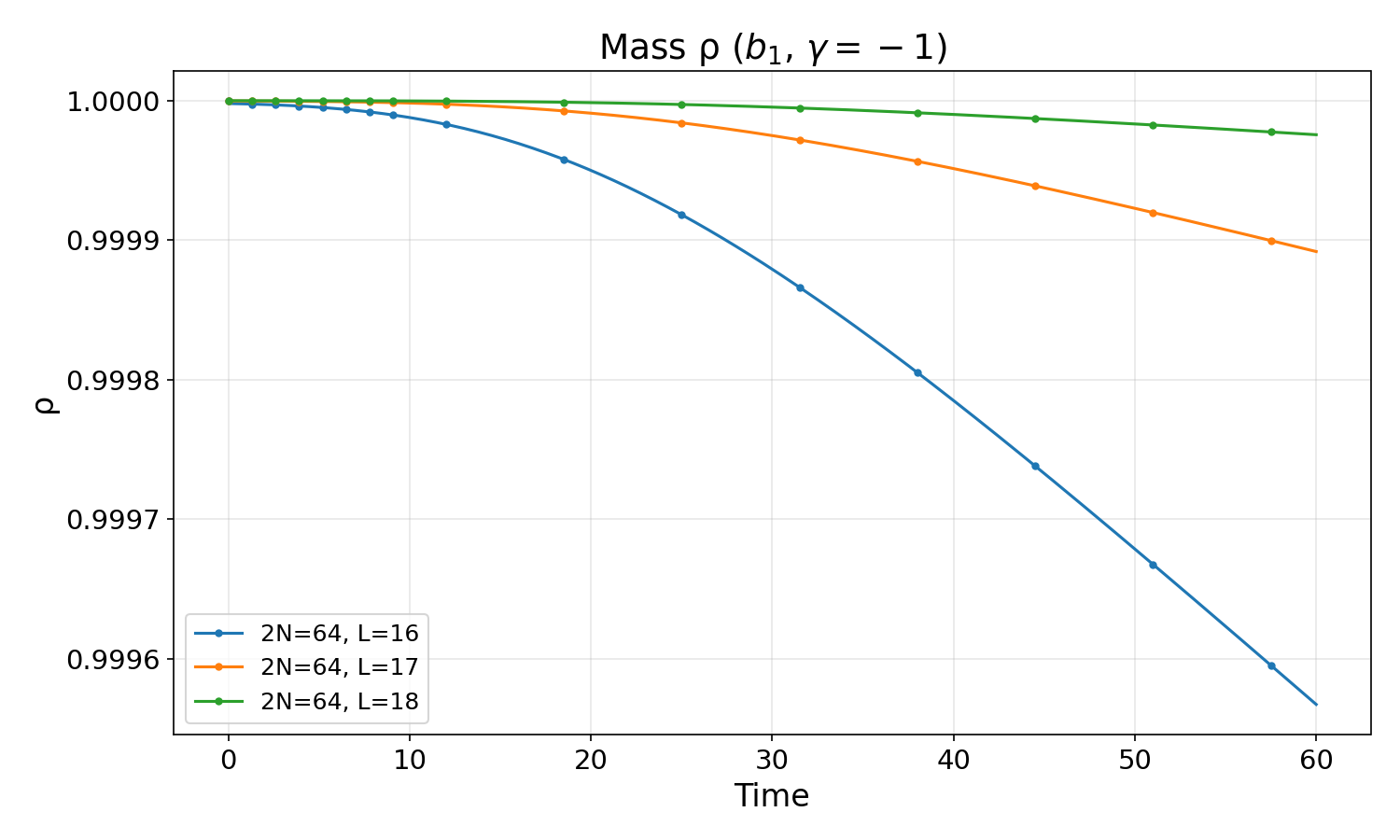}
\includegraphics[width=0.48\textwidth]{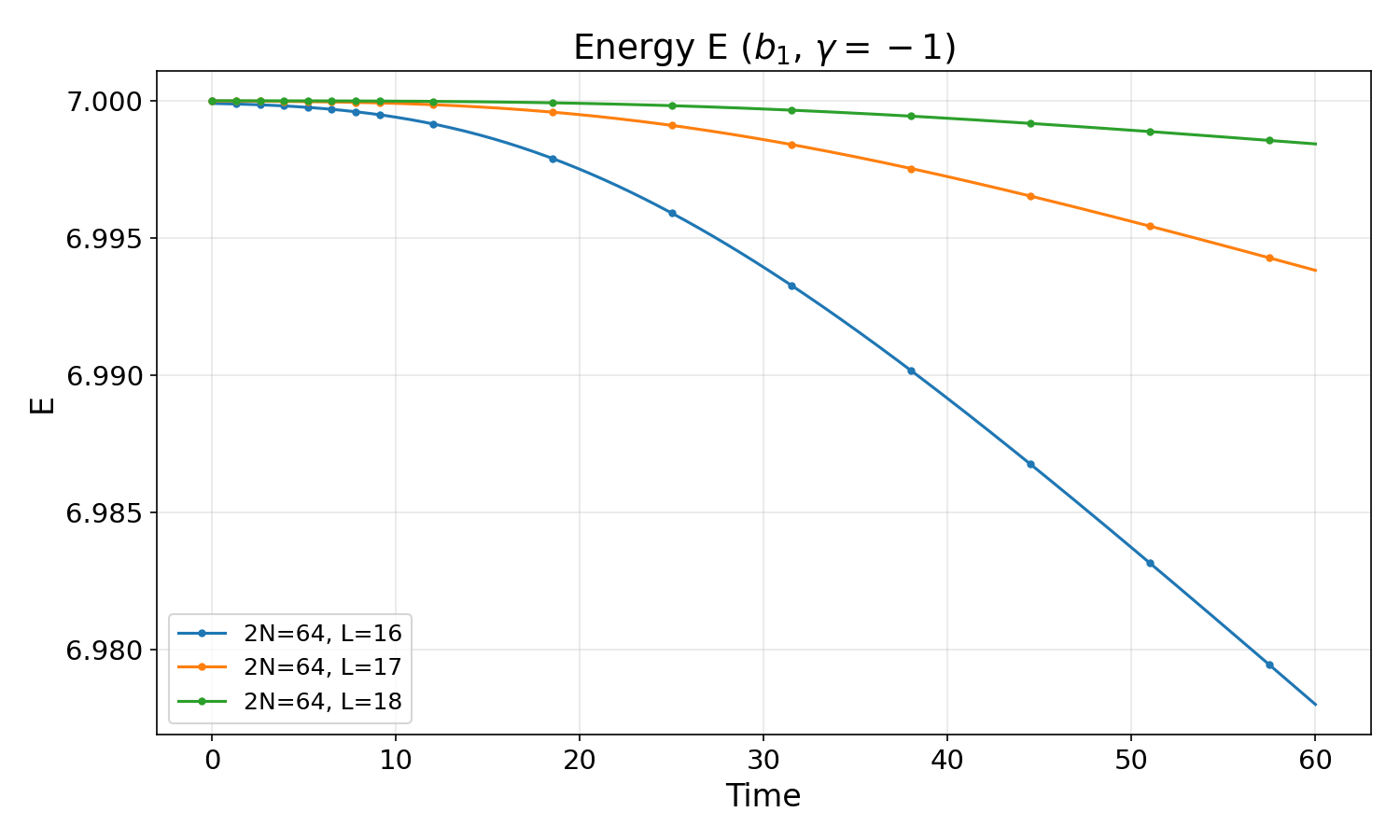}
\caption{Kernel $b_1$, $\gamma=-1$: mass $\rho$ (left) and energy $E$
(right), for $2N=64$ and $L=16,17,18$.}
\label{fig:numer-mass-b1-gm1}
\end{figure}

\begin{figure}[htbp]
\centering
\includegraphics[width=0.48\textwidth]{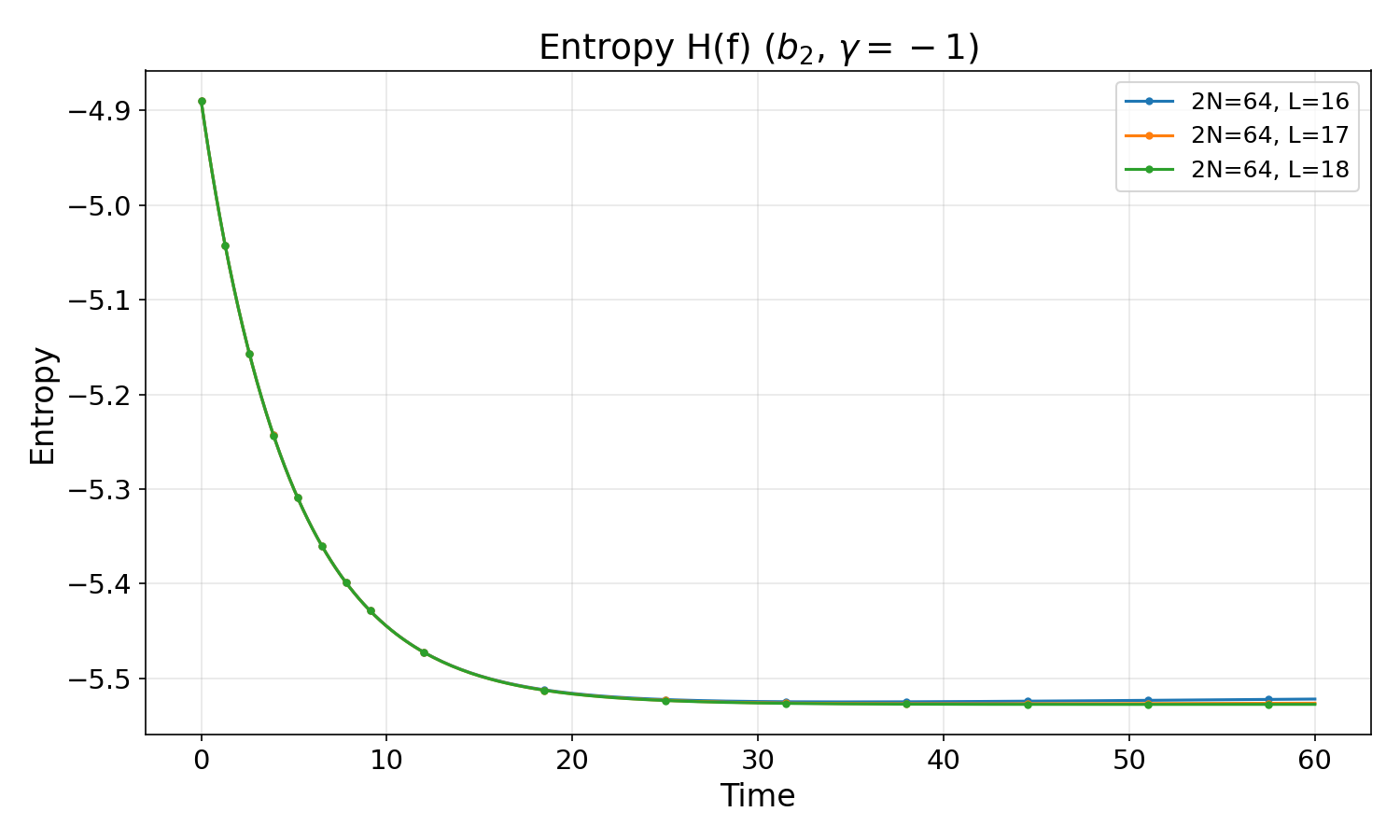}
\includegraphics[width=0.48\textwidth]{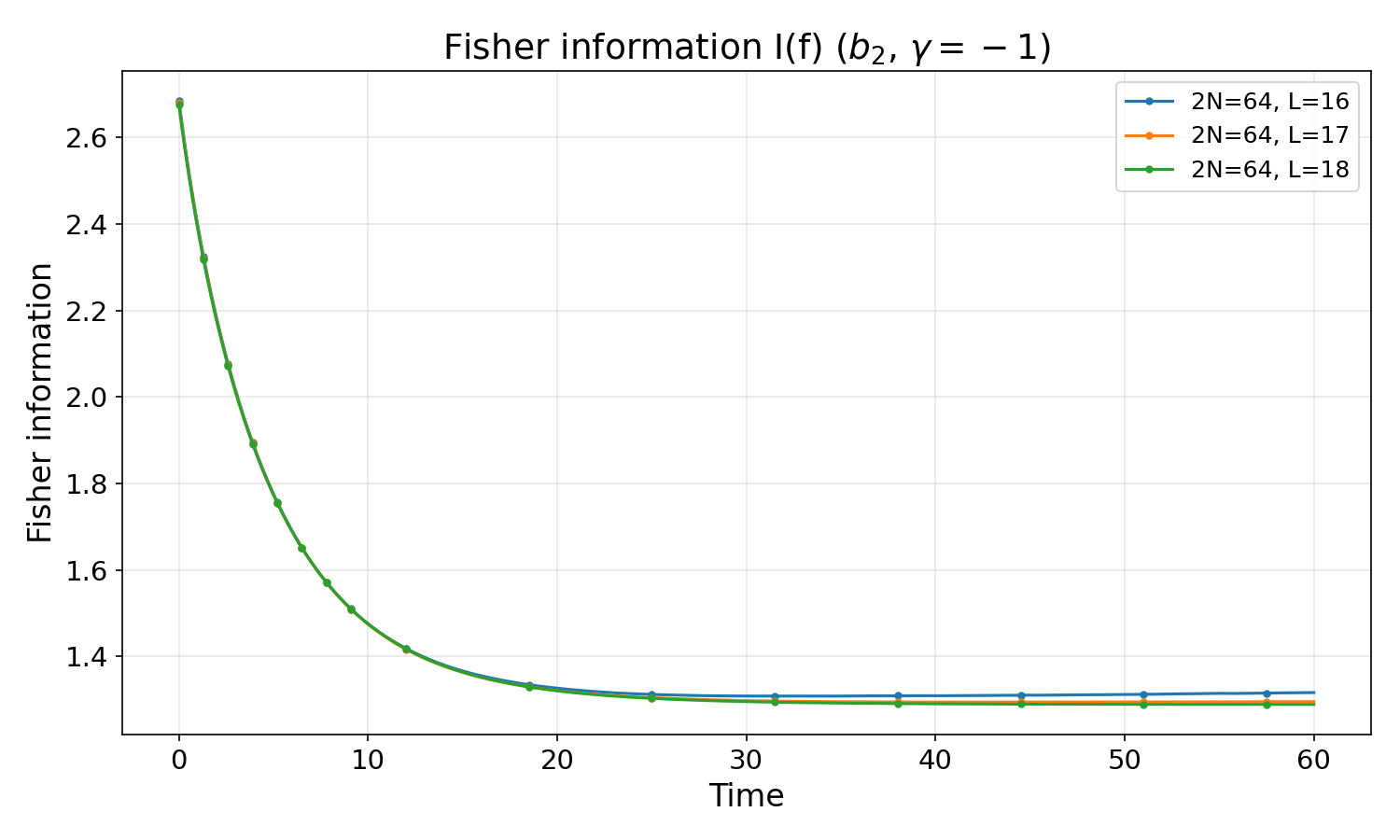}
\includegraphics[width=0.48\textwidth]{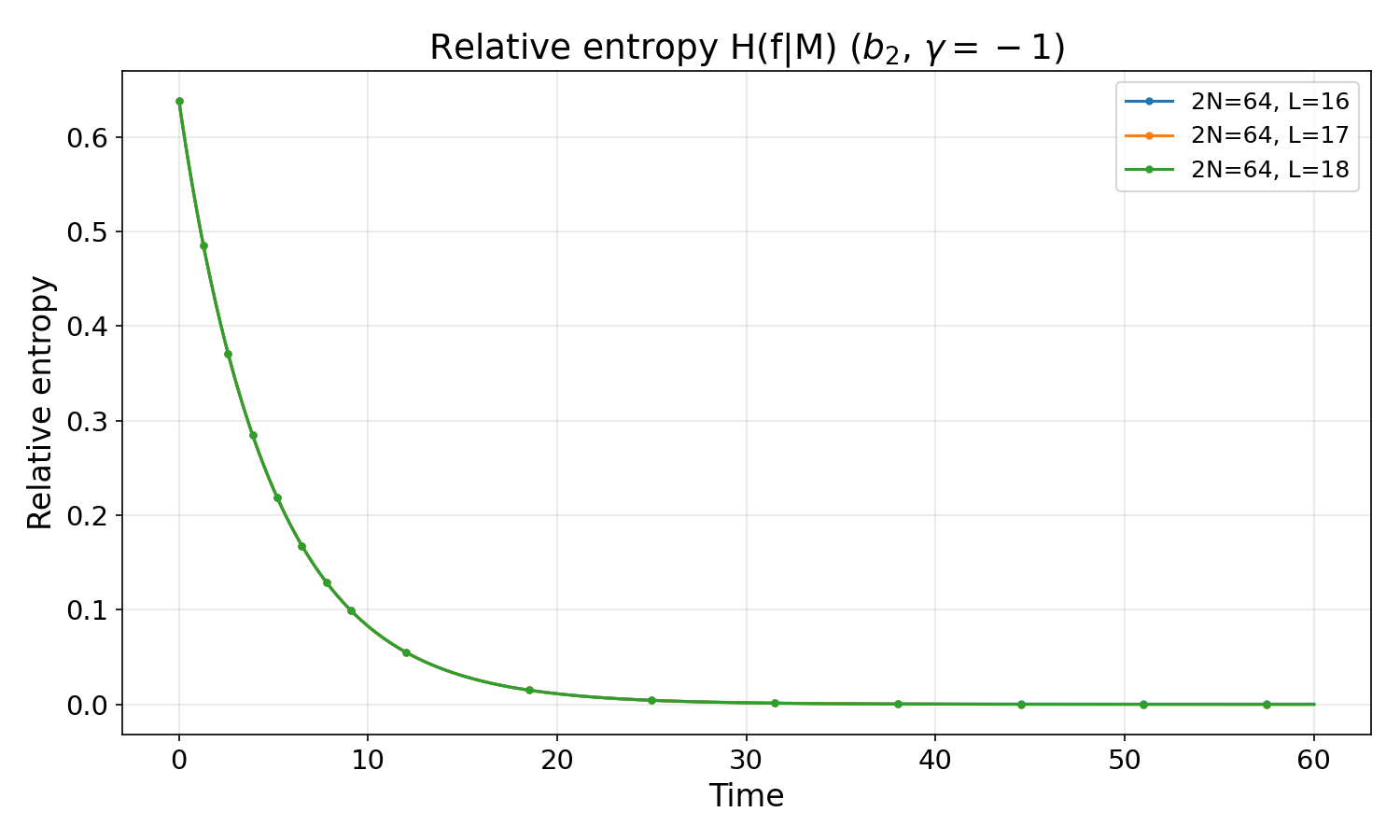}
\includegraphics[width=0.48\textwidth]{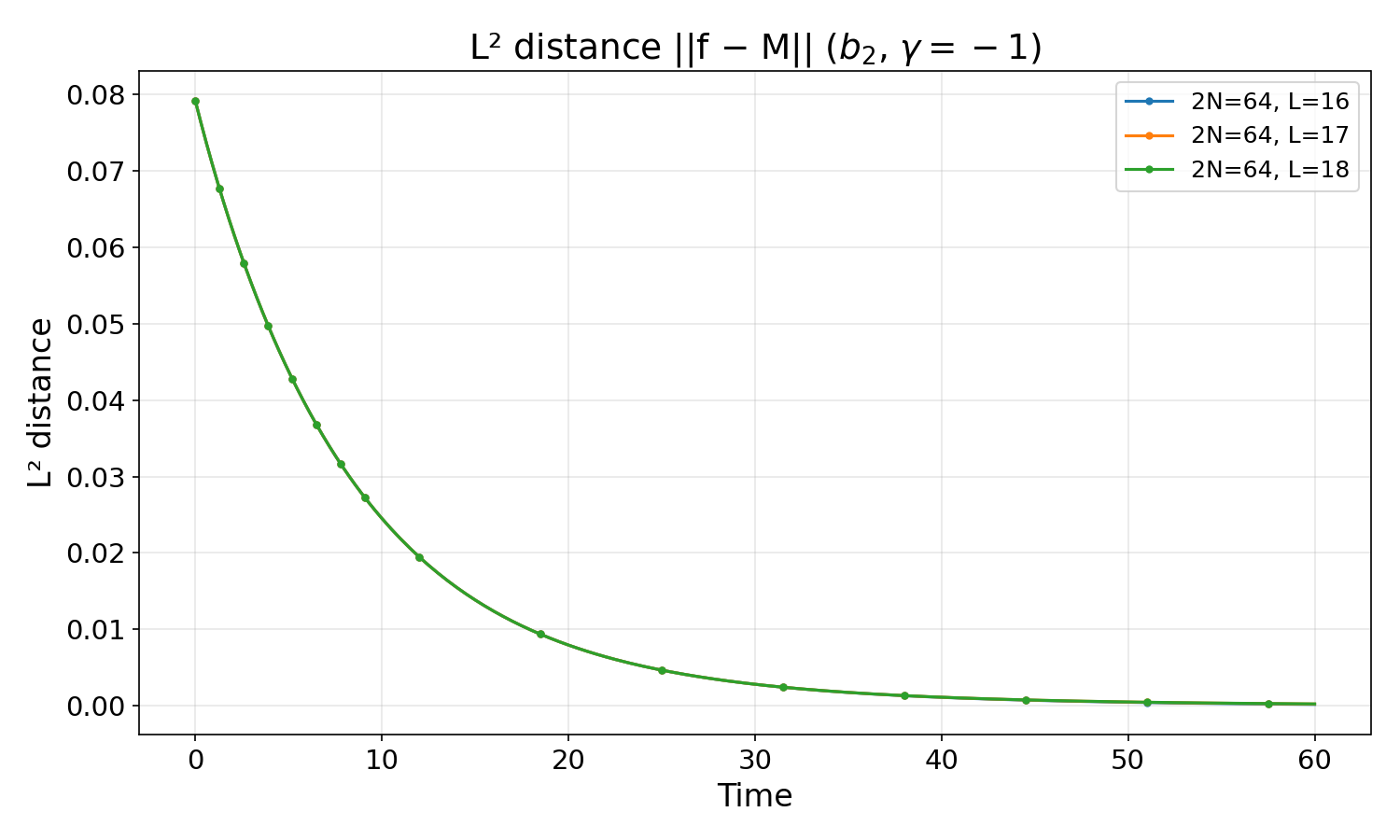}
\caption{Kernel $b_2$, $\gamma=-1$: entropy $H(f)$ (top left), Fisher
information $I(f)$ (top right), relative entropy
(bottom left) and
$L^2$ distance $\|f-M\|_{L^2(\cD_L)}$ (bottom right), for $2N=64$ and the
curves $L=16,17,18$.}
\label{fig:numer-rel-b2-gm1}
\end{figure}

\begin{figure}[htbp]
\centering
\includegraphics[width=0.48\textwidth]{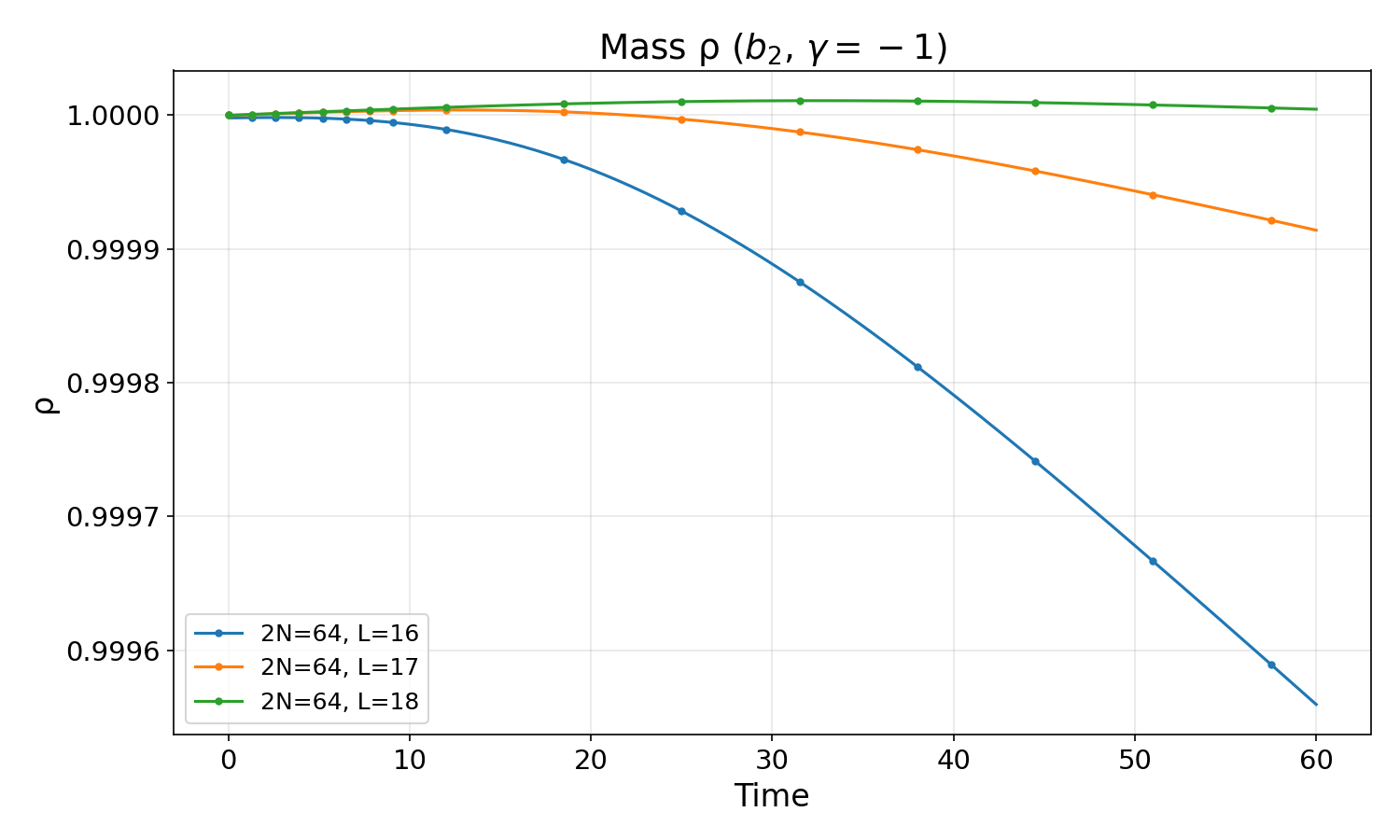}
\includegraphics[width=0.48\textwidth]{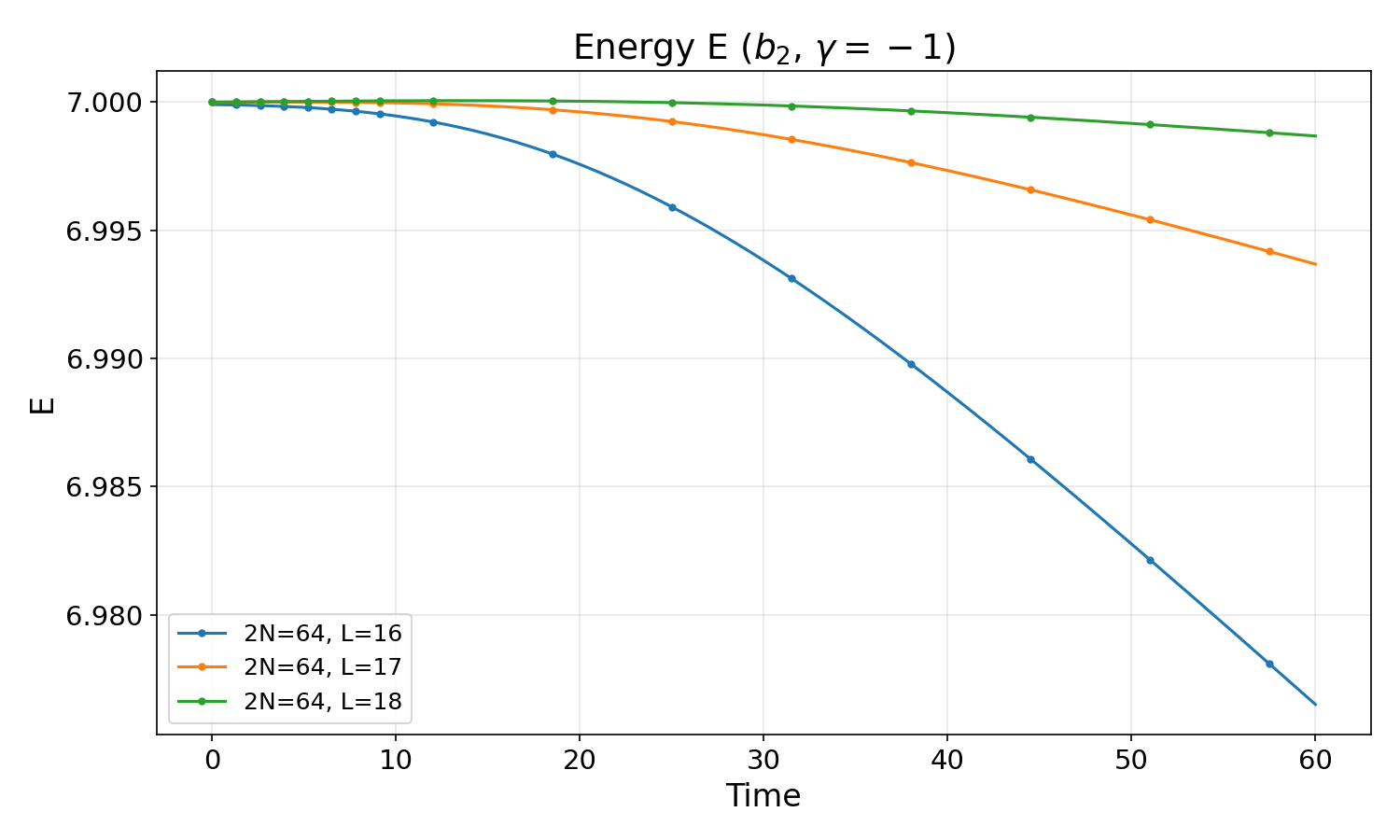}
\caption{Kernel $b_2$, $\gamma=-1$: mass $\rho$ (left) and energy $E$
(right), for $2N=64$ and $L=16,17,18$.}
\label{fig:numer-mass-b2-gm1}
\end{figure}

Figures~\ref{fig:numer-rel-b1-gm1} and~\ref{fig:numer-rel-b2-gm1} show the
four functionals for $b_1$ and $b_2$, and
Figures~\ref{fig:numer-mass-b1-gm1} and~\ref{fig:numer-mass-b2-gm1} the mass
and energy, for $2N=64$ and $L=16,17,18$. These quantities for the two kernels behave in the same
way. The plots show an overall decrease in the entropy, relative entropy,
$L^2$ distance and Fisher information over the displayed interval.

The entropy and Fisher information exhibit a slight late-time increase
in some runs. The
overall decay should therefore be read as the behavior observed in these
runs, not as an exact monotonicity property of the fully discrete method. The mass and
energy are not exactly conserved; the defects decrease as the domain grows
and, since $M$ is fixed by the initial invariants, they contribute to the
late-time discrepancy from $M$, causing the slight increase of entropy and the Fisher information, as in the cutoff computations of \cite{GHL}.
For this initial datum
and these normalized kernels, the change of angular profile has only a
modest effect on the displayed quantities.

\subsubsection{Cross-sections}
\begin{figure}[htbp]
\centering
\includegraphics[width=0.98\textwidth]{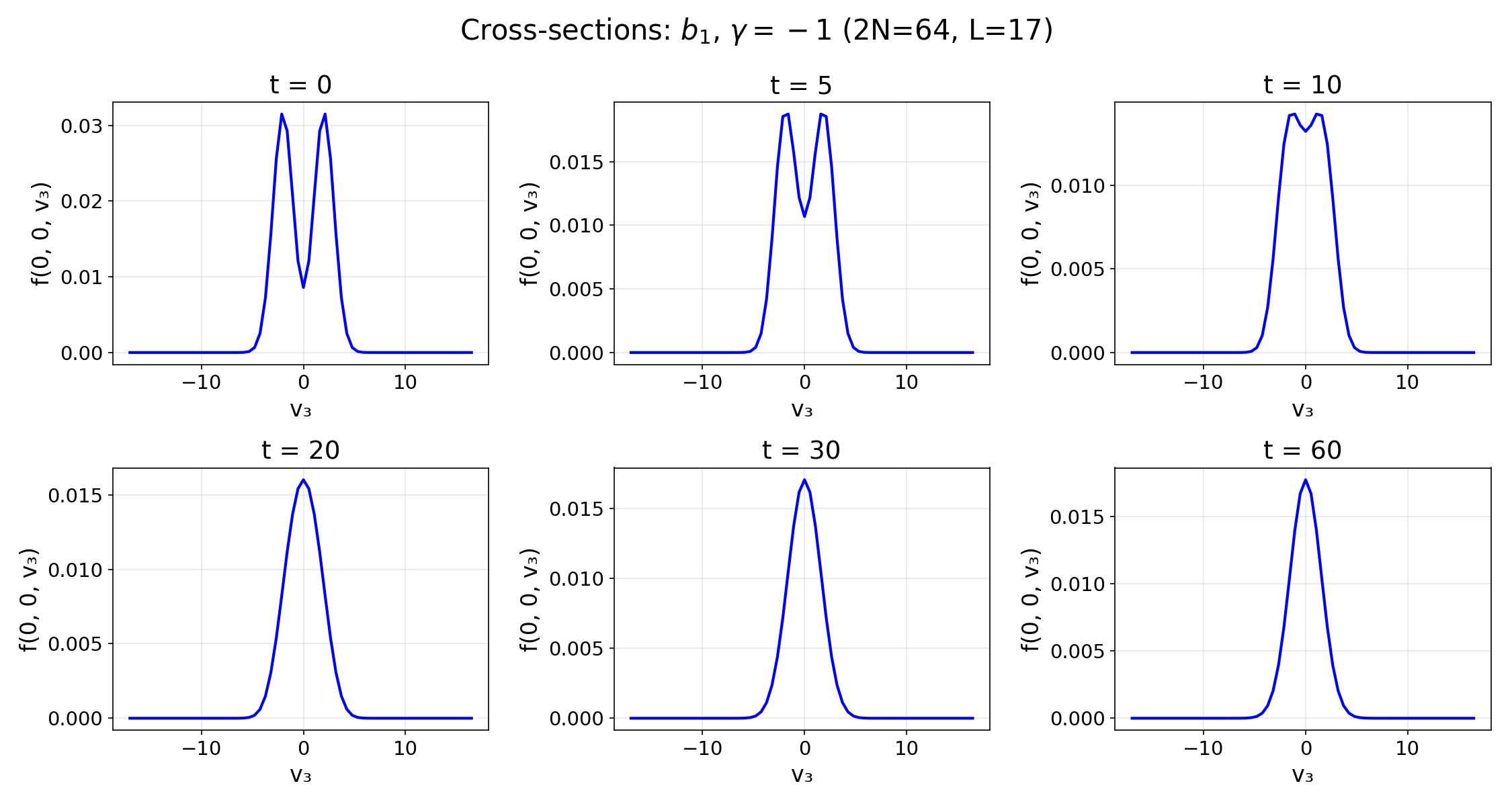}
\caption{Kernel $b_1$, $\gamma=-1$, $2N=64$, $L=17$: cross-sections
$f_N(t,0,0,v_3)$ at the times indicated in the panels.}
\label{fig:numer-xsec-b1-gm1}
\end{figure}

\begin{figure}[htbp]
\centering
\includegraphics[width=0.98\textwidth]{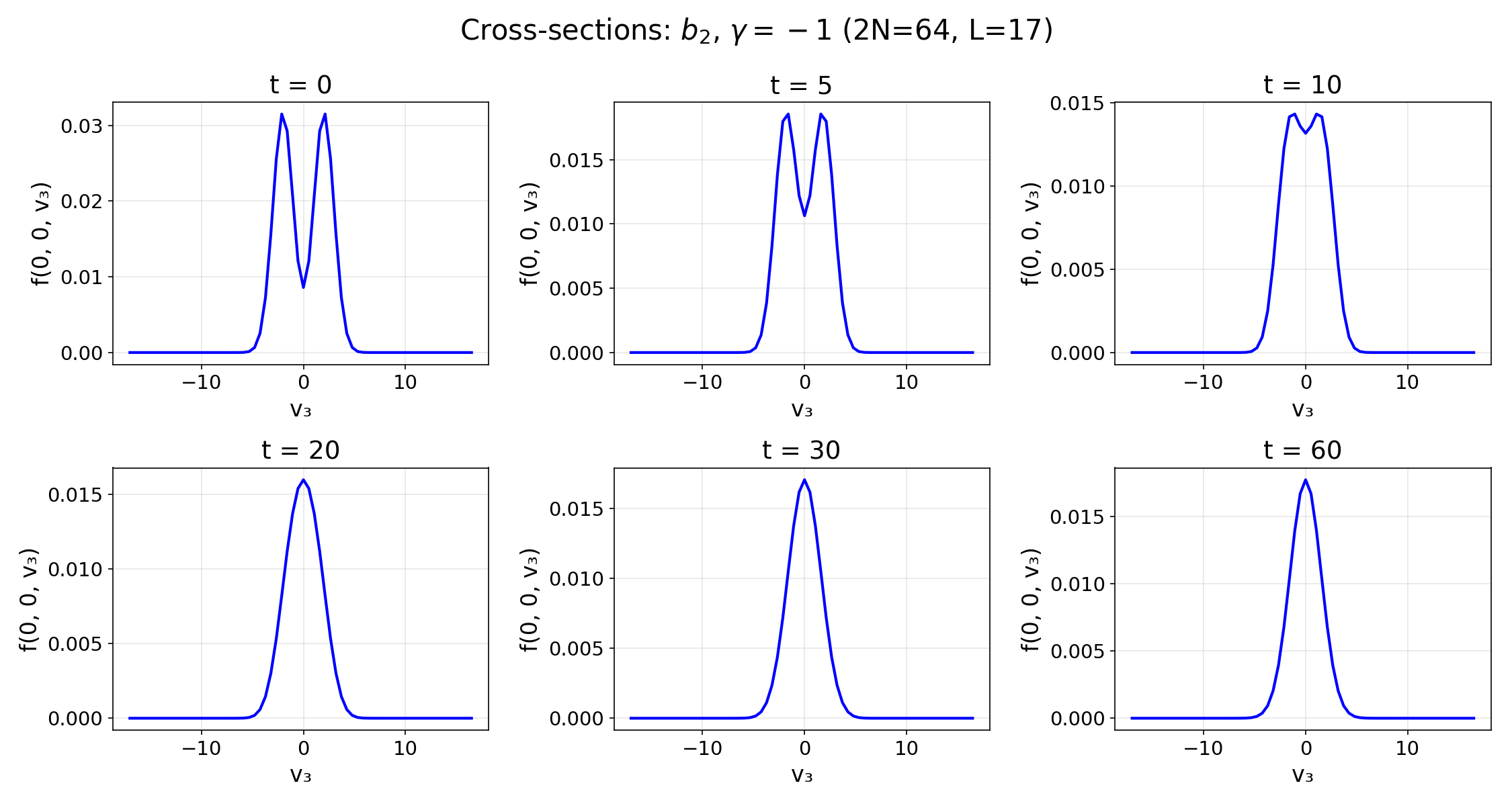}
\caption{Kernel $b_2$, $\gamma=-1$, $2N=64$, $L=17$: cross-sections
$f_N(t,0,0,v_3)$ at the times indicated in the panels.}
\label{fig:numer-xsec-b2-gm1}
\end{figure}

Figures~\ref{fig:numer-xsec-b1-gm1} and~\ref{fig:numer-xsec-b2-gm1} show
$f_N(t,0,0,v_3)$ at $t=0,5,10,20,30,60$, with $2N=64$ and $L=17$.
The two initial peaks become lower and move towards the centre, while the
dip between them fills in. Two shallow peaks remain at $t=10$; by $t=20$
the profile has a single central maximum. The later profiles change more
slowly and have the expected Maxwellian shape. Both kernels give a similar
sequence, in agreement with the functional diagnostics above.

\subsection{Relaxation to equilibrium: the case $\gamma=-2.9$}\label{sec:numer-relax-gm29}

We repeat the experiment with $\gamma=-2.9$, keeping the same initial
datum, angular kernels and velocity grids. Relaxation is slower in these
runs, so we extend the final time to $T=1000$. The time step is
$\Delta t=0.5$ on $[0,100]$ and $\Delta t=2.5$ on $[100,1000]$, giving
$560$ steps.  We use the same reference Maxwellian
and diagnostics.

\subsubsection{Convergence in the number of modes}
\begin{figure}[htbp]
\centering
\includegraphics[width=0.32\textwidth]{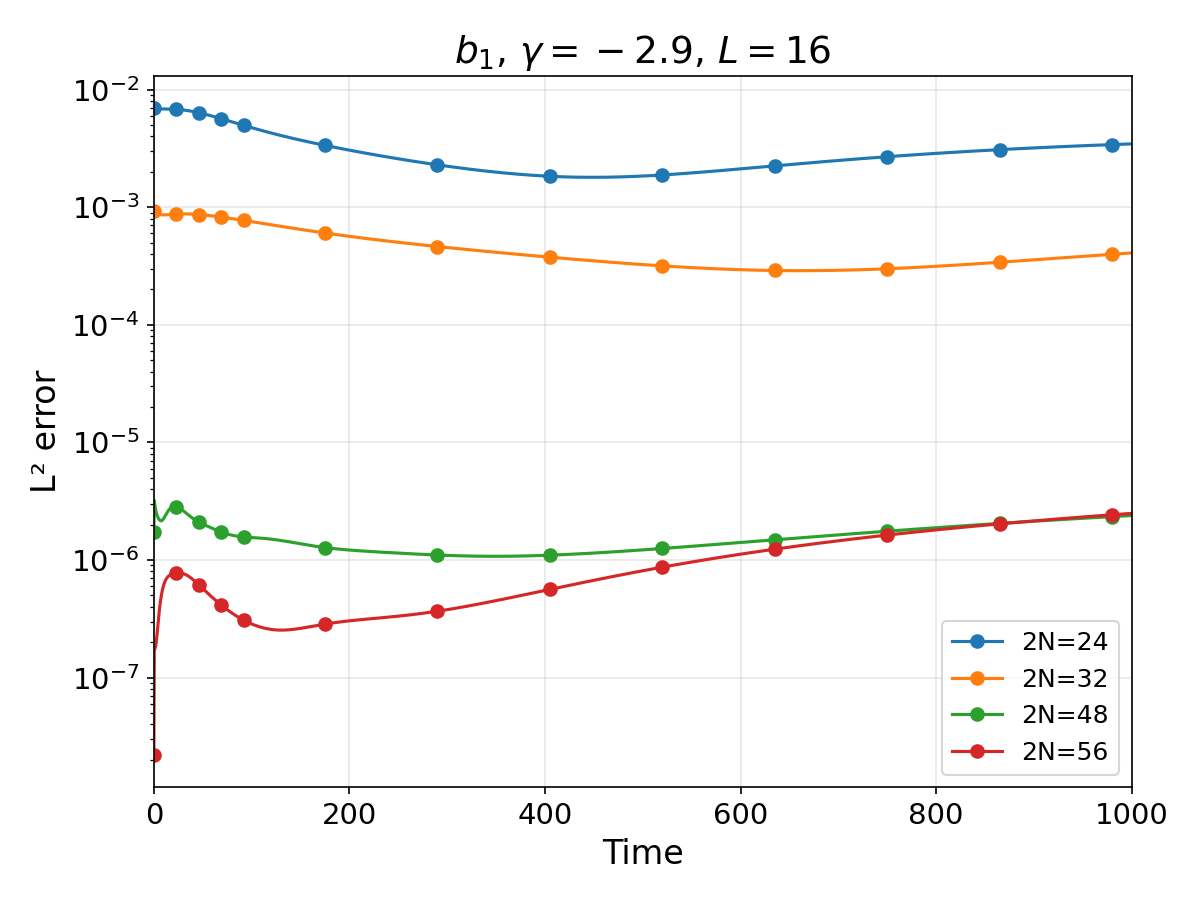}
\includegraphics[width=0.32\textwidth]{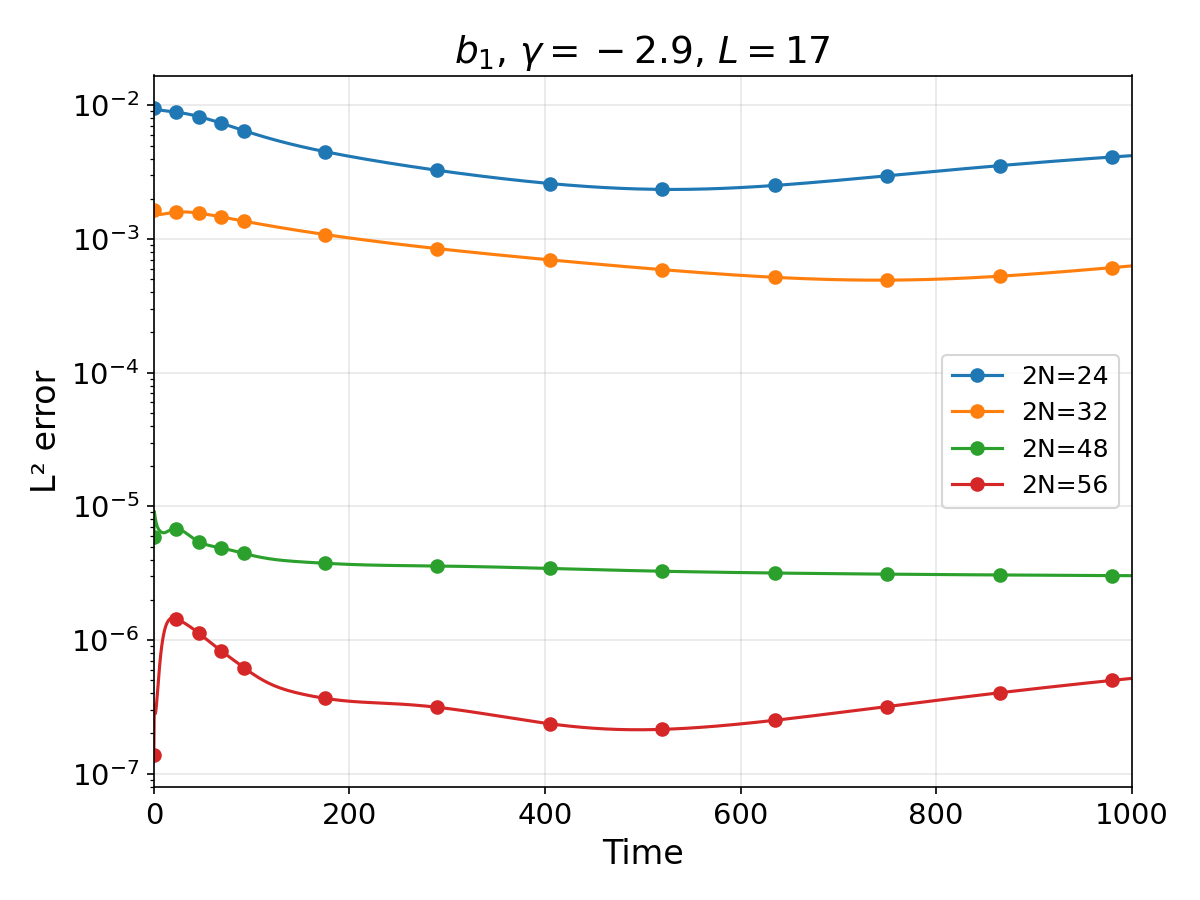}
\includegraphics[width=0.32\textwidth]{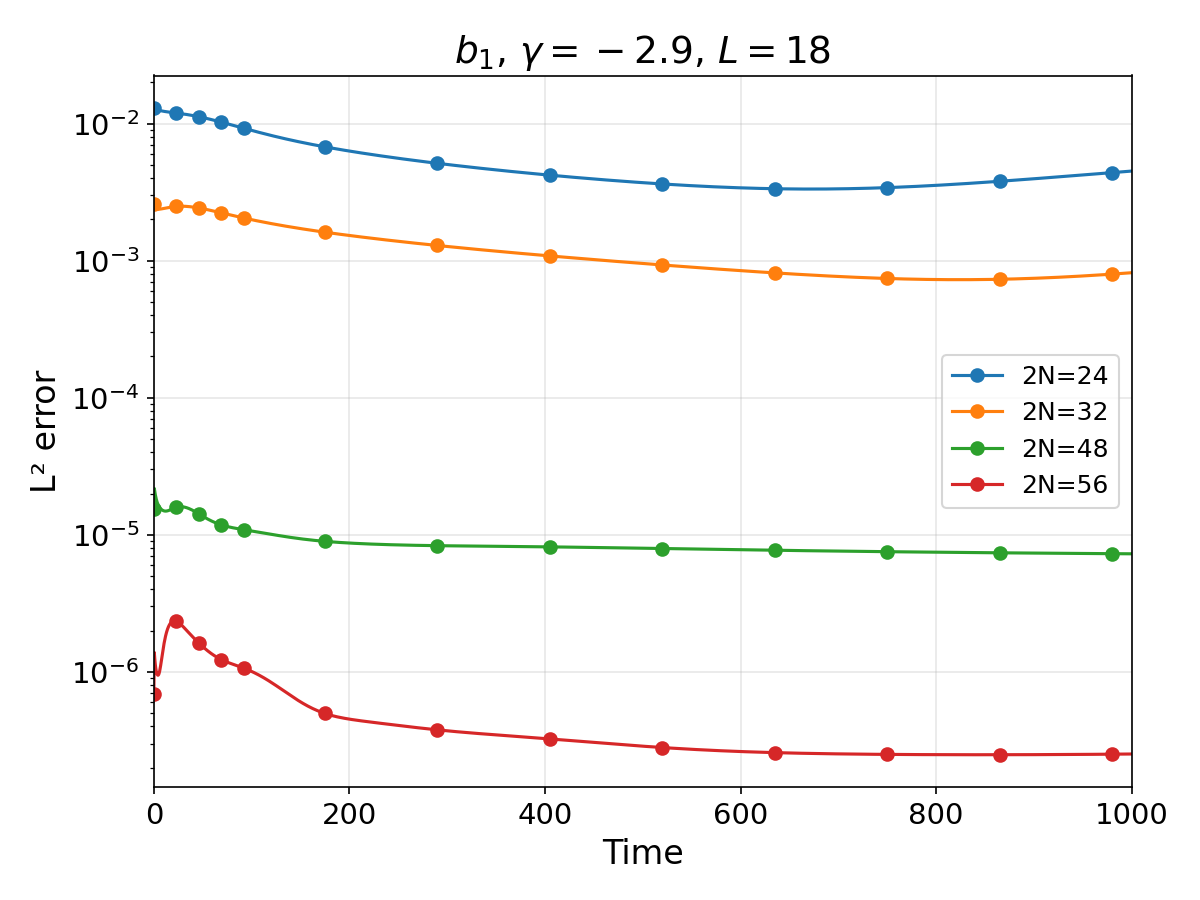}
\caption{Kernel $b_1$, $\gamma=-2.9$: error
$\|f_{2N}(t)-f_{64}(t)\|_{L^2(\cD_L)}$ against the $2N=64$ solution at the same
$L$, for $2N=24,32,48,56$; one panel per domain $L=16,17,18$.}
\label{fig:numer-conv-b1-gm29}
\end{figure}

\begin{figure}[htbp]
\centering
\includegraphics[width=0.32\textwidth]{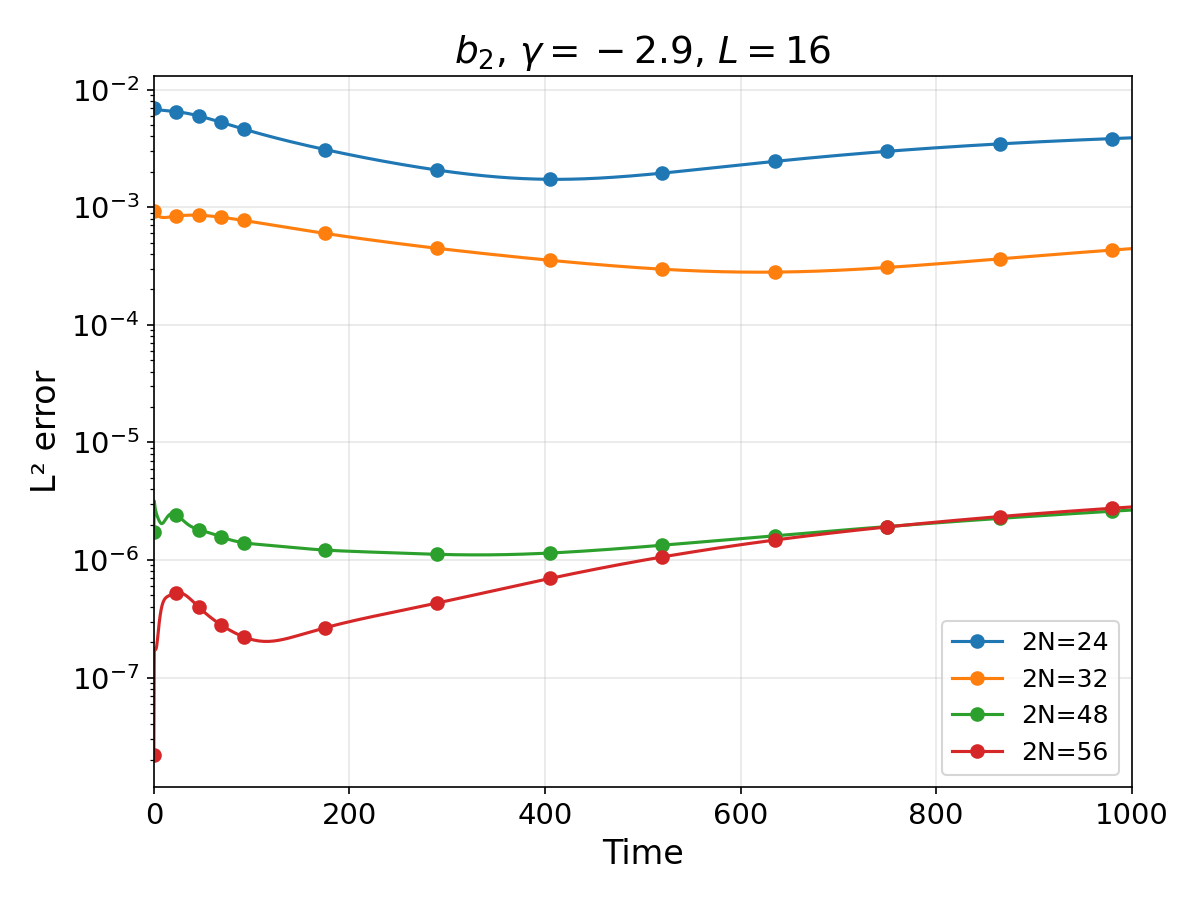}
\includegraphics[width=0.32\textwidth]{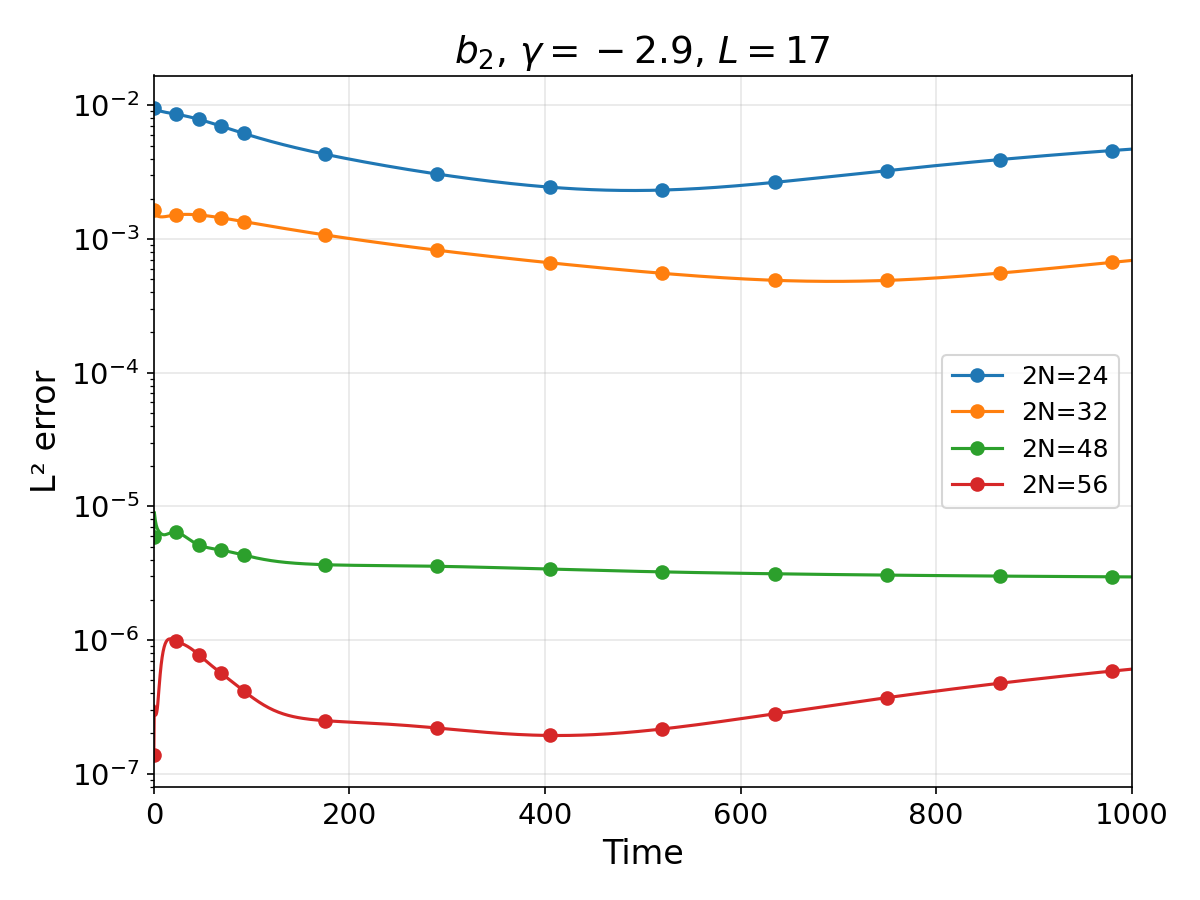}
\includegraphics[width=0.32\textwidth]{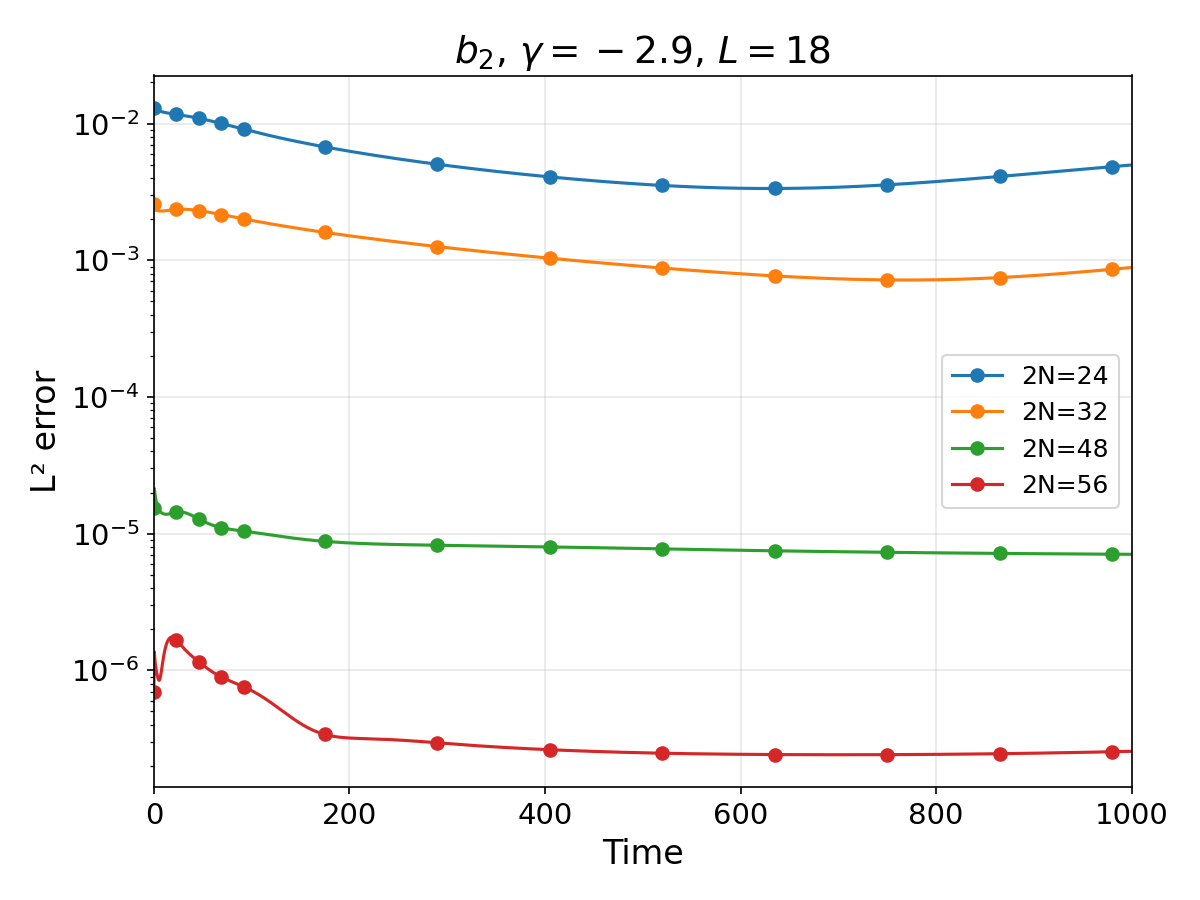}
\caption{Kernel $b_2$, $\gamma=-2.9$: error
$\|f_{2N}(t)-f_{64}(t)\|_{L^2(\cD_L)}$ against the $2N=64$ solution at the same
$L$, for $2N=24,32,48,56$; one panel per domain $L=16,17,18$.}
\label{fig:numer-conv-b2-gm29}
\end{figure}

Figures~\ref{fig:numer-conv-b1-gm29} and~\ref{fig:numer-conv-b2-gm29}
compare, for $b_1$ and $b_2$ respectively, the solutions with
$2N=24,32,48,56$ against the reference computation at $2N=64$ on the same
domain. Since the initial datum and the grids are unchanged, the initial
representation errors are the same as at $\gamma=-1$. The behavior is also
the same: the difference decreases as $N$ increases, most curves decrease
initially and rise again at large times, and for the smallest domain the
curves for $2N=48$ and $2N=56$ nearly coincide at large times, so that the
remaining difference is dominated by the velocity truncation common to both
computations. The final differences are of the same order as in the previous
case, although the time interval is much longer.

\subsubsection{Decay of the functionals}
\begin{figure}[htbp]
\centering
\includegraphics[width=0.48\textwidth]{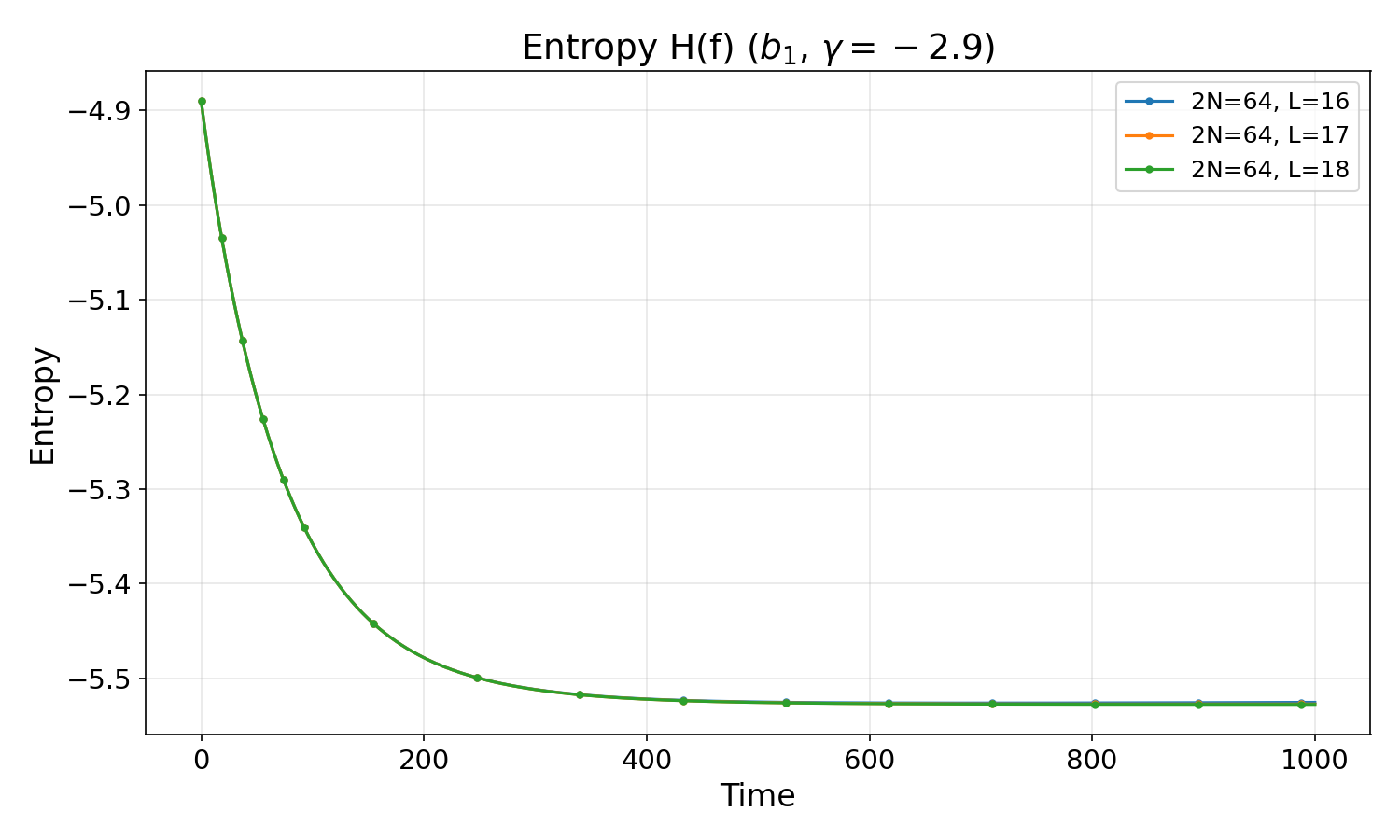}
\includegraphics[width=0.48\textwidth]{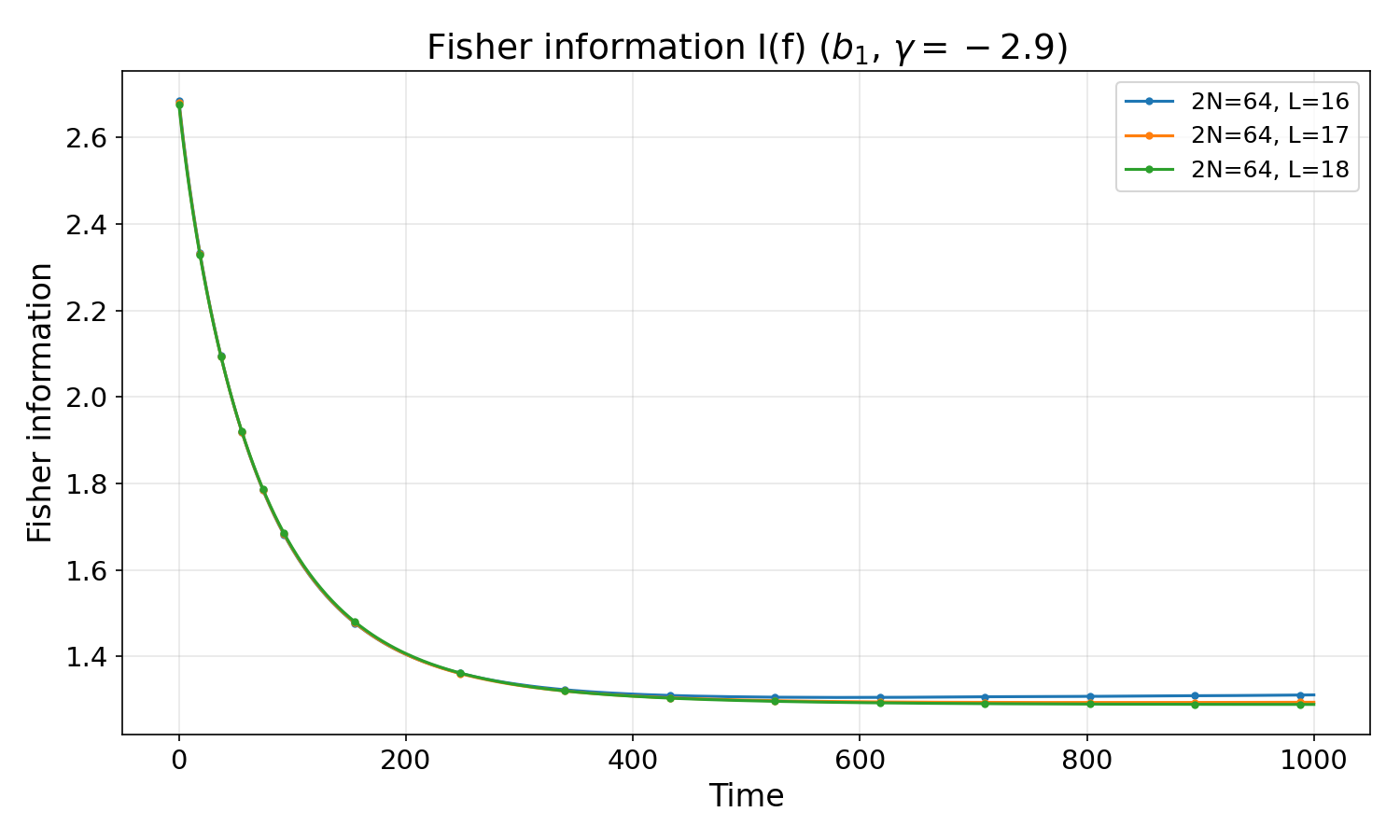}
\includegraphics[width=0.48\textwidth]{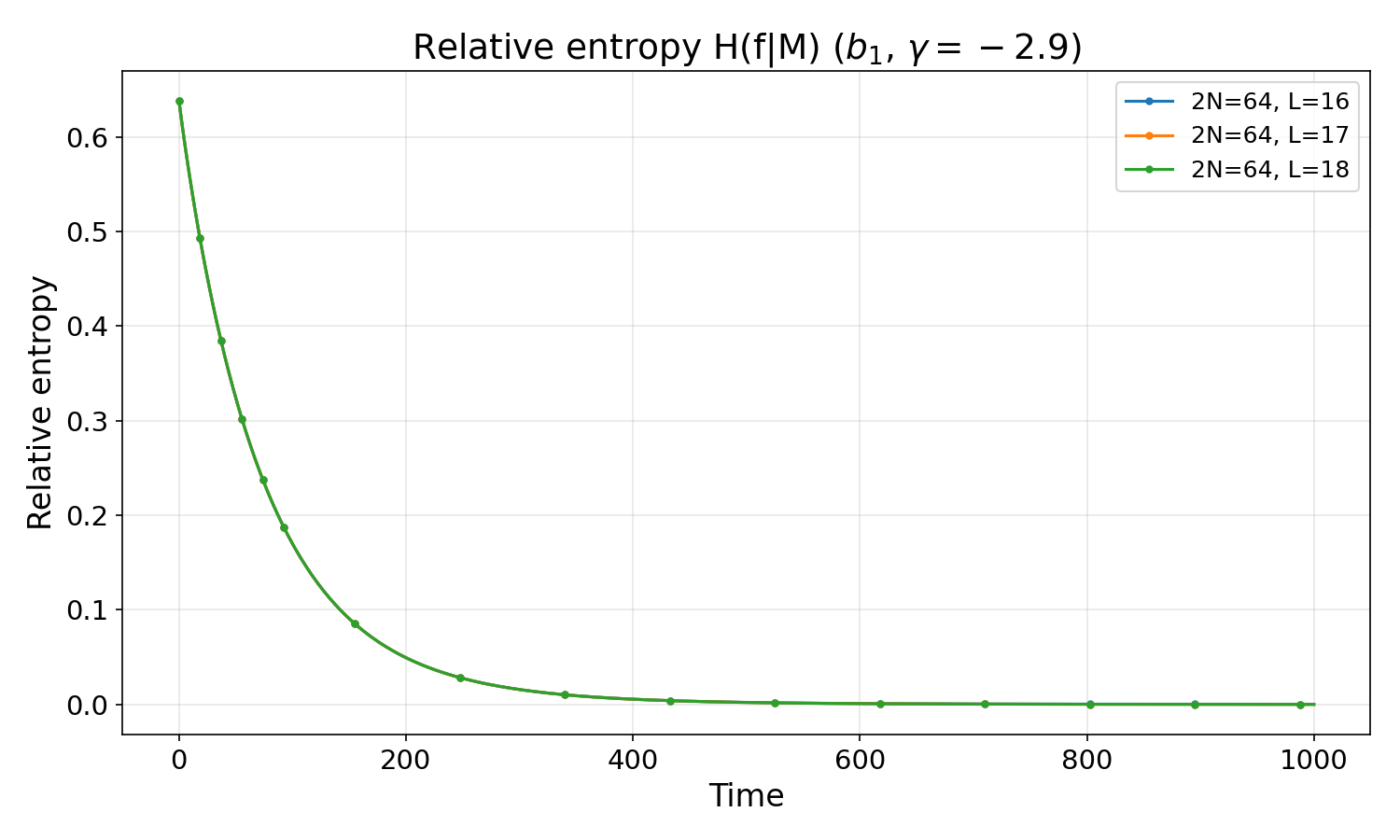}
\includegraphics[width=0.48\textwidth]{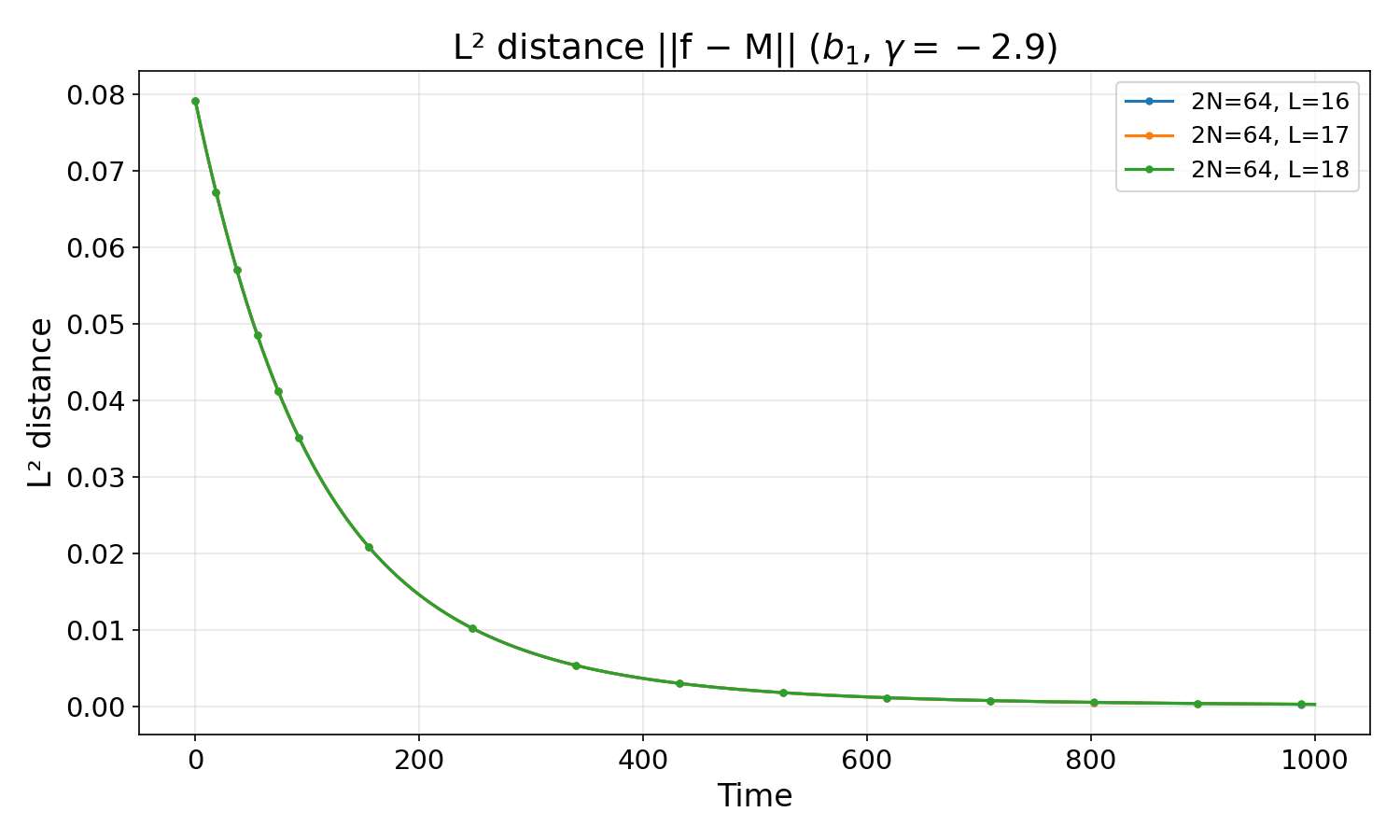}
\caption{Kernel $b_1$, $\gamma=-2.9$: entropy $H(f)$ (top left), Fisher
information $I(f)$ (top right), relative entropy
(bottom left) and
$L^2$ distance $\|f-M\|_{L^2(\cD_L)}$ (bottom right), for $2N=64$ and the
curves $L=16,17,18$.}
\label{fig:numer-rel-b1-gm29}
\end{figure}

\begin{figure}[htbp]
\centering
\includegraphics[width=0.48\textwidth]{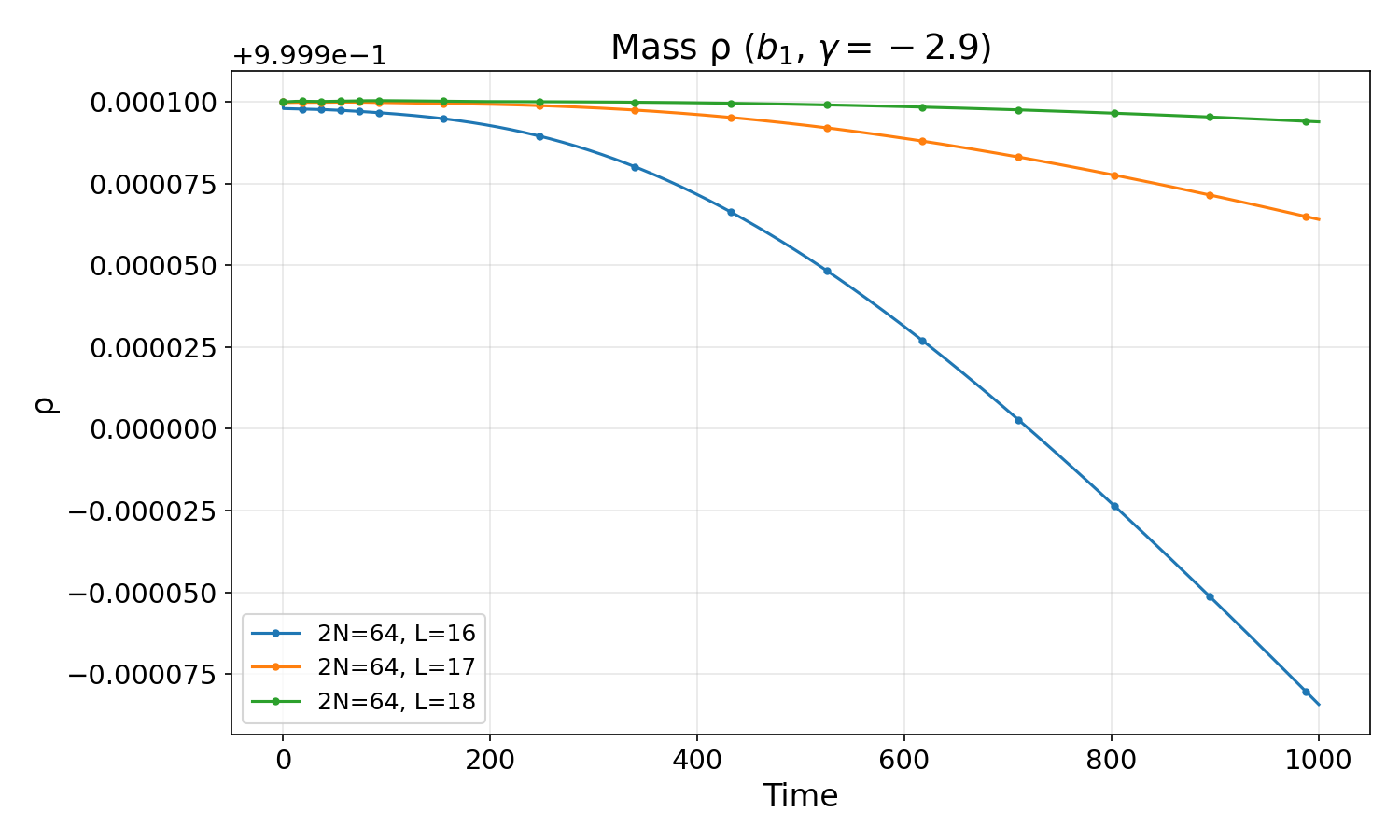}
\includegraphics[width=0.48\textwidth]{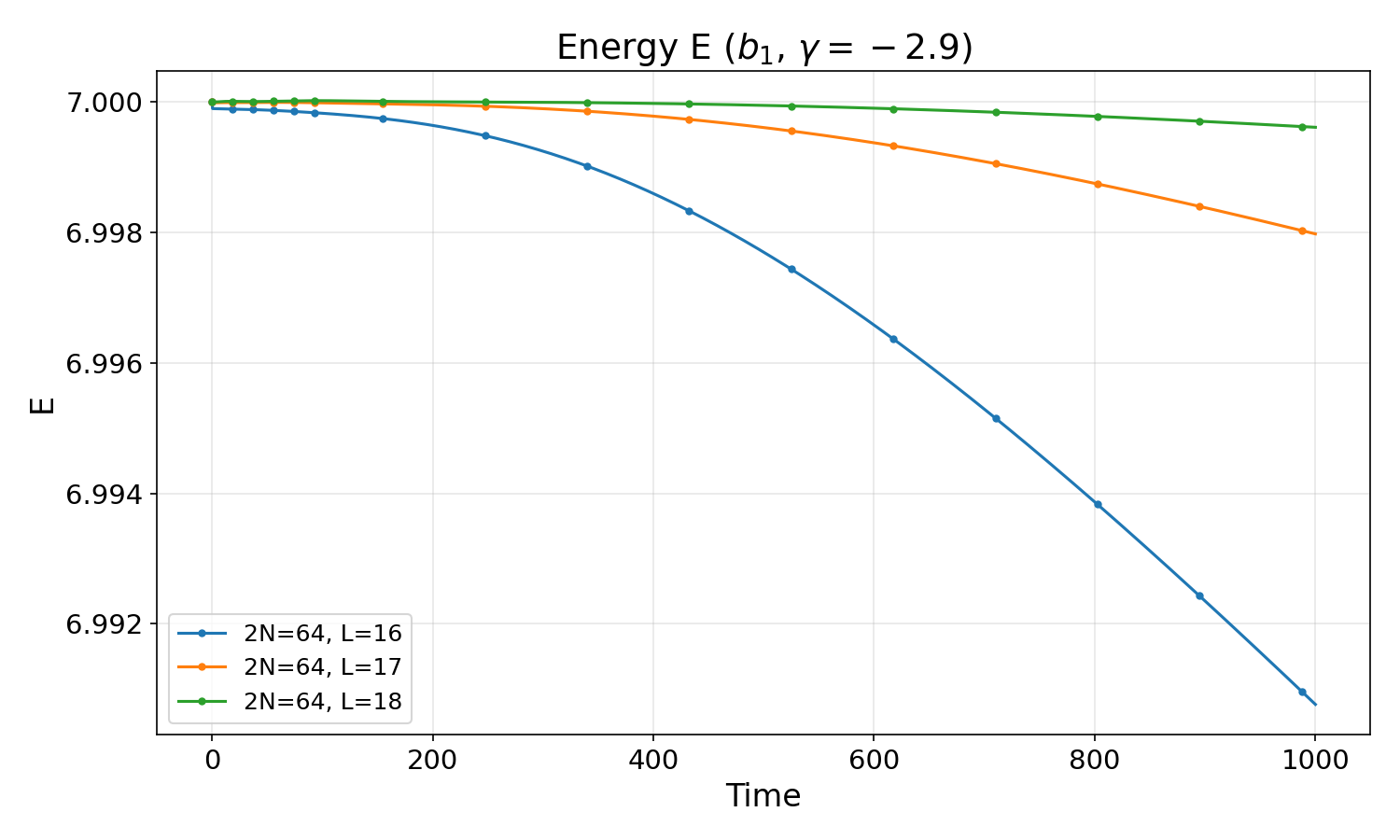}
\caption{Kernel $b_1$, $\gamma=-2.9$: mass $\rho$ (left) and energy $E$
(right), for $2N=64$ and $L=16,17,18$.}
\label{fig:numer-mass-b1-gm29}
\end{figure}

\begin{figure}[htbp]
\centering
\includegraphics[width=0.48\textwidth]{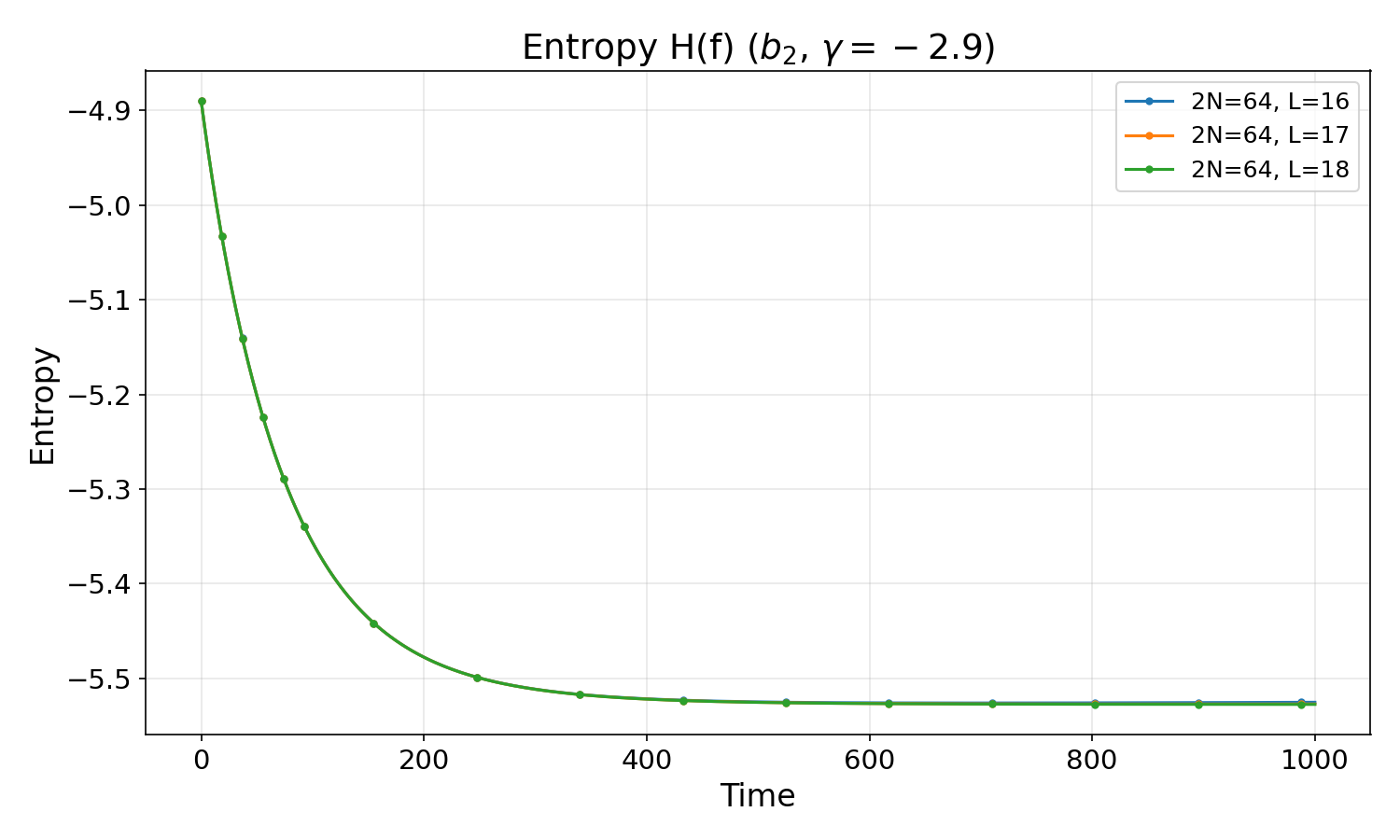}
\includegraphics[width=0.48\textwidth]{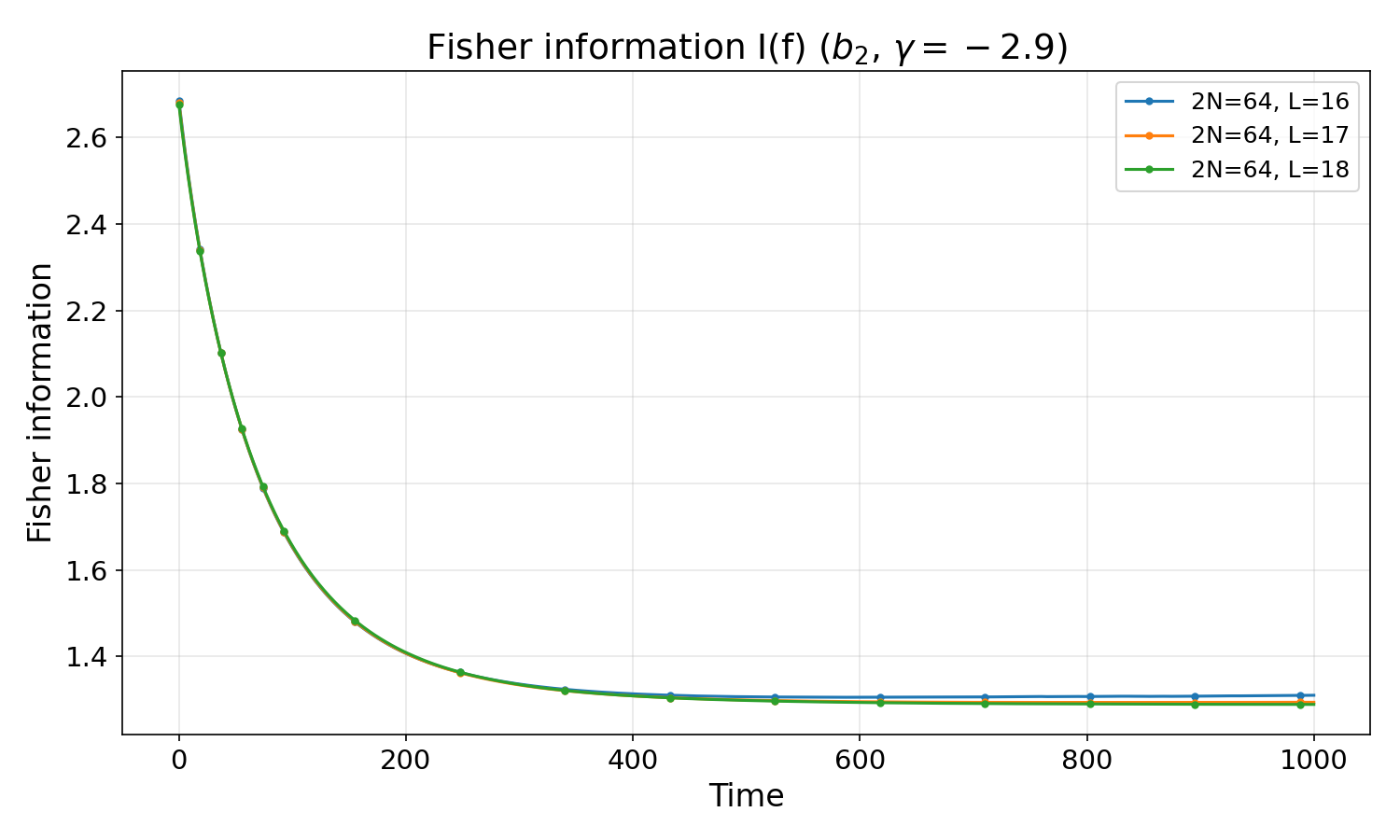}
\includegraphics[width=0.48\textwidth]{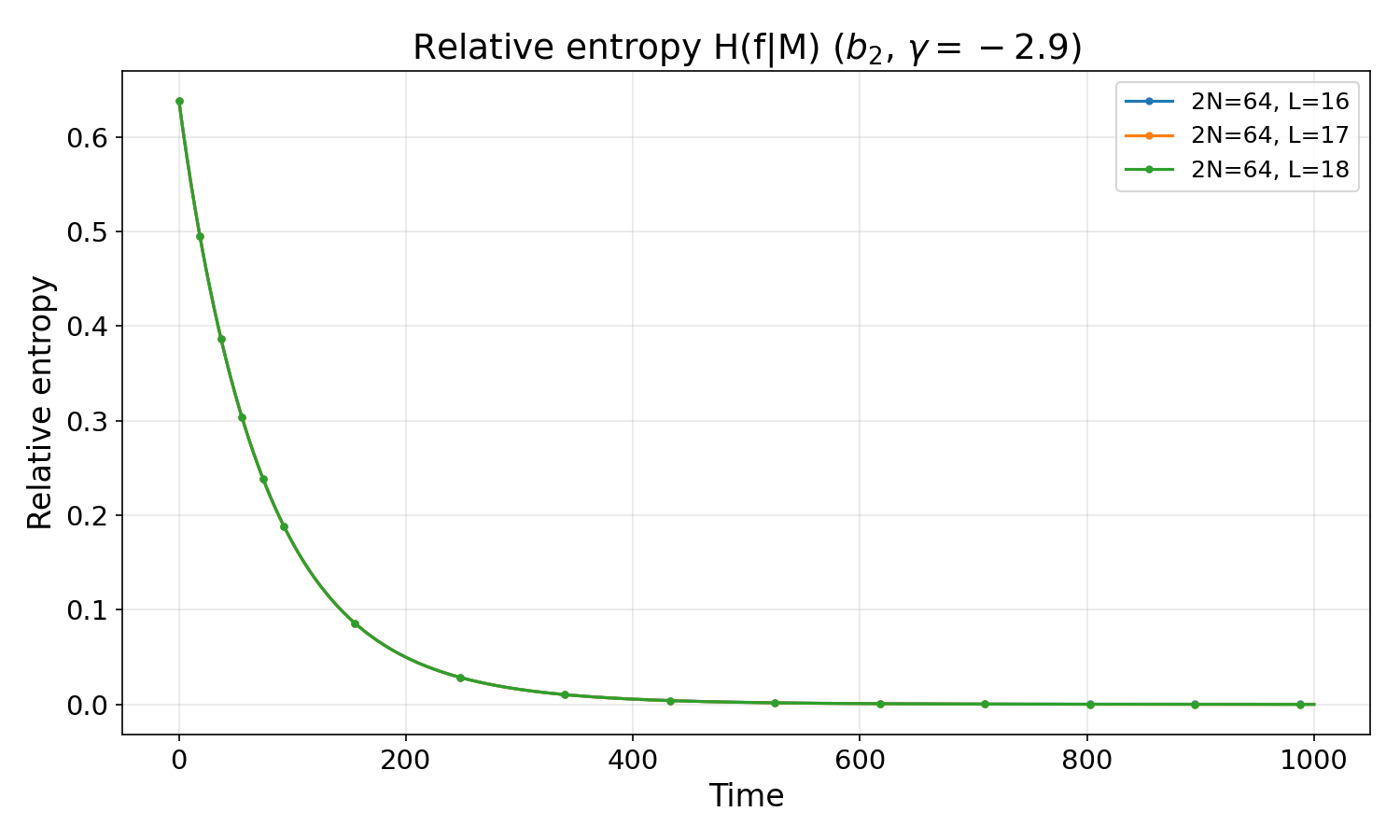}
\includegraphics[width=0.48\textwidth]{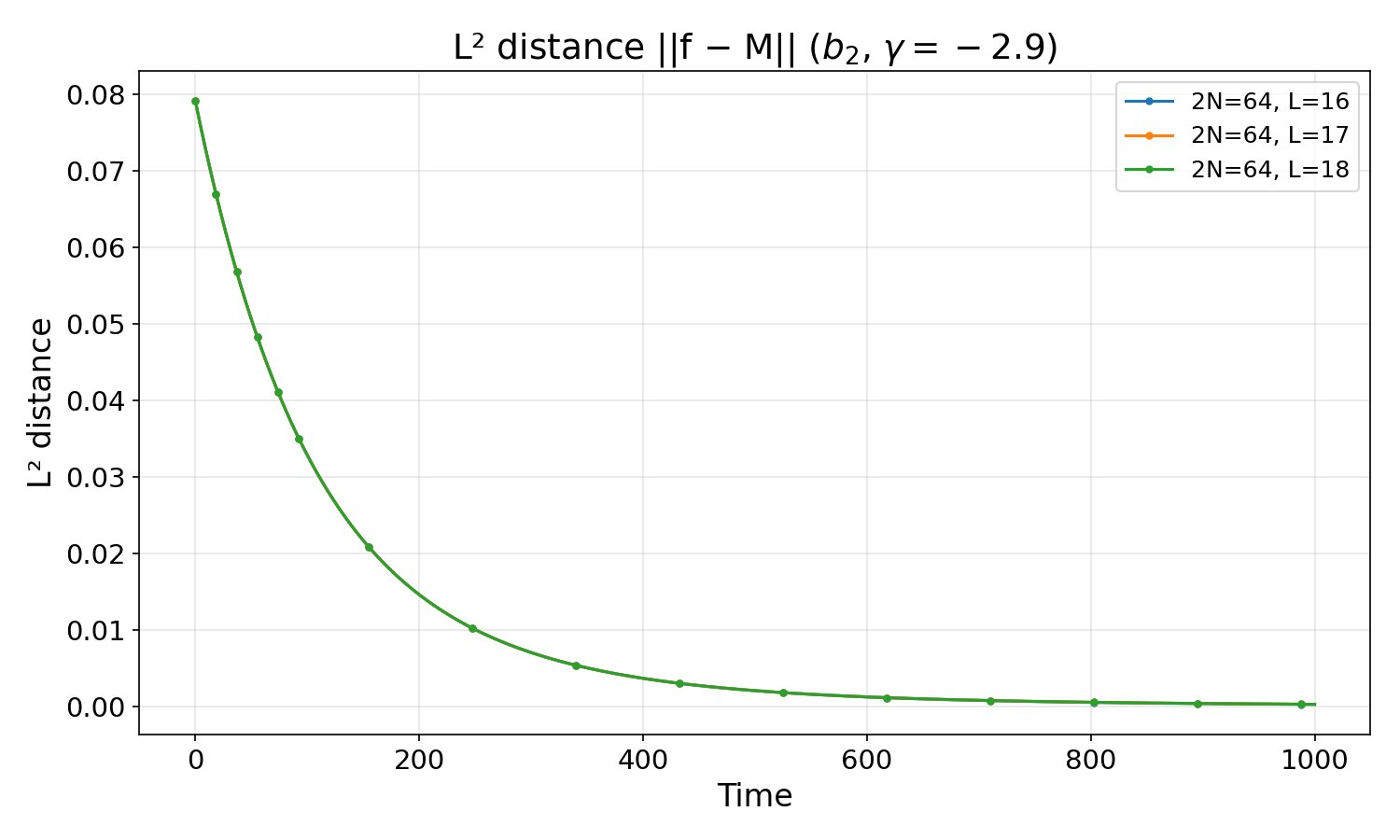}
\caption{Kernel $b_2$, $\gamma=-2.9$: entropy $H(f)$ (top left), Fisher
information $I(f)$ (top right), relative entropy
(bottom left) and
$L^2$ distance $\|f-M\|_{L^2(\cD_L)}$ (bottom right), for $2N=64$ and the
curves $L=16,17,18$.}
\label{fig:numer-rel-b2-gm29}
\end{figure}

\begin{figure}[htbp]
\centering
\includegraphics[width=0.48\textwidth]{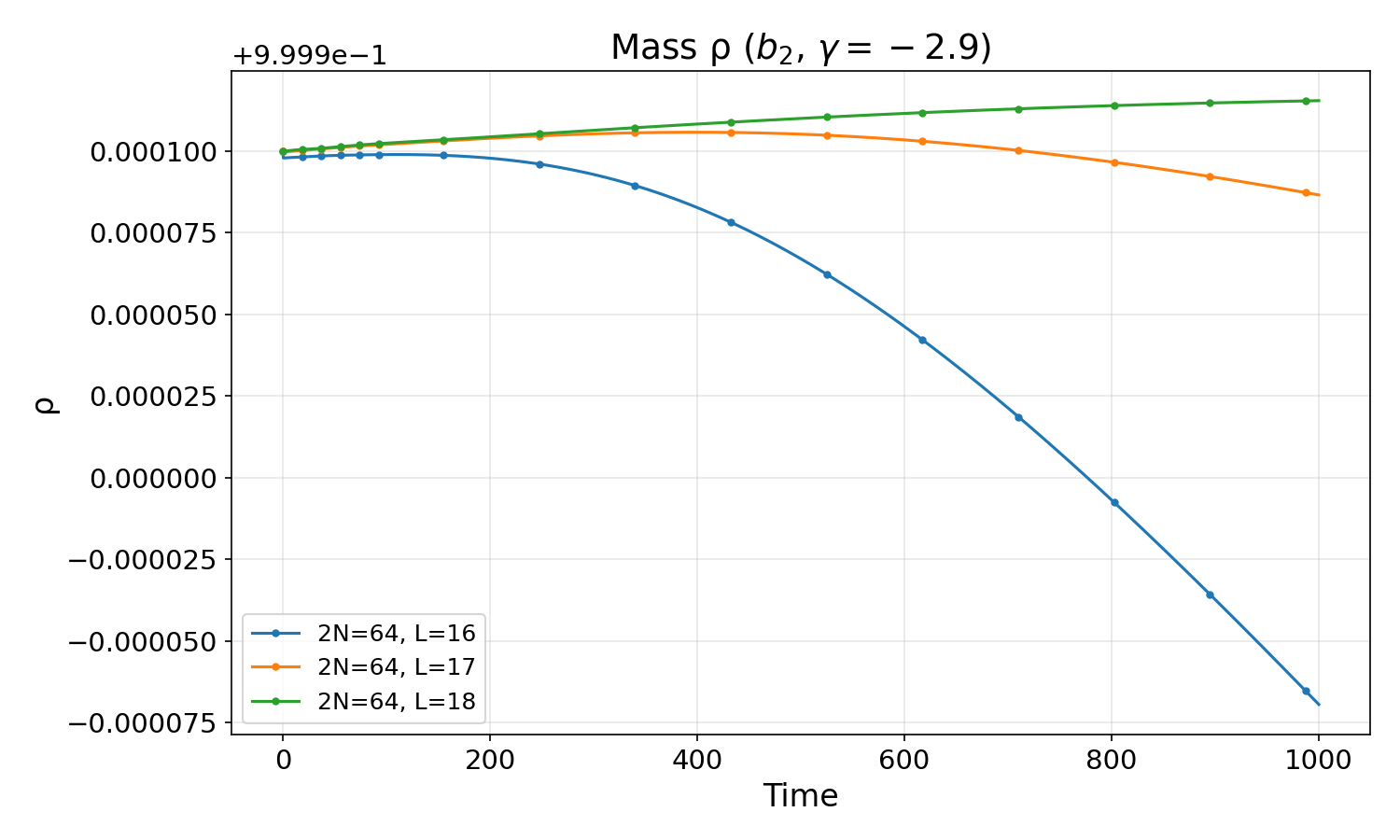}
\includegraphics[width=0.48\textwidth]{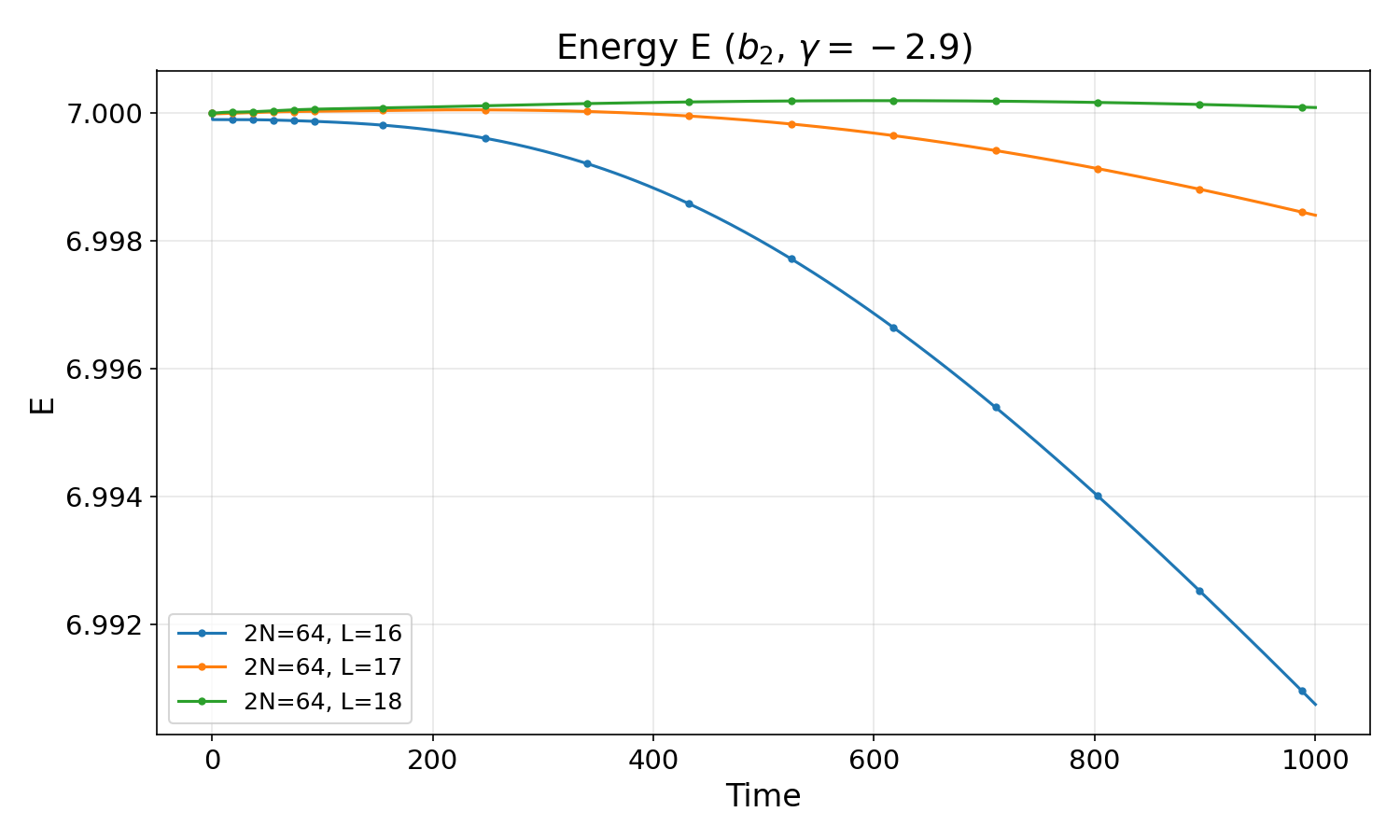}
\caption{Kernel $b_2$, $\gamma=-2.9$: mass $\rho$ (left) and energy $E$
(right), for $2N=64$ and $L=16,17,18$.}
\label{fig:numer-mass-b2-gm29}
\end{figure}

Figures~\ref{fig:numer-rel-b1-gm29} and~\ref{fig:numer-rel-b2-gm29} show
the four functionals for $b_1$ and $b_2$, and
Figures~\ref{fig:numer-mass-b1-gm29} and~\ref{fig:numer-mass-b2-gm29} the
mass and energy, for $2N=64$ and $L=16,17,18$. The approach to equilibrium is
qualitatively the same as for $\gamma=-1$, but takes place over a much longer
interval, and the two kernels again behave in the same way. For every $L$ the
entropy, the relative entropy and the $L^2$ distance decrease
over the displayed interval, and the Fisher information decreases overall. A small discrepancy remains at the
final time, and the plots do not establish an asymptotic decay rate.

As before, the late-time relative entropy is smaller for larger $L$, whereas
the final $L^2$ distance does not follow the same ordering. The mass and
energy are not exactly conserved; the defects decrease as the domain grows
and, since $M$ is fixed by the initial invariants, they contribute to the
late-time discrepancy from $M$. For this initial datum and these normalized kernels, the change of
angular profile has only a modest effect on the displayed quantities.

\subsubsection{Cross-sections}
\begin{figure}[htbp]
\centering
\includegraphics[width=0.98\textwidth]{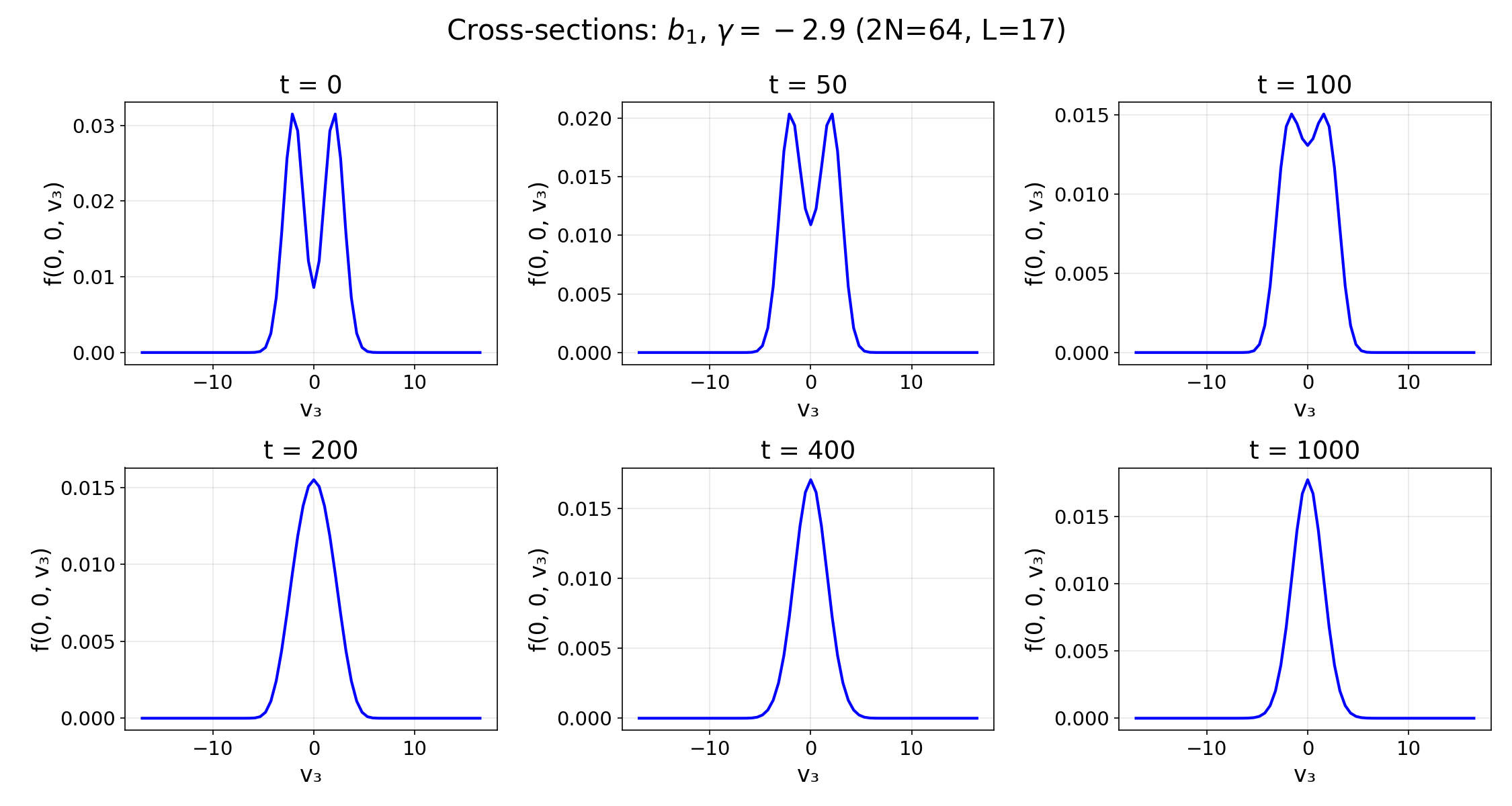}
\caption{Kernel $b_1$, $\gamma=-2.9$, $2N=64$, $L=17$: cross-sections
$f_N(t,0,0,v_3)$ at the times indicated in the panels.}
\label{fig:numer-xsec-b1-gm29}
\end{figure}

\begin{figure}[htbp]
\centering
\includegraphics[width=0.98\textwidth]{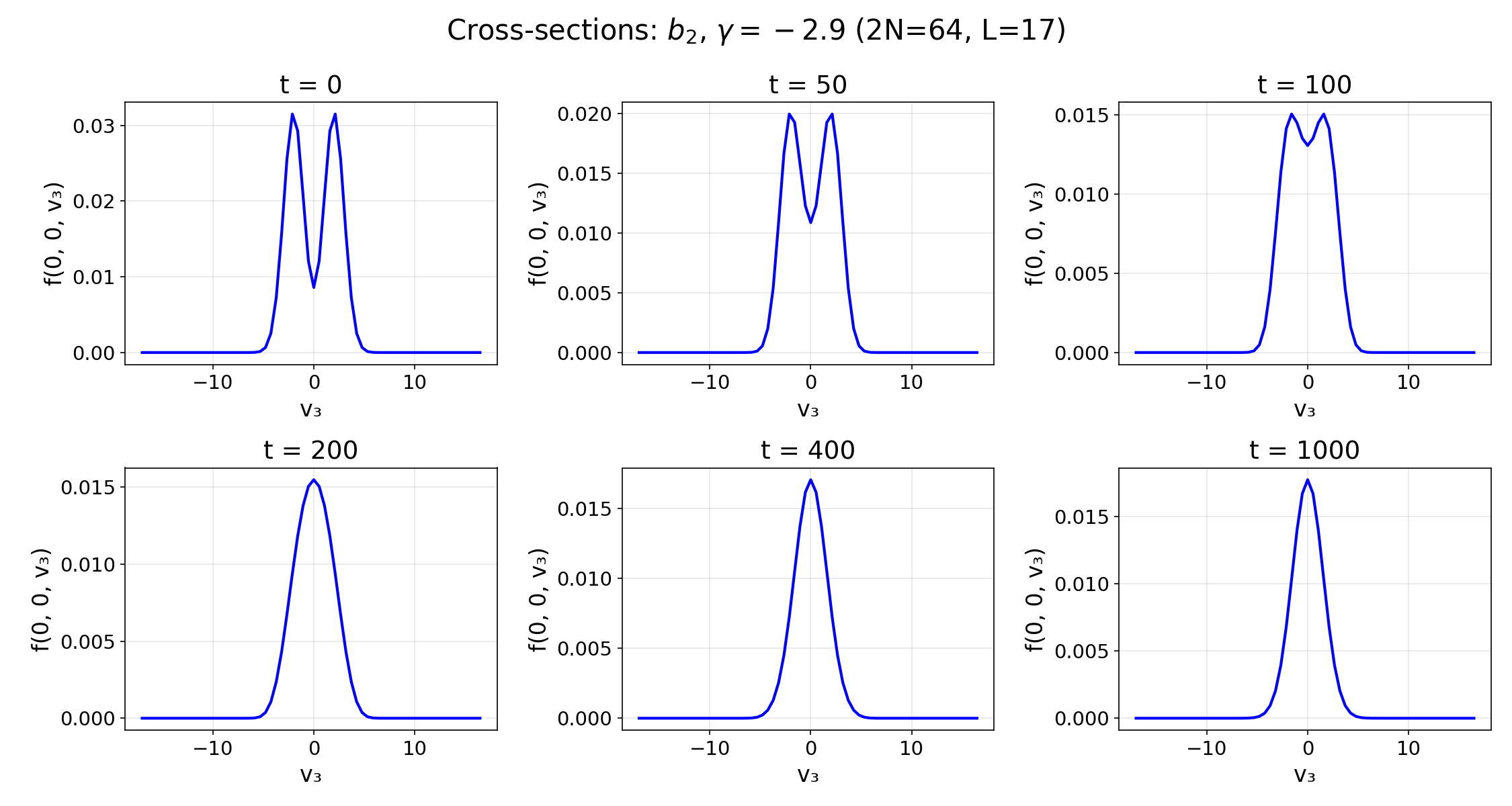}
\caption{Kernel $b_2$, $\gamma=-2.9$, $2N=64$, $L=17$: cross-sections
$f_N(t,0,0,v_3)$ at the times indicated in the panels.}
\label{fig:numer-xsec-b2-gm29}
\end{figure}

Figures~\ref{fig:numer-xsec-b1-gm29} and~\ref{fig:numer-xsec-b2-gm29}
show $f_N(t,0,0,v_3)$ at $t=0,50,100,200,400,1000$, for $2N=64$ and $L=17$.
The two peaks are still visible at $t=100$ and have merged into a single
central peak by $t=200$. The later profiles approach a Maxwellian shape.
Compared with Figures~\ref{fig:numer-xsec-b1-gm1} and
\ref{fig:numer-xsec-b2-gm1}, this transition takes place over a much longer
interval.

For the same initial datum and a fixed angular kernel, our numerical
results indicate that smaller values of $\gamma$ lead to slower relaxation
toward equilibrium over the tested parameter range. This observation is
qualitatively consistent with the convergence estimates of \cite{CHJ2024} for the inhomogeneous non-cutoff Boltzmann equation near a
global Maxwellian: for fixed polynomial velocity weights, smaller
$\gamma$ yields smaller algebraic decay exponents.

\subsection{Relation to the error estimate}\label{subsec:relation}

The bound \eqref{eq:errorEstimate} has three factors, and only its structure, not
its constants, is informative. The experiments above display two features that
are consistent with this structure. First, at fixed $N$ the error as a function
of $L$ has an interior minimum (Figures~\ref{fig:numer-b1-fixedN}
and~\ref{fig:numer-b2-fixedN}), which reflects the competition between the
velocity-truncation term $R^{-l}$ and the projection term
$R^{2k+3+\rho+|\gamma|}N^{-(1-\max\{s,\rho\})}$. Second, at fixed $L$ the error
decreases with $N$ until it saturates at a level which is lower for larger $L$;
this reflects the fact that the truncation term is independent of $N$.

Quantitatively, the observed decay is much faster than the
algebraic rates $N^{-(2s-1/2)}$ and $N^{-(1-s)}$ that
Theorem~\ref{thm:finite-stability} would predict within its range. This is expected:
the bound is not sharp in $N$, and the global statement concerns the
equilibrium-switched approximation rather than the long-time behavior of the
scheme itself. The numerical results therefore support the qualitative mechanism
behind the estimate, but they neither confirm nor contradict its thresholds.
Indeed, the purpose of these computations is to assess the performance of the
scheme, and they are not meant to be confined to the parameter range covered by
the theory.
\section*{Acknowledgement}
The work of L.-B. He was partially supported by the NSFC under grant 12141102 and New Cornerstone
Investigator Program 100001127. The research is supported by the High Performance Computing Center, Tsinghua University. 

\appendix
\renewcommand{\theequation}{\Alph{section}.\arabic{equation}}
\setcounter{equation}{0}
\section{Technical lemmas}\label{app:technical}
\setcounter{equation}{0}
\subsection{Well-posedness and regularity for the homogeneous Boltzmann equation}
This subsection collects the Fisher information estimates, local
well-posedness, moment bounds, pointwise lower bounds and entropy-production
inequality used below. The quantitative Sobolev estimate is proved in
Lemma~\ref{lem:fisher-slow-growth}.
Throughout this subsection the kernel satisfies $\mathbf{(A1)}$--$\mathbf{(A3)}$.

First we recall the spherical constant $\Lambda_b$ of \cite{ISV2026}. Let $\cB$ denote the spherical linear Boltzmann operator acting on functions $f:\S^2\to\R$,
\beq
\cB f(\sigma):=\int_{\S^2}\bigl(f(\sigma')-f(\sigma)\bigr)b(\sigma'\cdot\sigma)\,d\sigma',
\eeq
and let $\Gamma^2_{\cB,\Delta}$ be the associated iterated carr\'e du champ operator (differentiation first along the heat flow and then along the flow of $\cB$). Then $\Lambda_b\ge0$ is the largest constant such that, for every even function $f:\S^2\to(0,\infty)$,
\ben\label{eq:spherical-ineq}
\int_{\S^2}\Gamma^2_{\cB,\Delta}(\log f,\log f)\,f\,d\sigma
\ge\Lambda_b\iint_{\S^2\times\S^2}\f{(f(\sigma')-f(\sigma))^2}{f(\sigma')+f(\sigma)}\,b(\sigma'\cdot\sigma)\,d\sigma'\,d\sigma.
\een

\begin{thm}\label{thm:app-ISV}
(i) (Fisher information monotonicity, \cite[Theorem~1.2]{ISV2026}) If $|\gamma|\le2\sqrt{\Lambda_b}$, then along the smooth solutions considered in that theorem the Fisher information
\beq
I(f):=4\int_{\R^3}|\na\sqrt f\,|^2\,dv
\eeq
is non-increasing in $t$, and consequently $\|f(t)\|_{L^3}\ls I(f(t))\le I(f(\tau))$ for all $t\ge\tau>0$ (by the Sobolev embedding $\|\sqrt f\|_{L^6}\ls\|\na\sqrt f\|_{L^2}$ in $\R^3$).

(ii) (Finite Fisher information, \cite[Lemma~2.3]{ISV2026}) If
$\varepsilon>0$ and $g\in H^2_{3/2+\varepsilon}(\R^3)$ is nonnegative, then
\beq
 I(g)\le C_\varepsilon\|g\|_{H^2_{3/2+\varepsilon}}<\infty.
\eeq
Only these Fisher-information statements are used here, not the global
existence theorem of that paper.
\end{thm}

\begin{thm}[Local well-posedness, {\cite[Theorem~1.1(2) and estimate~(3)]{He2012}}]
\label{thm:app-He2012}
Let $0<s<1$, $\gamma\le2$ and $-1<\gamma+2s<0$.
Suppose $B=|v-v_*|^\gamma b(\cos\theta)$ is supported on
$0\le\theta\le\pi/2$ and satisfies
\beq
K\theta^{-1-2s}\le\sin\theta\,b(\cos\theta)
\le K^{-1}\theta^{-1-2s},\qquad 0<\theta\le\pi/2,
\eeq
for some $K>0$. For each integer $N\ge3$, there is a moment threshold
$\psi(N)$ such that, if $q\ge\psi(N)$ and
$0\le f_0\in L^1_q(\R^3)\cap H^N(\R^3)$, then there is a time $T>0$,
depending on $\|f_0\|_{L^1_q}$ and $\|f_0\|_{L^\infty}$,
and a unique local solution $f\ge0$ of \eqref{eq:Boltzmann}, with $f(0)=f_0$, such that
\beq
f\in C([0,T];H^N)\cap L^\infty([0,T];L^1_q\cap L\log L),
\qquad f\langle v\rangle^q\in C([0,T];\mathcal D'(\R^3)).
\eeq
For $t\in[0,T)$,
\beq
\|f(t)\|_{H^N}+\|f\|_{L^2([0,t];H^{N+s}_{\gamma/2})}
\ls C\bigl(t,\|f_0\|_{L^1_q},\|f_0\|_{H^N}\bigr).
\eeq
\end{thm}

Here $N$ denotes the Sobolev order and $\psi(N)$ the moment threshold;
an explicit formula for $\psi(N)$ is not needed below.
The weighted Sobolev spaces are defined as in \eqref{eq:defHml}.

For a fixed kernel and fixed $N$ and $q$, the local construction in
\cite[Lemma~4.1 and Lemma~4.2(3)]{He2012} gives a common positive existence
time when $\|f_0\|_{L^1_q}$ and $\|f_0\|_{L^\infty}$ are bounded.
Since $H^N(\R^3)\hookrightarrow L^\infty(\R^3)$ for $N\ge3$, the same
conclusion holds on bounded subsets of $L^1_q\cap H^N$.

We use this theorem with $N=3$, together with the kinetic-regularized
construction and uniform collision estimates in Sections~3--4 of
\cite{He2012}. Propagation of weighted regularity and local smoothing
are proved in Lemma~\ref{lem:initial-weighted-regularity}; that proof
does not use the smoothing part of He's theorem.

\begin{thm}[Linear moment growth]
\label{thm:app-CCL}
Let $-3<\gamma<0$, $q>2$, and let $f$ be a normalized entropy-class
weak solution on its interval of existence $[0,T)$, with
$f_0\in L^1_q\cap L\log L$. If
\beq
B(z,\sigma)>0\quad\hbox{a.e.},\qquad
A_*\langle z\rangle^\gamma
\le\int_{\S^2}B(z,\sigma)\sin^2\phi\,d\sigma
\le A^*|z|^\gamma,
\eeq
then
\ben\label{eq:app-linear-moment}
\|f(t)\|_{L^1_q}\le C_q(1+t),\qquad 0\le t<T.
\een
Here $C_q$ depends on $q,\gamma,A_*,A^*$, the initial moment and
initial entropy, but not on $T$.
\end{thm}

The proof of \cite[Theorem~1(I)]{CCL2009} in Section~4 uses only the
weak formulation and entropy inequality up to the time of evaluation.
The estimate therefore holds on any existing interval, without assuming
global existence. By Remark~\ref{rmk:hemisphere}, we apply this result to the same solution
with the original inverse power-law kernel: $b_{\mathrm{IPL}}(\cos\phi)>0$
for $0<\phi\le\pi$, the angular integral
$\int_{\S^2}b_{\mathrm{IPL}}(\cos\phi)\sin^2\phi\,d\sigma$ is finite
and strictly positive by $\mathbf{(A2)}$ and $s<1$, and
$|z|^\gamma\ge\langle z\rangle^\gamma$ since $\gamma<0$.

\begin{thm}[He--Ji--Shao lower bound]
\label{thm:app-HJS}
Assume $-3<\gamma<0$, $0<s<1$ and $\gamma+2s>-1$, with the
angular bounds of $\mathbf{(A2)}$.
Let $f$ be a nonnegative homogeneous mild solution on $[0,\infty)$,
normalized to mass one, momentum zero and energy three. Put
$\mu(v)=(2\pi)^{-3/2}e^{-|v|^2/2}$, and suppose
\beq
\sup_{t\ge0}H(f(t)\mid\mu)<\infty,
\qquad
\|f(t)\|_{W^{2,\infty}}+\|f(t)\|_{L^p}
\le A(1+t)^\varepsilon,
\eeq
where $A<\infty$, $0\le\varepsilon\le1$ and
$p>3/(3+\gamma)$. For every $0<\tau_0<1$ and
\beq
K>\frac{2\log(2/(1-s))}{\log2},
\eeq
there are constants $c,C>0$, independent of $t,v$, such that
\ben\label{eq:app-HJS-lower}
\begin{aligned}
f(t,v)&\ge c\exp\left[-C(1+t)^{\varepsilon A_{\gamma,s,K}}
                    (1+|v|^K)\right],\qquad t>\tau_0,\\
A_{\gamma,s,K}&=\frac{1+(4+\gamma)s}{1-s}+K.
\end{aligned}
\een
The constants may depend on the kernel, $p,A,\tau_0,K$ and the
hydrodynamic bounds. The same assertion applies after a fixed positive
time translation.
\end{thm}

The stated homogeneous lower bound follows from
\cite[Theorem~1.2]{HJS2021} and its proof, with $\nu=2s$ and a
positive prefactor $c$.
By Remark~\ref{rmk:hemisphere}, we use the original kernel
$b_{\mathrm{IPL}}$ when applying this result. The angular assumptions
in that theorem are stated asymptotically near zero. Its proof requires
truncated angular-integral estimates and a positive lower bound on
$[\pi/4,3\pi/4]$, both of which follow from $\mathbf{(A2)}$ for
$b_{\mathrm{IPL}}$.
Retaining the fixed factor $A$ in the regularity estimates changes
only $c,C$, not the time exponent. The entropy hypothesis above
also bounds $\int f|\log f|$ by the mass--energy bound and hence
provides the hydrodynamic entropy control used in that proof.
For the positive-time smooth solutions considered here, the
angularly truncated Duhamel formula gives the required mild formulation.

\begin{thm}[Villani's superquadratic entropy inequality]
\label{thm:app-Villani}
Let $f\ge0$ have mass one, momentum zero, energy three and finite
entropy. Define
\beq
\begin{aligned}
\mathcal E_f(v,v_*,\sigma)
&=(f'f_*'-ff_*)\log\frac{f'f_*'}{ff_*},\\
D_2(f)&=\frac14\int_{\R^3\times\R^3\times\S^2}
 (1+|v-v_*|^2)\mathcal E_f\,d\sigma\,dv_*\,dv,\\
T^{\max}(f)&=\max_{e\in\S^2}\int_{\R^3}(v\cdot e)^2 f(v)\,dv.
\end{aligned}
\eeq
Then
\ben\label{eq:app-Villani}
D_2(f)\ge\frac{|\S^2|}{28}\bigl(3-T^{\max}(f)\bigr)
 H(f\mid\mu).
\een
This is \cite[Theorem~2.1]{Villani2003}, in the normalization
explicitly recorded in \cite[Lemma~7.3]{CCL2009}.
In particular, $H(f\mid\mu)\le H_0$ implies
$D_2(f)\ge c(H_0)H(f\mid\mu)$ for some $c(H_0)>0$.
\end{thm}

For completeness, the last assertion follows directly from the
covariance matrix $\Sigma=\int v\otimes v\,f(v)\,dv$.
Comparison with the centered Gaussian of covariance $\Sigma$ gives
$H(f\mid\mu)\ge-\frac12\log\det\Sigma$.
Since $\operatorname{tr}\Sigma=3$, its least eigenvalue satisfies
$\lambda_{\min}(\Sigma)\ge\frac49e^{-2H_0}$; hence
\beq
3-T^{\max}(f)\ge2\lambda_{\min}(\Sigma)
\ge\frac89e^{-2H_0}>0.
\eeq

The angular measure in $D_2$ is the finite measure $d\sigma$, not
the non-integrable measure $b(\cos\phi)d\sigma$. In particular, if
\beq
\mathcal T_R(f):=\frac14\int_{|v-v_*|>R}
 (1+|v-v_*|^2)\mathcal E_f\,d\sigma\,dv_*\,dv,
\eeq
then, with $b_*:=\inf_{0<\theta\le\pi}b_{\mathrm{IPL}}(\cos\theta)
\ge C^{-1}\pi^{-2-2s}>0$ by $\mathbf{(A2)}$, Remark~\ref{rmk:hemisphere}
gives $D(f)=D_{\mathrm{IPL}}(f)$. Thus, for $R\ge1$ and $D_2(f)<\infty$,
\ben\label{eq:app-entropy-comparison}
D(f)\ge\frac{b_*}{2}R^{-(2-\gamma)}
             \bigl(D_2(f)-\mathcal T_R(f)\bigr).
\een
Indeed, on $|v-v_*|\le R$ one has
$|v-v_*|^\gamma\ge R^\gamma(1+|v-v_*|^2)/(1+R^2)$,
and $\mathcal E_f\ge0$.

\subsection{Weighted Sobolev spaces}

\begin{lem}[\cite{HE18}, Lemma~5.2 and Remark~5.1]\label{thm:Dml}
	Let $s, r \in \mathbb{R}$ and $a(v), b(\xi) \in C^{\infty}$ satisfy for any $\alpha \in \mathbb{Z}_{+}^3$,
	\beq
	\left|D_v^\alpha a(v)\right| \leq C_{1, \alpha}\langle v\rangle^{r-|\alpha|}, \quad\left|D_{\xi}^\alpha b(\xi)\right| \leq C_{2, \alpha}\langle\xi\rangle^{s-|\alpha|}, 
	\eeq
		for constants $C_{1, \alpha}, C_{2, \alpha}$. Then there exists a constant $C$ depending only on $s$, $r$, and finitely many of the constants $C_{1, \alpha}$ and $C_{2, \alpha}$ such that for any $f \in \mathscr{S}\left(\mathbb{R}^3\right)$,
	\beq
		\|a(v) b(D) f\|_{L^2} \leq C\left\|\langle D\rangle^s\langle v\rangle^r f\right\|_{L^2}, \quad\|b(D) a(v) f\|_{L^2} \leq C\left\|\langle v\rangle^r\langle D\rangle^s f\right\|_{L^2} .
	\eeq
		
		As a direct consequence, we get that, for any $m,l \in\R$,
		\ben\label{eq:Dmvl}
		\left\|\langle D\rangle^m\langle v\rangle^l f\right\|_{L^2} \sim\left\|\langle v\rangle^l\langle D\rangle^m f\right\|_{L^2} \sim\|f\|_{H_l^m}.\een
\end{lem}

\begin{lem}[\cite{FGH}, Lemma~B.2]\label{thm:interpolationSobolev}
Let $m,l\in\R$ and $\theta\in(0,1)$ be such that $m=m_1\theta+m_2(1-\theta)$, $l=l_1\theta+l_2(1-\theta)$. Then we have
\ben
\label{eq:interpolationSobolev}
\|f\|_{H^m_l} \;\ls\; \Hab{f}{m_1}{l_1}^{\theta}\;\Hab{f}{m_2}{l_2}^{1-\theta}.
\een
\end{lem}
\begin{lem}[\cite{HE18}, Lemma~5.7]\label{thm:fs2}  Suppose $f \in H_s^s\left(\mathbb{R}^3\right)$ with $s \geq 0$. Then
\ben
\label{eq:h1s}
  \left\|\left(-\Delta_{\mathbb{S}^2}\right)^{s / 2} f\right\|_{L^2} \ls\|f\|_{H_s^s}.\een
 As a result, we have \ben \label{eq:h1s2}
\|f\|_{H^s_{\gamma/2}}\ls \|f\|_{\HsA}\ls \|f\|_{H^s_{\gamma/2+s}},
\een
where the space $\HsA$ is defined in \eqref{eq:defhsA}.
\end{lem}

\subsection{Comparison of periodic and whole-space Sobolev norms}
\label{app:sobolev-comparison}

In this subsection $f$ is a function on the periodic cell $\cD_L$, $E_0f$
denotes its extension by zero to $\R^3$, and $f_{per}$ its $2L$-periodic
extension. The periodic norm is the Fourier-series norm \eqref{eq:Hda},
whereas the whole-space norm is the Bessel-potential norm of
\eqref{eq:defHml}; by Plancherel its square equals
$(2\pi)^{-3}\int_{\R^3}(1+|\xi|^2)^s|\widehat{E_0f}(\xi)|^2\,d\xi$. Neither
norm is identified with the other a priori.

\begin{lem}[Periodic and whole-space norms on an interior support]\label{lem:app-sobolev-comparison}
Let $R\ge1$ and $L=(3+\sqrt2)R/2$. For every $s\ge0$ there is a constant
$C_s\ge1$, independent of $R$ and $L$, such that for every $f\in L^2(\cD_L)$
with
\begin{equation}\label{eq:app-sobcmp-support}
 \operatorname{supp}f\subset\overline{B(0,R)}
\end{equation}
one has
\begin{equation}\label{eq:app-sobcmp-membership}
 f\in H^s_{per}(\cD_L)\quad\Longleftrightarrow\quad E_0f\in H^s(\R^3),
\end{equation}
and, whenever these equivalent conditions hold,
\begin{equation}\label{eq:app-sobcmp-equivalence}
 C_s^{-1}\|f\|_{H^s_{per}(\cD_L)}
 \le\|E_0f\|_{H^s(\R^3)}
 \le C_s\|f\|_{H^s_{per}(\cD_L)}.
\end{equation}
If $s=m$ is a nonnegative integer, then
\begin{equation}\label{eq:app-sobcmp-integer}
 \|E_0f\|_{H^m(\R^3)}=\|f\|_{H^m_{per}}.
\end{equation}
For an arbitrary compact set $K\Subset\cD_L$, the same conclusions hold for
$f$ supported in $K$, with constants depending only on $s$, $L$ and $K$.
\end{lem}

\begin{proof}
We first record the integer-order identities. Since
$(1+|\xi|^2)^m=\sum_{|\alpha|\le m}\binom{m}{\alpha}\xi^{2\alpha}$, Plancherel's identity gives
\ben\label{eq:app-sobcmp-der}
 \|U\|_{H^m(\R^3)}^2
 =\sum_{|\alpha|\le m}\binom{m}{\alpha}\|\pa^\alpha U\|_{L^2(\R^3)}^2,
\quad \|u\|_{H^m_{per}(\cD_L)}^2
 =\sum_{|\alpha|\le m}\binom{m}{\alpha}\|\pa^\alpha u\|_{L^2(\cD_L)}^2.
\een
Hence the constants relating these norms to the sums of the $L^2$ norms of
the derivatives of order at most $m$ depend only on $m$.

Define, initially on smooth functions,
\ben
J_Ru:=\psi^{2R}u_{per}\ \ \text{on }\R^3,
\qquad
K_RU:=\sum_{n\in\Z^3}(\psi^{2R}U)(\cdot+2Ln)\ \ \text{on }\cD_L.
\een
By \eqref{eq:psidef}, $\psi^{2R}=1$ on $\overline{B(0,R)}$ and
$\operatorname{supp}\psi^{2R}\subset B(0,2R)\Subset\cD_L$; moreover
$|\pa^\alpha\psi^{2R}|\ls R^{-|\alpha|}\le1$ for every multi-index $\alpha$,
because $R\ge1$. Only the term $n=0$ contributes to $K_RU$ on $\cD_L$, and
both products vanish in a neighborhood of $\pa\cD_L$, so differentiating
produces no boundary distributions. Leibniz's rule therefore yields,
for every integer $m\ge0$,
\begin{equation}\label{eq:app-sobcmp-integer-bounds}
 \|J_Ru\|_{H^m(\R^3)}\ls\|u\|_{H^m_{per}(\cD_L)},
 \qquad
 \|K_RU\|_{H^m_{per}(\cD_L)}\ls\|U\|_{H^m(\R^3)},
\end{equation}
with constants independent of $R$ and $L$. By density, $J_R$ and $K_R$
extend to bounded operators between the corresponding integer-order spaces.

For $0<\theta<1$, the Fourier definitions give the isometric complex
interpolation identities
\ben
[H^m(\R^3),H^{m+1}(\R^3)]_\theta=H^{m+\theta}(\R^3),
\qquad
[H^m_{per}(\cD_L),H^{m+1}_{per}(\cD_L)]_\theta=H^{m+\theta}_{per}(\cD_L).
\een
Both scales are identified with weighted $L^2$- and $\ell^2$-spaces, and
interpolation multiplies the weights with the exponents $1-\theta$ and
$\theta$.
Interpolating \eqref{eq:app-sobcmp-integer-bounds} at the orders $m$ and
$m+1$ therefore gives, for every $s=m+\theta\ge0$,
\begin{equation}\label{eq:app-sobcmp-real-bounds}
 \|J_Ru\|_{H^s(\R^3)}\ls\|u\|_{H^s_{per}(\cD_L)},
 \qquad
 \|K_RU\|_{H^s_{per}(\cD_L)}\ls\|U\|_{H^s(\R^3)},
\end{equation}
where the constants are obtained by interpolating those in
\eqref{eq:app-sobcmp-integer-bounds} and hence are again independent of $R$
and $L$.

If \eqref{eq:app-sobcmp-support} holds, then $J_Rf=E_0f$ and
$K_R(E_0f)=f$; combined with \eqref{eq:app-sobcmp-real-bounds}, this proves
\eqref{eq:app-sobcmp-membership} and \eqref{eq:app-sobcmp-equivalence}. At an
integer order $m$, the function $f$ vanishes in a neighborhood of
$\pa\cD_L$, so each distributional derivative $\pa^\alpha E_0f$ with
$|\alpha|\le m$ is the zero extension of $\pa^\alpha f$ and has the same
$L^2$ norm; then \eqref{eq:app-sobcmp-der} gives \eqref{eq:app-sobcmp-integer}.

For a compact set $K\Subset\cD_L$, the same argument applies with $\psi^{2R}$
replaced by a fixed cutoff $\chi\in C_c^\infty(\cD_L)$ equal to one near $K$.
The constants then depend on $s$, $L$ and the distance from $K$ to
$\pa\cD_L$, but not on $f$.
\end{proof}

\subsection{Weighted periodic Fourier multipliers}
\label{app:weighted-multipliers}We extend the equivalence in Lemma~\ref{thm:Dml} to periodic Fourier multipliers.

\begin{lem}\label{lem:app-weighted-multiplier}
Let $R\ge1$, $L=(3+\sqrt2)R/2$, and let $m_k$ be the periodic weight
defined in \eqref{eq:mkdef}, with $k\in\R$. Suppose that
$a\in C^\infty(\R^3)$ satisfies
\[
 |\partial_\xi^\alpha a(\xi)|
 \le C_\alpha\langle\xi\rangle^{-|\alpha|},\qquad \xi\in\R^3,
\]
for every multi-index $\alpha$. Define the periodic multiplier $T_{a,L}$ by
\[
 \widehat{T_{a,L}u}(n)=a(\pi n/L)\widehat u(n),\qquad n\in\Z^3.
\]
There exist an integer $J=J(k)\ge0$ and a constant $C_k$ such that, with
\[
 \mathfrak a_J(a):=\max_{|\alpha|\le J}
 \sup_{\xi\in\R^3}\langle\xi\rangle^{|\alpha|}
 |\partial_\xi^\alpha a(\xi)|,
\]
one has
\begin{equation}\label{eq:app-weighted-multiplier}
 \|m_kT_{a,L}u\|_{L^2(\cD_L)}
 \le C_k\mathfrak a_J(a)\|m_ku\|_{L^2(\cD_L)},
\end{equation}
where $J$ and $C_k$ are independent of $R,L,a$. Moreover, for the
periodic Bessel multiplier $\Lambda$ of Lemma~\ref{lem:weighted-estimates},
\begin{equation}\label{eq:app-fractional-commutator}
 \|[\Lambda^\sigma,m_k]u\|_{L^2(\cD_L)}
 \le C_{\sigma,k}\|m_ku\|_{L^2(\cD_L)},
 \qquad 0<\sigma<1,
\end{equation}
for smooth periodic $u$, with $C_{\sigma,k}$ independent of $R,L$.
\end{lem}

\begin{proof}
Extend all periodic functions to $\R^3$ and write $w=m_k=m_1^k$.
By the definition of the weight, $m_1\ge1$ and
$\|\nabla m_1\|_\infty\le C$ uniformly in $R,L$. Hence
$m_1(x)\le m_1(y)+C|x-y|\le m_1(y)(1+C|x-y|)$.
Interchanging $x$ and $y$ gives, for every real $k$,
\[
 \frac{w(x)}{w(y)}\le C_k\langle x-y\rangle^{|k|}.
\]
Moreover, $|\nabla\log w|=|k|\,|\nabla m_1|/m_1\le C_k$.
The mean value theorem therefore gives
$|w(x)/w(x-z)-1|\le C_k|z|$ when $|z|\le1$.
Combining this with the preceding ratio bound for $|z|>1$, we obtain
\[
 \left|\frac{w(x)}{w(x-z)}-1\right|
 \le C_k|z|\langle z\rangle^{|k|}.
\]

We use a dyadic Littlewood--Paley decomposition. Choose a fixed radial function $\eta\in C_c^\infty(\R^3)$, nonincreasing
in $|\xi|$, such that $0\le\eta\le1$, $\eta=1$ on $|\xi|\le1$,
and $\eta=0$ on $|\xi|\ge2$. Define
\[
 \chi_0(\xi)=\eta(\xi),\qquad
 \chi_j(\xi)=\eta(2^{-j}\xi)-\eta(2^{1-j}\xi),\quad j\ge1.
\]
Then $\chi_j\ge0$, and telescoping gives
\[
 \sum_{j=0}^N\chi_j(\xi)=\eta(2^{-N}\xi),\qquad
 \sum_{j=0}^\infty\chi_j(\xi)=1.
\]
For $j\ge1$, $\chi_j$ is supported in
$2^{j-1}\le|\xi|\le2^{j+1}$ and satisfies
$|\partial^\alpha\chi_j|\le C_\alpha2^{-j|\alpha|}$.
Put $a_j=a\chi_j$, $T_j=T_{a_j,L}$, and $K_j=\mathcal{F}^{-1}a_j$ by
\[
 K_j(z)=\frac{1}{(2\pi)^3}\int_{\R^3}e^{iz\cdot\xi}a_j(\xi)\,d\xi.
\]

We first estimate these kernels. Choose an integer $q$ such that
$2q>|k|+4$ and set $J=2q$. For $j\ge1$, let
\[
 b_j(\zeta)=a(2^j\zeta)\bigl(\eta(\zeta)-\eta(2\zeta)\bigr),
 \qquad b_0(\zeta)=a(\zeta)\eta(\zeta).
\]
The functions $b_j$, $j\ge1$, are supported in the fixed annulus
$1/2\le|\zeta|\le2$. On this annulus, the symbol bounds give
\[
 |\partial_\zeta^\alpha[a(2^j\zeta)]|
 =2^{j|\alpha|}|(\partial^\alpha a)(2^j\zeta)|
 \le C_\alpha\mathfrak a_J(a),\qquad |\alpha|\le J.
\]
Leibniz's rule thus yields
$\|\partial^\alpha b_j\|_{L^1(\R^3)}\le C_J\mathfrak a_J(a)$
for $|\alpha|\le J$, uniformly in $j\ge0$; the case $j=0$ follows
directly from its fixed compact support. Changing variables and then
integrating by parts gives
\[
 \begin{aligned}
 K_j(z)=\frac{2^{3j}}{(2\pi)^3}
   \int_{\R^3}e^{i2^jz\cdot\zeta}b_j(\zeta)\,d\zeta=\frac{2^{3j}(1+2^{2j}|z|^2)^{-q}}{(2\pi)^3}
   \int_{\R^3}e^{i2^jz\cdot\zeta}(1-\Delta_\zeta)^q b_j(\zeta)\,d\zeta.
 \end{aligned}
\]
Consequently,
\[
 |K_j(z)|\le C_k\mathfrak a_J(a)\,
       2^{3j}(1+2^j|z|)^{-2q},\qquad j\ge0.
\]

To identify the periodic operator, first take a trigonometric polynomial
$u$. Inserting its Fourier series with the normalization
\eqref{eq:Ffk}, we find
\[
 \begin{aligned}
 \int_{\R^3}K_j(z)u(x-z)\,dz
 &=\frac{1}{(2L)^3}\sum_{n\in\Z^3}\widehat u(n)e^{i\pi n\cdot x/L}
   \int_{\R^3}K_j(z)e^{-i\pi n\cdot z/L}\,dz\\
 &=\frac{1}{(2L)^3}\sum_{n\in\Z^3}
   a_j(\pi n/L)\widehat u(n)e^{i\pi n\cdot x/L}
 =T_j u(x).
 \end{aligned}
\]
Since $K_j\in L^1(\R^3)$, Minkowski's inequality and density extend
this identity to all periodic $u\in L^2(\cD_L)$.
In particular,
\[
 (wT_jw^{-1}-T_j)u(x)
 =\int_{\R^3}K_j(z)
   \left(\frac{w(x)}{w(x-z)}-1\right)u(x-z)\,dz.
\]
The periodic extension satisfies
$\|u(\cdot-z)\|_{L^2(\cD_L)}=\|u\|_{L^2(\cD_L)}$ for every
$z\in\R^3$. Therefore,
\[
 \begin{aligned}
 &\|wT_jw^{-1}-T_j\|_{L^2\to L^2}
 \le C_k\int_{\R^3}|K_j(z)|\,|z|\langle z\rangle^{|k|}\,dz\\
 &\le C_k\mathfrak a_J(a)\,2^{-j}
   \int_{\R^3}(1+|y|)^{-2q}|y|\langle2^{-j}y\rangle^{|k|}\,dy\le C_k\mathfrak a_J(a)\,2^{-j},
 \end{aligned}
\]
where we used $y=2^jz$, $\langle2^{-j}y\rangle\le\langle y\rangle$,
and $2q>|k|+4$ in the last two steps.

Let $S_N=\sum_{j=0}^N T_j$. Its symbol is
$a(\xi)\eta(2^{-N}\xi)$, so Parseval's identity gives
$\|S_N\|_{L^2\to L^2}\le\|a\|_\infty$ and
$S_Nu\to T_{a,L}u$ in $L^2$ for every $u\in L^2$.
Moreover,
\[
 \begin{aligned}
 \|wS_Nw^{-1}u\|_2
 &\le\|S_Nu\|_2
   +\sum_{j=0}^N\|(wT_jw^{-1}-T_j)u\|_2\le C_k\mathfrak a_J(a)\|u\|_2.
 \end{aligned}
\]
For each fixed $R$, multiplication by $w$ and by $w^{-1}$ is bounded
on $L^2$, so we may let $N\to\infty$ in this estimate. Replacing
$u$ by $wu$ then proves \eqref{eq:app-weighted-multiplier}, with a
constant independent of $R,L$.

Finally, let $a_\sigma(\xi)=\langle\xi\rangle^\sigma$, where
$0<\sigma<1$. Its derivatives satisfy
$|\partial^\alpha a_\sigma(\xi)|\le
C_{\alpha,\sigma}\langle\xi\rangle^{\sigma-|\alpha|}$.
Repeating the kernel calculation for $a_\sigma\chi_j$ gives
\[
 |K_j^\sigma(z)|\le C_{\sigma,k}\,
 2^{j(3+\sigma)}(1+2^j|z|)^{-2q},
\]
where $K_j^\sigma$ is the inverse Fourier transform of
$a_\sigma\chi_j$ with the same normalization as above. The preceding
weighted estimate consequently becomes
\[
 \|wT_{a_\sigma\chi_j,L}w^{-1}-T_{a_\sigma\chi_j,L}\|_{L^2\to L^2}
 \le C_{\sigma,k}2^{-j(1-\sigma)}.
\]
For smooth periodic $u$, the dyadic sums applied to $u$ and $wu$
converge in $L^2$ to $\Lambda^\sigma u$ and $\Lambda^\sigma(wu)$,
respectively. Applying the last estimate to $wu$ and summing, we obtain
\[
 \|w\Lambda^\sigma u-\Lambda^\sigma(wu)\|_2
 \le C_{\sigma,k}\sum_{j=0}^\infty2^{-j(1-\sigma)}\|wu\|_2
 \le C_{\sigma,k}\|wu\|_2,
\]
which is \eqref{eq:app-fractional-commutator}.
\end{proof}

\section{Computation of the kernel modes \texorpdfstring{$\beta(l,m)$}{beta(l,m)}}\label{app:beta}
\setcounter{equation}{0}

This appendix records the formulas and the numerical algorithm used to
evaluate the kernel modes $\beta(l,m)$ of Section~\ref{sec:Qp}. Only the
two profiles $b_1$ and $b_2$ introduced below enter the procedure and the
tables. All values in these tables are obtained by direct computation.
The error assessment below is empirical.

\subsection{Preliminaries and notation}\label{app:prelim}

If $l=m$, then $\beta(l,l)=0$. For $l,m\in\Z^3$ with $l\ne m$,
\eqref{eq:betalm_gnew} gives
\ben\label{eq:A-beta}
\beta(l,m)=C_0\int_{\S^2} b\rr{\f{l-m}{|l-m|}\cdot\si}\big(g(A)-g(B)\big)\,d\si,
\qquad
C_0=4\pi\rr{\f{2L}{\pi}}^{\ga+3},
\een
where, with $\lambda=R/L=\f{2}{3+\sqrt2}$ as in Section~\ref{sec:Qp},
\ben\label{eq:A-ABg}
A=\big|(l+m)+|l-m|\,\si\big|,\quad B=2|l|,
\quad
g(x)=\int_0^{\lambda\pi}\rho^{2+\ga}\sinc(\rho x)\,d\rho
=x^{-(3+\ga)}\int_0^{\lambda\pi x}\rho^{1+\ga}\sin\rho\,d\rho .
\een
We introduce the orthogonal basis $\{e_1,e_2,e_3\}$ of Section~\ref{sec:Qp} and the polar representation
$\si=\cos\th\,e_1+\sin\th\cos\vf\,e_2+\sin\th\sin\vf\,e_3$, so that, by \eqref{eq:A2-B2-gamma0},
\ben\label{eq:A-A2}
A^2(\th,\vf)=P(\th)+Q(\th)\cos\vf,\quad
P(\th)=2(|l|^2+|m|^2)+2(|l|^2-|m|^2)\cos\th,\quad
Q(\th)=4|l\times m|\sin\th,
\een
and $B^2=4|l|^2$. It follows that
\ben\label{eq:A-polar}
\beta(l,m)=C_0\int_0^\pi w(\th)\,\Big(\cI_\vf\big(P(\th),Q(\th)\big)-2\pi g(B)\Big)\,d\th,
\qquad
w(\th):=b(\cos\th)\sin\th,
\een
where the $\vf$-integral
\ben\label{eq:A-Iphi}
\cI_\vf(P,Q):=\int_0^{2\pi} g\big(\sqrt{P+Q\cos\vf}\,\big)\,d\vf
\een
depends only on the two scalar parameters $(P,Q)$. After this angular
average, the difference in parentheses in \eqref{eq:A-polar} is
$O(\th^2)$ as $\th\to0$, and its product with $w(\th)$ is integrable
for $0<s<1$.

\subsection{The angular kernels}\label{app:kernels}

The numerical tests use the full-sphere profiles $b_7$ and $b_8$ of
\cite[Section~5.3]{HQ}, relabelled as $b_1$ and $b_2$ for
$0<\th<\pi$. Their normalization gives the common BKW relaxation rate
$1/6$ in \eqref{eq:numer-lambda}:

\ben\label{eq:A-kernels}
\ba
b_1(\cos\th)=\f{1}{6\pi^2\,\sin\th\,\sin^2(\th/2)},&\qquad& s=\f12,\quad \nu=1,\\[1mm]
b_2(\cos\th)=\f{5\cos(\th/2)}{192\pi\,\sin\th\,\sin^{5/2}(\th/2)},&\qquad& s=\f34,\quad \nu=\f32,
\ea
\een
where $\nu=2s$. Both kernels are non-integrable at $\th=0$ (grazing
collisions) and satisfy the asymptotic expansion
\ben\label{eq:A-asym}
b(\cos\th)=C_b\,\sin^{-2-2s}(\th/2)+o\big(\sin^{-2-2s}(\th/2)\big),
\qquad \th\to0,
\een
with the constants
\ben\label{eq:A-Cb}
C_b=\f{1}{12\pi^2}\quad(b_1),
\qquad
C_b=\f{5}{384\pi}\quad(b_2).
\een
Accordingly, the weighted kernels
$w(\th)=b(\cos\th)\sin\th$ admit the closed forms
\ben\label{eq:A-w}
w_1(\th)=\f{1}{6\pi^2\sin^2(\th/2)},\qquad
w_2(\th)=\f{5\cos(\th/2)}{192\pi\sin^{5/2}(\th/2)},
\een
with the grazing asymptotics
\ben\label{eq:A-wasym}
w(\th)=K\,\th^{-1-2s}\,(1+O(\th^2)),
\qquad
K:=C_b\,2^{2+2s}
=\f{2}{3\pi^2}\ (b_1),\ \ \f{5\sqrt2}{48\pi}\ (b_2).
\een
The kernel $b_1$ also has a backward singularity at $\th=\pi$.
It is integrable with respect to the spherical measure, since $w_1$ is
bounded there.

\subsection{The function \texorpdfstring{$g$}{g}}\label{app:gfun}

Expanding $\sinc(\rho x)$ in its power series on $0\le\rho\le\lambda\pi$
and integrating term by term gives
\ben\label{eq:A-gseries}
g(x)=\sum_{n=0}^{\infty}a_{2n}\,x^{2n},
\qquad
a_{2n}=\f{(-1)^n(\lambda\pi)^{2n+3+\ga}}{(2n+1)!\,(2n+3+\ga)},
\een
so that $g$ is even and entire, with
$g(0)=\f{(\lambda\pi)^{3+\ga}}{3+\ga}$ and $g''(0)=2a_2$.

For $|l_i|,|m_i|\le N$ one has
\beq
 B=2|l|\le2\sqrt3\,N,\qquad
 A\le |l+m|+|l-m|\le2\sqrt6\,N,
\eeq
since $|l+m|^2+|l-m|^2=2(|l|^2+|m|^2)\le12N^2$. Hence
$x_{\max}\ge2\sqrt6\,N$ covers every argument of $g$ in \eqref{eq:A-beta}.

For each value of $\ga$, the radial function $g$ is computed separately.
The tabulations share the same grid in $x$, but their values, Taylor
coefficients and spline interpolants depend on $\ga$. Since $R/L$ is fixed,
the same radial table can be used for different domain sizes $L$; the
dependence on $L$ is contained in the prefactor $C_0$.
The evaluation of $g$ uses two zones.
\begin{itemize}
\item For $x\le x_{\mathrm{cut}}$ we use the truncated even Taylor
polynomial
\ben\label{eq:A-gtaylor}
g(x)\approx \sum_{n=0}^{4}a_{2n}x^{2n},
\een
i.e.\ degree $8$.
\item On $[x_{\mathrm{cut}},x_{\max}]$ the values $g(x_j)$ are tabulated on
the logarithmic grid
\ben\label{eq:A-splgrid}
x_j=x_{\mathrm{cut}}\,\rho^{j},\quad j=0,\dots,M-1,\qquad
\rho=(x_{\max}/x_{\mathrm{cut}})^{1/(M-1)},
\een
and interpolated by a not-a-knot cubic spline. The nodal values are obtained from the integral in
\eqref{eq:A-ABg}, integrated on the interval $[0,\lambda\pi x]$ and multiplied by $x^{-(3+\ga)}$.
\end{itemize}

We use $x_{\mathrm{cut}}=0.3$, $x_{\max}=1000$, and
$M=4\times10^5$ logarithmically spaced nodes. We check the resulting
evaluation of $g$ against independent reference values, using elementary
formulas for $\ga=0,-1$ and quadrature with an algebraic endpoint weight
for $\ga=-2.9$, with high-precision verification near the observed
maxima. The sampled maximum absolute errors are
approximately $1.12\times10^{-12}$, $8.52\times10^{-13}$ and
$1.33\times10^{-7}$ for $\ga=0,-1,-2.9$, respectively.

\subsection{Precomputation of the \texorpdfstring{$\vf$}{phi}-integral}\label{app:table}

Since $\cI_\vf$ depends on $(l,m,\th)$ only through $(P,Q)$, we
precompute a two-dimensional table for each $\ga$. The same table serves
both angular kernels and all domain sizes $L$, with $R/L$ fixed.
The physical parameters satisfy $P\ge Q\ge0$ by \eqref{eq:A-A2}.
We use a rectangular grid on
$[P_{\min},P_{\max}]\times[Q_{\min},Q_{\max}]$, where
$P_{\min}=Q_{\min}=10^{-8}$ and
\ben\label{eq:A-Pmax}
P_{\max}=Q_{\max}=1.1\cdot4k_{\max}^2,
\qquad k_{\max}=\sqrt3\,N,
\een
with $N=32$, the largest truncation parameter used in the experiments. There are $n=8000$ nodes
in each direction, uniformly spaced in the square-root variables:
\ben\label{eq:A-grid}
\sqrt{P_i}=\sqrt{P_{\min}}+i\,\f{\sqrt{P_{\max}}-\sqrt{P_{\min}}}{n-1},
\qquad i=0,\dots,n-1,
\een
and similarly for $Q_j$.

At each grid point, the table value is computed by the periodic
trapezoidal rule with $8192$ nodes,
\beq
\f{2\pi}{8192}\sum_{r=0}^{8191}
g\!\left(\sqrt{\max\{P_i+Q_j\cos(2\pi r/8192),0\}}\right),
\eeq
using the radial interpolant constructed in Section~\ref{app:gfun}.
The maximum with zero extends the computation to the part $Q>P$ of
the rectangular grid. Values at intermediate points are obtained by
bicubic spline interpolation, except near the diagonal as described below.
The degenerate cases are treated in Subsection~\ref{app:endpoint}.

At $P=Q$, the physical integral remains smooth because
$h(x):=g(\sqrt{x})$ is analytic. The replacement of negative arguments by
zero on the $Q>P$ side reduces regularity across the diagonal and can
impair interpolation for nearby physical pairs. We therefore evaluate
the integral separately in the band
\ben\label{eq:A-strip}
|P-Q|\le0.3\sqrt P+0.5.
\een
For $Q\le P$ and $P+Q\le400$, we use \eqref{eq:A-gseries} to write
\ben\label{eq:A-Iphiseries}
\cI_\vf(P,Q)=\sum_{n=0}^{\infty}a_{2n}M_n(P,Q),
\qquad M_n(P,Q):=\int_0^{2\pi}(P+Q\cos\vf)^n\,d\vf,
\een
and truncate the sum at $n=80$. The moments are computed recursively from
$M_0=2\pi$, $M_1=2\pi P$ and
\ben\label{eq:A-Mnrec}
(n+1)M_{n+1}=(2n+1)P\,M_n-n(P^2-Q^2)M_{n-1},\qquad n\ge1.
\een
For the remaining points in the band, we use direct trapezoidal
quadrature with
\ben\label{eq:A-nphi}
n_\vf=\min\Big\{8192,\ \max\big\{512,\
\big\lfloor27\sqrt{P+Q}\big\rfloor\big\}\Big\}
\een
nodes. 

\subsection{The grazing singularity}\label{app:near}

For $l\ne0$, $m\ne0$ and $l\times m\ne0$ the $\th$-integral in
\eqref{eq:A-polar} is split at $\varepsilon=10^{-2}$:
\beq
\int_0^\pi=\int_0^{\varepsilon}+\int_{\varepsilon}^{\pi} .
\eeq
On $[\varepsilon,\pi]$ the integrand is smooth and the integral is
evaluated by the Gauss--Legendre rule with $128$ nodes in $\th$, each node
requiring one evaluation of $\cI_\vf$.

On $[0,\varepsilon]$, set $h(x)=g(\sqrt x)$ and
\ben\label{eq:A-delta}
\delta(\th,\vf):=A^2(\th,\vf)-B^2=X(\th)+Y(\th)\cos\vf,
\quad
X(\th)=2\big(|l|^2-|m|^2\big)(\cos\th-1),\quad
Y(\th)=4|l\times m|\sin\th .
\een
A third-order Taylor expansion of $h$ at $B^2$ gives
\ben\label{eq:A-taylor}
h(A^2)-h(B^2)=\sum_{k=1}^{3}\f{1}{k!}\,h^{(k)}(B^2)\,\delta^k+R(\th,\vf),
\een
At each quadrature node, we evaluate $g(A)$ and $g(B)$ using the
precomputed cubic interpolant and subtract the three Taylor terms in
\eqref{eq:A-taylor} to approximate the remainder $R$. For fixed $l,m$, the exact remainder
satisfies $R(\th,\vf)=O(\delta^4)=O(\th^4)$ uniformly in $\vf$ as
$\th\to0$. The derivatives of $h$ follow from
\eqref{eq:dg}--\eqref{eq:gpp}:
\ben\label{eq:A-hderiv}
h'(x)=\f{g'(\sqrt x)}{2\sqrt x},\qquad
h''(x)=\f{g''(\sqrt x)}{4x}-\f{g'(\sqrt x)}{4x^{3/2}},\qquad
h'''(x)=\f{g'''(\sqrt x)}{8x^{3/2}}-\f{3g''(\sqrt x)}{8x^{2}}+\f{3g'(\sqrt x)}{8x^{5/2}},
\een
with $h'(0)=-(\lambda\pi)^{5+\ga}/\big(6(5+\ga)\big)$.
Since
\beq
\int_0^{2\pi}\delta^k\,d\vf=2\pi\,I_k(\th),\qquad
I_1=X,\qquad
I_2=X^2+\f12Y^2,\qquad
I_3=X^3+\f32XY^2,
\eeq
and $X=-D\th^2+O(\th^4)$, $Y=4c\,\th+O(\th^3)$ with
$D=|l|^2-|m|^2$, $c=|l\times m|$, the analytic part of the near-region
integral is
\ben\label{eq:A-J}
\ba
\int_0^{\varepsilon}\!\! w(\th)\int_0^{2\pi}\sum_{k=1}^{3}\f{h^{(k)}(B^2)}{k!}\,\delta^k\,d\vf\,d\th
\;\approx\;J_1+J_2+J_3,
\\
J_1=2\pi\cdot 2D\,h'(B^2)\cdot\Big(-\f{C_b\,2^{1+s}}{1-s}\,(1-\cos\varepsilon)^{1-s}\Big),
\\
J_2=2\pi\cdot\f{h''(B^2)}{2}\,K\,\Big(\f{D^2\,\varepsilon^{4-2s}}{4-2s}+\f{8c^2\,\varepsilon^{2-2s}}{2-2s}\Big),
\\
J_3=2\pi\cdot\f{h'''(B^2)}{6}\,K\,\Big(-\f{D^3\,\varepsilon^{6-2s}}{6-2s}-\f{24\,D\,c^2\,\varepsilon^{4-2s}}{4-2s}\Big),
\ea
\een
with constant $K$ as in \eqref{eq:A-wasym}. These are approximations to the
weighted Taylor moments.
The term $J_1$ is exact when $b$ is
replaced by the leading kernel $C_b\sin^{-2-2s}(\th/2)$ in
\eqref{eq:A-asym}. The Taylor remainder integral
$
\int_0^{\varepsilon}w(\th)\int_0^{2\pi}R(\th,\vf)\,d\vf\,d\th
$
is evaluated by a tensor-product rule with $64$ Gauss--Legendre nodes in
$\th$ and $512$ trapezoidal nodes in $\vf$. Thus the integral on the interval $[0,\varepsilon]$
is computed by
\beq
 \beta_{\rm near}^{\rm num}=C_0\left(J_1+J_2+J_3+
 \int_0^\varepsilon w(\th)\int_0^{2\pi}R(\th,\vf)\,d\vf\,d\th\right).
\eeq

\subsection{Collinear configurations}\label{app:endpoint}

When $l\times m=0$, including $l=0$ or $m=0$, one has $Q\equiv0$
in \eqref{eq:A-A2}. The integrand is then independent of $\vf$, and
\eqref{eq:A-polar} reduces to
\ben\label{eq:A-1d}
\beta(l,m)=2\pi C_0\int_0^\pi b(\cos\th)\sin\th\,\big(g(A(\th))-g(B)\big)\,d\th,
\een
with
\ben\label{eq:A-Aendpoint}
A(\th)=2|m|\sin(\th/2)\quad (l=0),
\qquad
A^2(\th)=4|l|^2+4\big(|m|^2-|l|^2\big)\sin^2(\th/2)\quad (l\parallel m).
\een
If $|l|=|m|$, then $A=B$ and $\beta(l,m)=0$.

To avoid cancellation near $\th=0$, we use Taylor expansions for
$g(A)-g(B)$. For $l=0$ and $A<10^{-6}$,
\ben\label{eq:A-gdiff}
g(A)-g(0)\approx\sum_{n=1}^{4}a_{2n}A^{2n}
\een
with the coefficients from \eqref{eq:A-gseries}. 

For $B>0$, when $\delta=A^2-B^2$ is small such that $|\delta|\le10^{-3}B^2$, we compute
$\delta=-4(|l|^2-|m|^2)\sin^2(\th/2)$ directly from the half-angle
formula and use the third-order Taylor expansion of
$h(B^2+\delta)-h(B^2)$ in $\delta$,
with derivatives from \eqref{eq:A-hderiv}.
Outside these ranges, we evaluate the difference by direct subtraction.

The weight $w$ is evaluated using \eqref{eq:A-w}. For $b_1$ and $b_2$,
these half-angle formulas and the even analyticity of $g$ give
\ben\label{eq:A-factor}
w(\th)\big(g(A(\th))-g(B)\big)=\th^{\,1-2s}\,\psi(\th),
\een
where $\psi$ is analytic in $\th^2$ near $\th=0$.
We split the integral at $\varepsilon_0=0.15$ and remove the endpoint
factor on $[0,\varepsilon_0]$ by the substitution
\ben\label{eq:A-power-transform}
\int_0^{\varepsilon_0} f(\th)\,d\th
=\int_0^{\varepsilon_0^{1/p}}f(u^p)\,p\,u^{p-1}\,du,
\qquad
p=\lceil 1/(2-2s)\rceil .
\een
For $b_1$ ($s=1/2$) and $b_2$ ($s=3/4$), one has $p=1$ and $p=2$,
respectively. In both cases $p\,(2-2s)=1$, so the transformed integrand is
$p\,\psi(u^p)$ and is analytic at $u=0$.
We apply Gauss--Legendre quadrature in $u$ on the transformed interval
and directly in $\th$ on $[\varepsilon_0,\pi]$, using $2048$ nodes per
subinterval for $l=0$ and $1024$ for the other collinear pairs.

\subsection{Computation and accuracy}\label{app:summary}
Each kernel mode in the prescribed finite index set is evaluated by the procedure above.

The computation is performed on the two kernels $b_1$ and $b_2$, the exponents
$\ga=0,-1,-2,-2.9$ and seven representative lattice configurations in
$[-8,8]^3\cap\Z^3$: orthogonal equal-norm ($l=(7,0,0)$, $m=(0,7,0)$),
generic ($l=(3,1,2)$, $m=(1,5,0)$), collinear ($l=(4,0,0)$, $m=(2,0,0)$),
$l=0$ ($m=(3,2,6)$), $|m|\gg|l|$ ($l=(1,0,0)$, $m=(7,7,7)$),
$|l|\gg|m|$ ($l=(7,7,7)$, $m=(1,0,0)$) and a large pair
($l=(7,7,7)$, $m=(7,-7,0)$).

The angular evaluation is compared with a separately assembled reference
using the same radial evaluator. For non-collinear pairs with $l,m\ne0$,
the reference uses a tenth-order expansion of $h$ on $[0,0.05]$, with
high-precision coefficients and analytically integrated azimuthal moments,
followed by refined angular product quadrature away from this interval.
The degenerate cases use the corresponding one-dimensional quadrature
with the endpoint expansions. Table~\ref{tab:A-ref} reports the relative differences.

\begin{table}[ht]
\centering
\caption{Relative differences of $\beta(l,m)$ against a separately
assembled angular reference using the same radial evaluator, for both
kernels and the seven lattice configurations.}
\label{tab:A-ref}
\small
\setlength{\tabcolsep}{3pt}
\begin{tabular}{@{}lcccccccc@{}}
\hline
Kernel & $\ga$ & orth.\ eq-norm & generic & collinear & $l=0$ & $|m|\!\gg\!|l|$ & $|l|\!\gg\!|m|$ & large pair \\
\hline
$b_1$ ($s=0.5$) & $0$ & $9.0\times10^{-8}$ & $3.5\times10^{-7}$ & $7.2\times10^{-11}$ & $1.8\times10^{-11}$ & $3.7\times10^{-7}$ & $2.7\times10^{-8}$ & $3.3\times10^{-7}$ \\
 & $-1$ & $8.6\times10^{-8}$ & $5.4\times10^{-7}$ & $3.9\times10^{-11}$ & $2.6\times10^{-10}$ & $3.0\times10^{-7}$ & $7.3\times10^{-9}$ & $4.4\times10^{-7}$ \\
 & $-2$ & $6.9\times10^{-8}$ & $4.5\times10^{-7}$ & $2.7\times10^{-10}$ & $2.8\times10^{-10}$ & $2.2\times10^{-7}$ & $4.4\times10^{-9}$ & $1.7\times10^{-7}$ \\
 & $-2.9$ & $1.3\times10^{-7}$ & $1.6\times10^{-6}$ & $5.3\times10^{-10}$ & $9.6\times10^{-10}$ & $1.4\times10^{-7}$ & $6.1\times10^{-9}$ & $2.5\times10^{-9}$ \\
\hline
$b_2$ ($s=0.75$) & $0$ & $8.2\times10^{-7}$ & $3.4\times10^{-5}$ & $1.5\times10^{-10}$ & $4.2\times10^{-9}$ & $1.1\times10^{-6}$ & $3.8\times10^{-7}$ & $1.4\times10^{-6}$ \\
 & $-1$ & $7.9\times10^{-7}$ & $1.0\times10^{-4}$ & $1.2\times10^{-10}$ & $7.8\times10^{-8}$ & $8.4\times10^{-7}$ & $9.0\times10^{-7}$ & $1.5\times10^{-6}$ \\
 & $-2$ & $6.5\times10^{-7}$ & $1.7\times10^{-6}$ & $1.7\times10^{-9}$ & $2.3\times10^{-9}$ & $6.2\times10^{-7}$ & $9.3\times10^{-8}$ & $3.8\times10^{-6}$ \\
 & $-2.9$ & $5.4\times10^{-7}$ & $2.6\times10^{-6}$ & $3.5\times10^{-9}$ & $2.2\times10^{-7}$ & $4.3\times10^{-7}$ & $6.6\times10^{-7}$ & $9.1\times10^{-7}$ \\
\hline
\end{tabular}
\end{table}

Over these configurations the relative difference ranges from $2\times10^{-11}$
to $2\times10^{-6}$ for $b_1$ and from $1\times10^{-10}$ to $1\times10^{-4}$
for $b_2$. The maximum absolute difference is $5.3\times10^{-6}$ for $b_1$
and $2.4\times10^{-5}$ for $b_2$. Relative differences can be large
near a zero of $\beta(l,m)$. The discrepancies in Table~\ref{tab:A-ref}
assess the angular calculation for the selected low-mode configurations.

\end{document}